\documentclass[a4paper]{article}

\usepackage[top=1.2in, bottom=1.5in, left=1.1in, right=1.8in]{geometry}
\usepackage{amsfonts}
\usepackage{amsmath}
\usepackage{amsthm,amssymb}
\usepackage{CJK,graphicx}
\usepackage{amscd}
\usepackage{amssymb}
\usepackage{mathrsfs}
\usepackage[all,cmtip]{xy}
\usepackage{lmodern}
\usepackage[Symbol]{upgreek}
\usepackage{bm}
\usepackage{eucal}
\usepackage[nopar]{lipsum}
\usepackage{rotating}
\usepackage{tikz}
\usepackage{calc}
\usepackage{tikz-cd}
\usepackage{mathabx}
\usepackage{tikz-3dplot}
\usepackage{hyperref}
\usetikzlibrary{calc}
\usetikzlibrary{arrows.meta,decorations.markings,intersections}
\usetikzlibrary{shapes.geometric}
\usepackage{lipsum}
\usepackage{makecell}
\usepackage{times}
\usepackage[T1]{fontenc}

\newsavebox\CBox
\newcommand\hcancel[2][0.5pt]{%
	\ifmmode\sbox\CBox{$#2$}\else\sbox\CBox{#2}\fi%
	\makebox[0pt][l]{\usebox\CBox}%
	\rule[0.5\ht\CBox-#1/2]{\wd\CBox}{#1}}

\newtheorem{theorem}{Theorem}
\newtheorem{corollary}[theorem]{Corollary}
\newtheorem{definition}[theorem]{Definition}
\newtheorem{lemma}[theorem]{Lemma}
\newtheorem{proposition}[theorem]{Proposition}

\newtheorem{remark}[theorem]{Remark}
\newtheorem{example}[theorem]{Example}

\numberwithin{equation}{section}

\begin{document}
	
\title{\textbf{Tamari lattices as Fukaya categories}}\author{Yin Li}\date{}\maketitle
	
\begin{abstract}
We prove that the derived category of the incidence algebra of the $n$-th Tamari poset is equivalent to the Fukaya--Seidel category of a quasi-homogeneous polynomial in $n-1$ variables with weights $(2,\cdots,n)$ and degree $2n+2$, solving a conjecture of Chapoton in 2012. Along the way, we also show that the derived categories of the incidence algebras of the poset of Dyck words of length $n$ and the $n$-th Tamari poset are equivalent.
\end{abstract}

\section{Introduction}

A lot of effort has been devoted to the computations of Fukaya categories since Seidel laid the foundation of the subject in his monograph \cite{psf}. These computations often lead to illuminating connections to other subjects like algebraic and geometric representation theories, algebraic geometry and combinatorics. As a few examples, see \cite{jas,cghh,ids,djlt,elf,klt,lllmf,ylk,isq}. In this paper, we show that the Fukaya categories of certain weighted homogeneous polynomials are related to the combinatorics of Catalan numbers.

Denote by $\mathrm{Tam}_n$ the $n$-th Tamari poset, which is a partial order on the set of planar binary trees with $n+1$ leaves and $n$ interior vertices. This poset is actually a lattice \cite{htp}. Note that the cardinality of $\mathrm{Tam}_n$ is given by the $n$-th Catalan number $c_n=\frac{1}{n+1}\binom{2n}{n}$. We define $D^b(\mathrm{Tam}_n)$ to be the bounded derived category of modules over the incidence algebra of $\mathrm{Tam}_n$. It is conjectured by Chapoton \cite{fco} and proved by Rognerud \cite{brt} that $D^b(\mathrm{Tam}_n)$ is fractional Calabi--Yau of dimension $(n(n-1),2n+2)$. 

On the other hand, we say a weighted homogeneous polynomial $w_n\in\mathbb{C}[x_2,\cdots,x_n]$ in $n-1$ variables and having an isolated critical point at the origin has \textit{Catalan weights} if
\begin{equation}
w_n(t^2x_2,\cdots,t^nx_n)=t^{2n+2}w_n(x_2,\cdots,x_n).
\end{equation}
Its Milnor number $\mu(w_n)=c_n$ is the $n$-th Catalan number. After Morsification, we get a Lefschetz fibration $\tilde{w}_n:\mathbb{C}^{n-1}\rightarrow\mathbb{C}$, so there is an associated directed $A_\infty$-category $\mathcal{F}(w_n)$, which is known as the \textit{Fukaya--Seidel category} of $w_n$, see \cite{psf}. Denote by $D^\mathit{perf}\mathcal{F}(w_n)$ its derived category. More generally, the derived Fukaya--Seidel category $D^\mathit{perf}\mathcal{F}(w)$ is expected to be fractional Calabi--Yau for a weighted homogeneous polynomial $w\in\mathbb{C}[x_2,\cdots,x_n]$, see \cite{fcp}.

We prove the following result conjectured by Chapoton in \cite{fco}, which establishes the equivalence between derived categories of Tamari posets and the derived Fukaya category of the quasi-homogeneous singularities having Catalan weights.

\begin{theorem}\label{theorem:main}
Let $\Bbbk$ be any field. For any $n\geq2$ and any weighted homogeneous polynomial $w_n$ with Catalan weights and having an isolated critical point at the origin, there is an equivalence
\begin{equation}
D^b(\mathrm{Tam}_n)\simeq D^\mathit{perf}\mathcal{F}(w_n)
\end{equation}
between triangulated categories over $\Bbbk$.
\end{theorem}

\begin{figure}[p]
\centering
\resizebox{\linewidth}{!}{%
\begin{tikzpicture}[x=1cm,y=1cm,line cap=round,line join=round,font=\normalsize]
% The five colours are shared by paths, critical values, and cycles.
\definecolor{ink}{HTML}{1B3549}
\definecolor{edge}{HTML}{466779}
\definecolor{one}{HTML}{115CC0}
\definecolor{two}{HTML}{773AA6}
\definecolor{three}{HTML}{BB5A00}
\definecolor{four}{HTML}{007B6B}
\definecolor{five}{HTML}{C3234B}
\tikzset{every node/.style={text=ink,inner sep=1.3pt},seam/.style={draw=edge,line width=.76pt},cyclefront/.style={line width=1.64pt},cycleback/.style={line width=1.30pt,dash pattern=on 2.4pt off 2.15pt},crosspoint/.style={circle,draw=white,line width=.48pt,fill=ink,inner sep=1.60pt},ray/.style={line width=1.08pt,postaction={decorate},decoration={markings,mark=at position .59 with{\arrow{Stealth[length=5.7pt,width=4.7pt]}}}},root/.style={circle,fill=ink,inner sep=1.24pt},leaf/.style={circle,draw=ink,fill=white,line width=.67pt,inner sep=1.19pt}}
% Model of the compact fibre: a tube, two handles, two open ends.
\pgfdeclareverticalshading{porcelain}{100bp}{color(0bp)=(edge!55);color(25bp)=(edge!42);color(34bp)=(edge!13);
color(55bp)=(edge!4);
color(65bp)=(white);
color(75bp)=(edge!24);
color(100bp)=(edge!30)}
\node at (0,2.12) {$\Sigma=\tilde{w}_3^{-1}(\ast)$};
\shade[shading=porcelain,draw=edge,line width=.8pt] (-5.68,1.64) .. controls (-3.2,1.64) and (-2.1,1.48) .. (0,1.48) .. controls (2.1,1.48) and (3.2,1.64) .. (5.68,1.64) arc[start angle=90,end angle=-90,x radius=.48,y radius=1.64] .. controls (3.2,-1.64) and (2.1,-1.48) .. (0,-1.48) .. controls (-2.1,-1.48) and (-3.2,-1.64) .. (-5.68,-1.64) arc[start angle=270,end angle=90,x radius=.48,y radius=1.64] -- cycle; \draw[seam,densely dashed] (-5.68,-1.64) arc[start angle=-90,end angle=90,x radius=.48,y radius=1.64]; \shade[draw=edge,line width=.8pt,left color=edge!32,right color=edge!5] (5.68,0) ellipse[x radius=.48,y radius=1.64];
			
% The narrow openings are tunnels through the surface, not punctures.
\foreach \xx in {-2.62,2.62}{
\begin{scope}[shift={(\xx,0)}] \path[fill=edge!11] (-1.10,-.25) .. controls (-.56,.75) and (.56,.75) .. (1.10,-.25) .. controls (.53,.20) and (-.53,.20) .. cycle; 
\draw[seam,fill=white] (-.91,0) .. controls (-.43,.44) and (.43,.44) .. (.91,0) .. controls (.43,-.44) and (-.43,-.44) .. cycle;
\draw[seam] (-1.12,-.22) .. controls (-1.04,-.12) and (-.97,-.055) .. (-.91,0);
\draw[seam] (1.12,-.22) .. controls (1.04,-.12) and (.97,-.055) .. (.91,0);
\end{scope}
}
% Back face. Keep these strokes underneath the visible face.
\draw[three,cycleback] (-1.71,0)
arc[start angle=180,end angle=360,x radius=1.71,y radius=.60];
\draw[four,cycleback] (2.62,1.567) .. controls (3.31,1.567) and (3.31,.33) .. (2.62,.33);
\draw[five,cycleback] (2.62,-1.567) .. controls (3.31,-1.567) and (3.31,-.33) .. (2.62,-.33);
% Front face. The only genuine intersections are on this side.
\draw[one,cyclefront,name path=leftloop] (-2.62,0) ellipse[x radius=1.56,y radius=.94];
\draw[two,cyclefront,name path=rightloop] (2.62,0) ellipse[x radius=1.56,y radius=.94];
\draw[three,cyclefront,name path=bridge] (-1.71,0) arc[start angle=180,end angle=0,x radius=1.71,y radius=.60];
\draw[four,cyclefront,name path=upper] (2.62,1.567) .. controls (1.93,1.567) and (1.93,.33) .. (2.62,.33);
\draw[five,cyclefront,name path=lower] (2.62,-1.567) .. controls (1.93,-1.567) and (1.93,-.33) .. (2.62,-.33);
\path[name intersections={of=leftloop and bridge,by=meetA}];
\path[name intersections={of=rightloop and bridge,by=meetB}];
\path[name intersections={of=rightloop and upper,by=meetC}];
\path[name intersections={of=rightloop and lower,by=meetD}];
\foreach \pt in {meetA,meetB,meetC,meetD} \node[crosspoint] at (\pt) {};
\node[text=one]   at (-4.64,0) {$V_1$};
\node[text=two]   at ( 4.64,0) {$V_2$};
\node[text=three] at (0,.98)   {$V_3$};
\node[text=four]  at (3.59,1.14) {$V_4$};
\node[text=five]  at (3.59,-1.14) {$V_5$};
			 
% Projection onto the regular basepoint.
\coordinate (b) at (0,-3.35);
\draw[ink,line width=.9pt,-{Stealth[length=6pt,width=5pt]}] (0,-1.67) -- node[right=4pt] {$\tilde{w}_3$} (0,-3.13);
% Topological coordinates on the base. The values are in real order,
% with the distance between the last two enlarged for readability.
\draw[draw=edge,line width=.78pt,fill=edge!3] (0,-5.87) ellipse[x radius=7.16,y radius=2.52]; 
\foreach \i/\xx/\col in {1/-4.90/one,2/-2.45/two,3/0/three,4/2.45/four,5/4.90/five}{\coordinate (c\i) at (\xx,-5.67);
\draw[\col,ray] (b) .. controls ({.40*\xx},-3.93) and ({.86*\xx},-4.73) .. (c\i);
\filldraw[fill=\col,draw=white,line width=.65pt] (c\i) circle[radius=2.56pt];
\node[anchor=west,text=\col] at (\xx+.11,-5.67) {$c_{\i}$};
}
\node[text=one]   at (-3.01,-4.12) {$\gamma_1$};
\node[text=two]   at (-1.98,-4.34) {$\gamma_2$};
\node[text=three] at ( .35,-4.62) {$\gamma_3$};
\node[text=four]  at (1.98,-4.34) {$\gamma_4$};
\node[text=five]  at (3.01,-4.12) {$\gamma_5$};
\fill[ink] (b) circle[radius=2.24pt];
\node[anchor=south east] at (-.12,-3.29) {$\ast$};
% Rooted planar full binary trees ordered by the table in Section 8.4.
% All four leaves lie on a common horizontal line.
\foreach \i/\xx in {1/-4.90,2/-2.45,3/0,4/2.45,5/4.90}{
\begin{scope}[shift={(\xx,-6.02)},draw=ink,line width=.83pt]
	\coordinate (R) at (0,0);
	\foreach \k/\xp in {a/-.66,b/-.22,c/.22,d/.66}
	\coordinate (leaf\k) at (\xp,-1.03);
	\ifcase\i\or
	\coordinate (P) at (-.22,-.34); \coordinate (Q) at (-.44,-.68);
	\draw (leafd)--(R)--(P)--(leafc) (P)--(Q) (leafa)--(Q)--(leafb);
	\or
	\coordinate (P) at (-.25,-.34); \coordinate (Q) at (0,-.68);
	\draw (leafd)--(R)--(P)--(leafa) (P)--(Q) (leafb)--(Q)--(leafc);
	\or
	\coordinate (P) at (-.44,-.48); \coordinate (Q) at (.44,-.48);
	\draw (P)--(R)--(Q) (leafa)--(P)--(leafb) (leafc)--(Q)--(leafd);
	\or
	\coordinate (P) at (.25,-.34); \coordinate (Q) at (0,-.68);
	\draw (leafa)--(R)--(P)--(leafd) (P)--(Q) (leafb)--(Q)--(leafc);
	\or
	\coordinate (P) at (.22,-.34); \coordinate (Q) at (.44,-.68);
	\draw (leafa)--(R)--(P)--(leafb) (P)--(Q) (leafc)--(Q)--(leafd);
	\fi
	\foreach \k in {a,b,c,d} \node[leaf] at (leaf\k) {};
	\foreach \k in {R,P,Q} \node[root] at (\k) {};
\end{scope}
}
\end{tikzpicture}%
}
\caption{A Lefschetz fibration associated with a morsification of $w_3:\mathbb{C}^2\rightarrow\mathbb{C}$. The five vanishing cycles form a $D_5$ configuration in the smooth fiber $\tilde{w}_3^{-1}(\ast)$. The critical values $c_1,\cdots,c_5$ are labeled by planar binary trees.}
\label{fig:w3-lefschetz}
\end{figure}
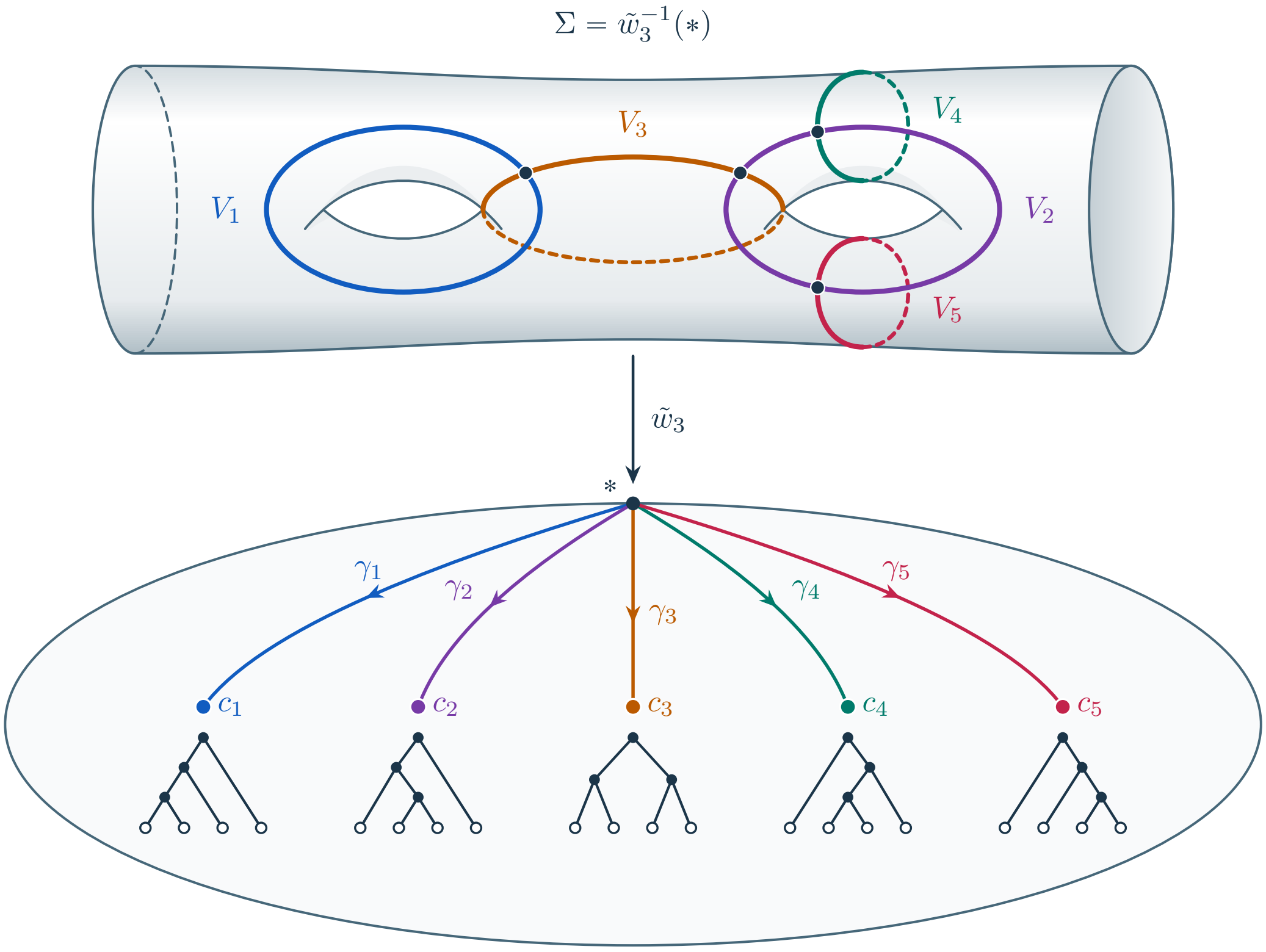

The case $n=3$ of the above theorem is illustrated in Figure \ref{fig:w3-lefschetz}. In particular, this proves that the derived Fukaya--Seidel category $D^\mathit{perf}\mathcal{F}(w_n)$ is fractional Calabi--Yau of dimension $(n(n-1),2n+2)$.

We give an outline of the argument. The proof of Theorem \ref{theorem:main} consists of two parts. In the first part, we study the set $\mathrm{Dyck}_n$ of length-$n$ Dyck words\footnote{By length $n$, we mean the word has $2n$ letters. $n$ is also known as the \textit{semilength}.} and prove the following result, which is also conjectured by Chapoton in \cite{fco}.

\begin{theorem}\label{theorem:Dyck}
For any $n\geq2$ and any field $\Bbbk$, there is an equivalence
\begin{equation}
D^b(\mathrm{Tam}_n)\simeq D^b(\mathrm{Dyck}_n)
\end{equation}
as triangulated categories over $\Bbbk$.
\end{theorem}

To prove Theorem \ref{theorem:Dyck}, we consider in Section \ref{section:TtoD} a sequence of alternative partial orders $\mathrm{Dyck}_n^{(i)}$, $1\leq i\leq n$ on $\mathrm{Dyck}_n$ motivated by the work of Chenevi\`{e}re \cite{ccl}, such that $\mathrm{Dyck}_n^{(1)}=\mathrm{Tam}_n$ and $\mathrm{Dyck}_n^{(n)}=\mathrm{Dyck}_n$. The decomposition of $\mathrm{Dyck}_n$ into different layers then allows us to construct an explicit tilting generator, which realizes the equivalence\footnote{This approach was proposed by Chenevi\`{e}re in \cite{ccl}.}
\begin{equation}
D^b\left(\mathrm{Dyck}_n^{(i-1)}\right)\simeq D^b\left(\mathrm{Dyck}_n^{(i)}\right),\textrm{ }2\leq i\leq n.
\end{equation}
Composing together these equivalences proves Theorem \ref{theorem:Dyck}.

In the second part of the proof, which occupies most of the contents of this paper, we identify $D^b(\mathrm{Dyck}_n)$ with the Fukaya category $D^\mathit{perf}\mathcal{F}(w_n)$.

We assume $n\geq3$, since the $n=2$ case is straightforward to verify. The starting point is the observation that adding a variable of weight $1$ to a weighted homogeneous polynomial with Catalan weights multiplies the Milnor number by $2n+1$. This extended polynomial has a particularly useful representative
\begin{equation}\label{eq:F0}
F_0(e_1,\cdots,e_n)=\frac{1}{2n+2}\sum_{i=1}^nx_i^{2n+2},
\end{equation}
where $e_1,\cdots,e_n$ are elementary symmetric polynomials of $x_1,\cdots,x_n$. After a linear perturbation, the critical points of $F_0-e_1$ are indexed by $n$-element subsets $K\subset\mathbb{Z}_{2n+1}$, and $\mathbb{Z}_{2n+1}$ acts freely on these subsets by translation, and the number of translation orbits is
\begin{equation}
\frac{1}{2n+1}\binom{2n+1}{n}=\frac{1}{n+1}\binom{2n}{n}=\mu(w_n).
\end{equation}
In Sections \ref{section:Fukaya}---\ref{section:thimble}, we establish the geometric framework needed to interpret the corresponding Lefschetz thimbles as products of arcs $L_K=\prod_{i\in K}\alpha_i$ in the derived \textit{partially wrapped Fukaya category} (cf. \cite{daf,gpss,zso})
\begin{equation}\label{eq:Wsym}
D^\mathit{perf}\mathcal{W}\left(\mathrm{Sym}^n(D),\Lambda^{(n)}\right)
\end{equation}
of the $n$-th symmetric product of a closed disc $D$ with $2n+2$ points $\Lambda\subset\partial D$ serving as stops, where $\alpha_i\subset D\setminus\Lambda$ for $i\in K$.

In Section \ref{section:sector}, we choose one representative from each $\mathbb{Z}_{2n+1}$-orbit according to the argument of its critical value. More precisely, we select the critical values contained in a fixed open sector with angular width $\frac{2\pi}{2n+1}$, after a sufficiently small perturbation separating coincident critical values. Let $\mathcal{K}_\theta$ denote the resulting set of representatives. We construct a deformation of $F_0-e_1$ for which the selected critical points indexed by $\mathcal{K}_\theta$ converge, after an appropriate rescaling, to an isolated singularity analytically equivalent to the stabilization $w_n+x_1^2$. Using Seidel's result \cite{pss} on the suspension invariance of the Fukaya categories of Lefschetz fibrations and deformation invariance, we obtain an equivalence between a subcategory $\mathcal{B}_\theta$ of (\ref{eq:Wsym}) and the Fukaya category $D^\mathit{perf}\mathcal{F}(w_n)$. The remaining difficulty is to relate the geometrically defined collection $\mathcal{K}_\theta$ to the combinatorics of Dyck words.

In Section \ref{section:WtoD}, we introduce two weight functions on the set of $n$-element subsets of $\mathbb{Z}_{2n+1}$, such that maximizing the first weight in each translation orbit recovers $\mathcal{K}_\theta$, and maximizing the second gives a collection $\mathcal{K}_{\max}$ of $n$-element subsets $\{u_1,\cdots,u_n\}$ with $0\leq u_1<\cdots<u_n\leq2n$ characterized by $u_i\geq2i$ for $1\leq i\leq n$. By interpolating linearly between these two weight functions, we construct a finite sequence of collections
\begin{equation}\label{eq:K}
\mathcal{K}^{(0)}=\mathcal{K}_\theta,\mathcal{K}^{(1)},\cdots,\mathcal{K}^{(N-1)},\mathcal{K}^{(N)}=\mathcal{K}_{\max},
\end{equation}
in which adjacent collections $\mathcal{K}^{(r-1)}$ and $\mathcal{K}^{(r)}$, where $1\leq r\leq N$, differ by the exchange of a single exceptional object. We also establish the vanishing conditions required by Theorem \ref{theorem:exceptional}, a crucial algebraic fact that enables us to prove equivalences between adjacent triangulated subcategories of (\ref{eq:Wsym}) corresponding to the collections (\ref{eq:K}).

Passing to the opposite category of (\ref{eq:Wsym}), we have a sequence of thick subcategories
\begin{equation}
\mathcal{B}^{(0)}=\mathcal{B}_\theta^\mathrm{op},\mathcal{B}^{(1)},\cdots,\mathcal{B}^{(N-1)},\mathcal{B}^{(N)}=\mathcal{B}_{\max},
\end{equation}
such that the final category $\mathcal{B}^{(N)}$ can be identified with the subcategory of the opposite category of (\ref{eq:Wsym}) generated by the collection of product Lagrangians indexed by $\mathcal{K}_{\max}$.

In Section \ref{section:proj}, we use the description of the partially wrapped Fukaya category (\ref{eq:Wsym}) in terms of higher Auslander algebras due to Dyckerhoff--Jasso--Lekili \cite{djlt}, together with the work of Pan \cite{spr}, to establish the equivalence
\begin{equation}
\mathcal{B}_{\max}\simeq D^b(\mathrm{Dyck}_n).
\end{equation}
We also prove that $\mathcal{B}_{\max}$ admits a tilting generator and one can use its images under the powers of the Serre functor to generate the opposite category of (\ref{eq:Wsym}). This allows us to apply Theorem \ref{theorem:exceptional} to prove that
\begin{equation}
\mathcal{B}_\theta^\mathrm{op}\simeq\mathcal{B}_{\max}.
\end{equation}
Combining with the previous equivalences, we get
\begin{equation}
D^\mathit{perf}\mathcal{F}(w_n)\simeq\mathcal{B}_\theta\simeq\mathcal{B}_{\max}^\mathrm{op}\simeq D^b(\mathrm{Dyck}_n)^\mathrm{op}\simeq D^b(\mathrm{Tam}_n)^\mathrm{op}\simeq D^b(\mathrm{Tam}_n),
\end{equation}
where the last equivalence follows from the self-duality of Tamari posets.

\begin{remark}
In this paper, we shall frequently pass from the partially wrapped Fukaya category (\ref{eq:Wsym}) to its opposite category. This enables us to reconcile the geometric conventions for the direction of wrapping with the algebraic conventions used in Theorem \ref{theorem:exceptional} and in the representation theory of finite posets. Note that passing to the opposite category reverses the direction of morphisms and replaces the Serre functor by its inverse. This allows us to formulate the vanishing conditions arising from the geometry of arcs in precisely the form required by Theorem \ref{theorem:exceptional}. Moreover, the same convention is compatible with the combinatorial identification in Section \ref{section:proj}. See for example, Lemma \ref{lemma:PDyck}, (iii). Thus working with the opposite Fukaya category provides a consistent framework for the geometric, combinatorial and representation-theoretic aspects of the proof.
\end{remark}

\section*{Acknowledgements}
I thank Bernhard Keller for drawing my attention to the subject in 2019 by suggesting that I read the paper of Rognerud \cite{brt}, from which I learned Chapoton's conjectures \cite{fco}. I worked on the problem in 2021, though without much progress. I'd like to thank Ilaria Di Dedda for presenting her work \cite{ids} on higher Auslander correspondence at the \textit{Symplectic Geometry and Gauge Theory Seminar} at Columbia University in October 2023, which motivated me to think about the problem again.

\section*{Methodology}
The current paper was written after several discussions with different versions of ChatGPT, ranging from GPT-5.6 sol to GPT-6.3 Astra. GPT-5.6 sol suggested the general strategy of the proof and GPT-6.3 Astra solved the essential algebraic and combinatorial difficulties (cf. the stuff presented in Sections \ref{section:TtoD}, \ref{section:diff1} and \ref{section:WtoD}). The author's contribution was solely to add some details and clarifications to AI's densely written argument to make it a readable proof.

\section{From Tamari to Dyck and back}\label{section:TtoD}

Let $\mathbb{K}$ be any field. In this section, we prove Theorem \ref{theorem:Dyck}, which relates the derived categories of Dyck words and Tamari posets. To do this, we consider a sequence of partial orders on the set of length-$n$ Dyck words such that the first one is isomorphic to $\mathrm{Tam}_n$ as a poset, and the last one is isomorphic to $\mathrm{Dyck}_n$ with its usual partial order. To compare two adjacent partial orders, we partition the set of Dyck words into layers according to the number of down steps preceding the $i$-th up step. We show that the two adjacent orders coincide on each layer and that the maps describing the effect of the two different orders on the suffix following the $i$-th up step are, respectively, the right and left adjoints of the same order-preserving map. Combining these adjunctions with Serre duality, we construct a tilting generator in the derived category of $\mathrm{Dyck}_n$ equipped with the $(i-1)$-th partial order, whose endomorphism algebra is isomorphic to the incidence algebra of $\mathrm{Dyck}_n$ equipped with the $i$-th partial order. Composing the resulting triangle equivalences yields the desired equivalence.

\subsection{Alternative orders on Dyck words}

Recall that a Dyck word of length $n$ is a path in $\mathbb{Z}_{\geq0}^2$ consisting of up steps $\nearrow=(1,1)$ and down steps $\searrow=(1,-1)$, starting at $(0,0)$ and ending at $(2n,0)$. A nonempty Dyck word is primitive if it first returns to height zero at its end. Label the up steps of the Dyck word from the left to the right by $\nearrow_1,\nearrow_2,\cdots$. For any $i\in\mathbb{N}$, the \textit{primitive block} at $\nearrow_i$ runs from that step through the first subsequent return to the height just before $\nearrow_i$. Such a return always exists since the path of the Dyck word ends at height zero.

\begin{definition}\label{definition:order}
For $1\leq k\leq n$, let $\mathrm{Dyck}_n^{(k)}$ be the poset whose underlying set is $\mathrm{Dyck}_n$, equipped with partial order $\leq_k$ such that $d,d'\in\mathrm{Dyck}_n$ satisfy $d\leq_kd'$ if $d'$ is obtained from $d$ by iterated replacement of $\searrow\blacksquare$ with $\blacksquare\searrow$ at a valley $\searrow\nearrow_i$, where $\blacksquare$ is the single letter $\nearrow_i$ if $i\leq k$ and the primitive block at $\nearrow_i$ if $i>k$.
\end{definition}

Note that Definition \ref{definition:order} is essentially a special case of the alt-Tamari posets introduced by Chenevi\`{e}re in \cite{ccl}, Section 4.1.

\begin{lemma}\label{lemma:n1}
We have $\mathrm{Dyck}_n^{(n)}=\mathrm{Dyck}_n$ and $\mathrm{Dyck}_n^{(1)}\cong\mathrm{Tam}_n$ as posets.
\end{lemma}
\begin{proof}
We first show that $\mathrm{Dyck}_n^{(n)}=\mathrm{Dyck}_n$. For a word $d\in\mathrm{Dyck}_n$, let $n_i(d)$ be the number of the down steps $\searrow$ before $\nearrow_i$. It follows that $\nearrow_i$ is the $i+n_i(d)$-th letter in $d$. Thus $d$ lies weakly below $d'$ if and only if $n_i(d)\geq n_i(d')$ for all $i$. Indeed, comparing heights after each given number of steps is equivalent to comparing the numbers of up steps already taken. If the inequalities hold, move $\nearrow_1,\cdots,\nearrow_n$ one by one to the left to their positions in $d'$. Suppose $\nearrow_1,\cdots,\nearrow_{i-1}$ have already been moved to their prescribed positions. Then every letter occupying a position $k$ with
\begin{equation}
i+n_i(d')\leq k<i+n_i(d)
\end{equation}
in the current word is a down step. Hence $\nearrow_i$ can be moved to its prescribed position by $n_i(d)-n_i(d')$ successive applications of the elementary move $\searrow\nearrow_i\mapsto\nearrow_i\searrow$.

We then prove $\mathrm{Dyck}_n^{(1)}\cong\mathrm{Tam}_n$. Recall that there is a bijection between the set of planar binary trees with $n+1$ leaves and $n$ interior vertices and the set of length $n$ Dyck words, such that if $T=\vert$ is the trivial binary tree with a single leaf, then the associated Dyck word $d(\vert)$ is empty. Moreover, if a tree $T=(T_L,T_R)$ has left subtree $T_L$ and right subtree $T_R$, then
\begin{equation}
d(T)=d(T_L)\nearrow d(T_R)\searrow.
\end{equation}
The right rotation $\left((T_A,T_B),T_C\right)\mapsto\left(T_A,(T_B,T_C)\right)$ on $\mathrm{Tam}_n$ acts by
\begin{equation}
d(T_A)\nearrow d(T_B)\searrow\nearrow d(T_C)\searrow\mapsto d(T_A)\nearrow d(T_B)\nearrow d(T_C)\searrow\searrow
\end{equation}
under this bijection. Note that the moved block is $\nearrow d(T_C)\searrow$. Conversely, in the expression $d(T_L)\nearrow d(T_R)\searrow$, a valley $\searrow\nearrow$ lies in $d(T_L)$ or $d(T_R)$, or it occurs just before the displayed $\nearrow$ when $T_L\neq\vert$. The last case corresponds to the rotation at the root and the first two cases correspond to rotations in the subtrees by induction. Since $\nearrow_1$ is never at a valley, by Definition \ref{definition:order}, every elementary move in $\mathrm{Dyck}_n^{(1)}$ consists of exchanging $\searrow$ with the primitive Dyck block immediately following it. As shown above, these moves correspond precisely to right rotations of planar binary trees. Hence we have a poset isomorphism $\mathrm{Dyck}_n^{(1)}\cong\mathrm{Tam}_n$.
\end{proof}

\subsection{Layers at a fixed up step}

Fix $2\leq i\leq n$, let $t=n_i(d)$ and $\vec{u}=(u_1,\cdots,u_{i-1}):=\left(n_1(d),\cdots,n_{i-1}(d)\right)$. The possible prefixes of $\nearrow_i$, namely the blocks in a Dyck word $d$ starting from the first letter and ending at $\nearrow_i$, are parametrized by
\begin{equation}\label{eq:para}
0\leq t\leq i-1,\textrm{ }0=u_1\leq\cdots\leq u_{i-1}\leq t,\textrm{ where }u_j\leq j-1\textrm{ for }1\leq j<i.
\end{equation}
The height at the end of this block is $i-t$. In the suffix of $\nearrow_i$, namely the block in $d$ consisting of letters after $\nearrow_i$, mark the down steps that attain a strict new minimum of height, starting the comparison at the height $i-t$. This gives the unique factorization
\begin{equation}\label{eq:fact}
d_1\searrow d_2\searrow\cdots\searrow d_r,\textrm{ where }r=i-t+1,
\end{equation}
where the $d_i$ are Dyck words, possibly empty, of total length $n-i$. Note that the marked steps successively reach heights $i-t-1,\cdots,0$. Conversely, any such tuple $(d_1,\cdots,d_r)$ and any prefix satisfying (\ref{eq:para}) give a Dyck word $d$.

\begin{definition}\label{definition:ordD}
For fixed $n,i\in\mathbb{Z}_{\geq2}$, let $D_r$ be the set of $r$-tuples of Dyck words $(d_1,\cdots,d_r)$ of total length $n-i$. We say $(d_1,\cdots,d_r)\leq_D(d_1',\cdots,d_r')$ if $(d_1',\cdots,d_r')\in D_r$ is obtained by the following moves.
\begin{itemize}
	\item[(i)] (Moves within a component) This is the same as in Definition \ref{definition:order}, namely for some $1\leq j\leq r$, we replace $\searrow\blacksquare$ with $\blacksquare\searrow$ for some non-empty primitive Dyck word $\blacksquare$.
	\item[(ii)] (Moves between adjacent components) Suppose for some $1\leq j<r$ we have $d_{j+1}=\blacksquare\tilde{d}_{j+1}$, where $\blacksquare$ is the first primitive block in $d_{j+1}$. Then one replaces $(d_1,\cdots,d_j,\blacksquare\tilde{d}_{j+1},\cdots,d_r)$ with $(d_1,\cdots,d_j\blacksquare,\tilde{d}_{j+1},\cdots,d_r)$.
\end{itemize}
\end{definition}

Note that these moves are precisely the elementary moves at the up steps following $\nearrow_i$ in (\ref{eq:fact}) as in Definition \ref{definition:order}. A primitive block beginning in a component $d_j$ ends within it. If the preceding down step $\searrow$ is a marked separator, the block is the first primitive factor of the next component. In both cases the resulting expression still has the form (\ref{eq:fact}). In particular, the order on the set $D_r$ is anti-symmetric, since its moves strictly increase the height on the corresponding suffixes.

Write $(t,\vec{u},\vec{d})$ for a Dyck word, where $\vec{d}\in D_r$. For a fixed value of $t$, consider the layer
\begin{equation}
L_t:=\left\{d\in\mathrm{Dyck}_n\vert n_i(d)=t\right\},
\end{equation}
then in either of the posets $\mathrm{Dyck}_n^{(i)}$ and $\mathrm{Dyck}_n^{(i-1)}$, it has the same partial order. In fact, a move at $\nearrow_j$ with $j<i$ decreases $u_j$ by one and preserves $t,\vec{d}$, while a move at $\nearrow_i$ is possible exactly when $t>u_{i-1}$ and decreases $t$ by $1$. Since no elementary move increases $t$, a sequence of moves between two words in $L_t$ cannot involve a move at $\nearrow_i$, which is how the poset $\mathrm{Dyck}_n^{(i)}$ differs from $\mathrm{Dyck}_n^{(i-1)}$. Let $U_t$ be the set of admissible tuples $\vec{u}\in\mathbb{Z}_{\geq0}^{i-1}$ specified by (\ref{eq:para}), then there is a partial order $\leq_U$ on $U_t$ defined by
\begin{equation}
\vec{u}\leq_U\vec{u}'\Leftrightarrow u_j\geq u_j'\textrm{ for every }1\leq j<i.
\end{equation}
The reason for reversing the inequalities is that an elementary move at $\nearrow_j$, with $j<i$, moves $\nearrow_j$ one position to the left. Consequently, $u_j$ decreases by one while the Dyck word becomes larger in the poset. 

\begin{lemma}
We have
\begin{equation}
\mathrm{Dyck}_n^{(i)}|_{L_t}\cong\mathrm{Dyck}_n^{(i-1)}|_{L_t}\cong(U_t,\leq_U)\times(D_r,\leq_D)
\end{equation}
as posets.
\end{lemma}
\begin{proof}
We have proved the first ismorphism. For the second one, suppose $u_j\geq u_j'$ for every $1\leq j<i$. As in the proof of Lemma \ref{lemma:n1}, we successively move $\nearrow_1,\cdots,\nearrow_{i-1}$ to their prescribed positions $j+u_j'$ by elementary moves of the form $\searrow\nearrow_j\mapsto\nearrow_j\searrow$. All these moves take place strictly before $\nearrow_i$, whose position remains fixed at $i+t$. In particular, neither $t$ nor $\vec{d}$ changes. This proves that the induced order on $U_t$ is precisely $\leq_U$.
\end{proof}

The two elementary moves at $\nearrow_i$ prescribed by Definition \ref{definition:order} in the posets $\mathrm{Dyck}_n^{(i)}$ and $\mathrm{Dyck}_n^{(i-1)}$ induce the following two maps
\begin{equation}
f_r^{(i)}(d_1,\cdots,d_r)=(\square,d_1,\cdots,d_r),
\end{equation}
\begin{equation}
f_r^{(i-1)}(d_1,\cdots,d_r)=(d_1,\square,d_2,\cdots,d_r)
\end{equation}
on the tuples $\vec{d}$, respectively, where $\square$ stands for the empty word. In the first case, the moved down step becomes the first separator. In the second case, the primitive block at $\nearrow_i$ is $\nearrow_id_1\searrow$, and the moved down step immediately follows its final $\searrow$.

\begin{example}
Let $n=3$ and $i=2$. In this case, each tuple in $D_r$ has a single nonempty component $\nearrow\searrow$, and every elementary move of Definition \ref{definition:ordD} shifts this component one position to the left, thereby producing a larger element of $D_r$. Thus $D_2$ and $D_3$ are chains of two and three elements, respectively. Both of the maps $f_2^{(2)}$ and $f_2^{(1)}$ send the minimum of the poset $D_2$ to the minimum of the poset $D_3$. The maximum $(\nearrow\searrow,\square)$ of $D_2$ goes to the middle element of $D_3$ under $f_2^{(2)}$, and to the maximum of $D_3$ under $f_2^{(1)}$. In words, the two moves of Definition \ref{definition:ordD} at $\nearrow_2$ send $\nearrow\searrow\nearrow\nearrow\searrow\searrow$ to $\nearrow\nearrow\searrow\nearrow\searrow\searrow$ and $\nearrow\nearrow\nearrow\searrow\searrow\searrow$, respectively.
\end{example}

Recall that for two posets $(P,\leq_P)$, $(Q,\leq_Q)$ and two order preserving maps $f:P\rightarrow Q$, $g:Q\rightarrow P$, we say that $f$ is a \textit{left adjoint} of $g$, and denote $f\dashv g$, if
\begin{equation}
f(p)\leq_Qq\equiv p\leq_Pg(q),
\end{equation}
for every $p\in P$ and $q\in Q$.

\begin{lemma}\label{lemma:order}
The maps $f_r^{(i)},f_r^{(i-1)}:D_r\rightarrow D_{r+1}$ are order-preserving. The concatenation
\begin{equation}
\begin{split}
\mathrm{con}_r:D_{r+1}&\rightarrow D_r, \\
(d_1,d_2,d_3,\cdots,d_{r+1})&\mapsto(d_1d_2,d_3,\cdots,d_{r+1})
\end{split}
\end{equation}
is order preserving and satisfies $f_r^{(i)}\dashv\mathrm{con}_r\dashv f_r^{(i-1)}$.
\end{lemma}
\begin{proof}
Insertion of an empty word in the first entry preserves both types of moves in Definition \ref{definition:ordD}. For insertion in the second position, write $\vec{d}=(d_1,\blacksquare\tilde{d}_2,d_3,\cdots,d_r)$ and $\vec{d}'=(d_1\blacksquare,\tilde{d}_2,d_3,\cdots,d_r)$, where $\blacksquare$ is the first primitive block of the Dyck word $d_2$. By the definition of $f_r^{(i-1)}$, we have the following sequence of elementary moves in $D_{r+1}$:
\begin{equation}
\begin{split}
f_r^{(i-1)}(\vec{d})&=(d_1,\square,\blacksquare\tilde{d}_2,d_3,\cdots,d_r) \\
&\rightarrow(d_1,\blacksquare,\tilde{d}_2,d_3,\cdots,d_r) \\
&\rightarrow(d_1\blacksquare,\square,\tilde{d}_2,d_3,\cdots,d_r) \\
&=f_r^{(i-1)}(\vec{d}').
\end{split}
\end{equation}
Consequently, $f_r^{(i-1)}(\vec{d})\leq_Df_r^{(i-1)}(\vec{d}')$. The check of $\mathrm{con}_r(\vec{d})\leq_D\mathrm{con}_r(\vec{d}')$ is similar and straightforward. We therefore omit the details.

Both $\mathrm{con}_r\circ f_r^{(i)}$ and $\mathrm{con}_r\circ f_r^{(i-1)}$ are the identity. Starting with the pair $(\square,d_1d_2)$, transfer the primitive blocks of $d_1$ according to their orders, followed by the primitive blocks in $d_2$, we will then arrive at the intermediate pair $(d_1,d_2)$ and the final pair $(d_1d_2,\square)$. Hence $f_r^{(i)}\circ\mathrm{con}_r\leq_D\mathrm{id}\leq_Df_r^{(i-1)}\circ\mathrm{con}_r$.
\end{proof}

For $\bullet=i-1$ or $i$, define $f_{r,s}^{(\bullet)}:=f_{s-1}^{(\bullet)}\circ\cdots\circ f_r^{(\bullet)}$ for $r<s$ and $f_{r,r}^{(\bullet)}:=\mathrm{id}_{D_r}$.

\begin{lemma}\label{lemma:comparison}
Let $r=i-t+1$ and $s=i-t'+1$. In $\mathrm{Dyck}_n^{(\bullet)}$ the comparison $(t,\vec{u},\vec{d})\leq_{\bullet}(t',\vec{u}',\vec{d}')$ holds exactly when
\begin{equation}
t\geq t',\textrm{ }\vec{u}\geq\vec{u}',\textrm{ }f_{r,s}^{(\bullet)}(\vec{d})\leq_D\vec{d}',
\end{equation}
where $\vec{u}\geq\vec{u'}$ means the inequality holds componentwise, and the first inequality ensures that $r\leq s$.
\end{lemma}
\begin{proof}
Suppose $(t,\vec{u},\vec{d})\leq_{\bullet}(t',\vec{u}',\vec{d}')$. By definition, there exists a sequence of elementary moves
\begin{equation}
\left(t_0,\vec{u}^{(0)},\vec{d}^{(0)}\right)\rightarrow\cdots\rightarrow\left(t_\ell,\vec{u}^{(\ell)},\vec{d}^{(\ell)}\right),
\end{equation}
where $\left(t_0,\vec{u}^{(0)},\vec{d}^{(0)}\right)=(t,\vec{u},\vec{d})$ and $\left(t_\ell,\vec{u}^{(\ell)},\vec{d}^{(\ell)}\right)=(t',\vec{u}',\vec{d}')$. Let $r_k=i-t_k+1$, so that $\vec{d}^{(k)}\in D_{r_k}$. For each $0\leq k<\ell$, the elementary move from $\left(t_k,\vec{u}^{(k)},\vec{d}^{(k)}\right)$ to $\left(t_{k+1},\vec{u}^{(k+1)},\vec{d}^{(k+1)}\right)$ is one of the following three types.
\begin{itemize}
	\item[(i)] (A move at $\nearrow_j$ with $j<i$) In this case,
	\begin{equation}
	t_{k+1}=t_k,\textrm{ }\vec{u}^{(k+1)}=\vec{u}^{(k)}-\vec{e}_j,\textrm{ }\vec{d}^{(k+1)}=\vec{d}^{(k)},
	\end{equation}
    where $\vec{e}_j$ denotes the $j$-th standard basis vector of $\mathbb{Z}^{i-1}$.
    \item[(ii)] (A move at $\nearrow_i$) In this case,
    \begin{equation}
    t_{k+1}=t_k-1,\textrm{ }\vec{u}^{(k+1)}=\vec{u}^{(k)},\textrm{ }\vec{d}^{(k+1)}=f_{r_k}^{(\bullet)}\left(\vec{d}^{(k)}\right).
    \end{equation}
    \item[(iii)] (A move at $\nearrow_j$ with $j>i$) In this case,
    \begin{equation}
    t_{k+1}=t_k,\textrm{ }\vec{u}^{(k+1)}=\vec{u}^{(k)},\textrm{ }\vec{d}^{(k)}\leq_D\vec{d}^{(k+1)}.
    \end{equation}
\end{itemize}
It follows immediately that
\begin{equation}
t=t_0\geq\cdots\geq t_\ell=t'
\end{equation}
and
\begin{equation}
\vec{u}=\vec{u}^{(0)}\geq\cdots\geq\vec{u}^{(\ell)}=\vec{u}',
\end{equation}
where the latter inequalities are understood componentwise. It remains to prove that $f_{r,s}^{(\bullet)}(\vec{d})\leq_D\vec{d}'$. We claim that for every $0\leq k\leq\ell$, $f_{r,r_k}^{(\bullet)}(\vec{d})\leq_D\vec{d}^{(k)}$. To see this, we proceed by induction on $k$. For $k=0$, the claim follows from $f^{(\bullet)}_{r,r_0}(\vec{d})=f^{(\bullet)}_{r,r}(\vec{d})=\vec{d}$. Suppose that the claim holds for some $k<\ell$, we consider the following two possibilities.
\begin{itemize}
	\item If $t_{k+1}=t_k$, then the cases (i) and (iii) above imply that $\vec{d}^{(k)}\leq_D\vec{d}^{(k+1)}$. Consequently,
	\begin{equation}
	f_{r,r_{k+1}}^{(\bullet)}(\vec{d})=f_{r,r_k}^{(\bullet)}(\vec{d})\leq_D\vec{d}^{(k)}\leq_D\vec{d}^{(k+1)}.
	\end{equation}
    \item If $t_{k+1}=t_k-1$, then the case (ii) above implies $\vec{d}^{(k+1)}=f_{r_k}^{(\bullet)}\left(\vec{d}^{(k)}\right)$. It follows from Lemma \ref{lemma:order} that
    \begin{equation}
    f_{r,r_{k+1}}^{(\bullet)}(\vec{d})=f_{r_k}^{(\bullet)}\left(f_{r,r_k}^{(\bullet)}(\vec{d})\right)\leq f_{r_k}^{(\bullet)}(\vec{d}^{(k)})=\vec{d}^{(k+1)}.
    \end{equation}
\end{itemize}
This completes the proof of the necessity part. 

Conversely, suppose $t\geq t'$, $\vec{u}\geq\vec{u}'$ and $f_{r,s}^{(\bullet)}(\vec{d})\leq_D\vec{d}'$, we shall construct a sequence of elementary moves in $\mathrm{Dyck}_n^{(\bullet)}$ realizing $(t,\vec{u},\vec{d})\leq_{\bullet}(t',\vec{u}',\vec{d}')$. The construction has three steps.
\begin{itemize}
	\item[(i)] (Changing the prefix coordinates from $\vec{u}$ to $\vec{u}'$) Since $u_j\geq u_j'$ for every $1\leq j<i$, we may successively move $\nearrow_1,\cdots,\nearrow_{i-1}$ to their prescribed positions, as in the proof of Lemma \ref{lemma:n1}. Since $j<i$, these moves are permitted in both $\mathrm{Dyck}_n^{(i)}$ and $\mathrm{Dyck}_n^{(i-1)}$. Moreover, they leave $t$ and $\vec{d}$ unchanged. It follows that
	\begin{equation}
	(t,\vec{u},\vec{d})\leq_\bullet(t,\vec{u}',\vec{d}).
	\end{equation}
    \item[(ii)] (Changing the layer from $t$ to $t'$) By (\ref{eq:para}), $u'_{i-1}\leq t'$. For every $a\in\mathbb{Z}$ with $t'<a\leq t$, we have $a>u'_{i-1}$. Thus, whenever the current layer is $a>t'$, there is at least one down step between $\nearrow_{i-1}$ and $\nearrow_i$. In particular, an elementary move at $\nearrow_i$ is admissible. Applying these moves successively $t-t'$ times gives
    \begin{equation}
    (t,\vec{u}',\vec{d})\mapsto\left(t',\vec{u}',f_{s-1}^{(\bullet)}\circ\cdots\circ f_r^{(\bullet)}(\vec{d})\right)
    \end{equation}
    By the definition of $f_{r,s}^{(\bullet)}$, this gives
    \begin{equation}
    (t,\vec{u}',\vec{d})\leq_\bullet\left(t',\vec{u}',f_{r,s}^{(\bullet)}(\vec{d})\right).
    \end{equation}
    \item[(iii)] (Changing the suffix tuple from $f_{r,s}^{(\bullet)}(\vec{d})$ to $\vec{d}'$) By assumption $f_{r,s}^{(\bullet)}(\vec{d})\leq_D\vec{d}'$, so there exists a sequence of elementary moves from $f_{r,s}^{(\bullet)}(\vec{d})$ to $\vec{d}'$ in $D_s$. Consequently,
    \begin{equation}
    \left(t',\vec{u}',f_{r,s}^{(\bullet)}(\vec{d})\right)\leq_\bullet(t',\vec{u}',\vec{d}').
    \end{equation}
\end{itemize}
The proof is completed by combing the three steps above with the transitivity of $\leq_\bullet$.
\end{proof}

\subsection{Construction of a tilting object and derived equivalence}

We start by introducing some basic notions. For a finite poset $P$, the linear category $\Bbbk P$ has a basis morphism $x\rightarrow y$ precisely for $x\leq_P y$, with the composite of two basis morphisms
\begin{equation}
(z\rightarrow w)\circ(x\rightarrow y)=\begin{cases}
0 & y\neq z, \\
x\rightarrow w & y=z.
\end{cases}
\end{equation}
Its endomorphism algebra is the incidence algebra. Let $h_x=\Bbbk P(-,x)$, then $\hom(h_x,h_y)=\hom_{\Bbbk P}(x,y)$. Let $\mathit{Perf}(\Bbbk P)$ be the homotopy category of bounded complexes of finitely generated projectives, and let $D^b(P)$ be the derived category. With our assumptions, we actually have $D^b(P)=\mathit{Perf}(\Bbbk P)$.

For an order-preserving map $f:P\rightarrow Q$ between finite posets, we use the same notation to denote the functor $D^b(P)\rightarrow D^b(Q)$ induced by $f$ which sends $h_x$ to $h_{f(x)}$, and a basis arrow to the corresponding basis arrow. In particular, composition of poset maps gives composition of functors. Moreover, adjunctions of poset maps give adjunctions of these functors.

Write $\mathbb{S}_r$ for the Serre functor on the derived category $D^b(D_r)$. For an object $X$ of $D^b(D_r)$ and an object $Z$ of $D^b(D_{r+1})$, Lemma \ref{lemma:order} gives
\begin{equation}\label{eq:Serre}
\begin{split}
\hom\left(Z,f_r^{(i-1)}(\mathbb{S}_r(X))\right)&\cong\hom\left(\mathrm{con}_r(Z),\mathbb{S}_r(X)\right)\cong\hom(X,\mathrm{con}_r(Z))^\ast \\
&\cong\hom\left(f_r^{(i)}(X),Z\right)^\ast\cong\hom\left(Z,\mathbb{S}_{r+1}\left(f_r^{(i)}(X)\right)\right).
\end{split}
\end{equation}
These isomorphisms are natural, so the Yoneda lemma gives an isomorphism $\theta_{r,r+1}:f_r^{(i-1)}\circ\mathbb{S}_r\xrightarrow{\simeq}\mathbb{S}_{r+1}\circ f_r^{(i)}$. For $r<s$, composing these isomorphisms we obtain
\begin{equation}
\theta_{r,s}:f_{r,s}^{(i-1)}\circ\mathbb{S}_r\xrightarrow{\simeq}\mathbb{S}_s\circ f_{r,s}^{(i)},\textrm{ where }\theta_{r,r}=\mathrm{id}.
\end{equation}
By construction, for $r\leq s\leq l$ they satisfy
\begin{equation}\label{eq:theta}
\theta_{r,l}(X)=\theta_{s,l}\left(f_{r,s}^{(i)}(X)\right)\circ f_{s,l}^{(i-1)}(\theta_{r,s}(X))
\end{equation}
for any object $X$ of $D^b(D_r)$.

For each admissible pair $(t,\vec{u})$, let
\begin{equation}
J_{t,\vec{u}}^{(\bullet)}:D^b(D_r)\rightarrow D^b\left(\mathrm{Dyck}_n^{(\bullet)}\right)
\end{equation}
be the functor induced by the poset map $\vec{d}\mapsto(t,\vec{u},\vec{d})$. If $t\geq t'$ and $\vec{u}\geq\vec{u}'$, then for $X$ an object of $D^b(D_r)$ and $Y$ an object of $D^b(D_s)$ there is a natural identification
\begin{equation}\label{eq:J}
R\hom_{\mathrm{Dyck}_n^{(\bullet)}}\left(J_{t,\vec{u}}^{(\bullet)}(X),J_{t',\vec{u}'}^{(\bullet)}(Y)\right)\cong R\hom_{D_s}\left(f_{r,s}^{(\bullet)}(X),Y\right).
\end{equation}
If $t<t'$ or $u_j<u_j'$ for some $1\leq j<i$, then the left-hand side of (\ref{eq:J}) vanishes by Lemma \ref{lemma:comparison}. In particular, the functor $J_{t,\vec{u}}^{(\bullet)}$ is fully faithful. For $r\leq s\leq l$, composition in (\ref{eq:J}) is given by
\begin{equation}\label{eq:compo}
(g,f)\mapsto g\circ f_{s,l}^{(\bullet)}(f).
\end{equation}

Recall that for a triangulated category $\mathcal{T}$ and a set of objects $\mathcal{E}$ of $\mathcal{T}$, $\mathrm{thick}(\mathcal{E})\subset\mathcal{T}$ is the smallest full triangulated subcategory containing $\mathcal{E}$ and closed under taking direct summands. A tilting generator of $\mathcal{T}$ is an object $G$ such that $\mathrm{thick}(G)=\mathcal{T}$ and $\hom_\mathcal{T}(G,G[\sigma])=0$ for any $\sigma\neq0$.

\begin{proposition}\label{proposition:tilt}
In $D^b\left(\mathrm{Dyck}_n^{(i-1)}\right)$, the object
\begin{equation}
T=\bigoplus_{(t,\vec{u},\vec{d})\in\mathrm{Dyck}_n^{(i-1)}}T_{t,\vec{u},\vec{d}},\textrm{ where }T_{t,\vec{u},\vec{d}}=J_{t,\vec{u}}^{(i-1)}\left(\mathbb{S}_{i-t+1}(h_{\vec{d}})\right)
\end{equation}
is a tilting generator, whose endomorphism algebra is isomorphic to $\Bbbk\mathrm{Dyck}_n^{(i)}$.
\end{proposition}
\begin{proof}
For each fixed $(t,\vec{u})$ the objects $\left\{\mathbb{S}_r(h_{\vec{d}})\right\}$ generate $D^b(D_r)$ because $\mathbb{S}_r$ is an equivalence. Thus the thick subcategory generated by $T$ contains all $J_{t,\vec{u}}^{(i-1)}h_{\vec{d}}$. As the prefix varies, these are all the representable modules of $\Bbbk\mathrm{Dyck}_n^{(i-1)}$, proving generation.

For $t\geq t'$, $\vec{u}\geq\vec{u}'$ and $\sigma\in\mathbb{Z}$, we have by (\ref{eq:J}) that
\begin{equation}\label{eq:hom}
\begin{split}
\hom\left(T_{t,\vec{u},\vec{d}},T_{t',\vec{u}',\vec{d}'}[\sigma]\right)&\cong\hom\left(f_{r,s}^{(i-1)}\left(\mathbb{S}_r(h_{\vec{d}})\right),\mathbb{S}_s\left(h_{\vec{d}'}[\sigma]\right)\right) \\
&\cong\hom\left(\mathbb{S}_s\left(f_{r,s}^{(i)}(h_{\vec{d}})\right),\mathbb{S}_s\left(h_{\vec{d}'}[\sigma]\right)\right) \\
&\cong\hom\left(f_{r,s}^{(i)}(h_{\vec{d}}),h_{\vec{d}'}[\sigma]\right),
\end{split}
\end{equation}
where the second isomorphism follows from (\ref{eq:Serre}), the $\hom$ spaces on the left-hand side are taken in $D^b\left(\mathrm{Dyck}_n^{(i-1)}\right)$ and the $\hom$ spaces on the right-hand side are taken in $D^b(D_s)$. For all other prefix pairs $(t,\vec{u})$ and $(t',\vec{u}')$, the $\hom$ spaces are zero. Note that when $\sigma\neq0$, since both $f_{r,s}^{(i)}(h_{\vec{d}})$ and $h_{\vec{d}'}$ are representable modules, (\ref{eq:hom}) vanishes. 

For the composition of morphisms, define the map
\begin{equation}
\begin{split}
\Phi_{X,Y}:\hom_{D^b(D_s)}\left(f_{r,s}^{(i)}(X),Y\right)&\xrightarrow{\cong}\hom_{D^b(D_s)}\left(f_{r,s}^{(i-1)}\left(\mathbb{S}_r(X)\right),\mathbb{S}_s(Y)\right), \\
f&\mapsto\mathbb{S}_s(f)\circ\theta_{r,s}(X)
\end{split}
\end{equation}
for any object $X$ in $D^b(D_r)$ and any object $Y$ in $D^b(D_s)$. To see this is an isomorphism, note that it is the composition of the following two isomorphisms
\begin{equation}
\begin{split}
\hom_{D^b(D_s)}\left(f_{r,s}^{(i)}(X),Y\right)&\xrightarrow{\mathbb{S}_s}\hom_{D^b(D_s)}\left(\mathbb{S}_s\left(f_{r,s}^{(i)}(X)\right),\mathbb{S}_s(Y)\right) \\
&\xrightarrow{-\circ\theta_{r,s}(X)}\hom_{D^b(D_s)}\left(f_{r,s}^{(i-1)}\left(\mathbb{S}_r(X)\right),\mathbb{S}_s(Y)\right),
\end{split}
\end{equation}
where the second isomorphism follows from (\ref{eq:theta}). If $g:f_{s,l}^{(i)}(Y)\rightarrow Z$ is another morphism in $D^b(D_l)$, then by (\ref{eq:compo}), the composition of $f$ and $g$ is $g\circ f_{s,l}^{(i)}(f):f_{r,l}^{(i)}(X)\rightarrow Z$. Similarly, the composition of $\Phi_{X,Y}(f)$ and $\Phi_{Y,Z}(g)$ is
\begin{equation}
\begin{split}
\Phi_{Y,Z}(g)\circ f_{s,l}^{(i-1)}\left(\Phi_{X,Y}(f)\right)&=\mathbb{S}_l(g)\circ\theta_{s,l}(Y)\circ f_{s,l}^{(i-1)}(\mathbb{S}_s(f))\circ f_{s,l}^{(i-1)}(\theta_{r,s}(X)) \\
&=\mathbb{S}_l\left(g\circ f_{s,l}^{(i)}(f)\right)\circ\theta_{r,l}(X) \\
&=\Phi_{X,Z}\left(g\circ f_{s,l}^{(i)}(f)\right),
\end{split}
\end{equation}
where the second equality follows from the naturality of $\theta_{s,l}$ and (\ref{eq:theta}). Taking $X,Y,Z$ to be representable modules proves the claimed isomorphism with $\Bbbk\mathrm{Dyck}_n^{(i)}$.
\end{proof}

\begin{proof}[Proof of Theorem \ref{theorem:Dyck}]
Proposition \ref{proposition:tilt} identifies $D^b\left(\mathrm{Dyck}_n^{(i-1)}\right)$ with $D^b\left(\mathrm{Dyck}_n^{(i)}\right)$ for each $2\leq i\leq n$. Composing these equivalences and applying Lemma \ref{lemma:n1} finishes the proof. The $n=1$ case is trivial.
\end{proof}

\section{Triangle equivalence between categories differing by one exceptional object}\label{section:diff1}

Suppose $n\geq3$. Let $\mathcal{T}$ be an idempotent complete triangulated category over $\Bbbk$, with a smooth and proper pretriangulated dg enhancement $\mathcal{T}_\mathrm{dg}$. Let $\mathbb{S}$ be the Serre functor on $\mathcal{T}$ satisfying $\mathbb{S}^{2n+2}\simeq[\sigma]$ for some $\sigma\in\mathbb{Z}$. For a full subcategory $\mathcal{C}\subset\mathcal{T}$, the condition $X\in{}^\perp\mathcal{C}$ means that $R\hom(X,\mathcal{C})=0$, and $X\in\mathcal{C}^\perp$ means that $R\hom(\mathcal{C},X)=0$. The purpose of this section is to prove the following theorem, which serves as a useful algebraic tool for comparing different subcategories of the partially wrapped Fukaya category constructed in Sections \ref{section:sector} and \ref{section:WtoD}.

\begin{theorem}\label{theorem:exceptional}
Let $\mathcal{B}$ and $\mathcal{B}'$ be generated by two subcollections of a single exceptional collection in $\mathcal{T}$. Suppose the second subcollection is obtained from the first one by replacing the object $X$ with $Y$. Assume
\begin{equation}\label{eq:s1}
R\hom_\mathcal{T}\left(\mathcal{B},\mathbb{S}^j(\mathcal{B})\right)=R\hom_\mathcal{T}\left(\mathcal{B}',\mathbb{S}^j(\mathcal{B}')\right)=0\textrm{ for }2\leq j\leq 2n+1,
\end{equation}
\begin{equation}\label{eq:s2}
R\hom_\mathcal{T}\left(Y,\mathbb{S}^j(\mathcal{B})\right)=0\textrm{ for }2\leq j\leq 2n+1\textrm{ and }j\neq a
\end{equation}
for some $2\leq a\leq2n+1$. If $\mathcal{B}$ has a tilting generator and $\mathcal{T}=\mathrm{thick}\left(\{\mathbb{S}^i(\mathcal{B})\vert0\leq i<2n+1\}\right)$, then
\begin{equation}\label{eq:s3}
\mathcal{B}'\simeq\mathcal{B},\textrm{ }\mathcal{T}=\mathrm{thick}\left(\{\mathbb{S}^i(\mathcal{B}')\vert0\leq i<2n+1\}\right).
\end{equation}
In particular, $\mathcal{B}'$ also has a tilting generator.
\end{theorem}

The proof of Theorem \ref{theorem:exceptional} consists of four steps. First, in Section \ref{section:diagram} we use the Serre translates $\mathbb{S}^i(\mathcal{B})$, $0\leq i\leq2n$ to identify $\mathcal{T}$ with the category of  $\mathcal{B}$-valued diagrams of perfect modules over an $A_{2n+1}$ quiver. Second, in Section \ref{section:object} we use the assumption (\ref{eq:s2}) to obtain an explicit semiorthogonal decomposition of $\mathcal{B}'$ with the subcategory $\mathcal{U}\subset\mathcal{T}$ generated by the common members of the two exceptional subcollections as one of its components. Third, we compare the semiorthogonal decompositions of $\mathcal{B}$ and $\mathcal{B}'$ by computing the derived $\hom$ complexes from objects of $\mathcal{U}$ to the respective complements in the semiorthogonal decompositions, which yields an equivalence $\mathcal{B}\simeq\mathcal{B}'$. This is done in Section \ref{section:glue}. Finally, we show in Section \ref{section:generation} that $\mathbb{S}^i(\mathcal{B}')$, $0\leq i\leq2n$ generate $\mathcal{T}$.

\subsection{Diagrams of perfect modules over a quiver}\label{section:diagram}

Let $Q$ be the $A_{2n+1}$ quiver $0\rightarrow1\rightarrow\cdots\rightarrow 2n$. We use covariant representations of $Q$. Denote by $[l,r]_Q$ the representation with one copy of $\Bbbk$ at each vertex from $l$ to $r$, identity maps between these copies, and zero elsewhere. Put
\begin{equation}
s_i=[i,i]_Q,\textrm{ }P_i=[i,2n]_Q,\textrm{ }I_i=[0,i]_Q.
\end{equation}
Thus $P_i$ is projective and $I_i$ is injective. Write $\mathbb{S}_Q$ for the Serre functor on $D^b(\mathrm{rep}_\Bbbk Q)$, where $\mathrm{rep}_\Bbbk Q$ is the abelian category of finite-dimensional representations of $Q$ over $\Bbbk$. Since $\mathbb{S}_Q(P_i)\simeq I_i$, applying $\mathbb{S}_Q$ to the projective resolution
\begin{equation}
0\rightarrow P_{r+1}\rightarrow P_l\rightarrow[l,r]_Q\rightarrow0
\end{equation}
for $r<2n$ gives
\begin{equation}\label{eq:SQ0}
\mathbb{S}_Q\left([l,r]_Q\right)\simeq\begin{cases}
[l+1,r+1]_Q[1] & r<2n \\
[0,l]_Q & r=2n.
\end{cases}
\end{equation}
In fact, $I_{r+1}\rightarrow I_l$ is the nonzero quotient map up to a scalar. In particular,
\begin{equation}\label{eq:SQ}
\mathbb{S}_Q^i(s_0)=s_i[i]\textrm{ for }0\leq i<2n+1,\textrm{ }\mathbb{S}_Q^{2n+1}(s_0)\simeq P_0[2n],\textrm{ }\mathbb{S}_Q^{2n+2}(s_0)\simeq s_0[2n].
\end{equation}

\begin{definition}
Let $\mathcal{B}_\mathrm{dg}$ be an enhancement of $\mathcal{B}$. A perfect $Q$-diagram in $\mathcal{B}$ is a diagram of right dg $\mathcal{B}_\mathrm{dg}$-modules
\begin{equation}
M_0\xrightarrow{f_0}M_1\xrightarrow{f_1}\cdots\xrightarrow{f_{2n-1}}M_{2n}
\end{equation}
such that each $M_i$ is a perfect module.
\end{definition}

Denote by $D_Q(\mathcal{B})$ the triangulated category of perfect $Q$-diagrams in $\mathcal{B}$. Note that this is just the subcategory of compact objects in $D^b\left((\Bbbk Q)^\mathrm{op}\otimes_\Bbbk\mathcal{B}_{dg}\right)$. Using the K\"{u}nneth formula and Serre duality, one can show that $\mathbb{S}_Q\otimes\mathbb{S}_\mathcal{B}$ is a Serre functor on $D_Q(\mathcal{B})$, where $\mathbb{S}_\mathcal{B}$ is the intrinsic Serre functor of $\mathcal{B}$.

\begin{lemma}\label{lemma:diagram}
Under the hypotheses of Theorem \ref{theorem:exceptional}, there is a triangle equivalence $\mathcal{T}\simeq D_Q(\mathcal{B})$ induced by a quasi-equivalence between their underlying dg enhancements, which takes $\mathcal{B}$ onto $s_0\otimes\mathcal{B}$. It intertwines the Serre functor $\mathbb{S}$ on $\mathcal{T}$ with $\mathbb{S}_Q\otimes\mathbb{S}_\mathcal{B}$, and $\mathbb{S}_\mathcal{B}^{2n+2}\simeq[\sigma-2n]$.
\end{lemma}
\begin{proof}
Choose a tilting generator $G$ of $\mathcal{B}$ and let $A=\mathrm{End}_\mathcal{B}(G)$. Consider the object $\bigoplus_{i=0}^{2n}\mathbb{S}^i(G)$ in $\mathcal{T}$. By assumption, it generates $\mathcal{T}$. For $1\leq j\leq 2n$ we have
\begin{equation}
R\hom_\mathcal{T}\left(G,\mathbb{S}^{-j}(G)\right)\simeq R\hom_\mathcal{T}\left(G,\mathbb{S}^{1+j}(G)\right)^\ast=0
\end{equation}
by Serre duality and (\ref{eq:s1}). Similarly, for $0\leq i<j\leq 2n$ with $j-i\geq2$, we have
\begin{equation}
R\hom_\mathcal{T}\left(\mathbb{S}^i(G),\mathbb{S}^j(G)\right)\simeq R\hom_\mathcal{T}\left(G,\mathbb{S}^{j-i}(G)\right)=0.
\end{equation}
On the other hand, for $0\leq i\leq 2n$,
\begin{equation}\label{eq:0}
R\hom_\mathcal{T}\left(\mathbb{S}^i(G),\mathbb{S}^i(G)\right)\simeq R\hom_\mathcal{T}(G,G)\simeq A.
\end{equation}
For $0\leq i\leq 2n-1$,
\begin{equation}\label{eq:1}
R\hom_\mathcal{T}\left(\mathbb{S}^i(G),\mathbb{S}^{i+1}(G)\right)\simeq R\hom_\mathcal{T}\left(G,\mathbb{S}(G)\right)\simeq R\hom_\mathcal{T}(G,G)^\ast\simeq A^\ast.
\end{equation}
Note that all complexes in (\ref{eq:0}) and (\ref{eq:1}) are concentrated in degree $0$, and any two morphisms in $R\hom_\mathcal{T}\left(\mathbb{S}^i(G),\mathbb{S}^{i+1}(G)\right)$ and $R\hom_\mathcal{T}\left(\mathbb{S}^{i+1}(G),\mathbb{S}^{i+2}(G)\right)$ compose to zero by (\ref{eq:s1}). This determines the endomorphism algebra $\mathrm{End}_\mathcal{T}\left(\bigoplus_{i=0}^{2n}\mathbb{S}^i(G)\right)$.

Now take the first $2n+1$ translates of $s_0\otimes G$ by the Serre functor in $D_Q(\mathcal{B})$. By (\ref{eq:SQ}), these are $s_i[i]\otimes\mathbb{S}_\mathcal{B}^i(G)$. They generate $D_Q(B)$ since each $\mathbb{S}_\mathcal{B}^i(G)$ generates $\mathcal{B}$. The only non-trivial morphisms between distinct simple modules are the $1$-dimensional groups $\mathrm{Ext}_{\Bbbk Q}^1(s_i,s_{i+1})$. Note that the shifts $[i]$ and $[i+1]$ put these morphisms in degree $0$. Serre duality in $\mathcal{B}$ therefore gives the isomorphism
\begin{equation}
\mathrm{End}_{D_Q(\mathcal{B})}\left(\bigoplus_{i=0}^{2n}s_i[i]\otimes\mathbb{S}_\mathcal{B}^i(G)\right)\cong\mathrm{End}_\mathcal{T}\left(\bigoplus_{i=0}^{2n}\mathbb{S}^i(G)\right).
\end{equation}

Note that both $\bigoplus_{i=0}^{2n}\mathbb{S}^i(G)$ and $\bigoplus_{i=0}^{2n}s_i[i]\otimes\mathbb{S}_\mathcal{B}^i(G)$ are tilting generators, and the comparison of their endomorphism algebras preserves the idempotents of the summands. Derived Morita theory then gives the asserted enhanced equivalence. See for example \cite{bko}, Theorem 3.8, b). Restricting to summands at degree $0$ of the tilting generators, we get generators of $\mathcal{B}$ and $s_0\otimes\mathcal{B}$, respectively. Uniqueness of the Serre functor up to natural isomorphisms implies that the equivalence we constructed intertwines the Serre functors. Applying the $(2n+2)$-th power of $\mathbb{S}_Q\otimes\mathbb{S}_\mathcal{B}$ on $s_0\otimes\mathcal{B}$ and applying (\ref{eq:SQ}) proves $\mathbb{S}_\mathcal{B}^{2n+2}\simeq[\sigma-2n]$.
\end{proof}

\begin{remark}
The diagram description of $\mathcal{T}$ in the lemma above is motivated by \cite{spr}, Theorem 6.2. See also \cite{wxr}, Section 3.2.
\end{remark}

\subsection{Description of the exchanged object}\label{section:object}

To prove Theorem \ref{theorem:exceptional}, first notice that it suffices to treat the cases $2\leq a\leq n+1$. In fact, the opposite category $\mathcal{T}^\mathrm{op}$ has Serre functor $\mathbb{S}^{-1}$. The condition $R\hom_\mathcal{T}\left(Y,\mathbb{S}^j(Z)\right)=0$ for any object $Z$ of $\mathcal{B}$ is equivalent to the vanishing of
\begin{equation}
R\hom_\mathcal{T}\left(\mathbb{S}^{-j}(Z),Y\right)\simeq R\hom_\mathcal{T}\left(Z,\mathbb{S}^j(Y)\right)\simeq R\hom_\mathcal{T}\left(Y,\mathbb{S}^{1-j}(Z)\right)^\ast.
\end{equation}
The substitution $j\mapsto 1-j$ permutes $2,\cdots,2n+1$ modulo $2n+2$. It preserves (\ref{eq:s1}) and replaces $a$ by $2n+3-a$ in (\ref{eq:s2}). Let $(E_1,\cdots,E_r)$ be the exceptional collection in $\mathcal{T}$ appearing in the hypotheses of Theorem \ref{theorem:exceptional}, then the reversed sequence $(E_r,\cdots,E_1)$ is an exceptional collection in $\mathcal{T}^\mathrm{op}$. The reversals of the two given subcollections generate $\mathcal{B}^\mathrm{op}$ and $(\mathcal{B}')^\mathrm{op}$, respectively, which still differ by replacing $X$ with $Y$. A tilting object is preserved after passing to the opposite category. On the other hand, applying $\mathbb{S}^{-2n}$ to the generation hypothesis of Theorem \ref{theorem:exceptional} yields
\begin{equation}
\mathcal{T}=\mathrm{thick}\left(\{\mathbb{S}^{-i}(\mathcal{B})\vert0\leq i<2n+1\}\right).
\end{equation}
After passing to the opposite category, we get
\begin{equation}
\mathcal{T}^\mathrm{op}=\mathrm{thick}\left(\{(\mathbb{S}^{-1})^i(\mathcal{B}^\mathrm{op})\vert0\leq i<2n+1\}\right).
\end{equation}
Hence the generation hypothesis is also preserved upon passage to the opposite category.

Let $\mathcal{U}\subset\mathcal{T}$ be the full triangulated subcategory generated by the common members of the two exceptional subcollections in Theorem \ref{theorem:exceptional}. In particular,
\begin{equation}
\mathcal{B}=\mathrm{thick}\left(\mathcal{U}\cup\{X\}\right),\textrm{ }\mathcal{B}'=\mathrm{thick}\left(\mathcal{U}\cup\{Y\}\right).
\end{equation}
We identify $\mathcal{B}$ with $s_0\otimes\mathcal{B}\subset D_Q(\mathcal{B})$ and $\mathcal{U}$ with $s_0\otimes\mathcal{U}\subset D_Q(\mathcal{B})$ as in Lemma \ref{lemma:diagram}. Write the exceptional collection generating $\mathcal{B}$ as $(U_1,\cdots,U_i,X,U_{i+1},\cdots,U_m)$, where $\mathcal{U}=\mathrm{thick}\left(\{U_1,\cdots,U_m\}\right)$. Then one can perform successive right mutations to get another exceptional collection of the form $(U_1,\cdots,U_m,E)$, where $E$ is an exceptional object. This gives the semiorthogonal decomposition
\begin{equation}\label{eq:UE}
\mathcal{B}=\langle\mathcal{U},E\rangle. 
\end{equation}
Thus $\langle E\rangle={}^\perp\mathcal{U}$ and $\langle E\rangle^\perp=\mathcal{U}$ inside $\mathcal{B}$. Write $J=[1,a-1]_Q$.

\begin{lemma}\label{lemma:JE}
In $D_Q(\mathcal{B})$ one has
\begin{equation}\label{eq:gen}
\mathcal{B}'=\left\langle s_0\otimes\mathcal{U},J\otimes\mathbb{S}_\mathcal{B}^a(E)\right\rangle,
\end{equation}
where the decomposition is semiorthogonal, $J\otimes\mathbb{S}_\mathcal{B}^a(E)$ is exceptional and
\begin{equation}\label{eq:SEU}
\mathbb{S}_\mathcal{B}^j(E)\in\mathcal{U}\textrm{ for }2\leq j<a.
\end{equation}
\end{lemma}
\begin{proof}
Note that we have a distinguished triangle
\begin{equation}\label{eq:triangle}
\bigoplus_{i=0}^{2n-1}P_{i+1}\otimes M_i\rightarrow\bigoplus_{i=0}^{2n}P_i\otimes M_i\rightarrow M\xrightarrow{[1]},
\end{equation}
where $M=(M_0\rightarrow\cdots\rightarrow M_{2n})$ is any object of $D_Q(\mathcal{B})$. Applying $R\hom_{D_Q(\mathcal{B})}(\cdot,s_j\otimes Z)$ to (\ref{eq:triangle}) and using the identity $R\hom_{\Bbbk Q}(P_i,s_j)\cong\delta_{ij}\Bbbk$, we obtain
\begin{equation}\label{eq:cone}
R\hom_{D_Q(\mathcal{B})}(M,s_j\otimes Z)\simeq R\hom_\mathcal{B}\left(\mathrm{Cone}(M_{j-1}\rightarrow M_j),Z\right).
\end{equation}
Let $\mathrm{ev}_j:D_Q(\mathcal{B})\rightarrow\mathcal{B}$ be the evaluation functor at vertex $j$, whose right adjoint is the functor $Z\mapsto I_j\otimes Z$. By adjunction, we obtain a bifunctorial isomorphism
\begin{equation}
R\hom_{D_Q(\mathcal{B})}(M,I_j\otimes Z)\simeq R\hom_\mathcal{B}(M_j,Z).
\end{equation}
Since $a<2n+1$ and $\mathbb{S}_Q^{2n+1}(s_0)$ is a shift of $P_0=I_{2n}$, (\ref{eq:s2}) gives $Y_{2n}=0$. For $2\leq j<2n+1$ and $j\neq a$, we claim that $Y_{j-1}\rightarrow Y_j$ is an isomorphism. To see this, note that by (\ref{eq:s2}) and (\ref{eq:cone}) we have
\begin{equation}
\begin{split}
0&\simeq R\hom_{D_Q(\mathcal{B})}\left(Y,\mathbb{S}^j(s_0\otimes Z)\right)\simeq R\hom_{D_Q(\mathcal{B})}\left(Y,s_j\otimes\mathbb{S}_\mathcal{B}^j(Z)\right)[j] \\
&\simeq R\hom_\mathcal{B}\left(\mathrm{Cone}(Y_{j-1}\rightarrow Y_j),\mathbb{S}_\mathcal{B}^j(Z)\right)[j]
\end{split}
\end{equation}
for every object $Z$ of $\mathcal{B}$. Since $\mathbb{S}_\mathcal{B}^j$ is essentially surjective, it follows that
\begin{equation}
R\hom_\mathcal{B}\left(\mathrm{Cone}(Y_{j-1}\rightarrow Y_j),W\right)=0
\end{equation}
for every object $W$ of $\mathcal{B}$, which implies that $\mathrm{Cone}(Y_{j-1}\rightarrow Y_j)\simeq0$. It follows that $Y$ has the form
\begin{equation}
Y_0\rightarrow\underbrace{Y_{a-1}\xrightarrow{\mathrm{id}}\cdots\xrightarrow{\mathrm{id}} Y_{a-1}}_{a-1}\rightarrow0\rightarrow\cdots\rightarrow0,
\end{equation}
and we have an exact triangle
\begin{equation}\label{eq:triangle1}
J\otimes Y_{a-1}\rightarrow Y\rightarrow s_0\otimes Y_0\xrightarrow{[1]}.
\end{equation}

Note that we have $Y_{a-1}\neq0$, since otherwise (\ref{eq:triangle1}) would imply that $Y$ lies in $\mathcal{B}$, contradicting the assumption of Theorem \ref{theorem:exceptional}. Since $\mathcal{U}\subset\mathcal{B}'$, (\ref{eq:s1}) gives $R\hom_{D_Q(\mathcal{B})}\left(Y,\mathbb{S}^a(s_0\otimes\mathcal{U})\right)=0$. At $j=a$ the cone in (\ref{eq:cone}) is $Y_{a-1}[1]$. It follows that
\begin{equation}\label{eq:YE}
Y_{a-1}\in{}^\perp\mathbb{S}_\mathcal{B}^a(\mathcal{U})=\left\langle\mathbb{S}_\mathcal{B}^a(E)\right\rangle.
\end{equation}
Thus $Y_{a-1}$ is a nonempty finite direct sum of shifts of $\mathbb{S}_\mathcal{B}^a(E)$.

We next show that $Y_0$ lies in $\mathcal{U}$. For $1\leq i\leq a-1$, let $F_i=[i,a-1]_Q\otimes Y_{a-1}$ and $F_a=0$. After applying $\mathbb{S}^a$ to $F_{i+1}\rightarrow F_i\rightarrow s_i\otimes Y_{a-1}\xrightarrow{[1]}$, we obtain the exact triangles
\begin{equation}
\mathbb{S}^a(F_{i+1})\rightarrow\mathbb{S}^a(F_i)\rightarrow\mathbb{S}^a(s_i\otimes Y_{a-1})\xrightarrow{[1]}.
\end{equation}
Since $s_i\otimes\mathcal{B}=\mathbb{S}^i(\mathcal{B})$, by Lemma \ref{lemma:diagram} and (\ref{eq:SQ}), we have $\mathbb{S}^a(s_i\otimes Y_{a-1})\in\mathbb{S}^{a+i}(\mathcal{B})$. As $a+1\leq a+i\leq 2a-1\leq 2n+1$, (\ref{eq:s2}) implies
\begin{equation}
R\hom_{D_Q(\mathcal{B})}\left(Y,\mathbb{S}^a(s_i\otimes Y_{a-1})\right)=0
\end{equation}
for every $1\leq i\leq a-1$. After descending induction on $i$, starting with $F_a=0$, we get
\begin{equation}\label{eq:van1}
R\hom_{D_Q(\mathcal{B})}\left(Y,\mathbb{S}^a(J\otimes Y_{a-1})\right)=0.
\end{equation}
First applying $\mathbb{S}^a$ and then applying $R\hom_{D_Q(\mathcal{B})}(Y,\cdot)$ to (\ref{eq:triangle1}), we obtain an exact triangle
\begin{equation}\label{eq:triangle2}
R\hom_{D_Q(\mathcal{B})}\left(Y,\mathbb{S}^a(J\otimes Y_{a-1})\right)\rightarrow R\hom_{D_Q(\mathcal{B})}\left(Y,\mathbb{S}^a(Y)\right)\rightarrow R\hom_{D_Q(\mathcal{B})}\left(Y,\mathbb{S}^a(s_0\otimes Y_0)\right)\xrightarrow{[1]}.
\end{equation}
By (\ref{eq:s1}), we have $R\hom_{D_Q(\mathcal{B})}\left(Y,\mathbb{S}^a(Y)\right)=0$. Combining with (\ref{eq:van1}), we get from (\ref{eq:triangle2}) that
\begin{equation}
\begin{split}
0&=R\hom_{D_Q(\mathcal{B})}\left(Y,\mathbb{S}^a(s_0\otimes Y_0)\right)\simeq R\hom_{D_Q(\mathcal{B})}\left(Y,s_a\otimes\mathbb{S}_\mathcal{B}^a(Y_0)[a]\right) \\
&\simeq R\hom_\mathcal{B}\left(Y_{a-1},\mathbb{S}_\mathcal{B}^a(Y_0)\right)
\end{split}
\end{equation}
By (\ref{eq:YE}) we have $R\hom_\mathcal{B}(E,Y_0)=0$, as required.

Since $Y_0$ is an object of $\mathcal{U}$, the generation claim (\ref{eq:gen}) now follows from (\ref{eq:triangle1}) and (\ref{eq:YE}). Let $K:=J\otimes\mathbb{S}_\mathcal{B}^a(E)$. Since $K_0=0$, applying (\ref{eq:cone}) with $M=K$ and $j=0$ yields
\begin{equation}
R\hom_{D_Q(\mathcal{B})}(K,s_0\otimes U)\simeq R\hom_\mathcal{B}(K_0,U)=0
\end{equation}
for every object $U$ of $\mathcal{U}$. Hence the decomposition (\ref{eq:gen}) is semiorthogonal. The resolution $0\rightarrow P_a\rightarrow P_1\rightarrow J\rightarrow0$ shows that $J$ is exceptional, hence so is $K$. Finally, for $2\leq j<a$, we have
\begin{equation}
\mathbb{S}_Q^j(J)=[1+j,a-1+j]_Q[j],
\end{equation}
since $2a-2\leq2n$. Since the unshifted interval contains $a$ and omits $1$, the same resolution gives
\begin{equation}\label{eq:homJ}
R\hom_{\Bbbk Q}\left(J,[1+j,a-1+j]_Q\right)\simeq\Bbbk[-1].
\end{equation}
Since $R\hom_{D_Q(\mathcal{B})}\left(K,\mathbb{S}^j(K)\right)=0$, it follows from the K\"{u}nneth formula that
\begin{equation}
\begin{split}
&R\hom_{\Bbbk Q}\left(J,\mathbb{S}_Q^j(J)\right)\otimes R\hom_\mathcal{B}\left(\mathbb{S}_\mathcal{B}^a(E),\mathbb{S}_\mathcal{B}^{a+j}(E)\right) \\
\simeq&R\hom_{\Bbbk Q}\left(J,[1+j,a-1+j]_Q[j]\right)\otimes R\hom_\mathcal{B}\left(E,\mathbb{S}_\mathcal{B}^{j}(E)\right) \\
\simeq&R\hom_\mathcal{B}\left(E,\mathbb{S}_\mathcal{B}^{j}(E)\right)[j-1]=0,
\end{split}
\end{equation}
where we have used (\ref{eq:homJ}) and the fact that $\mathbb{S}_\mathcal{B}^a$ is an autoequivalence. Thus $R\hom_\mathcal{B}\left(E,\mathbb{S}_\mathcal{B}^{j}(E)\right)=0$. Since $\langle E\rangle^\perp=\mathcal{U}$, this proves (\ref{eq:SEU}).
\end{proof}

\subsection{Gluing along the common subcategory}\label{section:glue}

Let $p$ and $\pi$ be the right adjoint and the left adjoint of the natural inclusion $\iota:\mathcal{U}\hookrightarrow\mathcal{B}$, respectively. Write $\Delta=p(E)$, we will implicitly identify the objects of $\mathcal{U}$ with their images in $\mathcal{B}$ for convenience. By Serre duality, we have the isomorphism
\begin{equation}\label{eq:duality}
p\circ\mathbb{S}_\mathcal{B}\simeq\mathbb{S}_\mathcal{U}\circ\pi,
\end{equation}
where $\mathbb{S}_\mathcal{U}$ denotes the Serre functor on $\mathcal{U}$.

\begin{lemma}\label{lemma:extension}
The module over $\mathcal{U}$ defined by
\begin{equation}
U\mapsto R\hom_{D_Q(\mathcal{B})}\left(s_0\otimes U,J\otimes\mathbb{S}_\mathcal{B}^a(E)\right)
\end{equation}
for every object $U$ of $\mathcal{U}$ is represented by $\mathbb{S}_\mathcal{U}^{a-1}(\Delta)$. In particular, the equivalence on common subcategories
\begin{equation}
\begin{split}
\Phi:\mathcal{U}&\rightarrow s_0\otimes\mathcal{U} \\
U&\mapsto s_0\otimes\mathbb{S}_\mathcal{U}^{a-1}(U)
\end{split}
\end{equation}
of $\mathcal{B}$ and $\mathcal{B}'$ extends to an enhanced equivalence $\mathcal{B}\simeq\mathcal{B}'$ taking $E$ to $J\otimes\mathbb{S}_\mathcal{B}^a(E)$.
\end{lemma}
\begin{proof}
Let $\varepsilon:\iota\circ p\Rightarrow\mathrm{id}_\mathcal{B}$ be the counit of the adjunction $\iota\dashv p$. Complete its component at $E$ to an exact triangle
\begin{equation}\label{eq:counit}
\Delta\rightarrow E\rightarrow C\xrightarrow{[1]}.
\end{equation}
By adjunction, $R\hom_\mathcal{B}(U,\Delta)\simeq R\hom_\mathcal{B}(U,E)$ for every object $U$ of $\mathcal{U}$, which implies that the cone $C$ lies in $\mathcal{U}^\perp$. By Serre duality, we have $\mathcal{U}^\perp=\mathbb{S}_\mathcal{B}({}^\perp\mathcal{U})=\left\langle\mathbb{S}_\mathcal{B}(E)\right\rangle$. Applying $R\hom_\mathcal{B}(E,\cdot)$ to the counit triangle (\ref{eq:counit}), we obtain
\begin{equation}
R\hom_\mathcal{B}(E,C)\simeq R\hom_\mathcal{B}(E,E)\simeq\Bbbk.
\end{equation}
By Serre duality, we also have
\begin{equation}
R\hom_\mathcal{B}\left(E,\mathbb{S}_\mathcal{B}(E)\right)\simeq R\hom_\mathcal{B}(E,E)^\ast\simeq\Bbbk.
\end{equation}
It follows that $C\simeq\mathbb{S}_\mathcal{B}(E)$.

As $\pi(E)=0$, applying $\pi$ to (\ref{eq:counit}) gives $\pi\left(\mathbb{S}_\mathcal{B}(E)\right)\simeq\Delta[1]$. By (\ref{eq:duality}), we have $p\left(\mathbb{S}_\mathcal{B}^2(E)\right)\simeq\mathbb{S}_\mathcal{U}\left(\Delta[1]\right)$. By induction and (\ref{eq:SEU}) we get
\begin{equation}\label{eq:stepa}
p\left(\mathbb{S}_\mathcal{B}^a(E)\right)\simeq\mathbb{S}_\mathcal{U}^{a-1}\left(\Delta[1]\right).
\end{equation}
The resolution $0\rightarrow P_1\rightarrow P_0\rightarrow s_0\rightarrow0$ yields $R\hom_{\Bbbk Q}(s_0,J)\simeq\Bbbk[-1]$. Using this fact and (\ref{eq:stepa}), we compute
\begin{equation}
\begin{split}
R\hom_{D_Q(\mathcal{B})}\left(s_0\otimes U,J\otimes\mathbb{S}_\mathcal{B}^a(E)\right)&\simeq R\hom_{\Bbbk Q}(s_0,J)\otimes R\hom_{\mathcal{B}}\left(U,\mathbb{S}_{\mathcal{B}}^a(E)\right) \\
&\simeq\Bbbk[-1]\otimes R\hom_{\mathcal{B}}\left(U,\mathbb{S}_{\mathcal{B}}^a(E)\right) \\
&\simeq R\hom_\mathcal{U}\left(U,p\left(\mathbb{S}_\mathcal{B}^a(E)\right)\right)[-1] \\
&\simeq R\hom_\mathcal{U}\left(U,\mathbb{S}_\mathcal{U}^{a-1}\left(\Delta[1]\right)\right)[-1] \\
&\simeq R\hom_\mathcal{U}\left(U,\mathbb{S}_\mathcal{U}^{a-1}(\Delta)\right).
\end{split}
\end{equation}
This proves the first claim.

It remains to prove that the equivalence $\Phi$ extends to an equivalence $\widehat{\Phi}:\mathcal{B}\rightarrow\mathcal{B}'$ with $\widehat{\Phi}(E)=J\otimes\mathbb{S}_\mathcal{B}^a(E)$. By Lemma \ref{lemma:JE}, we only need to prove the isomorphism
\begin{equation}
R\hom_\mathcal{B}(U,E)\simeq R\hom_{\mathcal{B}'}\left(\Phi(U),J\otimes\mathbb{S}_\mathcal{B}^a(E)\right)
\end{equation}
for every object $U$ of $\mathcal{U}$. To see this, first note that adjunction gives
\begin{equation}
R\hom_\mathcal{B}(U,E)\simeq R\hom_\mathcal{U}(U,\Delta).
\end{equation}
On the other hand, by (\ref{eq:stepa}) we have
\begin{equation}
\begin{split}
R\hom_{\mathcal{B}'}\left(\Phi(U),J\otimes\mathbb{S}_\mathcal{B}^a(E)\right)&\simeq R\hom_{\mathcal{B}'}\left(s_0\otimes\mathbb{S}_\mathcal{U}^{a-1}(U),J\otimes\mathbb{S}_\mathcal{B}^a(E)\right) \\
&\simeq R\hom_\mathcal{U}\left(\mathbb{S}_\mathcal{U}^{a-1}(U),\mathbb{S}_\mathcal{U}^{a-1}(\Delta)\right) \\
&\simeq R\hom_\mathcal{U}(U,\Delta).
\end{split}
\end{equation}
\end{proof}

\subsection{Generation after the exchange}\label{section:generation}

We complete the proof of Theorem \ref{theorem:exceptional}. Lemma \ref{lemma:extension} already gives the equivalence $\mathcal{B}'\simeq\mathcal{B}$. Let
\begin{equation}
\mathcal{S}=\mathrm{thick}\left(\left\{\mathbb{S}^i(\mathcal{B}')\vert0\leq i<2n+1\right\}\right).
\end{equation}
By (\ref{eq:SQ}) and Lemma \ref{lemma:JE},  $s_j\otimes\mathbb{S}_\mathcal{B}^j(\mathcal{U})\subset\mathcal{S}$ for every $0\leq j\leq 2n$. We need to show that $s_j\otimes\mathcal{B}\subset\mathcal{S}$ as well. The argument is separated into three cases.

For $0\leq i\leq2n+1-a$, the first case of (\ref{eq:SQ0}) together with Lemma \ref{lemma:diagram} gives, up to shift
\begin{equation}
\mathbb{S}^i\left(J\otimes\mathbb{S}_\mathcal{B}^a(E)\right)\simeq[i+1,i+a-1]_Q\otimes\mathbb{S}_\mathcal{B}^{i+a}(E).
\end{equation}
For a vertex $j$ that is not the last one in the interval $[i+1,i+a-1]$, $2\leq i+a-j<a$, therefore by (\ref{eq:SEU}) we have $\mathbb{S}_\mathcal{B}^{i+a}(E)\in\mathbb{S}_\mathcal{B}^j(\mathcal{U})$. When $j=i+a-1$, we get $s_j\otimes\mathbb{S}_\mathcal{B}^j\left(\mathbb{S}_\mathcal{B}(E)\right)$. By the counit triangle (\ref{eq:counit}) (where $C\simeq\mathbb{S}_\mathcal{B}(E)$), $\mathcal{U}$ together with $\mathbb{S}_\mathcal{B}(E)$ generates $\mathcal{B}$. This proves the claim for $a-1\leq j\leq2n$.

For $0\leq k\leq a-2$, applying the second case of (\ref{eq:SQ0}) and Lemma \ref{lemma:diagram}, we deduce that, up to degree shift
\begin{equation}
\mathbb{S}^{2n+2-a+k}\left(J\otimes\mathbb{S}_\mathcal{B}^a(E)\right)\simeq[k,2n+2-a+k]_Q\otimes\mathbb{S}_\mathcal{B}^k(E).
\end{equation}
For $k<j\leq a-2$, Serre duality and (\ref{eq:SEU}) imply that
\begin{equation}
R\hom_\mathcal{B}\left(E,\mathbb{S}_\mathcal{B}^{k-j}(E)\right)\simeq R\hom_\mathcal{B}\left(E,\mathbb{S}_\mathcal{B}^{1+j-k}(E)\right)^\ast=0.
\end{equation}
Thus $\mathbb{S}_\mathcal{B}^{k-j}(E)\in\mathcal{U}$ and $\mathbb{S}_\mathcal{B}^k(E)\in\mathbb{S}_\mathcal{B}^j(\mathcal{U})$. This shows that $s_j\otimes\mathbb{S}_\mathcal{B}^k(E)$ also belongs to $\mathcal{S}$ for $k<j\leq a-2$. 

To show that $s_k\otimes\mathbb{S}_\mathcal{B}^k(E)$ also belongs to $\mathcal{S}$, we use the vertex filtration argument. Define
\begin{equation}
F_j:=[j,2n+2-a+k]_Q\otimes\mathbb{S}_\mathcal{B}^k(E)\textrm{ where }k\leq j\leq2n+2-a+k,\textrm{ }F_{2n+3-a+k}=0.
\end{equation}
This gives a decreasing filtration
\begin{equation}
F_k\supset F_{k+1}\supset\cdots\supset F_{2n+2-a+k}\supset F_{2n+3-a+k}=0
\end{equation}
with $F_j/F_{j+1}\cong s_j\otimes\mathbb{S}_\mathcal{B}^k(E)$. Consequently, we have the exact triangles
\begin{equation}\label{eq:triangle3}
F_{j+1}\rightarrow F_j\rightarrow s_j\otimes\mathbb{S}_\mathcal{B}^k(E)\xrightarrow{[1]}.
\end{equation}
Since $s_j\otimes\mathbb{S}_\mathcal{B}^k(E)$ belongs to $\mathcal{S}$ for every $k<j\leq2n+2-a+k$, descending induction on $j$, starting with $F_{2n+3-a+k}=0$, shows that $F_{k+1}$ belongs to $\mathcal{S}$. The triangle (\ref{eq:triangle3}) at $j=k$ gives $s_k\otimes\mathbb{S}_\mathcal{B}^k(E)\in\mathcal{S}$. From the semiorthogonal decomposition (\ref{eq:UE}) of $\mathcal{B}$ and the fact that $\mathcal{S}_\mathcal{B}^k$ is an autoequivalence, we see $\mathcal{B}=\left\langle\mathbb{S}_\mathcal{B}^k(\mathcal{U}),\mathbb{S}_\mathcal{B}^k(E)\right\rangle$. It then follows that $s_k\otimes\mathcal{B}\subset\mathcal{S}$, which completes the proof that $s_j\otimes\mathcal{B}\subset\mathcal{S}$ for all $0\leq j\leq2n$.

To prove that $\mathcal{S}\simeq\mathcal{T}$, note that every diagram $M$ of $D_Q(\mathcal{B})$ admits a vertex filtration whose successive quotients are $s_j\otimes M_j$. Since all these quotients belong to $\mathcal{S}$, so does $M$.

\section{Fukaya categories of isolated singularities}\label{section:Fukaya}

In Section \ref{section:weight}, we construct an explicit weighted homogeneous polynomial $w_n^\ast$ with the Catalan weights and an isolated critical point at the origin for every $n\geq2$, and show that its Milnor number is the $n$-th Catalan number. In Section \ref{section:Morsi}, we prove that the derived Fukaya category of $w_n^\ast$ is independent, up to triangle equivalence, of the choice of the weighted homogeneous polynomial $w_n$ having Catalan weights. We then explain how the derived Fukaya category of a weighted homogeneous polynomial can be computed from its Morsification obtained by adding terms of strictly smaller weighted degree. These results will be used in Sections \ref{section:thimble} and \ref{section:sector} to identify the category generated by a suitable collection of Lefschetz thimbles of the polynomial $F_0(\vec{e})-e_1$ (cf. (\ref{eq:F0})) with $D^\mathit{perf}\mathcal{F}(w_n)$.

\subsection{Polynomials with Catalan weights}\label{section:weight}

Let $p(z)=1+\sum_{i=2}^nx_iz^i$. For $\alpha\in\mathbb{Q}$, consider the formal binomial expansion of
\begin{equation}
p(z)^\alpha:=\sum_{k=0}^\infty\binom{\alpha}{k}\left(\sum_{i=2}^nx_iz^i\right)^k\in\mathbb{C}[x_2,\cdots,x_n][\![z]\!]
\end{equation}
at $z=0$, where
\begin{equation}
\binom{\alpha}{k}=\frac{\alpha(\alpha-1)\cdots(\alpha-k+1)}{k!},\textrm{ }\binom{\alpha}{0}=1.
\end{equation}
Define
\begin{equation}
w_n^\ast(x_2,\cdots,x_{n}):=\mathrm{Coeff}_{p(z)^{2+\frac{1}{n}}}(z^{2n+2}),
\end{equation}
where the right-hand side means the coefficient of $z^{2n+2}$ in the binomial expansion of $p(z)^{2+\frac{1}{n}}$. Note that $w_n^\ast$ will serve as a particular representative of the polynomial $w_n$ considered in the introduction.

\begin{proposition}\label{proposition:Milnor}
$w_n^\ast(x_2,\cdots,x_{n})$ has an isolated critical point at the origin, and it is weighted homogeneous with Catalan weights. The Milnor number of every such polynomial is
\begin{equation}\label{eq:Milnor}
\mu(w_n)=\frac{1}{n+1}\binom{2n}{n}.
\end{equation}
\end{proposition}
\begin{proof}
Let $g(z)=p(z)^{1+\frac{1}{n}}=\sum_{r=0}^\infty g_rz^r$. At a critical point of $w_n^\ast$, we have
\begin{equation}
\frac{\partial w_n^\ast}{\partial x_i}=\left(2+\frac{1}{n}\right)g_{2n+2-i}=0,\textrm{ }2\leq i\leq n.
\end{equation}
Thus 
\begin{equation}\label{eq:h}
g_{n+2}=\cdots=g_{2n}=0. 
\end{equation}
The identity $pg'=(1+\frac{1}{n})p'g$ gives the recurrence relation
\begin{equation}\label{eq:rh}
rg_r=\sum_{i=2}^n\left(\left(2+\frac{1}{n}\right)i-r\right)x_ig_{r-i},
\end{equation}
where $g_j=0$ for $j<0$. Setting $r=2n+1$ in (\ref{eq:rh}) and using (\ref{eq:h}), we get $g_{2n+1}=0$. Continuing by induction proves that $g_r=0$ for $r\geq n+2$. At the critical point, $g(z)$ is therefore a polynomial. The identity $g^n=p^{n+1}$ and unique factorization show that $p$ is an $n$-th power of a polynomial of degree at most $1$. Since $p(0)=1$ and $p'(0)=0$, we have $p(z)\equiv1$. This proves that the only critical point of $w_n^\ast$ is the origin.

For the Milnor number of $w_n^\ast$, note that the Jacobian algebra $\mathbb{C}[x_2,\cdots,x_n]/(\partial_2w_n^\ast,\cdots,\partial_nw_n^\ast)$ is finite dimensional since the critical point is isolated and $w_n^\ast$ is quasi-homogeneous. Hence the homogeneous polynomials $\partial_2w_n^\ast,\cdots,\partial_nw_n^\ast$ form a homogeneous system of parameters of the Cohen--Macaulay ring $\mathbb{C}[x_2,\cdots,x_n]$, which must be regular. This enables us to compute the Hilbert series of $\mathbb{C}[x_2,\cdots,x_n]/(\partial_2w_n^\ast,\cdots,\partial_nw_n^\ast)$, which is given by
\begin{equation}
\prod_{i=2}^n\frac{1-t^{2n+2-i}}{1-t^i}.
\end{equation}
Taking the limit $t\rightarrow1$, we get $\prod_{i=2}^n\frac{2n+2-i}{i}$, proving (\ref{eq:Milnor}).
\end{proof}

\begin{remark}
It seems to be worth mentioning that exactly the same polynomial $w_n^\ast$ also appears in the work of Gorsky--Gukov--Sto\v{s}i\'{c}, as the specialization of the potential for the torus knot $T(n,n+1)$ with $r=1$ and $u_1=0$, see \cite{ggsq}, Equation (6.3). Its Jacobian algebra has an earlier description in Gorsky’s work on arc spaces \cite{ega}.
\end{remark}

\subsection{Smooth homotopy and Morsification}\label{section:Morsi}

Given any isolated singularity $\{w=0\}\subset\mathbb{C}^{n-1}$, where $n\geq2$, one can associate a directed $A_\infty$-category $\mathcal{F}(w)$. See \cite{psf}, Chapter 18 for its detailed construction. Here we briefly recall its definition. Suppose we have already fixed the universal choices of regular perturbation data for the definition of the Fukaya category $\mathcal{F}(M_w)$ of the Milnor fiber $M_w$ of $w$, so that its objects are closed, oriented, exact Lagrangian submanifolds equipped with $\textit{Spin}$ structures, and its morphism spaces are Floer cochain complexes $\mathit{CF}^\ast(V_i,V_j)$ for objects $V_i$ and $V_j$ of $\mathcal{F}(M_w)$. The $A_\infty$-structures
\begin{equation}
\mu^d:\mathit{CF}^\ast(V_{i_{d-1}},V_{i_d})\otimes\cdots\otimes\mathit{CF}^\ast(V_{i_0},V_{i_1})\rightarrow\mathit{CF}^\ast(V_{i_0},V_{i_d})
\end{equation}
are defined by counting solutions $u:D\setminus\{z_0,\cdots,z_d\}\rightarrow M_w$ of the Hamiltonian perturbed Cauchy--Riemann equations, where $z_0,\cdots,z_d\in\partial D$, the boundary arc on $\partial D$ from $z_j$ to $z_{j+1}$ is mapped to $V_{i_j}$ for $0\leq j\leq d-1$, and the boundary arc from $z_d$ to $z_0$ is mapped to $V_{i_d}$, and the punctures $z_j$ are mapped to Hamiltonian chords. Since $c_1(M_w)=0$, we can equip the objects of $\mathcal{F}(M_w)$ with \textit{gradings}, see \cite{psf}, Section 11. This makes the Floer complexes $\mathit{CF}^\ast(V_i,V_j)$ $\mathbb{Z}$-graded, and $\mathcal{F}(M_w)$ a $\mathbb{Z}$-graded $A_\infty$-category, which is well-defined over any field $\Bbbk$, with the $A_\infty$-structure map $\mu^d$ having degree $2-d$. In particular, a fixed basis of vanishing cycles $V_1,\cdots,V_\mu\subset M_w$, where $\mu$ is the Milnor number of $w$, gives rise to a collection of objects of $\mathcal{F}(M_w)$. The Fukaya category $\mathcal{F}(w)$ associated to the singularity $\{w=0\}$ is the directed $A_\infty$-subcategory of $\mathcal{F}(M_w)$, with objects $V_1,\cdots,V_\mu$, and morphism spaces
\begin{equation}
\hom_{\mathcal{F}(w)}(V_i,V_j)=\begin{cases}
\mathit{CF}^\ast(V_i,V_j) & i<j, \\
\Bbbk e_i & i=j, \\
0 & i>j,
\end{cases}
\end{equation}
where $e_i\in\mathit{CF}^0(V_i,V_i)$ is the unit in the Floer cochain complex of $V_i$, such that the $A_\infty$-structure $\mu^d$ is non-zero only if $1\leq i_0<\cdots<i_d\leq\mu$. Denote by $D^\mathit{perf}\mathcal{F}(w)$ the derived category of $\mathcal{F}(w)$.

\begin{remark}
Alternatively, the Fukaya category $\mathcal{F}(w)$ can be defined as follows. Let $\tilde{w}$ be a Morsification of $w$, so that the map $\tilde{w}:\mathbb{C}^{n-1}\rightarrow\mathbb{C}$ becomes a Lefschetz fibration, with one critical point in each singular fiber. After choosing an appropriate collection of vanishing paths $\gamma_1,\cdots,\gamma_\mu\subset\mathbb{C}$ connecting the critical values of $\tilde{w}$ to a regular value $b\in\mathbb{C}$, one can parallel transport the vanishing cycles $V_1,\cdots,V_\mu\subset\tilde{w}^{-1}(b)\cong M_w$ along the vanishing paths to obtain Lagrangian discs $\Delta_1,\cdots,\Delta_\mu\subset\mathbb{C}^{n-1}$. These Lagrangian discs are called Lefschetz thimbles. Let $\mathcal{F}(\tilde{w})$ be the $A_\infty$-category whose objects are the Lefschetz thimbles $\Delta_1,\cdots,\Delta_\mu$. By definition, the morphism spaces $\hom_{\mathcal{F}(\tilde{w})}(\Delta_i,\Delta_j)$ between two Lefschetz thimbles vanish if $i>j$, and equal to $H^\ast(\Delta_i;\Bbbk)=\Bbbk e_i$ if $i=j$. When $i<j$, $\hom_{\mathcal{F}(\tilde{w})}(\Delta_i,\Delta_j)$ can be computed in the regular fiber $\tilde{w}^{-1}(b)$, which is the only place where they intersect, and can be identified with the Floer complex $\mathit{CF}^\ast(V_i,V_j)$. Similarly, when $1\leq i_0<\cdots<i_d\leq\mu$, the $A_\infty$-structure maps $\mu^d$ can be computed in the fiber $\tilde{w}^{-1}(b)$, otherwise they are trivial. As we will see in Lemma \ref{lemma:Morsi}, there is an equivalence $D^\mathit{perf}\mathcal{F}(w)\simeq D^\mathit{perf}\mathcal{F}(\tilde{w})$ for any Morsification $\tilde{w}$ of $w$.
\end{remark}

\begin{lemma}\label{lemma:open}
Let $a_1,\cdots,a_N$ be positive integers and let $h\in\mathbb{N}$ satisfy $h>\max\{a_1,\cdots,a_N\}$. Endow $R=\mathbb{C}[x_1,\cdots,x_N]$ with the grading $\deg(x_i)=a_i$, and denote by $R_h$ its homogeneous component of degree $h$. Define
\begin{equation}
\mathcal{V}_{\vec{a},h}=\left\{f\in R_h\left\vert\mathrm{Crit}(f)=\{0\}\right\}\right.,
\end{equation}
where $\vec{a}=(a_1,\cdots,a_N)$. Suppose that $\mathcal{V}_{\vec{a},h}\neq\emptyset$, then the following statements are true.
\begin{itemize}
	\item[(i)] $\mathcal{V}_{\vec{a},h}$ is Zariski open in $R_h$ and path connected in the Euclidean topology.
	\item[(ii)] For any $f,f'\in\mathcal{V}_{\vec{a},h}$, there is an equivalence
	\begin{equation}
	D^\mathit{perf}\mathcal{F}(f)\simeq D^\mathit{perf}\mathcal{F}(f').
	\end{equation}
\end{itemize}
\end{lemma}
\begin{proof}
Let $\mathbb{P}(\vec{a})=\mathbb{P}(a_1,\cdots,a_N)$ be the weighted projective space. Consider the incidence variety
\begin{equation}
V=\left\{(f,[\vec{x}])\in R_h\times\mathbb{P}(\vec{a})\vert\partial_if(\vec{x})=0\textrm{ for all }1\leq i\leq N\right\}.
\end{equation}
Since $\partial_i f(\vec{x})$ is weighted homogeneous of degree $h-a_i$, this defines a closed subvariety of $R_h\times\mathbb{P}(\vec{a})$. Let $\pi_1:R_h\times\mathbb{P}(\vec{a})\rightarrow R_h$ be the projection to the first factor. Since $\pi_1$ is proper, $\mathcal{V}_{\vec{a},h}=R_h\setminus\pi_1(V)$ is Zariski open. Let $f,f'\in\mathcal{V}_{\vec{a},h}$ and consider the family
\begin{equation}
f_z=(1-z)f+zf',\textrm{ }z\in\mathbb{C}.
\end{equation}
$\Sigma:=\{z\in\mathbb{C}\vert f_z\notin\mathcal{V}_{\vec{a},h}\}$ is a proper Zariski closed subset of $\mathbb{C}$. Since $0,1\notin\Sigma$, it is finite. Since $\mathbb{C}\setminus\Sigma$ is path connected, so is $\mathcal{V}_{\vec{a},h}$. This proves (i).

To prove (ii), let $\gamma:[0,1]\rightarrow\mathbb{C}\setminus\Sigma$ be the path connecting $0$ and $1$. Choose a connected, relatively compact open neighborhood $\Omega$ of $\gamma([0,1])$ such that $\overline{\Omega}\subset\mathbb{C}\setminus\Sigma$. For every $z\in\overline{\Omega}$, weighted homogeneity gives
\begin{equation}
\sum_{i=1}^Na_ix_i\partial_if_z(\vec{x})=hf_z(\vec{x}).
\end{equation}
Consider the weighted Euler vector field
\begin{equation}
\xi=\sum_{i=1}^Na_i\left(x_i\frac{\partial}{\partial x_i}+\bar{x}_i\frac{\partial}{\partial\overline{x}_i}\right).
\end{equation}
Let $\rho(x)=\vert\!\vert\vec{x}\vert\!\vert^2$, we have
\begin{equation}
df_z(\xi)=hf_z,\textrm{ }d\rho(\xi)=2\sum_{i=1}^Na_i|x_i|^2>0
\end{equation}
for every $\vec{x}\neq0$. Consequently, $\xi$ is tangent to $f_z^{-1}(0)\setminus\{0\}$ and transverse to every sphere centered at the origin. In particular, $f_z^{-1}(0)\pitchfork S_\varepsilon^{2N-1}$ for every $z\in\overline{\Omega}$, where by $S_\varepsilon^{2N-1}$ we mean the sphere of radius $\varepsilon>0$ in $\mathbb{C}^N$. By compactness and openness of transversality, there exist $\varepsilon,\delta>0$ such that $f_z^{-1}(c)\pitchfork S_\varepsilon^{2N-1}$ holds for all $z\in\overline{\Omega}$ and $|c|\leq\delta$. The same transversality holds for every sufficiently small $C^1$-perturbation of the family $(f_z)_{z\in\overline{\Omega}}$.

Choose sufficiently small generic linear forms $\ell_0,\ell_1$ such that $\tilde{f}=f+\ell_0$, $\tilde{f}'=f'+\ell_1$ are Morsifications with pairwise distinct values. Consider the holomorphic family
\begin{equation}
F_z=f_z+(1-z)\ell_0+z\ell_1,\textrm{ }z\in\Omega.
\end{equation}
Since $\overline{\Omega}$ is compact, we may choose $\ell_0,\ell_1$ sufficiently small so that all critical points of $F_z$ in the ball $B_\varepsilon\subset\mathbb{C}^N$ of radius $\varepsilon>0$ lie in $B_{\frac{\varepsilon}{2}}$, and their critical values lie in the interior of the closed disc $D_\delta\subset\mathbb{C}$ of radius $\delta>0$, uniformly in $z\in\Omega$.

Consider the discriminant locus
\begin{equation}
\Sigma_1=\left\{z\in\Omega\left\vert\exists x\in\ring{B}_\varepsilon,d_xF_z=0,\det\left(\mathrm{Hess}_x(F_z)\right)=0\right\}\right..
\end{equation}
By the open mapping theorem, $\Sigma_1\subset\Omega$ is discrete. Over $\Omega\setminus\Sigma_1$, the critical values can locally be written as $c_i=F_z\left(p_i(z)\right)$, $i=1,\cdots,\mu$. The function
\begin{equation}
D(z)=\prod_{i<j}\left(c_i(z)-c_j(z)\right)^2
\end{equation}
is independent of the local labeling of the critical points and hence defines a holomorphic function on $\Omega\setminus\Sigma_1$. Since $D(0)\neq0$, its zero locus is also discrete in $\Omega\setminus\Sigma_1$, which we denote by $\Sigma_2$. We may therefore choose a smooth path $\zeta:[0,1]\rightarrow\Omega\setminus(\Sigma_1\cup\Sigma_2)$ connecting $0$ and $1$. It follows that
\begin{equation}
G_t:=F_{\zeta(t)},\textrm{ }t\in[0,1]
\end{equation}
is a smooth family of Morsifications with pairwise distinct critical values, with $G_0=\tilde{f}$ and $G_1=\tilde{f}'$.

Fix a common regular value $b\in\partial D_\delta$ for the family $G_t$, and let $M_t=G_t^{-1}(b)\cap B_\varepsilon$ be the smooth family of compact fibers, which are deformation equivalent to each other as Liouville domains. Since the critical values remain pairwise distinct, distinguished systems of vanishing paths may be chosen to vary smoothly on sufficiently short parameter intervals $I_1,\cdots,I_m\subset[0,1]$. The associated vanishing cycles $V_{1,t},\cdots,V_{\mu,t}\subset M_t$ then vary smoothly under symplectic parallel transport. It follows from \cite{kss}, Lemma 2.5 that the full $A_\infty$-subcategories of $\mathcal{F}(M_t)$ consisting of the vanishing cycles $V_{1,t},\cdots,V_{\mu,t}$ are quasi-equivalent to each other for $t\in I_j$, where $1\leq j\leq m$. Passing to directed $A_\infty$-subcategories shows that the $A_\infty$-categories $\mathcal{F}(G_t)$ are quasi-equivalent. On the overlaps of the intervals $\{I_j\}_{1\leq j\leq m}$, any two distinguished collections of vanishing paths are related by isotopies and Hurwitz moves. By \cite{psf}, Proposition 18.23, Hurwitz moves correspond to mutations of exceptional collections in $\mathcal{F}(G_t)$ and hence preserve the derived category. The equivalence $D^\mathit{perf}\mathcal{F}(f)\simeq D^\mathit{perf}\mathcal{F}(f')$ now follows from the compactness of $[0,1]$.
\end{proof}

\begin{lemma}\label{lemma:Morsi}
Let $g=f_h+g_{<h}\in\mathbb{C}[x_1,\cdots,x_N]$ be a polynomial in $N$ variables such that $\deg(x_i)=a_i<h$, where $f_h$ is weighted homogeneous of degree $h$ and has an isolated critical point at the origin, and every monomial of $g_{<h}$ has weighted degree strictly less than $h$.
\begin{itemize}
	\item[(i)] Suppose $g$ is a Morse function with pairwise distinct critical values, then there exists an equivalence
	\begin{equation}
	D^\mathit{perf}\mathcal{F}(f_h)\simeq D^\mathit{perf}\mathcal{F}(g).
	\end{equation}
    \item[(ii)] Let $(g_t)_{t\in[0,1]}$ be a smooth family of such polynomials with fixed weights and degree, and let $\gamma_{1,t},\cdots,\gamma_{\mu,t}\subset\mathbb{C}$ be a smoothly varying collection of vanishing paths. Denote by $\Delta_{1,t},\cdots,\Delta_{\mu,t}\subset\mathbb{C}^N$ the corresponding Lefschetz thimbles. Then there exists an equivalence
    \begin{equation}
    D^\mathit{perf}\mathcal{F}(g_0)\xrightarrow{\simeq}D^\mathit{perf}\mathcal{F}(g_1),
    \end{equation}
    sending $\Delta_{i,0}$ to $\Delta_{i,1}$ on the object level for every $1\leq i\leq\mu$.
\end{itemize}
\end{lemma}
\begin{proof}
We first prove (ii) and then use it to establish (i). The proof has four steps.

\paragraph{Step 1. Estimating the gradient at infinity} Write $g=f_h+\sum_{k=0}^{h-1}g_k$, where each $g_k$ is weighted homogeneous of degree $k$. Let $a_{\max}:=\max_{1\leq i\leq N}a_i$. For every $\vec{x}\in\mathbb{C}^N\setminus\{\vec{0}\}$, write
\begin{equation}
\vec{x}=(\rho^{a_1}\phi_1,\cdots,\rho^{a_N}\phi_N),
\end{equation}
where $\vert\!\vert\vec{\phi}\vert\!\vert=1$ and $\rho>0$. By weighted homogeneity, we have
\begin{equation}\label{eq:der1}
\partial_ig(\vec{x})=\rho^{h-a_i}\partial_if_h(\vec{\phi})+\sum_{k=0}^{h-1}\rho^{k-a_i}\partial_ig_k(\vec{\phi}).
\end{equation}
Since $k<h$, we obtain from (\ref{eq:der1}) that
\begin{equation}
\lim_{\rho\rightarrow\infty}\rho^{a_i-h}\partial_ig(x)=\partial_if_h(\vec{\phi})
\end{equation}
uniformly. Since $f_h$ has no critical points outside the origin, we have
\begin{equation}
C_0:=\min_{\vert\!\vert\vec{\phi}\vert\!\vert=1}\left\vert\!\left\vert df_h(\vec{\phi})\right\vert\!\right\vert>0.
\end{equation}
For $\rho\gg0$,
\begin{equation}
\vert\!\vert dg(\vec{x})\vert\!\vert^2=\sum_{i=1}^N\rho^{2(h-a_i)}\left\vert\rho^{a_i-h}\partial_ig(x)\right\vert^2\geq\rho^{2(h-a_{\max})}C_0^2/4.
\end{equation}
It follows that $\vert\!\vert dg(\vec{x})\vert\!\vert\geq C\rho^{h-a_{\max}}$ for some constant $C>0$ and $\rho\gg0$. Since $h>a_{\max}$, $\vert\!\vert dg(\vec{x})\vert\!\vert\rightarrow\infty$ when $\vert\!\vert\vec{x}\vert\!\vert\rightarrow\infty$. This implies the symplectic parallel transport maps away from the critical points of $g$ are well-defined. See \cite{psf}, Chapter III, Section 17. More precisely if $\gamma\subset\mathbb{C}$ is a path of regular values and $\vec{x}(s)$ is a horizontal lift of $\gamma(s)$, then
\begin{equation}\label{eq:est}
\left\vert\!\left\vert\dot{\vec{x}}(s)\right\vert\!\right\vert\leq C'\frac{\vert\dot{\gamma}(s)\vert}{\vert\!\vert dg(\vec{x}(s))\vert\!\vert}
\end{equation}
for some constant $C'>0$. This prevents horizontal lifts of finite-length paths from escaping to infinity.

\paragraph{Step 2. Vanishing cycles under homotopy} Let $(g_t)_{t\in[0,1]}$ be the family of polynomials in (ii), and write $g_t=f_{h,t}+g_{<h,t}$. Since every $f_{h,t}$ has an isolated critical point at the origin, we have
\begin{equation}
\min_{\substack{t\in[0,1]\\\vert\!\vert\vec{\phi}\vert\!\vert=1}}\left\vert\!\left\vert df_{h,t}(\vec{\phi})\right\vert\!\right\vert>0,
\end{equation}
and the estimate in Step 1 holds uniformly in $t\in[0,1]$. Let $b\in\mathbb{C}$ be the common initial point of the distinguished vanishing paths $\gamma_{1,t},\cdots,\gamma_{\mu,t}$ and let $\widehat{M}_t=g_t^{-1}(b)$ be the (non-compact) smooth fiber. Denote by $V_{1,t},\cdots,V_{\mu,t}\subset\widehat{M}_t$ the corresponding vanishing cycles. Consider the exhaustion function $\varrho(\vec{x})=\sum_{i=1}^N\vert x_i\vert^2$. Fix $t_0\in[0,1]$. Choose a sufficiently large regular value $C$ of $\varrho|_{\widehat{M}_{t_0}}$ such that $\widehat{M}_{t_0}\cap\left\{\varrho(\vec{x})<C\right\}$ contains all the vanishing cycles $V_{i,t_0}$. By openness of transversality, after restricting to a sufficiently small neighborhood of $t_0$, the compact manifolds $M_t^C:=\widehat{M}_t\cap\{\varrho\leq C\}$ form a smooth family of Liouville domains containing all the vanishing cycles $V_{i,t}$, $1\leq i\leq\mu$.

By \cite{kss}, Lemma 2.5, the Fukaya $A_\infty$-categories of these vanishing cycles for $t$ in a small neighborhood of $t_0$ are quasi-equivalent. Furthermore, \cite{kss}, Lemma 2.4 ensures that enlarging the Liouville domains does not change the resulting categories up to object-preserving quasi-equivalences. Now (ii) is proved by restricting to directed $A_\infty$-subcategories, taking their derived categories, and using the compactness of $[0,1]$, similar to what we have seen in Lemma \ref{lemma:open}.

\paragraph{Step 3. Weighted rescaling} We now prove (i). For $0<r\leq1$, define the weighted dilation
\begin{equation}
\delta_r(x_1,\cdots,x_N)=(r^{a_1}x_1,\cdots,r^{a_N}x_N),
\end{equation}
and put $G_r(\vec{x})=r^hg\left(\delta_r^{-1}(\vec{x})\right)$. By weighted homogeneity,
\begin{equation}
G_r(\vec{x})=r^h\left(r^{-h}f_h(\vec{x})+\sum_{k=0}^{h-1}r^{-k}g_k(\vec{x})\right)=f_h(\vec{x})+\sum_{k=0}^{h-1}r^{h-k}g_k(\vec{x}).
\end{equation}
Consequently, $G_1=g$ and when $r\rightarrow0$, $G_r$ converges under the $C_\mathrm{loc}^\infty$ norm to $f_h$. Let $\vec{p}_1,\cdots,\vec{p}_\mu\in\mathbb{C}^N$ be the critical points of $g$, with critical values $c_1,\cdots,c_\mu$. Since 
\begin{equation}
\partial_iG_r(\vec{x})=r^{h-a_i}(\partial_ig)\left(\delta_r^{-1}(\vec{x})\right),
\end{equation}
the critical points of $G_r$ are $\delta_r(\vec{p}_i)$, and their critical values are $r^hc_i$, where $1\leq i\leq\mu$. It follows that all critical points remain non-degenerate and their critical values remain pairwise distinct for $r>0$. 

Let $\gamma_1,\cdots,\gamma_\mu$ be a distinguished collection of vanishing paths for $g$, then $\gamma_{i,r}(s):=r^h\gamma_i(s)$ for $i=1,\cdots,\mu$ defines a distinguished collection of vanishing paths for $G_r$ for every $r>0$. Applying (ii) to the family $(G_t)_{t\in[r,1]}$, we get an equivalence
\begin{equation}\label{eq:equiv1}
D^\mathit{perf}\mathcal{F}(g)\simeq D^\mathit{perf}\mathcal{F}(G_r)
\end{equation}
for every $r>0$.

\paragraph{Step 4. Passing to the limit $r\rightarrow0$} Choose a ball $B_\varepsilon$ for $f_h$. Since $G_r(\vec{x})$ converges to $f_h(\vec{x})$ uniformly with all its derivatives on compact subsets when $r\rightarrow0$, and all critical points of $G_r$ converge to the origin, $G_r$ is a Morsification of $f_h$ inside $B_\varepsilon$ for sufficiently small $r>0$. It remains to verify that the vanishing cycles constructed globally for $G_r$ are contained in $B_\varepsilon$. Consider the annulus
\begin{equation}
A=\left\{\vec{x}\in\mathbb{C}^N\left\vert\frac{\varepsilon}{2}\leq\vert\!\vert\vec{x}\vert\!\vert\leq\varepsilon\right.\right\}.
\end{equation}
Since $f_h$ has no critical points in $A$, there exists a $C_1>0$ such that $\vert\!\vert df_h(\vec{x})\vert\!\vert\geq C_1$ for all $\vec{x}\in A$. By uniform convergence of the derivatives, for sufficiently small $r>0$, $\vert\!\vert dG_r(\vec{x})\vert\!\vert\geq\frac{C_1}{2}$ for all $\vec{x}\in A$. On the other hand,
\begin{equation}
\mathrm{length}(\gamma_{i,r})=r^h\mathrm{length}(\gamma_i).
\end{equation}
By the estimate (\ref{eq:est}), the length of any portion of a horizontal lift of a vanishing path contained in $A$ is bounded above by
\begin{equation}
\frac{2C'}{C_1}r^h\mathrm{length}(\gamma_i).
\end{equation}
For sufficiently small $r$, this quantity is $<\frac{\varepsilon}{2}$. Since every critical point $\delta_r(\vec{p}_i)$ of $G_r$ lies inside $B_{\frac{\varepsilon}{2}}$, a vanishing cycle near $\delta_r(\vec{p}_i)$ cannot cross the annulus $A$ during parallel transport, because crossing this annulus would require traveling a distance of at least $\frac{\varepsilon}{2}$. Thus all the relevant vanishing cycles are contained in $B_\varepsilon$.

Let $b$ be a common regular value of the functions $G_r$, then $M_r=G_r^{-1}(b)\cap B_\varepsilon$ is a Liouville domain inside its completion $\widehat{M}_r=G_r^{-1}(b)$. It follows from \cite{kss}, Lemma 2.4 that restricting to $M_r$ does not affect the Fukaya $A_\infty$-categories of vanishing cycles up to quasi-equivalence. This gives the equivalence
\begin{equation}
D^\mathit{perf}\mathcal{F}(G_r)\simeq D^\mathit{perf}\mathcal{F}(f_h)
\end{equation}
for sufficiently small $r>0$. Combining with (\ref{eq:equiv1}) finishes the proof.
\end{proof}

An immediate application of Lemma \ref{lemma:Morsi} is the invariance of the Fukaya--Seidel category under stabilization of the singularity.

\begin{corollary}\label{corollary:stabilization}
Let $n\geq3$ and let $w_n$ be a quasi-homogeneous polynomial with Catalan weights and having an isolated critical point at the origin. Then we have the equivalence
\begin{equation}
D^\mathit{perf}\mathcal{F}(w_n+x_1^2)\simeq D^\mathit{perf}\mathcal{F}(w_n).
\end{equation}
\end{corollary}
\begin{proof}
Let $\tilde{w}_n$ be a generic linear Morsification of $w_n$, then \cite{pss}, Theorem 6.4 gives the equivalence $D^\mathit{perf}\mathcal{F}(\tilde{w}_n+x_1^2)\simeq D^\mathit{perf}\mathcal{F}(\tilde{w}_n)$. Applying Lemma \ref{lemma:Morsi} to $\tilde{w}_n$ and $\tilde{w}_n+x_1^2$ with $\deg(x_1)=\frac{h}{2}=n+1$ finishes the proof. Note that \cite{pss}, Theorem 6.4 also assumes that $\mathrm{char}(\Bbbk)\neq2$, which is not necessary with the modern construction of Fukaya--Seidel categories, see for example \cite{psf1}.
\end{proof}

\section{Fukaya category of the symmetric product of a stopped disc}\label{section:sym}

From now on, we assume $n\geq3$. We begin by specifying our orientation conventions, since they determine both the direction of rotation induced by the Serre functor in the statement of Theorem \ref{theorem:DJL} and the choice of endpoints to be included in the half-open intervals used in the characterization of nonzero morphisms between arcs in Lemma \ref{lemma:int}.

Let $D$ be an oriented closed disc with $2n+2$ equally spaced marked boundary points $\Lambda\subset\partial D$, called \textit{stops}. We call the connected components $\partial D\setminus\Lambda$ \textit{free intervals}. Label these intervals by elements in $\mathbb{Z}_{2n+2}$ counterclockwisely. For distinct $u,v\in\mathbb{Z}_{2n+2}$, denote by $(\!(u,v)\!)$ the isotopy class of a properly embedded arc joining two distinct free intervals $I_u,I_v$, so its end points are allowed to move freely in $I_u$ and $I_v$. The \textit{cyclic interval} from $u$ to $v$ is defined as
\begin{equation}
[u,v):=\left\{u+k\vert k=0,\cdots,r-1\right\}\subset\mathbb{Z}_{2n+2},
\end{equation}
where $r$ is the unique integer satisfying $1\leq r<2n+2$ and $u+r=v$.

For $1\leq d\leq2n+1$, let
\begin{equation}
\Lambda^{(d)}=\bigcup_{\lambda\in\Lambda}\{\lambda\}\times\mathrm{Sym}^{d-1}(D)\subset\mathrm{Sym}^d(D).
\end{equation}
To this data, Auroux associates a $\mathbb{Z}$-graded $A_\infty$-category $\mathcal{W}\left(\mathrm{Sym}^d(D),\Lambda^{(d)}\right)$ called the partially wrapped Fukaya category \cite{daf}. Roughly speaking, the partially wrapped Fukaya category is an interpolation between the compact Fukaya category briefly recalled at the beginning of Section \ref{section:Morsi} and the wrapped Fukaya category introduced by Abouzaid--Seidel \cite{asa}. For its general theory, see \cite{gpss,zso}. Roughly speaking, the partially wrapped Fukaya category $\mathcal{W}\left(\mathrm{Sym}^d(D),\Lambda^{(d)}\right)$ allows certain Lagrangians $L$ with boundary as its objects, such that $\partial L\subset\partial\mathrm{Sym}^d(D)$ is a closed Legendrian submanifold disjoint from $\Lambda^{(d)}$. The morphism spaces $\mathit{CW}^\ast_\Lambda(L_i,L_j)$ for objects $L_i$ and $L_j$ of $\mathcal{W}\left(\mathrm{Sym}^d(D),\Lambda^{(d)}\right)$ take into account not only the transverse Lagrangian intersection points in the interior of the Liouville domain $\mathrm{Sym}^d(D)$, but also the Reeb chords on the boundary $\partial\mathrm{Sym}^d(D)$ with ends on the Legendrian submanifolds $\partial L_i$ and $\partial L_j$ that are disjoint from the stop $\Lambda^{(d)}$. The same holds for $A_\infty$-structure maps.

Write $\mathcal{W}_d$ for the $A_\infty$-category $\mathcal{W}^\mathit{perf}\left(\mathrm{Sym}^d(D),\Lambda^{(d)}\right)$, where the notation means enlarging $\mathcal{W}\left(\mathrm{Sym}^d(D),\Lambda^{(d)}\right)$ by including all perfect modules, so that the category becomes a pretriangulated $A_\infty$-category. 

\subsection{Floer complexes and arc slides}

We need the following useful criterion for detecting the non-vanishing of the morphisms between arcs in $\mathcal{W}_1^\mathit{op}$.

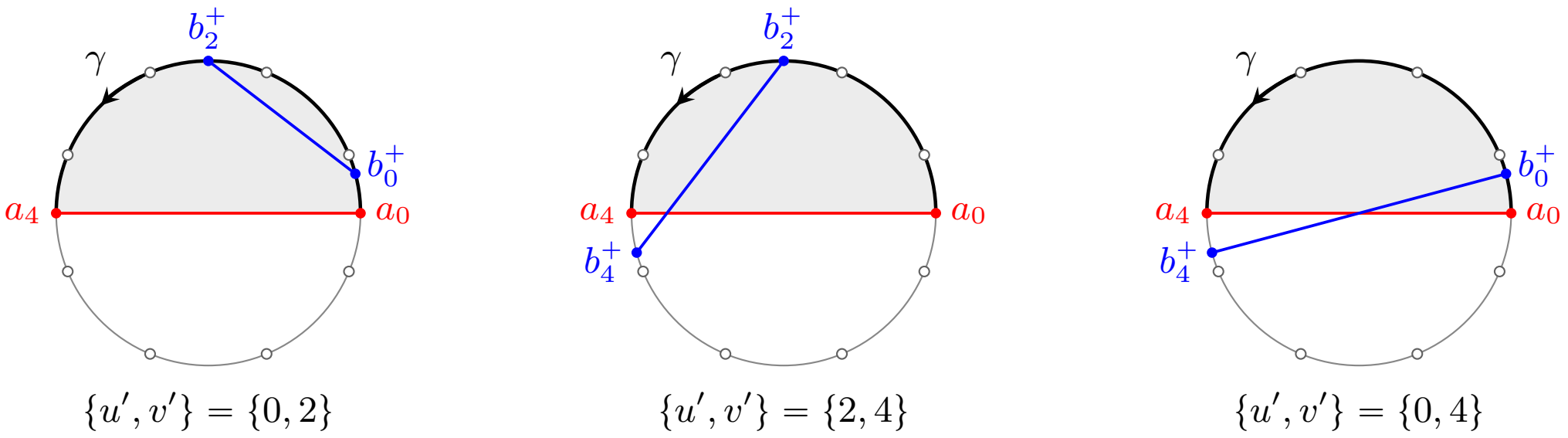
\begin{figure}
\centering
\begin{tikzpicture}[scale=1.06,font=\small]
\foreach \place/\first/\second/\firstlabel/\secondlabel in {0/15/90/0/2,4.65/90/195/2/4,9.30/15/195/0/4}{
\begin{scope}[xshift=\place cm]
\fill[black!15,opacity=0.5] (0:1.23) arc (0:180:1.23) -- cycle;
\draw[black!47] (180:1.23) arc (180:360:1.23);
\draw[line width=.85pt] (0:1.23) arc (0:180:1.23);
\draw[-stealth,line width=.9pt] (116:1.23) arc (116:135:1.23);
\node at (127:1.51) {$\gamma$};
\foreach \t in {22.5,67.5,...,337.5}
\draw[black!62,fill=white] (\t:1.23) circle (1.15pt);
\draw[red,line width=0.7pt] (0:1.23) -- (180:1.23);
\draw[blue,line width=0.7pt] (\first:1.23) -- (\second:1.23);
\foreach \t/\lab in {0/0,180/4}{
\fill [red] (\t:1.23) circle (1.2pt);
\node [red] at (\t:1.5) {$a_{\lab}$};
}
\foreach \t/\lab in {\first/\firstlabel,\second/\secondlabel}{
\fill [blue] (\t:1.23) circle (1.2pt);
\node [blue] at (\t:1.5) {$b_{\lab}^+$};
}
\node at (0,-1.60) {$\{u',v'\}=\{\firstlabel,\secondlabel\}$};
\end{scope}
}
\end{tikzpicture}
\caption{The case $n=3$ and $\alpha=(\!(0,4)\!)$}\label{fig:int}
\end{figure}

\begin{lemma}\label{lemma:int}
For $\alpha=(\!(u,v)\!)$ and $\beta=(\!(u',v')\!)$ we have
\begin{equation}
R\hom_{\mathcal{W}_1^\mathrm{op}}(\alpha,\beta)\neq0\Leftrightarrow\#\left(\{u',v'\}\cap[u,v)\right)=1.
\end{equation}
In other words, one end point of $\beta$ lies in $[u,v)$ and the other in its complement $[v,u)$. If non-zero, $R\hom_{\mathcal{W}_1^\mathrm{op}}(\alpha,\beta)$ is isomorphic to a shift of $\Bbbk$.
\end{lemma}
\begin{proof}
In the wrapped Fukaya category $\mathcal{W}_1$ of a stopped disc $(D,\Lambda)$ we can replace $\beta$ with its small push-off $\beta^+$ in the positive Reeb (counterclockwise) direction, so that $\beta^+$ comes after that of $\alpha$ in the counterclockwise order. Note that in this process, no endpoint crosses a stop in $\Lambda$, and we have an isomorphism $R\hom_{\mathcal{W}_1^\mathrm{op}}(\alpha,\beta)\simeq\mathit{CW}_\Lambda^\ast(\beta^+,\alpha)$.

Let $a_u\in I_u$ and $a_v\in I_v$ be the endpoints of the arc $\alpha$, and let $b_{u'}^+\in I_{u'}$ and $b_{v'}^+\in I_{v'}$ be the endpoints of $\beta^+$. Let $\gamma\subset\partial D$ be the open arc traversed counterclockwise from $a_u$ to $a_v$, then
\begin{equation}\label{eq:b}
b_\bullet^+\in\gamma\Leftrightarrow\bullet\in[u,v),\textrm{ where }\bullet=u'\textrm{ or }v'.
\end{equation}
In fact, if $\bullet\notin\{u,v\}$, then neither endpoint of $\gamma$ lies in $I_\bullet$. Thus $I_\bullet$ is either contained in $\gamma$ or disjoint from it. It is contained in $\gamma$ exactly when $\bullet$ occurs strictly between $u$ and $v$ in counterclockwise order. If $\bullet=u$, we encounter $b_{u}^+$ after $a_u$ before leaving $u$, so $b_{u}^+\in\gamma$. If $\bullet=v$, we reach $a_v$ before $b_{v}^+$, so $b_{v}^+\notin\gamma$. See Figure \ref{fig:int} for an illustration.

Since the endpoints determine the isotopy class of an arc in a disc, we may choose representatives of $\alpha$ and $\beta^+$ that are straight line segments. The line segment connecting $a_u$ and $a_v$ separates $\gamma$ from $\partial D\setminus\gamma$, hence $\beta^+$ crosses $\alpha$ exactly once if precisely one of $b_{u'}^+$ and $b_{v'}^+$ belongs to $\gamma$, and is disjoint from $\alpha$ otherwise. By (\ref{eq:b}), the first case occurs exactly when $\#\left(\{u',v'\}\cap[u,v)\right)=1$.

The Floer complex $\mathit{CW}^\ast_\Lambda(\beta^+,\alpha)$ is generated by intersection points between $\beta^+$ and $\alpha$ in the interior of the disc and the Reeb chords from $\beta^+$ to $\alpha$ on the boundary that are disjoint from $\Lambda$. In our case there is no such Reeb chord, proving that $\mathit{CW}_\Lambda^\ast(\beta^+,\alpha)\simeq\Bbbk$.
\end{proof}

In higher dimensions, we can use Lemma \ref{lemma:int} to compute the morphism spaces of product Lagrangians.

\begin{lemma}\label{lemma:ab}
Let $\vec{\alpha}=(\alpha_1,\cdots,\alpha_d)$ and $\vec{\beta}=(\beta_1,\cdots,\beta_d)$ be two families of arcs, such that
\begin{equation}
\alpha_i\cap \alpha_j=\emptyset,\textrm{ }\beta_i\cap\beta_j=\emptyset\textrm{ for }i\neq j.
\end{equation}
Consider the corresponding product Lagrangians $L_{\vec{\alpha}}=\prod_{i=1}^d\alpha_i$ and $L_{\vec{\beta}}=\prod_{i=1}^d\beta_i$. Consider the subset
\begin{equation}\label{eq:set}
\left\{\varsigma\in S_d\left\vert R\hom_{\mathcal{W}_1^\mathrm{op}}\left(\alpha_i,\beta_{\varsigma(i)}\right)\neq0\textrm{ for every }1\leq i\leq d\right.\right\}
\end{equation}
of the symmetric group $S_d$.
\begin{itemize}
	\item[(i)] If (\ref{eq:set}) is empty, then $R\hom_{\mathcal{W}_d^\mathrm{op}}(L_{\vec{\alpha}},L_{\vec{\beta}})=0$.
	\item[(ii)] If (\ref{eq:set}) has a single element, then there exists $\sigma\in\mathbb{Z}$ such that
	\begin{equation}
	R\hom_{\mathcal{W}_d^\mathrm{op}}(L_{\vec{\alpha}},L_{\vec{\beta}})\simeq\Bbbk[-\sigma].
	\end{equation}
\end{itemize}
\end{lemma}
\begin{proof}
By taking the small positive push-offs of the arcs $\beta_i$ for each $1\leq i\leq d$ so that in each free interval, all endpoints of the $\beta_i$'s occur after the endpoints of $\alpha_j$ in the counterclockwise order, while preserving the relative order of the endpoints within $\vec{\alpha}$ and $\vec{\beta}$, we can form the product Lagrangian $L_{\vec{\beta}}^+=\prod_{i=1}^d\beta_i^+$. There is a quasi-isomorphism
\begin{equation}
R\hom_{\mathcal{W}_d^\mathrm{op}}(L_{\vec{\alpha}},L_{\vec{\beta}})\simeq\mathit{CW}_\Lambda^\ast(L_{\vec{\beta}}^+,L_{\vec{\alpha}}),
\end{equation}
where $\mathit{CW}_\Lambda^\ast$ denotes the wrapped Floer cochain complex computed in $\left(\mathrm{Sym}^d(D),\Lambda^{(d)}\right)$. Represent all arcs by line segments in a round disc. Since the arcs within each family are pairwise disjoint, their endpoints do not alternate. Consequently, the line segment representatives remain pairwise disjoint within each family. By the proof of Lemma \ref{lemma:int}, for every $1\leq i,j\leq d$, we have
\begin{equation}\label{eq:ab+}
\#(\alpha_i\cap\beta_j^+)=\begin{cases}
1 & \textrm{if }R\hom_{\mathcal{W}_1^\mathrm{op}}(\alpha_i,\beta_j)\neq0, \\
0 & \textrm{otherwise}.
\end{cases}
\end{equation}

We claim that there is a bijection between $L_{\vec{\alpha}}\cap L_{\vec{\beta}}^+$ and (\ref{eq:set}). To see this, let $q\in L_{\vec{\alpha}}\cap L_{\vec{\beta}}^+$. Since $q\in\mathrm{Sym}^d(D)$, it can be regarded as an unordered collection of $d$ points in $D$. Since the arcs $\alpha_1,\cdots,\alpha_d$ are pairwise disjoint, there exists a unique ordering $(q_1,\cdots,q_d)$ such that $q_i\in\alpha_i$. Similarly, since the arcs $\beta_1^+,\cdots,\beta_d^+$ are pairwise disjoint, there exists a unique permutation $\varsigma\in S_d$ such that $q_i\in\beta_{\varsigma(i)}^+$, where $1\leq i\leq d$. By (\ref{eq:ab+}), we obtain $R\hom_{\mathcal{W}_1^\mathrm{op}}\left(\alpha_i,\beta_{\varsigma(i)}\right)\neq0$, where $1\leq i\leq d$, which implies that $\varsigma$ is an element of (\ref{eq:set}). Conversely, for an element $\varsigma$ of (\ref{eq:set}), by (\ref{eq:ab+}) for each $i$ there is a unique element $q_i\in\alpha_i\cap\beta_{\varsigma(i)}^+$. Since the arcs $\alpha_i$ are pairwise disjoint, the points $q_1,\cdots,q_d$ are distinct, hence they give rise to a point $q_\varsigma\in L_{\vec{\alpha}}\cap L_{\vec{\beta}}^+$.

All the intersection points constructed above lie outside the big diagonal of $\mathrm{Sym}^d(D)$. Since the intersections between individual arcs are transverse, the corresponding intersections between the product Lagrangians are also transverse. Consequently, as a graded $\Bbbk$-vector space, we have
\begin{equation}
\mathit{CW}^\ast_\Lambda(L_{\vec{\beta}}^+,L_{\vec{\alpha}})\cong\bigoplus_{\varsigma\textrm{ is an element of (\ref{eq:set})}}\Bbbk[-\sigma_{\varsigma}],
\end{equation}
where $\sigma_{\varsigma}\in\mathbb{Z}$ denotes the degree of the generator corresponding to the intersection point $q_\varsigma$. Note that the Reeb chords are absent from the contributions for the same reason as in the proof of Lemma \ref{lemma:int}. This proves both (i) and (ii).
\end{proof}

\begin{lemma}\label{lemma:height}
Let $\mathcal{A}=\left\{\alpha_1,\cdots,\alpha_{2n+1}\right\}$ be a family of pairwise disjoint properly embedded arcs in $D$. Assume that no two distinct arcs in $\mathcal{A}$ join the same unordered pair of free intervals. For any subsets $I,J\subset\{1,\cdots,2n+1\}$ of cardinality $d$, set $L_I=\prod_{i\in I}\alpha_i$, $L_J=\prod_{j\in J}\alpha_j$. Then we have the following.
\begin{itemize}
	\item[(i)] The Floer complex $\mathit{CW}^\ast_\Lambda(L_I,L_J)$ admits a homogeneous basis indexed by bijections $\varsigma:I\rightarrow J$ satisfying, for every $i\in I$, one of the following:
	\begin{itemize}
		\item $\varsigma(i)=i$.
		\item The arcs $\alpha_i$ and $\alpha_{\varsigma(i)}$ have endpoints in a common free interval $I_u$, and the endpoint of $\alpha_i$ precedes that of $\alpha_{\varsigma(i)}$ in the counterclockwise order on $I_u$.
	\end{itemize}
    \item[(ii)] Suppose, in addition, that there exists a function $F:\mathcal{A}\rightarrow\mathbb{R}$ such that for every free interval $I_u$, whenever the endpoints of the arcs $\alpha_{i_1},\cdots,\alpha_{i_r}$ occur in the counterclockwise order along $I_u$, one has
    \begin{equation}
    F(\alpha_{i_1})<\cdots<F(\alpha_{i_r}).
    \end{equation}
    Then every bijection $\varsigma$ satisfying one of the two conditions in (i) satisfies $F(\alpha_i)\leq F(\alpha_{\varsigma(i)})$ for every $i\in I$, with equality if and only if $\varsigma(i)=i$.
    
    In particular, if we define
    \begin{equation}
    F(I):=\sum_{i\in I}F(\alpha_i),
    \end{equation}
    then $\mathit{CW}^\ast_\Lambda(L_I,L_J)\neq0$ only if $F(I)\leq F(J)$, with equality only when $I=J$.
\end{itemize}
\end{lemma}
\begin{proof}
To prove (i), first note that we can replace $\mathit{CW}_\Lambda^\ast(L_I,L_J)$ with $\mathit{CW}_\Lambda^\ast(L_I^+,L_J)$, where $L_I^+=\prod_{i\in I}\alpha_i^+$ is the product of small push-offs of the arcs $\alpha_i$ in the positive Reeb direction. We choose these perturbations so that in each free interval, all endpoints of the arcs $\alpha_i^+$, $i\in I$, occur after all endpoints of the arcs $\alpha_j$, $j\in J$, in the counterclockwise order, while preserving the relative order within the family $(\alpha_i)_{i\in I}$. As before, we may represent these arcs by line segments in a round disc. For $i\in I$ and $j\in J$, write $i\triangleright j$ if either $i=j$ or $\alpha_i$ and $\alpha_j$ have endpoints in a common free interval, and the endpoint of $\alpha_i$ precedes that of $\alpha_j$ in the counterclockwise order within this free interval. We claim that
\begin{equation}\label{eq:a+a}
\#(\alpha_i^+\cap\alpha_j)=\begin{cases}
1 & \textrm{if }i\triangleright j, \\
0 & \textrm{otherwise}.
\end{cases}
\end{equation}
To see this, note that when $i=j$, it is clear that the line segments representing $\alpha_i^+$ and $\alpha_i$ intersect at a unique point. When $i\neq j$ and $\alpha_i,\alpha_j$ have no common free interval containing their endpoints, since by assumption $\alpha_i\cap\alpha_j=\emptyset$, their endpoints do not alternate on $\partial D$, which is still true after perturbing $\alpha_i$ to $\alpha_i^+$. Thus $\alpha_i^+\cap\alpha_j=\emptyset$. Finally, suppose $i\neq j$ and $\alpha_i$ and $\alpha_j$ have endpoints in a common free interval $I_u$. By assumption, $\alpha_i$ and $\alpha_j$ cannot have both endpoint labels in common. Write $x_i,y_i$ for the endpoints of $\alpha_i$, and $x_j,y_j$ for the endpoints of $\alpha_j$, where $x_i,x_j\in I_u$, but $y_i,y_j$ belong to different free intervals. Suppose first that $x_i$ precedes $x_j$ in the counterclockwise order. Since $\alpha_i\cap\alpha_j=\emptyset$, the four endpoints necessarily occur in the cyclic order $x_i,x_j,y_j,y_i$. After the positive push-off of $\alpha_i$, their order becomes $x_j,x_i^+,y_j,y_i^+$. The endpoints of $\alpha_i^+$ and $\alpha_j$ now alternate, so we have $\#(\alpha_i^+\cap\alpha_j)=1$. Conversely, suppose that $x_j$ precedes $x_i$, one can argue similarly to show that the endpoints do not alternate after perturbation, therefore $\alpha_i^+\cap\alpha_j=\emptyset$.

By the same argument as in the proof of Lemma \ref{lemma:ab}, there is a bijection between $L_I^+\cap L_J$ and the set of bijections
\begin{equation}
\left\{\varsigma:I\rightarrow J\left\vert\alpha_i^+\cap\alpha_{\varsigma(i)}\neq\emptyset\textrm{ for every }i\in I\right.\right\}.
\end{equation}
Applying (\ref{eq:a+a}), we obtain a bijection between $L_I^+\cap L_J$ and
\begin{equation}
\left\{\varsigma:I\rightarrow J\vert i\triangleright\varsigma(i)\right\},
\end{equation}
which proves (i).

To prove (ii), let $\varsigma:I\rightarrow J$ be a bijection satisfying the conditions in (i). Fix $i\in I$. If $\varsigma(i)\neq i$, (i) implies that $\alpha_i$ and $\alpha_{\varsigma(i)}$ have endpoints in a common free interval, and the endpoint of $\alpha_i$ precedes that of $\alpha_{\varsigma(i)}$ in the counterclockwise order. By the hypothesis on $F$, we have $F(\alpha_i)<F(\alpha_{\varsigma(i)})$. Consequently, $F(\alpha_i)\leq F(\alpha_{\varsigma(i)})$ for every $i\in I$. Summing these inequalities over $i\in I$ gives $F(I)\leq F(J)$, where the equality holds if and only if $\varsigma(i)=i$ for every $i\in I$, which implies $I=J$. Finally, if $\mathit{CW}_\Lambda^\ast(L_I,L_J)\simeq\mathit{CW}_\Lambda^\ast(L_I^+,L_J)\neq0$, then by (i), there exists a bijection $\varsigma:I\rightarrow J$ satisfying the required conditions, implying $F(I)\leq F(J)$, with strict inequality whenever $I\neq J$.
\end{proof}

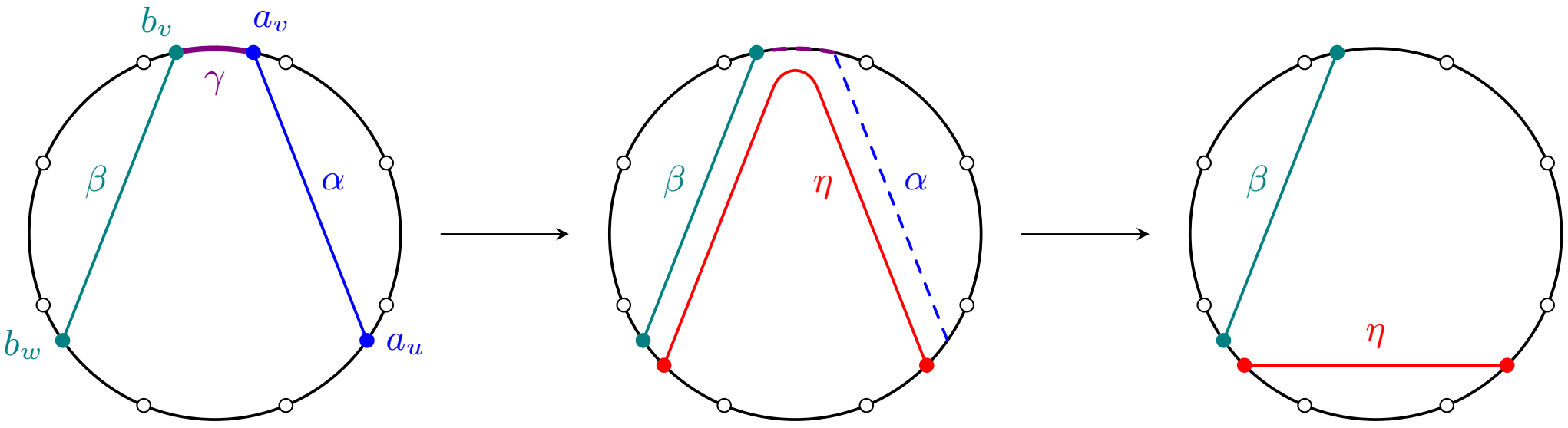
\begin{figure}[htbp]
\centering
\begin{tikzpicture}[scale=1,font=\small, line cap=round, line join=round, arcA/.style={blue!,line width=0.7pt}, arcB/.style={teal!, line width=0.7pt},arcC/.style={red!,line width=0.7pt},boundary/.style={black, line width=0.7pt},stop/.style={circle,draw=black,fill=white,line width=0.4pt,inner sep=1.16pt},endpoint/.style={circle, inner sep=1.3pt}]
% Draw the three stopped discs.
\foreach \offset in {0,5,10}{
\begin{scope}[xshift=\offset cm]
				
\draw[boundary] (0,0) circle (1.6);
				
% Eight stops on the boundary.
\foreach \angle in {22.5,67.5,...,337.5}{\node[stop] at (\angle:1.6) {};}
				
\end{scope}
}
% -------------------------------------------------
% First diagram: the original arcs A and B.
% -------------------------------------------------
\begin{scope}
			
\coordinate (au) at (-35:1.6);
\coordinate (av) at (78:1.6);
\coordinate (bv) at (102:1.6);
\coordinate (bw) at (215:1.6);
			
\draw[arcA] (au) -- (av);
\draw[arcB] (bv) -- (bw);
			
% The boundary segment gamma.
\draw[violet, line width=1.4pt]
(78:1.6) arc[start angle=78,end angle=102,radius=1.6];
			
\node[violet] at (0,1.3) {$\gamma$};
			
% Endpoints.
\node[endpoint,fill=blue] at (au) {};
\node[endpoint,fill=blue] at (av) {};
\node[endpoint,fill=teal] at (bv) {};
\node[endpoint,fill=teal] at (bw) {};
% Endpoint labels.
\node[blue!] at (-30:1.9) {$a_u$};
\node[blue!] at (75:1.9) {$a_v$};
\node[teal!] at (105:1.9) {$b_v$};
\node[teal!] at (210:1.9) {$b_w$};
			
% Arc labels.
\node[blue!] at (1.02,0.45) {$\alpha$};
\node[teal!] at (-1.02,0.45) {$\beta$};
			
\node at (0,-2.25) {(a) original arcs};
			
\end{scope}
		
% -------------------------------------------------
% Second diagram: construction of the slide C.
% -------------------------------------------------
\begin{scope}[xshift=5cm]
			
% Original arc A.
\draw[arcA,dashed]
(-35:1.6) -- (78:1.6);
			
% Arc B remains fixed.
\draw[arcB]
(102:1.6) -- (215:1.6);
			
% Boundary segment gamma.
\draw[violet,dashed,line width=1pt]
(78:1.6) arc[start angle=78,end angle=102,radius=1.6];
			
% The smoothed push-off of A union gamma union B.
\draw[arcC] (-45:1.6) -- (0.19,1.26).. controls (0.11,1.46) and (-0.11,1.46) ..(-0.19,1.26)-- (225:1.6);
			
% Endpoints of B.
\node[endpoint,fill=teal!] at (102:1.6) {};
\node[endpoint,fill=teal!] at (215:1.6) {};
			
% Endpoints of C.
\node[endpoint,fill=red!] at (-45:1.6) {};
\node[endpoint,fill=red!] at (225:1.6) {};
			
% Arc labels.
\node[blue!] at (1.04,0.45) {$\alpha$};
\node[teal!] at (-1.04,0.45) {$\beta$};
\node[red!] at (0.24,0.40) {$\eta$};
			
\node at (0,-2.25) {(b) sliding $\alpha$ along $\beta$};
\end{scope}
		
% -------------------------------------------------
% Third diagram: the resulting arcs B and C.
% -------------------------------------------------
\begin{scope}[xshift=10cm]
			
\draw[arcB] (102:1.6) -- (215:1.6);
			
% Straighten C by isotopy.
\draw[arcC] (225:1.6) -- (-45:1.6);
			
% Endpoints.
\node[endpoint,fill=teal!] at (102:1.6) {};
\node[endpoint,fill=teal!] at (215:1.6) {};
\node[endpoint,fill=red!] at (225:1.6) {};
\node[endpoint,fill=red!] at (-45:1.6) {};
			
% Arc labels.
\node[teal!] at (-1.02,0.45) {$\beta$};
\node[red!] at (0,-0.88) {$\eta$};
			
\node at (0,-2.25) {(c) after isotopy};
			
\end{scope}
		
% Arrows between the diagrams.
\draw[->,>=stealth] (1.95,0) -- (3.05,0);
\draw[->,>=stealth] (6.95,0) -- (8.05,0);
		
\end{tikzpicture}
	
\caption{Sliding the arc $\alpha=(\!(u,v)\!)$ along the arc $\beta=(\!(v,w)\!)$ produces the arc $\eta=(\!(u,w)\!)$.}
\label{fig:arc-slide}
\end{figure}

\begin{definition}\label{definition:slide}
Let $I_u,I_v,I_w\subset\partial D$ be different free intervals, and let $\alpha=(\!(u,v)\!)$ and $\beta=(\!(v,w)\!)$ be two disjoint properly embedded arcs in $D$. Denote by $a_u,a_v$ the endpoints of $\alpha$ in the free intervals $I_u$ and $I_v$, respectively. Similarly, let $b_v,b_w$ be the endpoints of $\beta$. Suppose that $a_v$ precedes $b_v$ in the counterclockwise order on $I_v$, let $\gamma\subset I_v$ be the closed boundary segment joining $a_v$ to $b_v$. Consider the piecewise smooth path
\begin{equation}\label{eq:path}
\alpha\cup\gamma\cup\beta
\end{equation}
joining $a_u$ to $b_w$. The arc $\eta$ obtained by sliding $\alpha$ along $\beta$ is a properly embedded arc obtained by pushing the path (\ref{eq:path}) slightly into the interior of $D$ away from the endpoints $a_u$ and $b_w$, smoothing its corners and choosing its endpoints in $u$ and $w$ so that $\eta$ is disjoint from $\alpha$ and $\beta$. See Figure \ref{fig:arc-slide}.
\end{definition}

The statement of the following lemma can be found in \cite{djlt}, Lemma 2.3.4. (i) is proved in \cite{daf}, Lemma 5.2, and (ii) follows from the discussions immediately follows that proof, which makes use of Perutz's Hamiltonian handleslide theorem \cite{tph}.

\begin{lemma}\label{lemma:slide}
Let $\alpha,\beta,\eta$ be as in Definition \ref{definition:slide}. Let $\kappa_1,\cdots,\kappa_r$ be pairwise disjoint properly embedded arcs satisfying the following conditions.
\begin{itemize}
	\item Each $\kappa_i$ is disjoint from $\alpha,\beta,\eta$ and $\gamma$.
	\item None of the $\kappa_i$'s is isotopic to $\alpha,\beta$ or $\eta$.
\end{itemize}
Then we have the following.
\begin{itemize}
	\item[(i)] Suppose $r=d-1$, let $L_{\vec{\kappa}}=\prod_{i=1}^{d-1}\kappa_i$. For suitable choices of gradings there is a non-split exact triangle
	\begin{equation}
	L_{\vec{\kappa}}\times\alpha\xrightarrow{\gamma}L_{\vec{\kappa}}\times\beta\rightarrow L_{\vec{\kappa}}\times\eta\xrightarrow{[1]}
	\end{equation}
    in $\mathcal{W}_d$. In particular, $L_{\vec{\kappa}}\times\eta$ is quasi-isomorphic to the mapping cone associated to the morphism corresponding to the generator $\gamma\in\mathit{CW}^\ast_\Lambda(\alpha,\beta)$.
    \item[(ii)] Suppose $d\geq2$ and $r=d-2$, and let $L_{\vec{\kappa}}=\prod_{i=1}^{d-2}\kappa_i$. Then for suitable choices of gradings there is an isomorphism
    \begin{equation}
    L_{\vec{\kappa}}\times\alpha\times\beta\simeq L_{\vec{\kappa}}\times\eta\times\beta
    \end{equation}
    in $\mathcal{W}_d$.
\end{itemize}
\end{lemma}

\subsection{Full exceptional collection and the Serre functor}\label{section:exceptional}

Consider the free interval $I_{2n+1}\subset\partial D$. For each $0\leq i<2n+1$, let $\alpha_i=(\!(i,2n+1)\!)$. Choose pairwise disjoint representatives of $\alpha_0,\cdots,\alpha_{2n}$ such that each $\alpha_i$ has one endpoint in $I_i$ and the other in $I_{2n+1}$. We call this collection of arcs a \textit{fan}. For $\vec{u}=(u_1,\cdots,u_n)$ with $0\leq u_1<\cdots<u_n<2n+1$, let $L_{\alpha_{\vec{u}}}=\prod_{i=1}^n\alpha_{u_i}$, where $\alpha_{u_i}=(\!(u_i,2n+1)\!)$. Then $L_{\alpha_{\vec{u}}}$ is an object of the wrapped Fukaya category $\mathcal{W}_n$ of the stopped Liouville domain $\left(\mathrm{Sym}^n(D),\Lambda^{(n)}\right)$. For $\vec{v}$ with $0\leq v_1<\cdots<v_n<2n+1$, write $\vec{u}\preccurlyeq\vec{v}$ if
\begin{equation}
u_1\leq v_1<u_2\leq v_2<\cdots<u_n\leq v_n.
\end{equation}

We need the following result of Dyckerhoff--Jasso--Lekili \cite{djlt}.

\begin{theorem}\label{theorem:DJL}
Consider the index set
\begin{equation}\label{eq:ind}
\mathcal{I}_n:=\left\{(u_1,\cdots,u_n)\in\mathbb{Z}^n\vert0\leq u_1<\cdots<u_n<2n+1\right\}.
\end{equation}
Then the following statements are true.
\begin{itemize}
	\item[(i)] The category $\mathcal{W}_n^\mathrm{op}$ is smooth and proper.
	\item[(ii)] With respect to appropriate choices of gradings, the collection $(L_{\alpha_{\vec{u}}})_{\vec{u}\in\mathcal{I}_n}$ of product Lagrangians is a full strong exceptional collection in $\mathcal{W}_n^\mathrm{op}$, with respect to any linear extension of the componentwise partial order $\vec{u}\leq\vec{v}$.
	\item[(iii)] For any $\vec{u},\vec{v}\in\mathcal{I}_n$, we have
	\begin{equation}
	R\hom_{\mathcal{W}_n^\mathrm{op}}\left(L_{\alpha_{\vec{u}}},L_{\alpha_{\vec{v}}}[\sigma]\right)\cong\begin{cases}
	\Bbbk & \textrm{if }\vec{u}\preccurlyeq\vec{v}, \\
	0 & \textrm{otherwise},
	\end{cases}
	\end{equation}
    for some $\sigma\in\mathbb{Z}$.
    \item[(iv)] For each pair $\vec{u}\leq\vec{v}$, one can find a generator
    \begin{equation}
    f_{\vec{u},\vec{v}}\in\mathit{CW}^\ast_\Lambda(L_{\alpha_{\vec{v}}},L_{\alpha_{\vec{u}}})
    \end{equation}
    such that $f_{\vec{u},\vec{u}}=e_{\vec{u}}$, where $e_{\vec{u}}\in\mathit{CW}^0_\Lambda(L_{\alpha_{\vec{u}}},L_{\alpha_{\vec{u}}})$ is the idempotent. For $\vec{u}\preccurlyeq\vec{v}$ and $\vec{v}\preccurlyeq\vec{w}$,
    \begin{equation}
    f_{\vec{v},\vec{w}}\circ f_{\vec{u},\vec{v}}=\begin{cases}
    f_{\vec{u},\vec{w}} & \textrm{if }\vec{u}\preccurlyeq\vec{w}, \\
    0 & \textrm{otherwise}.
    \end{cases}
    \end{equation}
    \item[(v)] Let $\varphi_n:D\rightarrow D$ be the clockwise rotation by  $\frac{\pi}{n+1}$, so that $\varphi_n(I_j)=I_{j-1\textrm{ mod }2n+2}$. The Serre functor $\mathbb{S}_n^{-1}$ of $\mathcal{W}^\mathrm{op}_n$ is induced, up to grading, by the simultaneous rotation of all factors. More precisely, for any $L_{\vec{\alpha}}=\prod_{i=1}^n\alpha_i$ of pairwise disjoint arcs $\alpha_1,\cdots,\alpha_n$, there exists an integer $\sigma_{\vec{\alpha}}$ such that
    \begin{equation}
    \mathbb{S}_n^{-1}(L_{\vec{\alpha}})=\left(\varphi_n(\alpha_1)\times\cdots\times\varphi_n(\alpha_n)\right)[\sigma_{\vec{\alpha}}].
    \end{equation}
    In particular, there exists an $r\in\mathbb{Z}$ such that $\mathbb{S}_n^{-2n-2}\cong[r]$.
\end{itemize}
\end{theorem}
\begin{proof}
This follows from \cite{djlt}, Theorem 2.2.3, Lemma 2.3.9, Proposition 2.5.1 and Remark 2.5.2. Here we only explain the differences in index conventions. In \cite{djlt}, Section 1.3.1, the free intervals are numbered clockwisely. Identifying our distinguished free interval $I_{2n+1}$ with the free interval labeled by $0$ in their convention, the change of labels is given by $j\mapsto 2n+1-j$. Consequently, the arc $\alpha_{u_j}$ corresponds to $L_{0,2n+1-u_j}$ in their notation. Since the product of arcs in the symmetric product is independent of the order of its factors, the object $L_{\vec{u}}$ corresponds to the product Lagrangian indexed by the increasing tuple $(2n+1-u_n,\cdots,2n+1-u_1)$.
\end{proof}

\section{Lefschetz thimbles in the symmetric product}\label{section:thimble}

In this section, we determine the images of certain Lefschetz thimbles under the equivalence established by Di Dedda \cite{ids}. The case of the symmetric square was previously treated in \cite{idr}. More precisely, consider the polynomial $f(x)=\frac{x^{2n+2}}{2n+2}-x$, whose critical values form the vertices of a regular $(2n+1)$-gon, and its associated symmetric polynomial $f^{(n)}:\mathrm{Sym}^n(\mathbb{C})\rightarrow\mathbb{C}$. We choose parallel vanishing paths for $f$ and denote the corresponding arcs by $\alpha_0,\cdots,\alpha_{2n}$. Our aim is to show that, for each $n$-element subset $K\subset\mathbb{Z}_{2n+1}$, the Lefschetz thimble associated with the critical point of $f^{(n)}$ indexed by $K$ corresponds, up to a grading shift, to the product Lagrangian $L_K:=\prod_{j\in K}\alpha_j$ in $\mathcal{W}_n$. Di Dedda establishes the correspondence between Lefschetz thimbles and product Lagrangians starting from a configuration in which the critical values of the one-variable polynomial lie on the real line. To obtain the corresponding result for our choices of polynomial and vanishing paths, we deform the initial configuration to the regular polygon configuration described above. During this deformation, we study how changes in the vanishing paths affect both the arcs in the disc and the Lefschetz thimbles in the symmetric product. We then show that the correspondence between these objects is preserved throughout the deformation.

We remark that the description of Lefschetz thimbles associated with parallel vanishing paths as products of arcs in a symmetric product already appears in the work of Auroux \cite{daICM}, Sections 3.3.1 and 3.3.2, who also relates the Fukaya category of the corresponding Lefschetz fibration to the partially wrapped Fukaya category of the symmetric product. 

\subsection{Critical points and parallel vanishing paths}\label{section:parallel}

Let $\vec{e}=(e_1,\cdots,e_n)$ be the elementary symmetric functions of $x_1,\cdots,x_n$. For a polynomial $f(x)$ of degree $2n+2$, let
\begin{equation}
f^{(n)}(\vec{e})=\sum_{i=1}^nf(x_i)\in\mathbb{C}[e_1,\cdots,e_n]
\end{equation}
be the associated symmetric polynomial. Assigning weight $i$ to the variable $e_i$, define the weighted homogeneous polynomial of degree $2n+2$:
\begin{equation}
F_0(\vec{e})=\frac{1}{2n+2}\sum_{i=1}^nx_i^{2n+2}.
\end{equation}
If $f(x)=a_{2n+2}x^{2n+2}+\cdots+a_0$, where $a_{2n+2}\neq0$, then
\begin{equation}
f^{(n)}(\vec{e})=(2n+2)a_{2n+2}F_0(\vec{e})+G(\vec{e}),
\end{equation}
where every monomial of $G$ has weighted degree strictly less than $2n+2$.

We want to describe the critical points and critical values of $f^{(n)}$ in terms of those of $f$. For this purpose, associate to each point $\vec{e}$ the monic polynomial
\begin{equation}
Q_{\vec{e}}(X):=X^n-e_1X^{n-1}+e_2X^{n-2}-\cdots+(-1)^ne_n=\prod_{i=1}^n(X-x_i).
\end{equation}

Part (ii) of the lemma below follows essentially from \cite{daICM}, Proposition 12 when the critical values are pairwise distinct. We give a direct algebraic argument which also establishes the divisibility in part (i).

\begin{lemma}\label{lemma:critical}
We have the following.
\begin{itemize}
	\item[(i)] A point $\vec{e}$ is a critical point of $f^{(n)}$ if and only if $Q_{\vec{e}}(X)$ divides $f'(X)$. In particular, the polynomial $F_0(\vec{e})$ has an isolated critical point at the origin.
	\item[(ii)] Suppose $f'$ has $2n+1$ distinct roots $\zeta_1,\cdots,\zeta_{2n+1}$, then all critical points of $f^{(n)}$ are non-degenerate and correspond naturally to $n$-element subsets of $\{1,\cdots,2n+1\}$. The critical value corresponding to such a subset $K$ is $c_K=\sum_{i\in K}f(\zeta_i)$. Different subsets may have the same critical value.
\end{itemize}
\end{lemma}
\begin{proof}
We first compute the differential of $f^{(n)}$. Via the identification between $\mathbb{C}^n$ and the space of monic polynomials in the variable $X$ of degree $n$, the tangent space at $\vec{e}$ is naturally identified with the vector space
\begin{equation}
\mathbb{C}[X]_{<n}:=\left\{H\in\mathbb{C}[X]\vert\deg(H)<n\right\}.
\end{equation}
We claim that
\begin{equation}\label{eq:df}
d\left(f^{(n)}\right)_{\vec{e}}(H)=-\mathrm{Coeff}_{\frac{f'(X)H(X)}{Q_{\vec{e}}(X)}}(X^{-1}),
\end{equation}
where the right-hand side is the coefficient of $X^{-1}$ in the Laurent expansion of $\frac{f'(X)H(X)}{Q_{\vec{e}}(X)}$ at infinity.

Suppose first that $Q_{\vec{e}}$ has pairwise distinct roots $x_1,\cdots,x_n$, consider the $1$-parameter deformation
\begin{equation}
Q_{\vec{e}}^t(X)=Q_{\vec{e}}(X)+tH(X).
\end{equation}
By the implicit function theorem, for sufficiently small $|t|$, the roots of $Q_t$ can be expressed as holomorphic functions $x_1(t),\cdots,x_n(t)$ satisfying $x_i(0)=x_i$, $Q_{\vec{e}}^t(x_i(t))=0$ for $i=1,\cdots,n$. Differentiating the latter equality with respect to $t$ at $t=0$, we obtain $x_i'(0)=-\frac{H(x_i)}{Q'(x_i)}$. It follows from the chain rule that
\begin{equation}
d\left(f^{(n)}\right)_{\vec{e}}(H)=\left.\frac{d}{dt}\right\vert_{t=0}\sum_{i=1}^nf(x_i(t))=-\sum_{i=1}^n\frac{f'(x_i)H(x_i)}{Q_{\vec{e}}'(x_i)}.
\end{equation}
On the other hand, the partial fraction decomposition gives
\begin{equation}
\frac{f'(X)H(X)}{Q_{\vec{e}}(X)}=P(X)+\sum_{i=1}^n\frac{f'(x_i)H(x_i)}{Q_{\vec{e}}'(x_i)}\cdot\frac{1}{X-x_i}
\end{equation}
for some polynomial $P(X)\in\mathbb{C}[X]$. Taking the Laurent expansions of $\frac{1}{X-x_i}$ at infinity and comparing coefficients proves (\ref{eq:df}) when $Q_{\vec{e}}$ has distinct roots. Finally, for any fixed $H(X)$, both sides of (\ref{eq:df}) are polynomials of $\vec{e}$. Since the locus of monic polynomials with distinct roots is Zariski dense, (\ref{eq:df}) holds for all $\vec{e}\in\mathbb{C}^n$.

Next, we characterize the critical points of $f^{(n)}$. By Euclidean division, there exist unique polynomials $S(X)$ and $R(X)$ such that $f'(X)=Q_{\vec{e}}(X)S(X)+R(X)$, where $\deg(R)<n$. Applying (\ref{eq:df}) we obtain
\begin{equation}
d\left(f^{(n)}\right)_{\vec{e}}(H)=-\mathrm{Coeff}_{\frac{R(X)H(X)}{Q_{\vec{e}}(X)}}(X^{-1}).
\end{equation}
If $Q_{\vec{e}}(X)$ divides $f'(X)$, then $R(X)\equiv0$. Hence $d\left(f^{(n)}\right)_{\vec{e}}(H)=0$ for every $H\in\mathbb{C}[X]_{<n}$, which implies that $\vec{e}$ is a critical point of $f^{(n)}$. Conversely, suppose $R(X)\nequiv0$, write $R(X)=r_kX^k+\cdots+r_0$, where $r_k\neq0$ and $0\leq k<n$. Taking $H(X)=X^{n-1-k}$, we have
\begin{equation}
R(X)H(X)=r_kX^{n-1}+\textrm{lower degree terms}.
\end{equation}
Since $Q_{\vec{e}}(X)$ is monic of degree $n$, its Laurent expansion at infinity gives
\begin{equation}
\frac{R(X)H(X)}{Q_{\vec{e}}(X)}=r_kX^{-1}+O(X^{-2}),
\end{equation}
therefore $d\left(f^{(n)}\right)_{\vec{e}}(H)=-r_k\neq0$. In particular, taking $f(x)=\frac{x^{2n+2}}{2n+2}$, we have $f^{(n)}=F_0$ and $f'(X)=X^{2n+1}$. Since the only monic divisor of $X^{2n+1}$ of degree $n$ is $X^n$, we have $\vec{e}\in\mathrm{Crit}(F_0)$ if and only if $Q_{\vec{e}}(X)=X^n$, which is in turn equivalent to $\vec{e}=0$. This proves (i).

Suppose $f'$ has $2n+1$ distinct roots $\zeta_1,\cdots,\zeta_{2n+1}$. By (i), the critical points of $f^{(n)}$ correspond bijectively to monic degree $n$ divisors of $f'$. Since $f'$ has no repeated roots, every such divisor is of the form $Q_K(X)=\prod_{i\in K}(X-\zeta_i)$, where $K\subset\{1,\cdots,2n+1\}$ is a subset with $|K|=n$. Denote the corresponding critical point by $\vec{e}_K$. By the definition of $f^{(n)}$, its critical value is $f^{(n)}(\vec{e}_K)=\sum_{i\in K}f(\zeta_i)$. To prove (ii), it remains to show that $\vec{e}_K$ is non-degenerate. Write $K=\{i_1,\cdots,i_n\}$. Since $\zeta_{i_1},\cdots,\zeta_{i_n}$ are pairwise distinct, the Jacobian determinant of the map $(x_1,\cdots,x_n)\mapsto(e_1,\cdots,e_n)$ at $(\zeta_{i_1},\cdots,\zeta_{i_n})$ is, up to sign, the Vandermonde determinant $\prod_{1\leq a<b\leq n}(\zeta_{i_a}-\zeta_{i_b})\neq0$. Thus $x_1,\cdots,x_n$ form a system of local holomorphic coordinates near $\vec{e}_K$. In these coordinates, $f^{(n)}=\sum_{i=1}^nf(x_i)$, hence the Hessian matrix at $\vec{e}_K$ is
\begin{equation}
\mathrm{Hess}_{\vec{e}_K}\left(f^{(n)}\right)=\mathrm{diag}\left(f''(\zeta_{i_1}),\cdots,f''(\zeta_{i_n})\right).
\end{equation}
Since every $\zeta_i$ is a simple root of $f'$, we have $f''(\zeta_i)\neq0$, which implies the non-degeneracy of $\vec{e}_K$.
\end{proof}

\begin{definition}\label{definition:ray}
Let $f(x)$ be a polynomial of degree $2n+2$ with $2n+1$ distinct critical points $\zeta_1,\cdots,\zeta_{2n+1}$, whose critical values are $c_1,\cdots,c_{2n+1}$. Fix $\theta\in\mathbb{R}$. For $c\in\mathbb{C}$, define its height in the direction $e^{\sqrt{-1}\theta}$ by
\begin{equation}
h_\theta(c):=\mathrm{Im}(e^{-i\theta}c).
\end{equation}
Suppose $h_\theta(c_i)\neq h_\theta(c_j)$ whenever $i\neq j$.
\begin{itemize}
	\item[(i)] For each $1\leq i\leq2n+1$, consider the ray
	\begin{equation}
	\begin{split}
	\gamma_i:[0,\infty)&\rightarrow\mathbb{C}, \\
	t&\mapsto c_i+te^{\sqrt{-1}\theta}.
	\end{split}
	\end{equation}
    By the assumption on heights, these rays are pairwise disjoint and are away from the critical values of $f$ except at the starting point.
    \item[(ii)] Choose $R\gg0$ so that all critical values of $f$ lie in the interior of the closed disc $D_R\subset\mathbb{C}$ of radius $R$. For each $1\leq i\leq2n+1$, let $T_i>0$ be the positive real number satisfying $\vert\gamma_i(T_i)\vert=R$. Let $\alpha_i(f)$ be the connected component of $f^{-1}\left(\gamma_i([0,T_i])\right)$ containing the critical point $\zeta_i$. Then $\alpha_i(f)\subset f^{-1}(D_R)$ is a properly embedded arc, and the arcs $\alpha_1(f),\cdots,\alpha_{2n+1}(f)$ are pairwise disjoint. Equip $f^{-1}(D_R)$ with the set of $2n+2$ boundary stops
    \begin{equation}
    \Lambda=f^{-1}(-Re^{\sqrt{-1}\theta}).
    \end{equation}
    \item[(iii)] For any subset $K\subset\{1,\cdots,2n+1\}$ with $|K|=n$, define $c_K:=\sum_{i\in K}c_i$ and
    \begin{equation}
    L_K(f):=\prod_{i\in K}\alpha_i(f)\subset\mathrm{Sym}^n\left(f^{-1}(D_R)\right).
    \end{equation}
    Since $f^{-1}(D_R)$ is diffeomorphic to a disc $D$, after equipping $L_K$ with a grading, it can be regarded as an object of the Fukaya category $\mathcal{W}_n$.
\end{itemize}
\end{definition}

\begin{remark}
To see why exactly two lifts of the ray $\gamma_i$ meet at $\zeta_i$, note that we have $f'(\zeta_i)=0$ and $f''(\zeta_i)\neq0$. By the holomorphic Morse lemma, there exists a local holomorphic coordinate $w$ centered at $\zeta_i$ such that $f(x)=c_i+w(x)^2$ near $\zeta_i$. Consequently, for sufficiently small $t>0$, the equation $f(x)=\gamma_i(t)=c_i+te^{\sqrt{-1}\theta}$ has precisely two solutions $x_i^\pm(t)=w^{-1}\left(\pm\sqrt{t}e^{\frac{\sqrt{-1}}{2}\theta}\right)$. Since $\gamma_i((0,T_i])$ contains no critical values of $f$, the path-lifting property extends these two local branches uniquely to maps $\tilde{\gamma}_i^\pm:(0,T_i]\rightarrow f^{-1}(D_R)$. After extending these maps continuously to $0$, we get
\begin{equation}
\alpha_i(f)=\tilde{\gamma}_i^+([0,T_i])\cup\tilde{\gamma}_i^-([0,T_i]).
\end{equation}
Moreover, in the local coordinate, the union is a segment of the straight line $e^{\frac{\sqrt{-1}}{2}\theta}\mathbb{R}$, thus the two lifted paths $\tilde{\gamma}_i^\pm$ join smoothly at $\zeta_i$, forming a single properly embedded arc.
\end{remark}

We establish some basic properties of the arcs $\alpha_1(f),\cdots,\alpha_{2n+1}(f)\subset f^{-1}(D_R)$.

\begin{lemma}\label{lemma:bp}
The following statements are true.
\begin{itemize}
\item[(i)] The graph whose vertices are the $2n+2$ free intervals of $\partial f^{-1}(D_R)$ and whose edges are the arcs $\alpha_1(f),\cdots,\alpha_{2n+1}(f)$ is a tree.
\item[(ii)] If $\alpha_i(f)$ and $\alpha_j(f)$ have endpoints in a common free interval $I_u$, then the endpoint of $\alpha_i(f)$ precedes that of $\alpha_j(f)$ in the counterclockwise order if and only if
\begin{equation}
h_\theta(c_i)<h_\theta(c_j).
\end{equation}
\end{itemize}
\end{lemma}
\begin{proof}
Let $\Gamma$ be the graph in (i). Each simple critical point determines a local monodromy transposition exchanging the two sheets $\tilde{\gamma}_i^\pm$ corresponding to the endpoints of $\alpha_i(f)$. Since the branched covering is connected, the subgroup generated by these transpositions acts transitively on the $2n+2$ sheets. It follows that $\Gamma$ is connected. Moreover, since $\Gamma$ has $2n+2$ vertices and $2n+1$ edges, it must be a tree.

To prove (ii), rotate the target plane of $f$ by $-\theta$ so that the rays $\gamma_i$ become horizontal rightward rays of heights $h_\theta(c_i)$. Their intersections with the right semicircle of $\partial D_R$ occur in counterclockwise order of increasing height. Since the restriction of $f$ to each free interval is orientation-preserving, the corresponding lifted endpoints occur in the same order.
\end{proof}

As a consequence, the function
\begin{equation}
F\left(\alpha_i(f)\right):=h_\theta(c_i)
\end{equation}
satisfies the hypotheses of Lemma \ref{lemma:height}. In particular, for any two distinct $n$-element sets $K,J\subset\{1,\cdots,2n+1\}$, we have
\begin{equation}
\mathit{CW}_\Lambda^\ast\left(L_K(f),L_J(f)\right)\neq0\Rightarrow h_\theta(c_K)<h_\theta(c_J),
\end{equation}
where $h_\theta(c_K)=\sum_{i\in K}h_\theta(c_i)$.

Let $\vec{e}_K$ be the critical point of $f^{(n)}$ corresponding to the $n$-element subset $K\subset\{1,\cdots,2n+1\}$, which has critical value $c_K=\sum_{i\in K}c_i$. Assume that two different critical values of $f^{(n)}$ have different heights, i.e. $h_\theta(c_K)\neq h_\theta(c_J)$ for $K\neq J$. For each $K$, consider the ray
\begin{equation}
\begin{split}
\gamma_K:[0,\infty)&\rightarrow\mathbb{C}, \\
t&\mapsto c_K+te^{\sqrt{-1}\theta}.
\end{split}
\end{equation}
Choose a sufficiently large real number $C$ such that $C>\max_K|c_K|$, and set
\begin{equation}
b=2Ce^{\sqrt{-1}\theta},\textrm{ }q_K=e^{\sqrt{-1}\theta}\left(C+\sqrt{-1}h_\theta(c_K)\right).
\end{equation}
Let $\lambda_K$ be the smooth path obtained by concatenating the line segment from $b$ to $q_K$ with the line segment from $q_K$ to $c_K$, and smoothing the corner at $q_K$ if necessary. For distinct critical values, these paths have pairwise disjoint interiors and a common regular basepoint $b$. Denote by $\Delta_K(f)\subset\mathrm{Sym}^n(\mathbb{C})$ the Lefschetz thimble associated with the critical point $\vec{e}_K$ and the vanishing path $\lambda_K$.

When several critical points of $f^{(n)}$ have the same critical value, say
\begin{equation}
c_{K_1}=\cdots=c_{K_r}=c
\end{equation}
for different $n$-element subsets $K_1,\cdots,K_r\subset\{1,\cdots,2n+1\}$, we shall associate the same vanishing path to all critical points having critical value $c$ (cf. \cite{ids}, Definition 3.2). More precisely, choose pairwise disjoint neighbourhoods $U_1,\cdots,U_r$ for the critical points $\vec{e}_{K_1},\cdots,\vec{e}_{K_r}$ so that $f^{(n)}$ is a Morse function in these neighborhoods. For a regular value $c'$ sufficiently close to $c$ along their common vanishing path, let
\begin{equation}
V_{K_i}^\mathrm{loc}\subset U_i\cap\left(f^{(n)}\right)^{-1}(c')
\end{equation}
be the corresponding local vanishing cycles. Since the neighborhoods $U_i$ are pairwise disjoint, the local vanishing cycles $V_{K_i}^\mathrm{loc}$ are also pairwise disjoint. Parallel transport along the common path from $c'$ to $b$ preserves disjointness. Consequently, the resulting vanishing cycles in the reference fiber $\left(f^{(n)}\right)^{-1}(b)$ are pairwise disjoint, so the corresponding Lefschetz thimbles are mutually orthogonal as objects in the Fukaya category. It follows that a sufficiently small perturbation separating these coincident critical values may change the ordering of the corresponding objects in the Fukaya category while keeping their individual isomorphism classes. Thus we may retain their original labels $K_1,\cdots,K_r$ throughout such a perturbation.

\subsection{Di Dedda's equivalence}

We first recall the Morsification considered by Di Dedda in \cite{ids}, Definitions 3.7 and 3.8.

Let $f\in\mathbb{R}[x]$ be a real perturbation of $x^{2n+2}$, having $2n+1$ distinct critical points
\begin{equation}
\zeta_1>\cdots>\zeta_{2n+1},
\end{equation}
such that $\zeta_i$ is a local minimum for odd $i$ and a local maximum for even $i$. The corresponding critical values are given by
\begin{equation}\label{eq:cv}
c_i=\begin{cases}
\frac{i-1}{2}\varepsilon & \textrm{if }i\textrm{ is odd}, \\
\frac{1}{2}+\left\lfloor\frac{2n+1-i}{2}\right\rfloor\varepsilon & \textrm{if }i\textrm{ is even},
\end{cases}
\end{equation}
where $\varepsilon>0$ is sufficiently small. We shall refer to such an $f$ as a \textit{real alternating perturbation} of $z^{2n+2}$.

Recall that $F_0(\vec{e})=\frac{1}{2n+2}\sum_{i=1}^nx_i^{2n+2}$. By \cite{ids}, Theorem 3.50, there is an equivalence
\begin{equation}\label{eq:FSW}
\Phi_D:D^\mathit{perf}\mathcal{F}(F_0)\xrightarrow{\simeq}\mathcal{W}_n
\end{equation}
between the Fukaya category associated to the Lefschetz fibration coming from the Morsification of $F_0:\mathrm{Sym}^n(\mathbb{C})\rightarrow\mathbb{C}$ and the partially wrapped Fukaya category of the stopped Liouville domain $\left(\mathrm{Sym}^n(D),\Lambda^{(n)}\right)$. The equivalence (\ref{eq:FSW}) is constructed by identifying two distinguished collections of generators: on the left-hand side we have Lefschetz thimbles associated to vanishing paths that are line segments joining the common regular value $-ni$ to the critical values of $f^{(n)}$, while on the right-hand side we have products of arcs in a stopped disc $(D,\Lambda)$.

The following lemma establishes the same correspondence in terms of the parallel vanishing paths introduced in Section \ref{section:parallel}. Note that we can regard $\Delta_K(f)$ as an object of $D^\mathit{perf}\mathcal{F}(F_0)$ thanks to Lemma \ref{lemma:Morsi}, as the leading weighted homogeneous part of $f^{(n)}$ is a non-zero scalar multiple of $F_0$.

\begin{lemma}\label{lemma:alt}
Let $f$ be the real alternating perturbation described above. Choose $\theta=-\frac{\pi}{2}$, so that the associated rays are directed vertically downwards. For each $1\leq i\leq2n+1$, let $\alpha_i(f)$ be the properly embedded arc in the disc associated with the ray
\begin{equation}
\gamma_i(t)=c_i-\sqrt{-1}t,\textrm{ }t\geq0
\end{equation}
as in Definition \ref{definition:ray}. For each subset $K\subset\{1,\cdots,2n+1\}$ with $|K|=n$, let $L_K(f)=\prod_{i\in K}\alpha_i(f)$ be the product Lagrangian and let $\Delta_K(f)$ be the Lefschetz thimble associated to the critical point $\vec{e}_K$ of $f^{(n)}$. Then after a cyclic relabeling of the free intervals, the equivalence (\ref{eq:FSW}) satisfies
\begin{equation}
\Phi_D\left(\Delta_K(f)\right)\simeq L_K(f)[\sigma_K],
\end{equation}
where $\sigma_K\in\mathbb{Z}$ depends on the choices of gradings.
\end{lemma}
\begin{proof}
The proof is divided into three steps.

\paragraph{Step 1. Comparison of the vanishing paths} By \cite{ids}, Definitions 3.8 and 3.28, the vanishing paths for the real alternating perturbation $f$ and its associated symmetric polynomial $f^{(n)}$ are given respectively by the line segments
\begin{equation}
[-\sqrt{-1},c_i]\textrm{ and }[-n\sqrt{-1},c_K],
\end{equation}
where $c_i=f(\zeta_i)$ and $c_K=\sum_{i\in K}c_i$. We claim that these vanishing paths can be continuously deformed into the collections of parallel vanishing paths introduced in Section \ref{section:parallel} for $\theta=-\frac{\pi}{2}$.

To see this, choose $C>0$ sufficiently large. We first move the respective basepoints along the negative imaginary axis to $b=-2C\sqrt{-1}$, keeping all vanishing paths straight during the deformation. For each critical value $c$, consider the family of piecewise linear paths
\begin{equation}\label{eq:pl}
\left[b,q_s(c)\right]\cup\left[q_s(c),c\right],\textrm{ }s\in[0,1],
\end{equation}
where $q_s(c)=\frac{s+1}{2}c-C\sqrt{-1}$. Note that when $s=0$, $q_0(c)$ is the midpoint of the segment joining $b$ to $c$, and when $s=1$, $q_1(c)=c-C\sqrt{-1}$, so it's a homotopy from the line segment joining $b$ to $c$ to the piecewise linear path associated with the downward ray emanating from $c$. Denote by $\lambda_{c,s}$ a smoothing of (\ref{eq:pl}) at the corner. We can choose the deformation $\lambda_{c,s}$ so that the paths associated with distinct critical values have disjoint interiors. Moreover, coincident critical values determine coincident vanishing paths throughout the deformation. Consequently, no Hurwitz move can occur during this deformation, and the corresponding Lefschetz thimbles retain their labels, up to grading shifts.

\paragraph{Step 2. Identification of the associated arcs} Choose a real number $t$ such that
\begin{equation}
\max_{\substack{1\leq i\leq 2n+1\\i\textrm{ is odd}}}c_i<t<\min_{\substack{1\leq i\leq 2n+1\\i\textrm{ is even}}}c_i,
\end{equation}
whose existence follows from (\ref{eq:cv}). Since $t$ is strictly larger than every local minimum and strictly smaller than every local maximum of $f$, $f(z)=t$ has precisely $2n+2$ distinct real solutions, which we denote by $r_1>\cdots>r_{2n+2}$, which satisfy
\begin{equation}
r_1>\zeta_1>\cdots>r_{2n+1}>\zeta_{2n+1}>r_{2n+2}.
\end{equation}
Since all critical values of $f$ are real, the restriction of $f$ to the lower half-plane is an unramified cover of degree $2n+2$. Label these sheets by $1,\cdots,2n+2$ according to the branches in the inverse image of $f$ determined by $r_1,\cdots,r_{2n+2}$. Denote the corresponding free intervals by $I_1,\cdots,I_{2n+2}\subset f^{-1}(D_R)$, which are in the preimage of $\partial D_R\setminus\{\sqrt{-1}R\}$. We claim that $\alpha_i(f)=(\!(i,i+1)\!)$ for every $1\leq i\leq 2n+1$.

To see this, consider the two real branches in the inverse image of $f$ passing through $r_i$ and $r_{i+1}$. As the real variable approaches $c_i$ from $t$, these two branches converge to the critical point $\zeta_i$, and the two branches in the inverse image of $f$ over the lower half-plane that converge to $\zeta_i$ are precisely those labeled by $i$ and $i+1$. By Definition \ref{definition:ray}, the corresponding lifts of the downward ray $c_i-\sqrt{-1}\mathbb{R}_{\geq0}$ form the arc $\alpha_i(f)$.

\paragraph{Step 3. Comparison with the convention of \cite{ids}} It remains to determine the cyclic order of the free intervals $I_1,\cdots,I_{2n+2}$. Consider the downward ray $\gamma(s)=t-\sqrt{-1}s$, where $s\geq0$, and denote its lift starting at $r_k$ by $x_k(s)$. Thus $f(x_k(s))=t-\sqrt{-1}s$, $x_k(0)=r_k$. Differentiating at $s=0$, we get $f'(r_k)x'_k(0)=-\sqrt{-1}$, so $x'_k(0)=-\frac{\sqrt{-1}}{f'(r_k)}$. Since the leading coefficient of $f$ is positive and the real roots of $f(x)=t$ are ordered decreasingly, the sign of $f'(r_k)$ is $(-1)^{k-1}$. It follows that
\begin{equation}
\begin{cases}
\mathrm{Im}\left(x_k(s)\right)<0 & \textrm{if }k\textrm{ is odd}, \\
\mathrm{Im}\left(x_k(s)\right)>0 & \textrm{if }k\textrm{ is even},
\end{cases}
\end{equation}
for sufficiently small $s>0$. Note that these inequalities actually hold for every $s>0$, because otherwise some $x_k(s)$ would be real, contradicting $f(x_k(s))=t-\sqrt{-1}s\notin\mathbb{R}$. The lifted paths $x_1(s),\cdots,x_{2n+2}(s)$ are pairwise disjoint, so their endpoints on upper and lower half-circles of $\partial f^{-1}(D_R)$ preserve the respective orders of their starting points on the real axis. It follows that the clockwise cyclic order of the free boundary intervals is
\begin{equation}
I_{2n+2},I_{2n},\cdots,I_2,I_1,I_3,\cdots,I_{2n+1}.
\end{equation}
Following the convention of \cite{ids}, number these intervals clockwise from $0$ to $2n+1$, such that $I_{2n+2}$ is assigned the label $0$. Let $0\leq\ell(I_k)\leq2n+1$ be the resulting label of the free interval $I_k$, then
\begin{equation}
\begin{cases}
\ell(I_{2i})=n+1-i & 1\leq i\leq n+1, \\
\ell(I_{2i+1})=n+1+i & 0\leq i\leq n.
\end{cases}
\end{equation}
Combining these with $\alpha_i(f)=(\!(i,i+1)\!)$ proved in Step 2, we obtain
\begin{equation}
\begin{cases}
\alpha_{2n+1-2i}(f)=(\!(i,2n+1-i)\!) & 0\leq i\leq n, \\
\alpha_{2n+2-2i}(f)=(\!(i,2n+2-i)\!) & 1\leq i\leq n.
\end{cases}
\end{equation}
These are precisely the arcs appearing in \cite{ids}, Definition 3.47. Therefore, after identifying the boundary labels, for every $n$-element subset $K\subset\{1,\cdots,2n+1\}$, the product $L_K(f)=\prod_{i\in K}\alpha_i(f)$ agrees, up to grading, with the product Lagrangian indexed by $K$ constructed in \cite{ids}, Definition 3.47.

We can now apply \cite{ids}, Theorem 3.50, which shows that the equivalence $\Phi_D$ explicitly identifies the Lefschetz thimble $\Delta_K(f)$ of $f^{(n)}$ with the product Lagrangian $L_K(f)$ in $\mathrm{Sym}^n\left(f^{-1}(D_R)\right)$.
\end{proof}

\subsection{Equivalence at a general phase}

In this subsection, we prove a general version of Lemma \ref{lemma:alt}. The main difference is that $f$ is no longer required to be a real alternating perturbation of $x^{2n+2}$, and the vanishing paths are not necessarily directed vertically downwards. 

\begin{proposition}\label{proposition:general}
Let $f\in\mathbb{C}[x]$ be a polynomial of degree $2n+2$ with $2n+1$ distinct critical points $\zeta_1,\cdots,\zeta_{2n+1}$. Let $c_i=f(\zeta_i)$ and $c_K=\sum_{i\in K}c_i$ for every $n$-element subset $K\subset\{1,\cdots,2n+1\}$. Suppose $\theta\in\mathbb{R}$ satisfies the following:
\begin{itemize}
	\item[(i)] For any $i\neq j$, $h_\theta(c_i)\neq h_\theta(c_j)$.
	\item[(ii)] For any two $n$-element subsets $K,J\subset\{1,\cdots,2n+1\}$, $c_K\neq c_J\Rightarrow h_\theta(c_K)\neq h_\theta(c_J)$.
\end{itemize}
For each $K$, let $\Delta_K(f)$ be the Lefschetz thimble associated with the critical point $\vec{e}_K$ of $f^{(n)}$, and let $L_K(f)=\prod_{i\in K}\alpha_i(f)$ be the corresponding product Lagrangian in Definition \ref{definition:ray}. Then there exists an equivalence of triangulated categories
\begin{equation}
\Phi_{f,\theta}:D^\mathit{perf}\mathcal{F}(F_0)\xrightarrow{\simeq}\mathcal{W}_n
\end{equation}
such that for every $n$-element subset $K$,
\begin{equation}
\Phi_{f,\theta}\left(\Delta_K(f)\right)\simeq L_K(f)[\sigma_K]
\end{equation}
for some $\sigma_K\in\mathbb{Z}$.
\end{proposition}
\begin{proof}
Let $f_\mathrm{alt}$ denote the real alternating perturbation considered in Lemma \ref{lemma:alt}, where we have an equivalence $\Phi_D:D^\mathit{perf}\mathcal{F}(F_0)\simeq\mathcal{W}_n$ such that $\Phi_D\left(\Delta_K(f_\mathrm{alt})\right)\simeq L_K(f_\mathrm{alt})[\sigma_K]$ for every $K\subset\{1,\cdots,2n+1\}$ with $|K|=n$. We shall deform $f_\mathrm{alt}$ into $f$ and show that this correspondence is preserved throughout the deformation. The proof is divided into six steps.

\paragraph{Step 1. Construction of a generic deformation} After rotating the target complex planes of $f_\mathrm{alt}$ and $f$, we may assume that the chosen rays in both systems are directed horizontally to the right. Thus the height of a critical value $c$ is simply $h_0(c)=\mathrm{Im}(c)$. Consider the space
\begin{equation}
\mathcal{G}_{2n+2}:=\left\{\left.g(x)=\sum_{i=0}^{2n+2}u_ix^i\right\vert u_{2n+2}\neq0,g'\textrm{ has }2n+1\textrm{ distinct critical roots}\right\}
\end{equation}
Since $\mathcal{G}_{2n+2}$ is a nonempty Zariski open subset of $\mathbb{C}^{2n+3}$, it is path-connected. It follows that there exists a smooth path
\begin{equation}
[0,1]\rightarrow\mathcal{G}_{2n+2},\textrm{ }t\mapsto f_t
\end{equation}
satisfying $f_0=f_\mathrm{alt}$ and $f_1=f$. Since every $f_t$ has $2n+1$ distinct critical points, we may label them continuously along the path by $\zeta_1(t),\cdots,\zeta_{2n+1}(t)$. For $1\leq i\leq2n+1$, set
\begin{equation}
c_i(t)=f_t\left(\zeta_i(t)\right),\textrm{ }h_0\left(c_i(t)\right)=\mathrm{Im}\left(c_i(t)\right).
\end{equation}
For every subset $K\subset\{1,\cdots,2n+1\}$, write $c_K(t)=\sum_{i\in K}c_i(t)$, $h_\theta(c_K(t))=\sum_{i\in K}h_\theta(c_i(t))$. By Lemma \ref{lemma:critical}, when $|K|=n$, the $c_K(t)$'s are precisely the critical values of $f_t^{(n)}(\vec{e}):=\sum_{i=1}^nf_t(x_i)$.

Fix $g_0(x)\in\mathcal{G}_{2n+2}$. By the holomorphic implicit function theorem, there exists an open neighborhood $U$ of $g_0$ in $\mathcal{G}_{2n+2}$ on which the critical points $\zeta_j$ of $g(x)=\sum_{i=0}^{2n+2}u_ix^i$ can be expressed as holomorphic functions of the coefficients $\vec{u}=(u_0,\cdots,u_{2n+2})$. Since $g'(\zeta_j)=0$, the chain rule gives $\frac{\partial c_j}{\partial u_i}=\zeta_j^i$. It follows that the Jacobian matrix $\left(\frac{\partial c_j}{\partial u_i}\right)_{\substack{1\leq j\leq 2n+1\\0\leq i\leq2n}}$ is a Vandermonde matrix with nonzero determinant. Thus we have proved that the holomorphic map
\begin{equation}\label{eq:cm}
\begin{split}
U&\rightarrow\mathbb{C}^{2n+1} \\
g&\mapsto\left(c_1(\vec{u}),\cdots,c_{2n+1}(\vec{u})\right)
\end{split}
\end{equation}
is a submersion.

\paragraph{Step 2. Order change of critical values} For a generic perturbation of the path $t\mapsto f_t$, we may arrange that the following conditions are satisfied.
\begin{itemize}
	\item[(i)] For every $t\in(0,1)$, the critical values $c_i(t)$ are pairwise distinct, and the critical values $c_K(t)$ corresponding to different subsets of cardinality $n$ are pairwise distinct.
	\item[(ii)] The heights of two critical values $c_K(t)$ for different $K$ become equal only at finitely many parameters $0<t_1<\cdots<t_N<1$.
	\item[(iii)] At each $t_\ell$, where $1\leq\ell\leq N$, we have the following.
	\begin{itemize}
		\item When $K\neq J$ and $h_0(c_K(t_\ell))=h_0(c_J(t_\ell))$, $\left.\frac{d}{dt}\right\vert_{t=t_\ell}\left(h_0(c_K(t))-h_0(c_J(t))\right)\neq0$.
		\item When two pairs of distinct $n$-element subsets $(K,J)$ and $(K',J')$ satisfy $h_0(c_K(t_\ell))=h_0(c_J(t_\ell))$, $h_0(c_{K'}(t_\ell))=h_0(c_{J'}(t_\ell))$, we have $H_{K,J}=H_{K',J'}$, where
		\begin{equation}
		H_{K,J}:=\left\{(x_1,\cdots,x_{2n+1})\in\mathbb{R}^{2n+1}\left\vert\sum_{i\in K}x_i=\sum_{j\in J}x_j\right.\right\}
		\end{equation}
	    is a hyperplane in $\mathbb{R}^{2n+1}$.
	\end{itemize}
\end{itemize}
To justify these genericity assumptions, observe that the coincidence of two critical values defines a complex hyperplane in $\mathbb{C}^{2n+1}$, whereas the coincidence of their heights defines a real hyperplane. Moreover, the intersection of any two distinct real hyperplanes arising in this way has real codimension $2$. Since the map (\ref{eq:cm}) is a submersion by Step 1, the inverse images of these loci have the same respective codimensions in $\mathcal{P}_{2n+2}$. Hence, we may perturb the deformation so that it avoids all the loci of real codimension $2$ and intersects each of the real hyperplanes transversely. After separating any coincident critical values at the endpoints as described below, compactness of the parameter interval implies that only finitely many such intersections occur.

If some critical values of $f_t^{(n)}$ coincide at the endpoints of the deformation, we first separate them by an arbitrarily small perturbation. The discussion at the end of Section \ref{section:parallel} ensures that the corresponding Lefschetz thimbles retain their labels under this operation. 

We now describe more precisely what happens at a parameter $t=t_\ell$ where two heights coincide. Suppose $K,J$ are different $n$-element subsets satisfying $h_0(c_K(t_\ell))=h_0(c_J(t_\ell))$. Canceling the common terms gives
\begin{equation}\label{eq:hnc}
\sum_{i\in K\setminus J}h_0(c_i(t_\ell))=\sum_{j\in J\setminus K}h_0(c_j(t_\ell)),
\end{equation}
which defines a hyperplane $H_{K\setminus J,J\setminus K}\subset\mathbb{R}^{2n+1}$. Note that two such hyperplanes coincide precisely when $K\setminus J$ and $J\setminus K$ agree up to a reversal of the relative order of the corresponding critical values with respect to their heights. Consequently, all pairs of $n$-element subsets of $\{1,\cdots,2n+1\}$ whose heights exchange order at $t_\ell$ are of the form
\begin{equation}\label{eq:pair}
I\sqcup T,\textrm{ }I'\sqcup T,
\end{equation}
where
\begin{equation}
T\subset\{1,\cdots,2n+1\}\setminus(I\cup I')\textrm{ and }|T|=n-|I|.
\end{equation}
Moreover, at $t=t_\ell$, the common heights of the pairs of critical values corresponding to different choices of $T$ are pairwise distinct. Otherwise, for different $T,T'$ we would have $h_0(c_T(t_\ell))=h_0(c_{T'}(t_\ell))$, which defines another hyperplane containing the same point, contradicting the genericity assumption. Consequently, for $t$ sufficiently close to $t_\ell$ and $t\neq t_\ell$, the two critical values in each pair (\ref{eq:pair}) are adjacent in the ordering by increasing height. Since the corresponding pairs of vanishing paths $(\lambda_{I\sqcup T},\lambda_{I'\sqcup T})$ are mutually disjoint, the associated Hurwitz moves when crossing the value $t_\ell$ commute and may be treated separately.

\paragraph{Step 3. Crossing a $t_\ell$} For every $t$ at which no heights coincide, write
\begin{equation}
\alpha_i(t)=\alpha_i(f_t),\textrm{ }L_K(t)=\prod_{i\in K}\alpha_i(t),\textrm{ }\Delta_K(t)=\Delta_K(f_t).
\end{equation}
Suppose $t$ varies in an interval containing no $t_\ell$'s introduced in Step 2. It follows that the vanishing paths vary continuously without changing their relative order. Furthermore, the leading weighted homogeneous part of $f_t^{(n)}$ is a nonzero scalar multiple of $F_0$. After rescaling the target accordingly, Lemma \ref{lemma:Morsi} applies, which allows us to identify the Lefschetz thimbles $\Delta_K(t)$ before and after the deformation for sufficiently small $t$. On the other hand, the arcs $\alpha_i(t)$ vary by isotopy under the induced identification of the stopped discs. Consequently, the product Lagrangians $L_K(t)$ are also identified up to grading shifts. To prove the proposition, it therefore suffices to prove that the correspondence between $\Delta_K(t)$ and $L_K(t)$ is preserved when $t$ passes through a $t_\ell$ where the heights of two critical values become equal.

Fix such a parameter $t_\ell$ and choose $\delta>0$ sufficiently small so that $t_\ell$ is the only such parameter in the closed interval $[t_\ell-\delta,t_\ell+\delta]$. For simplicity, write
\begin{equation}
\Delta_K^\pm=\Delta_K(t_\ell\pm\delta),\textrm{ }L_K^\pm=L_K(t_\ell\pm\delta),\textrm{ }\alpha_i^\pm=\alpha_i(t_\ell\pm\delta).
\end{equation}
Assume inductively that there exists an equivalence $\Phi^-:D^\mathit{perf}\mathcal{F}(F_0)\xrightarrow{\simeq}\mathcal{W}_n$ satisfying $\Phi^-(\Delta_K^-)\simeq L_K^-[\sigma_K]$ for some $\sigma_K\in\mathbb{Z}$ for every $n$-element subset $K$.

We discuss two different cases.

\paragraph{Step 4. When no individual critical values have equal heights} Assume $h_0(c_i(t_\ell))\neq h_0(c_j(t_\ell))$ for every $i\neq j$. Equivalently, the subsets $K\setminus J$ and $J\setminus K$ in (\ref{eq:hnc}) satisfy $|K\setminus J|=|J\setminus K|\geq2$. Without loss of generality, we may assume
\begin{equation}\label{eq:hKJ}
h_0(c_K(t_\ell-\delta))<h_0(c_J(t_\ell-\delta)).
\end{equation}
We claim that $\mathit{CW}_\Lambda^\ast(L_K^-,L_J^-)=0$. Suppose otherwise, then by Lemma \ref{lemma:height}, there exists a bijection $\varsigma:K\rightarrow J$ such that
\begin{equation}
h_0(c_i(t_\ell-\delta))\leq h_0\left(c_{\varsigma(i)}(t_\ell-\delta)\right)
\end{equation}
for every $i\in K$. Since the relative ordering of the individual heights remains constant on this interval, these inequalities remain valid as $t\rightarrow t_\ell^-$. It follows that $h_0\left(c_{\varsigma(i)}(t_\ell)\right)\geq h_0(c_i(t_\ell))$ for any $i\in K$. However, we also have
\begin{equation}
\sum_{i\in K}\left(h_0\left(c_{\varsigma(i)}(t_\ell)\right)-h_0(c_i(t_\ell))\right)=h_0(c_J(t_\ell))-h_0(c_K(t_\ell))=0.
\end{equation}
Since every summand is non-negative, we must have $h_0(c_i(t_\ell))=h_0\left(c_{\varsigma(i)}(t_\ell)\right)$ for every $i\in K$. By the distinctness of the individual heights at $t_\ell$, we get $K=J$ and $\varsigma=\mathrm{id}$, a contradiction. By Lemma \ref{lemma:height}, (ii) and (\ref{eq:hKJ}), we also have $\mathit{CW}^\ast_\Lambda(L_J^-,L_K^-)=0$. Thus $L_K^-$ and $L_J^-$ are mutually orthogonal as objects in the Fukaya category $\mathcal{W}_n$.

By the induction hypothesis, the same holds for $\Delta_K^-$ and $\Delta_J^-$. By \cite{psf}, Proposition 18.23, the Hurwitz moves of the vanishing paths arising when crossing $t_\ell$ correspond to mutations of exceptional collections, but a mutation of two mutually orthogonal exceptional objects merely interchanges their positions, up to shifts. Since no heights of the individual critical values $c_i(t)$ change order for $t\in[t_\ell-\delta,t_\ell+\delta]$, none of the arcs $\alpha_i^-$ undergoes an arc slide in the sense of Definition \ref{definition:slide}. Hence there are quasi-isomorphisms
\begin{equation}
L_K^+\simeq L_K^-,\textrm{ }L_J^+\simeq L_J^-
\end{equation}
in the Fukaya category $\mathcal{W}_n$ up to grading shifts. The correspondence between $\Delta_K(t)$ and $L_K(t)$ is therefore preserved in this case.

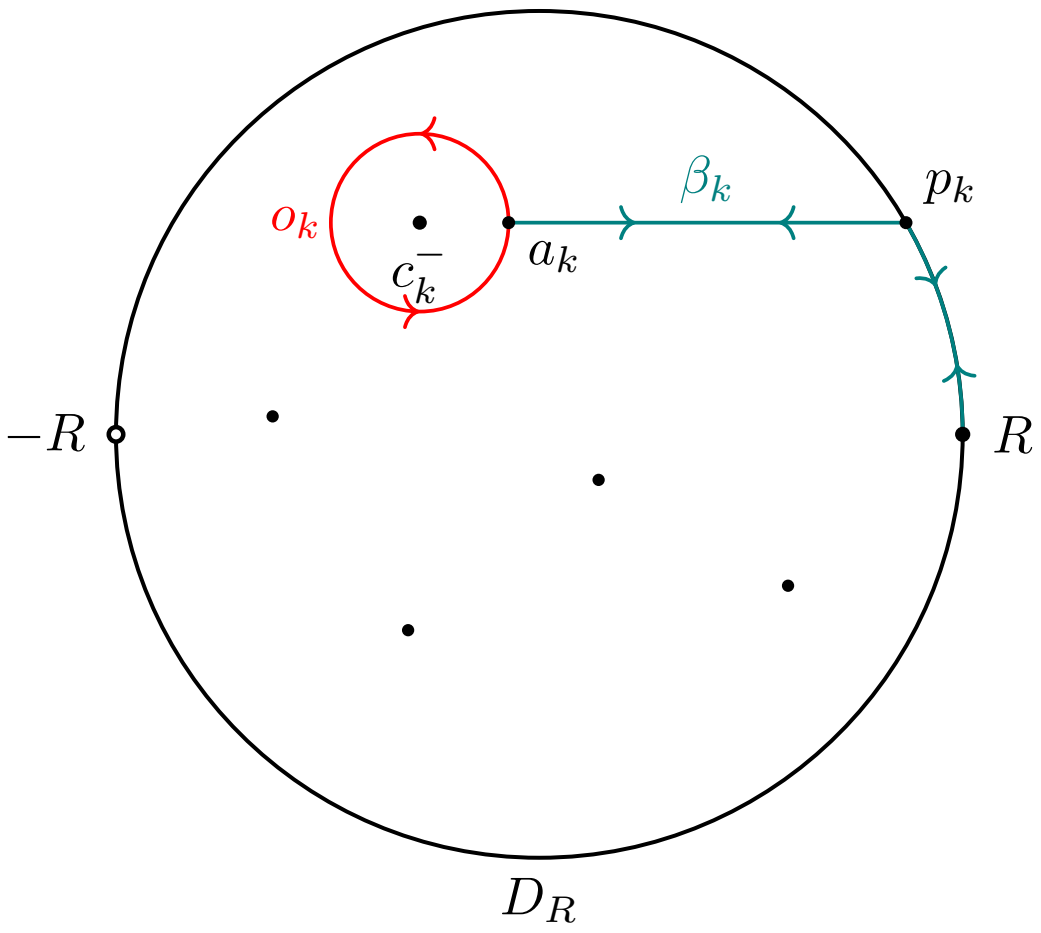
\begin{figure}[htbp]
	\centering
	\begin{tikzpicture}[line cap=round,line join=round,there and back/.style={draw=teal,line width=0.7pt,decoration={markings,mark=at position .32 with {\arrow{>}},
	mark=at position .68 with {\arrowreversed{>}}},postaction={decorate}},
	positive circle/.style={draw=red,line width=0.7pt,decoration={markings,mark=at position .25 with \arrow{>},mark=at position .75 with \arrow{>}},postaction={decorate}},scale=0.7]
	% Coordinates, with R=4 and Im(v_k^-)=2.
	\coordinate (B) at (4,0);
	\coordinate (P) at (30:4);
	\coordinate (V) at (-1.13,2);
	\coordinate (A) at (-.29,2);
	% The target disc.
	\filldraw[fill=white,draw=black,line width=.75pt] (0,0) circle (4);
	\node at (0,-4.4) {$D_R$};
		
	% Other critical values.
	\foreach \x/\y in {-2.52/.17,-1.24/-1.85,.56/-.43,2.35/-1.43}{\fill[black] (\x,\y) circle (1.65pt);}
		
	% Boundary arc from R to p_k and back.
	\draw[there and back] (B) arc[start angle=0,end angle=30,radius=4];
		
	% Horizontal segment from p_k to a_k and back.
	\draw[there and back]
	(P) -- (A)
	node[midway,above=0pt,text=teal] {$\beta_k$};
		
	% Counterclockwise circle around the critical value.
	\draw[positive circle] (A) arc[start angle=0,end angle=360,radius=.84];
		
	\node[text=red] at (-2.3,2) {$o_k$};
		
	% The critical value v_k^-.
	\fill[black] (V) circle (1.9pt) node[below=0pt,text=black] {$c_k^-$};
		
	% The regular basepoint R.
	\fill[black] (B) circle (2.05pt) node[right=2pt] {$R$};
		
	% The intersection point p_k.
	\fill[black] (P) circle (1.75pt) node[above right=0pt] {$p_k$};
		
	% The basepoint a_k of the small circle.
	\fill[black] (A) circle (1.75pt) node[below right=0pt] {$a_k$};
		
	% The distinguished boundary point -R.
	\draw[black,fill=white,line width=.85pt] (-4,0) circle (1.95pt) node[left=2pt] {$-R$};
	\end{tikzpicture}
	\caption{The loop $\ell_k=\beta_k\ast o_k\ast\beta_k^{-1}$ based at $R$. The path $\beta_k$ follows the boundary of $D_R$ from $R$ to $p_k$ and then the horizontal line segment from $p_k$ to $a_k$. The circle $o_k$ is traversed once counterclockwise around the critical value $c_k^-$.}
	\label{fig:monodromy-loop}
\end{figure}

\paragraph{Step 5. When two individual critical values have equal heights} Suppose now that there exist different indices $i,j$ such that $h_0(c_i(t_\ell))=h_0(c_j(t_\ell))$. By the genericity assumptions in Step 2, this is the only equality among individual heights at $t_\ell$. Without loss of generality, assume that
\begin{equation}
h_0(c_i(t_\ell-\delta))<h_0(c_j(t_\ell-\delta))
\end{equation}
for sufficiently small $\delta>0$. By Step 2, every pair of $n$-element subsets of $\{1,\cdots,2n+1\}$ whose heights exchange order at $t_\ell$ has the form
\begin{equation}
K=T\sqcup\{i\},\textrm{ }J=T\sqcup\{j\},
\end{equation}
where $T\subset\{1,\cdots,2n+1\}\setminus\{i,j\}$ satisfies $|T|=n-1$. We first determine the Floer complexes between the associated product Lagrangians in $\mathrm{Sym}^n\left(f_{t_\ell-\delta}^{-1}(D_R)\right)$. By the argument of Step 4, any bijection $\varsigma:K\rightarrow J$ corresponding to a Floer generator must satisfy
\begin{equation}
h_0\left(c_{\varsigma(i)}(t_\ell)\right)=h_0\left(c_i(t_\ell)\right)
\end{equation}
for every $i\in K$. By genericity, we necessarily have
\begin{equation}\label{eq:biji}
\varsigma(k)=\begin{cases}
k & k\in T, \\
j & k=i.
\end{cases}
\end{equation}
We consider two subcases.
\begin{itemize}
	\item[(i)] ($\alpha_i^-$ and $\alpha_j^-$ have no common endpoint interval) By Lemma \ref{lemma:height}, (i), the bijection (\ref{eq:biji}) does not provide a Floer generator, so we have
	\begin{equation}
	\mathit{CW}_\Lambda^\ast(L_K^-,L_J^-)\simeq\mathit{CW}_\Lambda^\ast(L_J^-,L_K^-)\simeq0.
	\end{equation}
    For each $1\leq k\leq2n+1$, let $\tau_k\in S_{2n+2}$ denote the monodromy of $f_{t_\ell-\delta}:\mathbb{C}\rightarrow\mathbb{C}$ around $c_k^-:=c_k(t_\ell-\delta)$ along the loop $\ell_k$ as in Figure \ref{fig:monodromy-loop}. Since $\zeta_k(t_\ell-\delta)$ is a simple critical point, this monodromy is a transposition exchanging precisely the two sheets corresponding to the endpoints of $\alpha_k^-$. Since the monodromy transpositions associated with $\alpha_i^-$ and $\alpha_j^-$ have disjoint supports, they commute with each other. It follows that the Hurwitz move does not change the isotopy classes of the individual arcs. The argument of Step 4 now shows that the correspondence between $\Delta_K(t)$ and $L_K(t)$ is preserved when the parameter $t$ passes through the value $t_\ell$.
    \item[(ii)] ($\alpha_i^-$ and $\alpha_j^-$ have a common endpoint interval) By Lemma \ref{lemma:bp}, (i), the graph formed by the free intervals and arcs in the disc $f_{t_\ell-\delta}^{-1}(D_R)$ is a tree, so the two arcs have exactly one free interval $I_b\subset\partial f_{t_\ell-\delta}^{-1}(D_R)$ as their common endpoint. Moreover, their endpoints are adjacent in this interval. Indeed, if the endpoint of another arc $\alpha_k^-$ occurred between them, we would have
    \begin{equation}
    h_0\left(c_i(t_\ell-\delta)\right)<h_0\left(c_k(t_\ell-\delta)\right)<h_0\left(c_j(t_\ell-\delta)\right)
    \end{equation}
    for sufficiently small $\delta>0$. Passing to the limit $\delta\rightarrow0$ would give $h_0\left(c_i(t_\ell)\right)<h_0\left(c_k(t_\ell)\right)<h_0\left(c_j(t_\ell)\right)$, contradicting the genericity assumption in Step 2. By Lemma \ref{lemma:height}, the bijection (\ref{eq:biji}) implies that
    \begin{equation}
    \mathit{CW}^\ast_\Lambda(L_K^-,L_J^-)\simeq\Bbbk[-\sigma]
    \end{equation}
    for some $\sigma\in\mathbb{Z}$, whereas
    \begin{equation}
    \mathit{CW}^\ast_\Lambda(L_J^-,L_K^-)\simeq0.
    \end{equation}
    Let $q:L_K^-\rightarrow L_J^-[-\sigma]$ be a non-zero morphism, unique up to multiplication by a nonzero scalar. We now compare the geometric change of arcs with the categorical mutation.
    
    Suppose at $t_\ell$ we have $h_0(c_i(t_\ell))=h_0(c_j(t_\ell))$ and $\mathrm{Re}(c_i(t_\ell))<\mathrm{Re}(c_j(t_\ell))$. Since the rays are directed horizontally to the right, the critical value $c_j(t_\ell)$ lies in the interior of the ray $\gamma_i(t_\ell)$ emanating from $c_i(t_\ell)$. By transversality, the difference $h_0(c_i(t))-h_0(c_j(t))$ changes sign as $t$ passes through $t_\ell$, so the ray $\gamma_i(t)$ emanating from $c_i(t)$ moves from one side of $c_j(t)$ to the other, whereas the ray $\gamma_j(t)$ never encounters $c_i(t)$ in a neighborhood of $t_\ell$. Write 
    \begin{equation}
    \alpha_i^-=(\!(a,b)\!),\textrm{ }\alpha_j^-=(\!(b,c)\!).
    \end{equation}
    The corresponding local monodromy transpositions around $c_i^-$ and $c_j^-$ about the loops $\ell_i$ and $\ell_j$ are $\tau_i=(ab)$, $\tau_j=(bc)$. Under the Hurwitz move exchanging the vanishing paths $\gamma_i(t)$ and $\gamma_j(t)$, $\tau_i$ is replaced with
    \begin{equation}
    \tau_j\circ\tau_i\circ\tau_j^{-1}=(ac),
    \end{equation}
    while $\tau_j$ remains unchanged. It follows that
    \begin{equation}
    \alpha_i^+=(\!(a,c)\!),\textrm{ }\alpha_j^+=\alpha_j^-.
    \end{equation}
    Thus $\alpha_i^+$ is obtained by sliding $\alpha_i^-$ along $\alpha_j^-$, in the sense of Definition \ref{definition:slide}. Let $L_T^-:=\prod_{k\in T}\alpha_k^-$, then
    \begin{equation}
    L_K^-=L_T^-\times\alpha_i^-,\textrm{ }L_J^-=L_T^-\times\alpha_j^-,
    \end{equation}
    and 
    \begin{equation}
    L_K^+=L_T^-\times\alpha_i^+.
    \end{equation}
    Note that the other arcs $\alpha_k^+$, where $k\neq i$, are disjoint from $\alpha_i^+$. To see that $\alpha_i^+$ is not isotopic to any of the arcs $\alpha_k^+$, $k\neq i$, suppose the converse is true. Since an isotopy of properly embedded arcs avoiding the stops preserves the free intervals containing their endpoints, $\alpha_k^+$ must also join $I_a$ to $I_c$. The graph associated with the original collection of arcs $\alpha_i^-,\alpha_j^-,\alpha_k^-$ and the free intervals where their endpoints lie would then contain the three edges $(\!(a,b)\!),(\!(b,c)\!),(\!(a,c)\!)$, forming a cycle of length $3$, contradicting the fact that the graph is a tree. By Lemma \ref{lemma:slide}, (i), we have
    \begin{equation}
    L_K^+\simeq\mathrm{Cone}(q)[\sigma]
    \end{equation}
    for some $\sigma\in\mathbb{Z}$. On the Fukaya--Seidel category side, observe that $c_K(t)-c_J(t)=c_i(t)-c_j(t)$. In particular, the relative positions of $c_K(t)$ and $c_J(t)$ are exactly the same as those of $c_i(t)$ and $c_j(t)$. Therefore, the Hurwitz move changes the Lefschetz thimble $\Delta_K^-$ by mutation through $\Delta_J^-$, leaving $\Delta_J^-$ unchanged. By the induction hypothesis, this mutation corresponds, up to shift, to the cone of $q$. This establishes the required correspondence $\Phi^+\left(\Delta_I^+\right)\simeq L_I^+[\sigma_I]$ for $I=J,K$ and the equivalence $\Phi^+:D^\mathit{perf}\mathcal{F}(F_0)\xrightarrow{\simeq}\mathcal{W}_n$, where $\sigma_I\in\mathbb{Z}$.
    
    The case $\mathrm{Re}(c_i(t_\ell))>\mathrm{Re}(c_j(t_\ell))$ is parallel, and we omit the details.
    
    Suppose $K'=T'\cup\{i,j\}$ with $|T'|=n-2$ is an $n$-element subset of $\{1,\cdots,2n+1\}$. By Lemma \ref{lemma:slide}, (ii), sliding one factor of a product along another factor already contained in that product preserves its isomorphism class up to shift. Hence
    \begin{equation}
    L_{K'}^+=L_{T'}^-\times\alpha_i^+\times\alpha_j^+\simeq L_{T'}^-\times\alpha_i^-\times\alpha_j^-= L_{K'}^-
    \end{equation}
    up to grading shifts.
    
    Finally, products containing neither $\alpha_i^-$ nor $\alpha_j^-$ are unchanged. This completes the verification of the correspondence between $\Delta_K(t)$ and $L_K(t)$ for every $n$-element subset $K\subset\{1,\cdots,2n+1\}$ at the crossing parameter $t=t_\ell$.
\end{itemize}

\paragraph{Step 6. Conclusion} By Step 2, there are only finitely many crossing parameters $t_1,\cdots,t_N\in(0,1)$. Between two adjacent crossing parameters, the correspondence is preserved by Step 3. At each crossing parameter $t_\ell$, Steps 4 and 5 show that the mutations of the Lefschetz thimbles agree with the corresponding changes of the product Lagrangians. Starting with the equivalence of Lemma \ref{lemma:alt} and proceeding inductively through all crossing parameters, we obtain an equivalence $\Phi_{f,0}:D^\mathit{perf}\mathcal{F}(F_0)\xrightarrow{\simeq}\mathcal{W}_n$ such that $\Phi_{f,0}\left(\Delta_K(f)\right)\simeq L_K(f)[\sigma_K]$ for every $n$-element subset $K\subset\{1,\cdots,2n+1\}$, where $\sigma_K\in\mathbb{Z}$. 

If some critical values of $f^{(n)}_t$ coincide at $t=0$ or $1$, by Lemma \ref{lemma:critical}, the corresponding critical points remain distinct and non-degenerate throughout the deformation. We may therefore follow each labeled critical point $\vec{e}_K(t)$ and its associated local Lefschetz thimble $\Delta_K(t)$ in a neighborhood of the endpoint. When several critical values coincide, we assign to them the same vanishing path, in accordance with \cite{ids}, Definition 3.2. The corresponding Lefschetz thimbles remain pairwise disjoint and retain their individual labels. Finally, undoing the initial rotations of the target planes gives the assertion for the original phase $\theta$.
\end{proof}

\subsection{The polygon of critical values}\label{section:polygon}

We now specialize Proposition \ref{proposition:general} to the case
\begin{equation}\label{eq:poly}
f(x)=\frac{x^{2n+2}}{2n+2}-x,
\end{equation}
whose associated symmetric polynomial is
\begin{equation}
f^{(n)}(\vec{e})=F_0(\vec{e})-e_1.
\end{equation}
Since $f'(x)=x^{2n+1}-1$, the critical points of $f$ are precisely the $(2n+1)$-th roots of unity $\zeta_i=\exp\left(\frac{2i\pi\sqrt{-1}}{2n+1}\right)$, where $0\leq i\leq 2n$. Their corresponding critical values are $c_i=-\frac{2n+1}{2n+2}\zeta_i$. In particular, the critical values of $f$ form the vertices of a regular $(2n+1)$-gon centered at the origin. Choose a sufficiently small $\theta>0$ satisfying the hypothesis of Proposition \ref{proposition:general}. For the remainder of this subsection, write
\begin{equation}
\alpha_i=\alpha_i(f),\textrm{ }\Delta_K=\Delta_K(f),\textrm{ }L_K=L_K(f).
\end{equation}

By Proposition \ref{proposition:general}, there is an equivalence
\begin{equation}
\Phi_{\theta}:D^\mathit{perf}\mathcal{F}(F_0)\xrightarrow{\simeq}\mathcal{W}_n
\end{equation}
with $\Phi_{\theta}(\Delta_K)\simeq L_K[\sigma_K]$ for every $n$-element subset $K\subset\{1,\cdots,2n+1\}$ and some $\sigma_K\in\mathbb{Z}$. We shall now determine explicitly the endpoint labels of the arcs $\alpha_i$.

\begin{figure}[htbp]
	\centering
	\begin{tikzpicture}[x=3.5cm,y=3.5cm,font=\small,line cap=round,line join=round,ray/.style={blue,line width=0.9pt,-{Stealth[length=2.3mm,width=1.7mm]}},branchcut/.style={red,line width=0.9pt,dash pattern=on 3.5pt off 2.5pt,-{Stealth[length=2.3mm,width=1.7mm]}},critical/.style={circle,fill=black,inner sep=1.8pt},crossing/.style={circle,draw=black,fill=white,line width=0.7pt,inner sep=1.5pt}]
	% Parameters: n=3, m=7, h=8.
	\pgfmathsetmacro{\kap}{7/8}
		
	% Critical values v_j = -(7/8) exp(2 pi i j/7).
	\foreach \j in {0,...,6}{\pgfmathsetmacro{\ang}{180+360*\j/7}\coordinate (v\j) at (\ang:\kap);}
		
	% The regular heptagon of critical values.
	\draw[gray!55,thin,fill=gray!4]
	(v0) -- (v1) -- (v2) -- (v3) --(v4) -- (v5) -- (v6) -- cycle;
		
	% Radial branch cuts C_j.
	\foreach \j/\rad/\pos in {
	0/1.30/left,
	1/1.48/below,
	2/1.20/below,
	3/2.35/below,
	4/2.35/above,
	5/1.20/above,
	6/1.48/above%
}{
	\pgfmathsetmacro{\ang}{180+360*\j/7}
	\draw[branchcut]
	(v\j) -- (\ang:\rad)
	node[\pos=0pt] {$C_{\j}$};
	}
		
	% Horizontal vanishing rays gamma_j.
	\coordinate (rightend) at (2.15,0);
		
	\foreach \j in {0,...,6}{\draw[ray](v\j) -- (rightend |- v\j)node[right=3pt] {$\gamma_{\j}$};}
		
	% The origin.
	\fill[black] (0,0) circle[radius=1.1pt] node[above=0pt,black] {$0$};
		
	% Critical values and their labels.
	\foreach \j/\pos in {
	0/above,
	1/above right,
	2/below left,
	3/above left,
	4/below left,
	5/above left,
	6/below right%
	}{
	\node[critical] at (v\j) {};
	\node[\pos=1pt] at (v\j) {$c_{\j}$};
	}
		
	\foreach \j in {1,2,5,6}{
	\pgfmathsetmacro{\yy}{-\kap*sin(360*\j/7)}
	\pgfmathsetmacro{\xx}{abs(\yy)/tan(180/7)}
	\node[crossing] at (\xx,\yy) {};
	}
		
	% Legend.
	\begin{scope}[shift={(-1.15,-1.55)},font=\footnotesize]
			
	\node[critical] at (0,0) {};
	\node[right=3pt] at (0,0) {critical value};
			
	\draw[ray] (0.90,0) -- (1.13,0);
	\node[right=2pt] at (1.13,0) {vanishing ray};
			
	\draw[branchcut] (2.00,0) -- (2.23,0);
	\node[right=2pt] at (2.23,0) {branch cut};
			
	\node[crossing] at (2.98,0) {};
	\node[right=3pt] at (2.98,0) {crossing};
			
	\end{scope}
\end{tikzpicture}
\caption{The critical values, horizontal vanishing rays and radial branch cuts of $f(x)=x^8/8-x$ for $n=3$ and $\theta=0$. The critical values $c_i=-\frac78\zeta^i$, where $\zeta=\exp(2\pi i/7)$, form a regular heptagon. The blue rays are $\gamma_i(t)=c_i+t$ for $t\geq0$, and the red dashed rays represent the branch cuts $C_j=\{-s\zeta^j\mid s\geq\frac{7}{8}\}$.}\label{fig:critical-values-branch-cuts}
\end{figure}
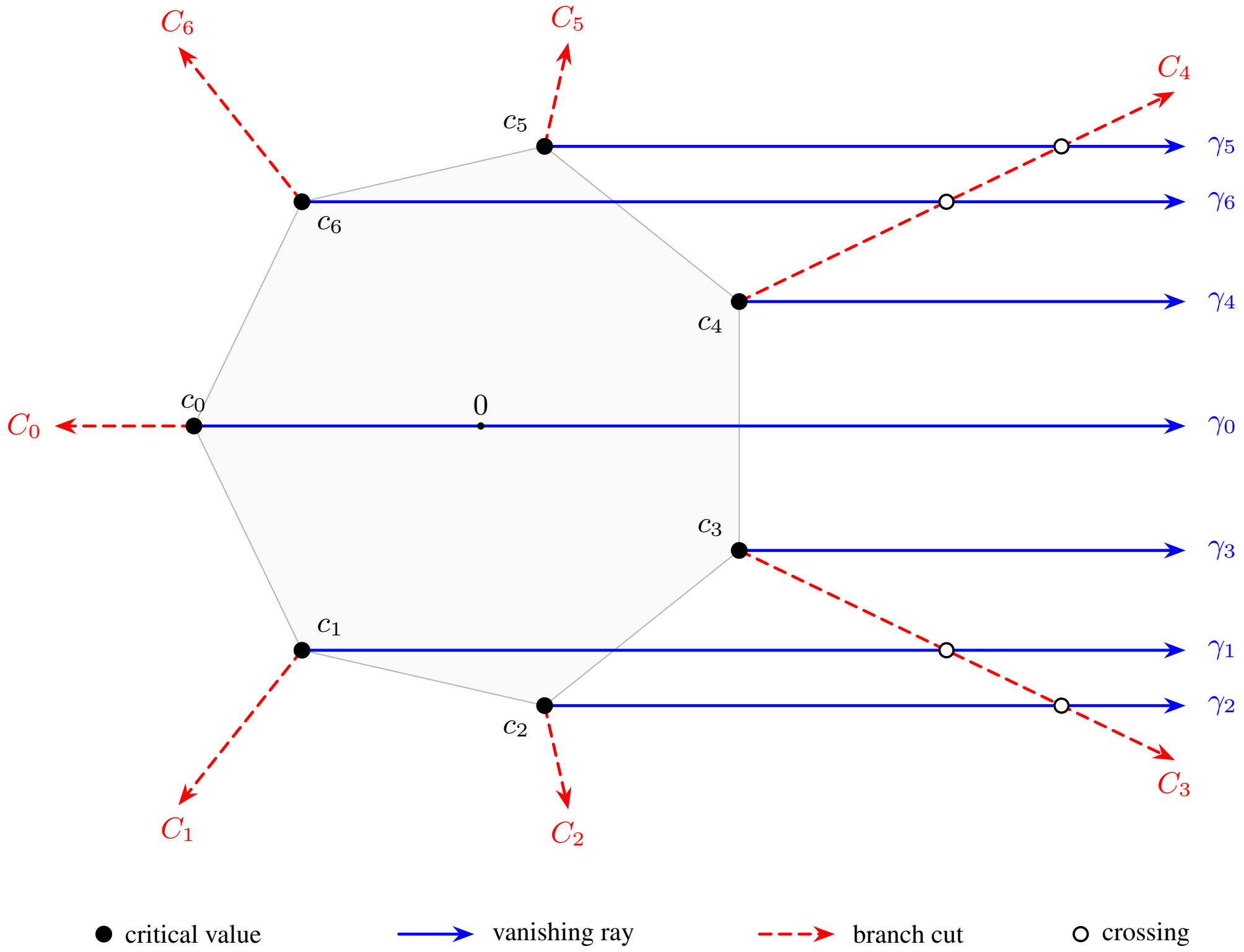

\begin{lemma}\label{lemma:label}
For each $1\leq i\leq n$, let $b_i=\max\{i+1,n+1-i\}$, then
\begin{equation}
\alpha_i=(\!(i,b_i)\!),\textrm{ }\alpha_{2n+1-i}=(\!(2n+2-i,2n+2-b_i)\!).
\end{equation}
Moreover, $\alpha_0=(\!(0,n+1)\!)$.
\end{lemma}
\begin{proof}
The main idea of the proof is to introduce a collection of radial branch cuts, determine how the branches in the inverse image of $f$ are permuted when crossing these cuts, and then follow the two branches defining each arc $\alpha_i$. The proof is divided into five steps.

\paragraph{Step 1. Reduction to horizontal rays} We first show that the critical values $c_i$ have pairwise distinct imaginary parts. Suppose that $\mathrm{Im}(c_i)=\mathrm{Im}(c_j)$ for some $i\neq j$, then $\mathrm{Im}(\zeta_i)=\mathrm{Im}(\zeta_j)$. Since $\zeta_i$ and $\zeta_j$ are different points on the unit circle, we have $\zeta_i=-\bar{\zeta}_j$, and hence $\zeta_{i+j}=-1$, which is impossible. Consequently, for sufficiently small $\theta>0$, varying the angle from $0$ to $\theta$ preserves the relative ordering of the heights of the individual critical values. Thus the associated arcs vary by isotopy, and their endpoint labels remain unchanged. It therefore suffices to prove the lemma for $\theta=0$. From now on, we consider the horizontal rays
\begin{equation}
\gamma_i(t)=c_i+t,\textrm{ where }t\geq0.
\end{equation}

\paragraph{Step 2. Construction of radial branch cuts} For each $0\leq k\leq 2n$, define
\begin{equation}
C_k:=\left\{-s\zeta_k\left\vert s\geq\frac{2n+1}{2n+2}\right.\right\}.
\end{equation}
Thus $C_k$ is the ray starting at $c_k$ and extending radially away from the origin, see Figure \ref{fig:critical-values-branch-cuts}. Set $\Omega=\mathbb{C}\setminus\bigcup_{k=0}^{2n}C_k$. Note that $\Omega$ is simply-connected and contains no critical values of $f$. Consequently, the restriction $f:f^{-1}(\Omega)\rightarrow\Omega$ is a trivial cover of degree $2n+2$. We have
\begin{equation}
f^{-1}(0)=\{0\}\cup\left\{\left.(2n+2)^{\frac{1}{2n+1}}\zeta_k\right\vert0\leq k\leq 2n\right\}.
\end{equation}
We label the corresponding branches in the inverse image of $f$ by
\begin{equation}
g_\ast,g_0,\cdots,g_{2n},
\end{equation}
where $g_\ast(0)=0$ and $g_k(0)=(2n+2)^{\frac{1}{2n+1}}\zeta_k$. We claim that crossing the branch cut $C_k$ induces the transposition $\tau_k=(\ast k)$. To see this, note that for every $r\geq0$ we have
\begin{equation}
f(r\zeta_k)=\zeta_k\left(\frac{r^{2n+2}}{2n+2}-r\right).
\end{equation}
Consider the real-valued function $\varphi(r)=\frac{r^{2n+2}}{2n+2}-r$, which is strictly decreasing on $[0,1]$ and strictly increasing on $[1,\infty)$. Moreover, $\varphi(0)=\varphi\left((2n+2)^{\frac{1}{2n+1}}\right)=0$ and $\varphi(1)=-\frac{2n+1}{2n+2}$. Thus, as $s$ increases from $0$ to $\frac{2n+1}{2n+2}$, the two solutions of $f(x)=-s\zeta_k$ on the radial line $z=r\zeta_k$, starting respectively at $0$ and $(2n+2)^{\frac{1}{2n+1}}\zeta_k$, converge to the same critical point $\zeta_k$. These solutions correspond precisely to the branches $g_\ast$ and $g_k$. Since $\zeta_k$ is a simple critical point, the local monodromy around $c_k$ exchanges these two branches and fixes all the others.

\paragraph{Step 3. Identification of the branches with free intervals} We next determine the free interval associated to each branch in the inverse image of $f$. Recall that the free intervals are labeled as follows. For $\theta=0$ and $R\gg0$, label the points in the regular fiber $f^{-1}(R)=\{x_i(R)\vert i\in\mathbb{Z}_{2n+2}\}$,
so that
\begin{equation}
x_i(R)\sim((2n+2)R)^{\frac{1}{2n+2}}\exp\left(\frac{2i\pi\sqrt{-1}}{2n+2}\right)\textrm{ when }R\rightarrow\infty.
\end{equation}
For each $i\in\mathbb{Z}_{2n+2}$, denote by $I_i$ the unique connected component of $f^{-1}\left(\partial D_R\setminus\{-R\}\right)$ containing $x_i(R)$, which gives a counterclockwise labeling of the free intervals of $f^{-1}(\partial D_R)$. We claim that
\begin{equation}\label{eq:gI}
g_\ast(R)\in I_{n+1},\textrm{ }g_i(R)\in I_i\textrm{ for }0\leq i\leq n.
\end{equation} 
First, the branch in the inverse image of $f$ starting at the origin remains on the negative real axis as the target variable increases along the positive real axis, so $\arg\left(g_\ast(R)\right)=\pi$, which gives $g_\ast(R)\in I_{n+1}$. Similarly, the branch starting at $(2n+2)^{\frac{1}{2n+1}}$ remains on the positive real axis, so $g_0(R)\in I_0$. For $1\leq i\leq n$, since $\frac{i}{n+1}\pi<\frac{2i}{2n+1}\pi<\frac{2i+1}{2n+2}\pi$, the initial point $g_i(0)=(2n+2)^{\frac{1}{2n+1}}\zeta_i$ lies in the open sector
\begin{equation}
S_i=\left\{x\in\mathbb{C}^\ast\left\vert\frac{i}{n+1}\pi<\arg(x)<\frac{2i+1}{2n+2}\pi\right.\right\}.
\end{equation}
On either boundary ray of $S_i$, we have $x^{2n+2}\in\mathbb{R}$, so $\mathrm{Im}(f(x))=-\mathrm{Im}(x)\neq0$. Since $f(g_i(t))=t$ for every $t\in\mathbb{R}_{\geq0}$, the branch $g_i(t)$ cannot cross either boundary ray of $S_i$. Hence $g_i(t)\in S_i$. On the other hand, by looking at the leading term of $f(x)$ one can see that every branch in the inverse image of $f$ over the positive real axis is asymptotic to one of the directions $\frac{2k}{2n+2}\pi$, where $0\leq k\leq 2n+1$. The only such direction contained in the closure of $S_i$ is $\frac{i}{n+1}\pi$, therefore
\begin{equation}
\lim_{R\rightarrow\infty}\arg\left(g_i(R)\right)=\frac{i}{n+1}\pi.
\end{equation}
This proves (\ref{eq:gI}).

Finally, for sufficiently large $R$, the endpoint $p_i\in\partial D_R$ of each horizontal ray $\gamma_i$ can be joined to $R\in\partial D_R$ by a short boundary arc that avoids all branch cuts and the point $-R\in\partial D_R$. This implies that
\begin{equation}
g_\bullet(R)\in I_j\Rightarrow g_\bullet(p_i)\in I_j,
\end{equation}
where $0\leq j\leq n+1$ and $\bullet$ stands for any one of $\ast,0,\cdots,n$.

\paragraph{Step 4. Determination of the endpoint labels of $\alpha_i$ for $0\leq i\leq n$} We first consider the case $i=0$. The critical value $c_0=-\frac{2n+1}{2n+2}$ lies on the negative real axis. By Step 2, the two branches in the inverse image of $f$ meeting at the corresponding critical point are $g_\ast$ and $g_0$. The horizontal ray starting at $c_0$ crosses no branch cut after leaving $c_0$. Consequently, by (\ref{eq:gI}), its two lifted branches terminate in $I_{n+1}$ and $I_0$, proving $\alpha_0=(\!(0,n+1)\!)$.

Now suppose $1\leq i\leq n$, and put $\vartheta_i=\frac{2i}{2n+1}\pi$. Since $0<\vartheta_i<\pi$, the critical value $c_i=-\frac{2n+1}{2n+2}e^{\sqrt{-1}\vartheta_i}$ lies in the lower half-plane. By Step 2, the two branches defining $\alpha_i$ have labels $\ast$ and $i$. We determine which of the radial branch cuts $C_k$ are crossed by the horizontal ray $\gamma_i(t)=-\frac{2n+1}{2n+2}e^{\sqrt{-1}\vartheta_i}+t$, $t\geq0$, and in what order these crossings occur as $t\rightarrow\infty$. The argument of $\gamma_i(t)$ increases strictly from $\vartheta_i-\pi$ towards $0$, so the only possible branch cuts it can cross are $C_k$ with $i<k\leq n$, and as $t$ increases, $\gamma_i(t)$ crosses these branch cuts in the increasing order of $k$. For such a $k$, the intersection of the horizontal ray $\gamma_i$ with the radial line containing $C_k$ satisfies
\begin{equation}
-\frac{2n+1}{2n+2}e^{\sqrt{-1}\vartheta_i}+t=-se^{\sqrt{-1}\vartheta_k}
\end{equation}
for some $s,t>0$. Comparing imaginary parts gives
\begin{equation}
s=\left(\frac{2n+1}{2n+2}\right)\frac{\sin\vartheta_i}{\sin\vartheta_k}.
\end{equation}
The intersection point lies on the branch cut $C_k$ precisely when $s>\frac{2n+1}{2n+2}$, it follows that $\vartheta_i+\vartheta_k>\pi$, which is equivalent to $i+k>\frac{2n+1}{2}$, i.e. $k\geq n+1-i$. Combining with $k\geq i+1$, we conclude that for $1\leq i<n$, the first branch cut crossed by $\gamma_i(t)$ is $C_{b_i}$, where $b_i=\max\{i+1,n+1-i\}$. Since $\tau_k=(\ast k)$, crossing this branch cut changes the pair of branches in the inverse image of $f$ by
\begin{equation}
\tau_{b_i}\left(\{\ast,i\}\right)=\{b_i,i\}.
\end{equation}
Every subsequent branch cut $C_k$ satisfies $k>b_i$, so its associated transposition $\tau_k$ fixes both $i$ and $b_i$, and the pair of labels remains unchanged after the first crossing. By Step 3, the two lifted branches therefore terminate in $I_i$ and $I_{b_i}$, and we have proved $\alpha_i=(\!(i,b_i)\!)$ for $1\leq i<n$. For $i=n$, there is no branch cut to cross, so the pair of branches in the inverse image of $f$ remains $g_\ast,g_n$. It follows from (\ref{eq:gI}) that $\alpha_n=(\!(n,n+1)\!)$.

\paragraph{Step 5. Determination of the remaining endpoint labels} Since $f$ has real coefficients, we have $f(\bar{x})=\overline{f(x)}$. We also have $c_{2n+1-i}=\bar{c}_i$, and $\gamma_{2n+1-i}(t)=\overline{\gamma_i(t)}$. It follows that the arc $\alpha_{2n+1-i}$ is the image of $\alpha_i$ under complex conjugation. By our labeling convention recalled in Step 3, complex conjugation sends the free interval $I_j$ to $I_{-j}$, where the indices are taken modulo $2n+2$. Consequently,
\begin{equation}
\alpha_{2n+1-i}=(\!(-i,-b_i)\!)=(\!(2n+2-i,2n+2-b_i)\!),\textrm{ where }1\leq i\leq n.
\end{equation}
Finally, by Step 1, these endpoint labels are preserved when the horizontal rays are rotated through a sufficiently small positive angle $\theta$.
\end{proof}

\section{The Fukaya category over a sector}\label{section:sector}

As in Section \ref{section:polygon}, let $\zeta_i=\exp\left(\frac{2i\pi\sqrt{-1}}{2n+1}\right)$, where $0\leq i\leq2n$, be the critical points of the polynomial $f(x)$ defined as in (\ref{eq:poly}). As in (\ref{eq:ind}), denote by $\mathcal{I}_n$ the set of $n$-element subsets of $\{0,\cdots,2n\}$. By Lemma \ref{lemma:critical}, the critical points of the symmetric polynomial $f^{(n)}(\vec{e})=F_0(\vec{e})-e_1$ are naturally indexed by the elements of $\mathcal{I}_n$. For each $K\in\mathcal{I}_n$, the corresponding critical value is
\begin{equation}
c_K=-\frac{2n+1}{2n+2}\sum_{i\in K}\zeta_i.
\end{equation}
Consider the action of the cyclic group $\mathbb{Z}_{2n+1}$ on $\mathcal{I}_n$ by translation, defined by
\begin{equation}
K+j:=\left\{i+j\vert i\in K\right\},\textrm{ }j\in\mathbb{Z}_{2n+1}.
\end{equation}
This action is free. Moreover, for every $K\in\mathcal{I}_n$ and $j\in\mathbb{Z}_{2n+1}$, we have
\begin{equation}
c_{K+j}=-\frac{2n+1}{2n+2}\sum_{i\in K}\zeta_{i+j}=\zeta_jc_K.
\end{equation}
Thus, whenever $c_K\neq0$, the critical values corresponding to the elements of the translation orbit of $K$ form the vertices of a regular $(2n+1)$-gon centered at the origin.

Choose a sufficiently small $\theta>0$ satisfying the hypotheses of Proposition \ref{proposition:general} and such that no nonzero critical value $c_K$ of $f^{(n)}$ lies on the boundary of the open sector
\begin{equation}
S_\theta:=\left\{re^{\sqrt{-1}\phi}\left\vert r>0,\theta-\frac{\pi}{2n+1}<\phi<\theta+\frac{\pi}{2n+1}\right.\right\}.
\end{equation}
Since the angular width of $S_\theta$ is $\frac{2\pi}{2n+1}$, every $\mathbb{Z}_{2n+1}$-orbit with nonzero critical values in $\mathcal{I}_n$ contains precisely one element $K$ satisfying $c_K\in S_\theta$. Our goal in this section is to identify the triangulated subcategory of $\mathcal{W}_n$ generated by the product Lagrangians corresponding to these representatives $K\in\mathcal{I}_n$, together with suitable representatives of the $\mathbb{Z}_{2n+1}$-orbits in $\mathcal{I}_n$ whose critical values vanish. In particular, we will prove the following.

\begin{theorem}\label{theorem:sector}
Let $w_n\in\mathbb{C}[x_2,\cdots,x_n]$ be a weighted homogeneous polynomial of degree $2n+2$, with weights $\deg(x_i)=i$ for $2\leq i\leq n$, and having an isolated critical point at the origin. There exists a subset $\mathcal{K}_\theta\subset\mathcal{I}_n$ satisfying the following properties.
\begin{itemize}
	\item[(i)] For every $\mathbb{Z}_{2n+1}$-orbit $\mathcal{O}\subset\mathcal{I}_n$, $\vert\mathcal{K}_\theta\cap\mathcal{O}\vert=1$.
	\item[(ii)] For every $K\in\mathcal{I}_n$ such that $c_K\neq0$,
	\begin{equation}
	K\in\mathcal{K}_\theta\Leftrightarrow c_K\in S_\theta.
	\end{equation}
    \item[(iii)] Let
    \begin{equation}
    \mathcal{B}_\theta:=\mathrm{thick}\left(\left\{L_K\vert K\in\mathcal{K}_\theta\right\}\right)\subset\mathcal{W}_n,
    \end{equation}
    where $L_K:=\prod_{i\in K}\alpha_i$ is the product Lagrangian. Then there exists an equivalence of triangulated categories
    \begin{equation}
    D^\mathit{perf}\mathcal{F}(w_n)\simeq\mathcal{B}_\theta.
    \end{equation}
\end{itemize}
\end{theorem}

For $\mathbb{Z}_{2n+1}$-orbits in $\mathcal{I}_n$ whose corresponding critical values vanish, the choice of representatives is determined by the perturbation constructed in Lemma \ref{lemma:per} below.

\begin{remark}
It is worth pointing out that the freeness of the $\mathbb{Z}_{2n+1}$-action implies
\begin{equation}
\vert\mathcal{K}_\theta\vert=\frac{1}{2n+1}\binom{2n+1}{n}=\frac{1}{n+1}\binom{2n}{n}=\mu(w_n).
\end{equation}
Thus the number of selected product Lagrangians agrees with the Milnor number of $w_n$, as computed in Proposition \ref{proposition:Milnor}.
\end{remark}

\subsection{Separating the critical values}

We need to overcome two difficulties when working with the polynomial $F_0(\vec{e})=\frac{1}{2n+2}\sum_{i=1}^nx_i^{2n+2}$. First, its restriction to $e_1=0$ may have non-isolated critical points. Second, the critical values of $f^{(n)}(\vec{e})=F_0(\vec{e})-e_1$ may coincide or vanish, making the selection of representatives by sectors ambiguous. In the following lemma, we resolve these difficulties by perturbing $F_0$ within the space of weighted homogeneous polynomials while preserving the correspondence established in Proposition \ref{proposition:general}.

\begin{lemma}\label{lemma:per}
Let $\mathcal{V}_{2n+2}$ denote the complex vector space of weighted homogeneous polynomials of degree $2n+2$ in the variables $e_1,\cdots,e_n$, where $\deg(e_i)=i$. Fix a $\theta>0$ which is sufficiently small and satisfies the assumptions of Proposition \ref{proposition:general}. Then there exists a polynomial $F\in\mathcal{V}_{2n+2}$, sufficiently close to $F_0$, such that the following properties hold.
\begin{itemize}
	\item[(i)] Both $F$ and its restriction
	\begin{equation}\label{eq:wn}
	w_n(e_2,\cdots,e_n):=F(0,e_2,\cdots,e_n)
	\end{equation}
    have an isolated critical point at the origin.
    \item[(ii)] The polynomial $G(\vec{e})=F(\vec{e})-e_1$ has precisely $\binom{2n+1}{n}$ non-degenerate critical points $\vec{e}_K(F)$, $K\in\mathcal{I}_n$. Their critical values $c_K(F):=G\left(\vec{e}_K(F)\right)$ are nonzero and have pairwise distinct heights with respect to $\theta$. In particular, they are pairwise distinct.
    \item[(iii)] The automorphism
    \begin{equation}\label{eq:aut}
    \begin{split}
    \rho:\mathbb{C}^n&\rightarrow\mathbb{C}^n \\
    (e_1,\cdots,e_n)&\mapsto(\zeta_1e_1,\cdots,\zeta_ne_n)
    \end{split}
    \end{equation}
    satisfies $\rho\left(\vec{e}_K(F)\right)=\vec{e}_{K+1}(F)$ and $c_{K+1}(F)=\zeta_1c_K(F)$.
    \item[(iv)] Define
    \begin{equation}\label{eq:Ktheta}
    \mathcal{K}_\theta:=\left\{K\in\mathcal{I}_n\vert c_K(F)\in S_\theta\right\}.
    \end{equation}
    Then $\mathcal{K}_\theta$ contains exactly one representative of each $\mathbb{Z}_{2n+1}$-orbit in $\mathcal{I}_n$. Moreover, whenever $c_K=-\frac{2n+1}{2n+2}\sum_{i\in K}\zeta_i\neq0$, we have $K\in\mathcal{K}_\theta\Leftrightarrow c_K\in S_\theta$.
    \item[(v)] Let $\Delta_K(F)$ be the Lefschetz thimble of $G(\vec{e})=F(\vec{e})-e_1$ associated with $\vec{e}_K(F)$ and the parallel vanishing paths in direction $e^{\sqrt{-1}\theta}$. There exists an equivalence
    \begin{equation}
    \Phi_{F,\theta}:D^\mathit{perf}\mathcal{F}(F)\xrightarrow{\simeq}\mathcal{W}_n
    \end{equation}
    such that $\Phi_{F,\theta}\left(\Delta_K(F)\right)\simeq L_K[\sigma_K]$ for every $K\in\mathcal{I}_n$ and some $\sigma_K\in\mathbb{Z}$, where $L_K$ is the product Lagrangian constructed using the data in Section \ref{section:polygon}.
\end{itemize}
\end{lemma}
\begin{proof}
The proof is divided into six steps.

\paragraph{Step 1. Existence of perturbations} Consider the subsets
\begin{equation}
\mathcal{U}_1=\left\{F\in\mathcal{V}_{2n+2}\vert\mathrm{Crit}(F)=\{0\}\right\}
\end{equation}
and
\begin{equation}
\mathcal{U}_2=\left\{F\in\mathcal{V}_{2n+2}\vert\mathrm{Crit}(F|_{e_1=0})=\{0\}\right\}.
\end{equation}
By Lemma \ref{lemma:open}, $\mathcal{U}_1$ is Zariski open in $\mathcal{V}_{2n+2}$. Moreover, Lemma \ref{lemma:critical}, (i) implies that $F_0\in\mathcal{U}_1$, so $\mathcal{U}_1\neq\emptyset$. To establish the same property for $\mathcal{U}_2$, let $\mathcal{V}_{2n+2}'$ denote the vector space of weighted homogeneous polynomials of degree $2n+2$ in $e_2,\cdots,e_n$, with weights $2,\cdots,n$. Consider the restriction map
\begin{equation}
\mathcal{V}_{2n+2}\rightarrow\mathcal{V}_{2n+2}',\textrm{ }F\mapsto F|_{e_1=0},
\end{equation}
which is linear and surjective. By Proposition \ref{proposition:Milnor}, there exists a polynomial in $\mathcal{V}_{2n+2}'$ having an isolated critical point at the origin, so $\mathcal{U}_2$ is also a non-empty Zariski open subset of $\mathcal{V}_{2n+2}$. It follows that the intersection $\mathcal{U}=\mathcal{U}_1\cap\mathcal{U}_2$ is Zariski open and dense, and hence dense in the usual Euclidean topology. Therefore, there exist polynomials $F\in\mathcal{U}$ that are arbitrarily close to $F_0$.

\paragraph{Step 2. Critical points under deformations} For every $F\in\mathcal{V}_{2n+2}$, let $G(\vec{e})=F(\vec{e})-e_1$. Recall that $G_0(\vec{e})=F_0(\vec{e})-e_1=f^{(n)}(\vec{e})$. By Lemma \ref{lemma:critical}, its critical points $\vec{e}_K(F_0)$ are non-degenerate and naturally indexed by the subsets $K\in\mathcal{I}_n$. Consider the holomorphic map
\begin{equation}
\begin{split}
\Psi:\mathcal{V}_{2n+2}\times\mathbb{C}^n&\rightarrow\mathbb{C}^n \\
(F,\vec{e})&\mapsto\nabla G(\vec{e}).
\end{split}
\end{equation}
For every $K\in\mathcal{I}_n$, we have $\Psi\left(F_0,\vec{e}_K(F_0)\right)=0$ and
\begin{equation}
D_{\vec{e}}\Psi\left(F_0,\vec{e}_K(F_0)\right)=\left(\frac{\partial\Psi_i}{\partial e_j}\left(F_0,\vec{e}_K(F_0)\right)\right)_{\substack{1\leq i\leq n\\1\leq j\leq n}}=\mathrm{Hess}_{\vec{e}_K(F_0)}(G_0).
\end{equation}
The matrix on the right-hand side is invertible by the non-degeneracy of $\vec{e}_K(F_0)$. By the holomorphic implicit function theorem, there exists a neighborhood $\mathcal{N}$ of $F_0$ in $\mathcal{V}_{2n+2}$ and holomorphic maps $\vec{e}_K:\mathcal{N}\rightarrow\mathbb{C}^n$ such that $\vec{e}_K(F_0)=\vec{e}_K(F_0)$ and $\nabla G\left(\vec{e}_K(F)\right)=0$. After shrinking $\mathcal{N}$, we may assume that these critical points remain pairwise distinct and non-degenerate. We claim that they exhaust all the critical points of $G$.

Suppose otherwise, then there exist a sequence $F_\nu\rightarrow F_0$ and critical points $\vec{f}_\nu=(f_{\nu,1},\cdots,f_{\nu,n})$ of $G_\nu(\vec{e})=F_\nu(\vec{e})-e_1$ which differ from all the critical points $\vec{e}_K(F_\nu)$, $K\in\mathcal{I}_n$. If the sequence $(\vec{f}_\nu)$ is bounded, after passing to a subsequence, we may assume $\vec{f}_\nu$ converges to a point $\vec{f}\in\mathbb{C}^n$ such that $\nabla G_0(\vec{f})=0$. Hence $\vec{f}=\vec{e}_K(F_0)$ for some $K\in\mathcal{I}_n$, contradicting the local uniqueness in the implicit function theorem. Suppose instead that $(\vec{f}_\nu)$ is unbounded. After passing to a subsequence, we may write
\begin{equation}
f_{\nu,i}=R_\nu^i\xi_{\nu,i},\textrm{ where }R_\nu:=\max_{1\leq i\leq n}\vert\vec{f}_{\nu,i}\vert^{\frac{1}{i}}\rightarrow\infty\textrm{ as }\nu\rightarrow\infty.
\end{equation}
Since $\max_{1\leq i\leq n}\vert\xi_{\nu,i}\vert=1$, we may assume that $\lim_{\nu\rightarrow\infty}\vec{\xi}_\nu=\vec{\xi}\neq0$. Since $\vec{f}_\nu$ is a critical point of $G_\nu$, we have $\frac{\partial F_\nu}{\partial e_i}(\vec{f}_\nu)=\delta_{i1}$, where the right-hand side is the Kronecker delta. By weighted homogeneity,
\begin{equation}
\frac{\partial F_\nu}{\partial e_i}(\vec{\xi}_\nu)=R_\nu^{i-2n-2}\delta_{i1}.
\end{equation}
Since $i<2n+2$, taking limits when $\nu\rightarrow\infty$ gives $\frac{\partial F_0}{\partial e_i}(\vec{\xi})=0$ for $1\leq i\leq n$. This contradicts $\mathrm{Crit}(F_0)=\{0\}$. Therefore, after possibly shrinking the neighborhood $\mathcal{N}$, we have
\begin{equation}
\mathrm{Crit}(G)=\left\{\vec{e}_K(F)\vert K\in\mathcal{I}_n\right\}.
\end{equation}
\paragraph{Step 3. Nonvanishing of the critical values} Pick $F\in\mathcal{N}\cap\mathcal{U}$, and let $\vec{e}$ be a critical point of $G$. We first show that $e_1\neq0$. In fact, we have
\begin{equation}\label{eq:dF}
\frac{\partial F}{\partial e_1}(\vec{e})=1,\textrm{ }\frac{\partial F}{\partial e_i}(\vec{e})=0\textrm{ for }2\leq i\leq n.
\end{equation}
If $e_1=0$, then by (\ref{eq:wn}) we have
\begin{equation}
\frac{\partial w_n}{\partial e_i}(e_2,\cdots,e_n)=0\textrm{ for }2\leq i\leq n.
\end{equation}
Since $w_n$ has an isolated critical point at the origin and is weighted homogeneous, we obtain $e_2=\cdots=e_n=0$. Thus $\vec{e}=0$, and we have $\frac{\partial F}{\partial e_1}(\vec{0})=0$, contradicting (\ref{eq:dF}).

Now apply the weighted Euler identity
\begin{equation}
(2n+2)F(\vec{e})=\sum_{i=1}^nie_i\frac{\partial F}{\partial e_i}(\vec{e}).
\end{equation}
Using (\ref{eq:dF}) we get $(2n+2)F(\vec{e})=e_1$. It follows that
\begin{equation}
G(\vec{e})=F(\vec{e})-e_1=-\frac{2n+1}{2n+2}e_1.
\end{equation}
In particular, writing $\vec{e}_K(F)=\left(e_{K,1}(F),\cdots,e_{K,n}(F)\right)$, we have
\begin{equation}
c_K(F)=-\frac{2n+1}{2n+2}e_{K,1}(F)\neq0.
\end{equation}

\paragraph{Step 4. Separation of critical values} For every $K\in\mathcal{I}_n$, consider the holomorphic function
\begin{equation}
c_K:\mathcal{N}\rightarrow\mathbb{C},\textrm{ }F\mapsto G\left(\vec{e}_K(F)\right).
\end{equation}
Let $P\in\mathcal{V}_{2n+2}$ be an arbitrary weighted homogeneous polynomial of degree $2n+2$. By the chain rule,
\begin{equation}\label{eq:dc}
(dc_K)_F(P)=P\left(\vec{e}_K(F)\right)+dG|_{\vec{e}_K(F)}\left((d\vec{e}_K)_F(P)\right)=P\left(\vec{e}_K(F)\right),
\end{equation}
where the vanishing of the second term follows from the fact that $\vec{e}_K(F)$ is a critical point of $G$. We claim that, for any two distinct subsets $K,J\in\mathcal{I}_n$, the differential $d(c_K-c_J)$ is non-vanishing on $\mathcal{N}\cap\mathcal{U}$. By (\ref{eq:dc}),
\begin{equation}
d(c_K-c_J)_F(P)=P\left(\vec{e}_K(F)\right)-P\left(\vec{e}_J(F)\right).
\end{equation}
We analyze the following two cases.
\begin{itemize}
	\item[(i)] When $e_{K,1}(F)\neq e_{J,1}(F)$, taking $P=F$ and applying the weighted Euler identity, we obtain
	\begin{equation}
	d(c_K-c_J)_F(F)=\frac{e_{K,1}(F)-e_{J,1}(F)}{2n+2}\neq0.
	\end{equation}
    \item[(ii)] When $e_{K,1}(F)=e_{J,1}(F)$, there exists $2\leq i\leq n$ such that $e_{K,i}(F)\neq e_{J,i}(F)$. Consider the monomial $P(\vec{e})=e_1^{2n+2-i}e_i$, whose weighted degree is $2n+2$, so $P\in\mathcal{V}_{2n+2}$. By Step 3, $e_{K,1}(F)=e_{J,1}(F)\neq0$, which implies that
    \begin{equation}
    d(c_K-c_J)_F(P)=e_{K,1}^{2n+2-i}\left(e_{K,i}(F)-e_{J,i}(F)\right)\neq0.
    \end{equation}
\end{itemize}
In particular, each $c_K-c_J$ is a holomorphic submersion on $\mathcal{N}\cap\mathcal{U}$, so the subset defined by
\begin{equation}
\mathrm{Im}\left(e^{-\sqrt{-1}\theta}(c_K(F)-c_J(F))\right)=0
\end{equation}
is a real hypersurface in $\mathcal{N}\cap\mathcal{U}$. Similarly, since
\begin{equation}
(dc_K)_F(F)=F\left(\vec{e}_K(F)\right)=\frac{e_{K,1}(F)}{2n+2}\neq0,
\end{equation}
we may avoid the real hypersurfaces defined by
\begin{equation}
\mathrm{Im}\left(e^{-\sqrt{-1}(\theta\pm\frac{\pi}{2n+1})}c_K(F)\right)=0.
\end{equation}
Since there are only finitely many such hypersurfaces, we may choose $F\in\mathcal{N}\cap\mathcal{U}$ to be arbitrarily close to $F_0$, such that
\begin{equation}
h_\theta(c_K(F))\neq h_\theta(c_J(F))\textrm{ for }K\neq J
\end{equation}
and
\begin{equation}
c_K(F)\notin\partial\overline{S}_\theta\textrm{ for every }K.
\end{equation}
This establishes (i) and (ii).

\paragraph{Step 5. Cyclic symmetry} Consider the automorphism $\rho:\mathbb{C}^n\rightarrow\mathbb{C}^n$ as defined in (\ref{eq:aut}). Since $F$ is weighted homogeneous of degree $2n+2$, we have $F\left(\rho(\vec{e})\right)=\zeta_{2n+2}F(\vec{e})=\zeta_1F(\vec{e})$. It follows that
\begin{equation}\label{eq:Grho}
G\left(\rho(\vec{e})\right)=\zeta_1G(\vec{e}).
\end{equation}
Differentiating (\ref{eq:Grho}) we get
\begin{equation}
dG|_{\rho(\vec{e})}\circ d\rho_{\vec{e}}=\zeta_1dG|_{\vec{e}}.
\end{equation}
Since $d\rho_{\vec{e}}$ is invertible, $\rho$ preserves the critical locus of $G$.

At $F_0\in\mathcal{V}_{2n+2}$, multiplication of each $z_j$ by $\zeta_1$ induces multiplication of its $i$-th elementary symmetric coordinate by $\zeta_i$. Therefore, $\rho\left(\vec{e}_K(F_0)\right)=\vec{e}_{K+1}(F_0)$. By Step 2, we have $\rho\left(\vec{e}_K(F)\right)=\vec{e}_{K+1}(F)$ for every $F\in\mathcal{N}$. Applying (\ref{eq:Grho}) gives
\begin{equation}
c_{K+1}(F)=\zeta_1c_K(F),
\end{equation}
which proves (iii).

Let $\mathcal{K}_\theta$ be as in (\ref{eq:Ktheta}). Since all critical values are nonzero, the critical values associated with the $\mathbb{Z}_{2n+1}$-orbit of $K$ are
\begin{equation}\label{eq:cvs}
c_K(F),\zeta_1c_K(F),\cdots,\zeta_{2n}c_K(F),
\end{equation}
which form the vertices of a $(2n+1)$-gon centered at the origin. Since the angular width of $S_\theta$ is $\frac{2\pi}{2n+1}$, and no critical value lies on $\partial\overline{S}_\theta$, precisely one of the critical values in (\ref{eq:cvs}) belongs to $S_\theta$. Thus $\mathcal{K}_\theta$ contains exactly one representative of each $\mathbb{Z}_{2n+1}$-orbit. Furthermore, by continuity,
\begin{equation}
\lim_{F\rightarrow F_0}c_K(F)=c_K.
\end{equation}
For every $K\in\mathcal{I}_n$ such that $c_K\neq0$ our choice of $\theta>0$ ensures that $c_K\notin\partial\overline{S}_\theta$. Hence, for $F$ sufficiently close to $F_0$,
\begin{equation}
c_K(F)\in S_\theta\Leftrightarrow c_K\in S_\theta,
\end{equation}
which proves (iv).

\paragraph{Step 6. Action on the Lefschetz thimbles} We may assume that $\mathcal{N}$ is convex. Choose a polynomial $F_\ast\in\mathcal{N}\cap\mathcal{U}$ satisfying the genericity conditions established in Step 4, and consider the deformation
\begin{equation}\label{eq:ft}
F_t=F_0+t(F_\ast-F_0),\textrm{ where }t\in[0,1].
\end{equation}
Let $G_t=F_t-e_1$, $c_K(t)=G_t\left(\vec{e}_K(F_t)\right)$, then $c_K(t)$ are real analytic in $t$. Since all the required non-vanishing and height inequalities hold at $t=1$, by weighted homogeneity it follows that the real analytic functions on $\mathcal{N}$ defined by
\begin{equation}\label{eq:raf}
F\mapsto\mathrm{Im}\left(e^{-\sqrt{-1}\theta}(c_K(F)-c_J(F))\right)\textrm{ and }F\mapsto\mathrm{Im}\left(e^{-\sqrt{-1}(\theta\pm\frac{\pi}{2n+1})}c_K(F)\right)
\end{equation}
are not identically zero. Since their zeros are isolated, they are non-vanishing for sufficiently small $t>0$. Since the set $\mathcal{I}_n$ is finite, we may assume that the non-vanishing of (\ref{eq:raf}) holds simultaneously for all $K$ and $J$.

Consider the affine line in $\mathcal{V}_{2n+2}$ defined by replacing the real parameter $t\in[0,1]$ in (\ref{eq:ft}) with the complex one $t\in\mathbb{C}$, and let
\begin{equation}
w_{n,t}:=F_t|_{e_1=0}=(1-t)w_{n,0}+tw_{n,\ast},\textrm{ where }t\in\mathbb{C}.
\end{equation}
By Lemma \ref{lemma:open}, the subset
\begin{equation}
Z:=\{t\in\mathbb{C}\vert w_{n,t}\textrm{ fails to have an isolated critical point at the origin}\}
\end{equation}
is Zariski closed, hence finite. Consequently, $w_{n,t}$ has an isolated critical point at the origin for all sufficiently small $t>0$.

We may therefore replace $F_\ast$ with $F_{t_0}$ for sufficiently small $t_0>0$, and take $F=F_{t_0}$. For any $K,J\in\mathcal{I}_n$ with $c_K(0)\neq c_J(0)$, the choice of $\theta>0$ gives $h_\theta(c_K(0))\neq h_\theta(c_J(0))$. By continuity, their relative height order remains unchanged throughout $[0,t_0]$, after replacing $t_0$ with a smaller number if necessary. When different subsets $K,J\in\mathcal{I}_n$ satisfy $c_K(0)=c_J(0)$, choose disjoint open neighborhoods $U_K$ and $U_J$ of the corresponding critical points $\vec{e}_K(F_0)$ and $\vec{e}_J(F_0)$ such that for every $F$ sufficiently close to $F_0$, $G=F-e_1$ has a unique non-degenerate critical point $\vec{e}_K(F)$ in $U_K$ and a unique critical point $\vec{e}_J(F)$ in $U_J$. The local vanishing cycles corresponding to $\vec{e}_K(F)$ and $\vec{e}_J(F)$ can be chosen inside these neighborhoods and parallel transported along their common vanishing path, as explained at the end of Section \ref{section:parallel}. The resulting vanishing cycles are pairwise disjoint, so the corresponding Lefschetz thimbles are mutually orthogonal. Under a sufficiently small perturbation, the local vanishing cycles vary continuously in $U_K$ and $U_J$. Their parallel transports to the reference fiber also vary continuously, since the portions of the vanishing paths outside $F(U_K)$ and $F(U_J)$ avoid all critical values. It follows that separating the coincident critical values by deforming $F_0$ to $F=F_{t_0}$ preserves each Lefschetz thimble up to grading shift. By the same argument as in Lemma \ref{lemma:Morsi}, for every $K\in\mathcal{I}_n$ there is an equivalence
\begin{equation}
\Phi_{t_0}:D^\mathit{perf}\mathcal{F}(F_0)\xrightarrow{\simeq}D^\mathit{perf}\mathcal{F}(F)
\end{equation}
such that $\Phi_{t_0}(\Delta_K(F_0))\simeq\Delta_K(F)[\sigma'_K]$ for some $\sigma'_K\in\mathbb{Z}$. On the other hand, Proposition \ref{proposition:general} provides an equivalence
\begin{equation}
\Phi_{f,\theta}:D^\mathit{perf}\mathcal{F}(F_0)\xrightarrow{\simeq}\mathcal{W}_n
\end{equation}
with $\Phi_{f,\theta}(\Delta_K(F_0))\simeq L_K[\sigma_K'']$ for some $\sigma_K''\in\mathbb{Z}$. Taking the composition $\Phi_{f,\theta}\circ\Phi_{t_0}^{-1}$ gives the desired equivalence $\Phi_{F,\theta}$. This proves (v).
\end{proof}

Fix a weighted homogeneous polynomial $F$ as in Lemma \ref{lemma:per}, and write
\begin{equation}
w_n(e_2,\cdots,e_n)=F(0,e_2,\cdots,e_n).
\end{equation}
We want to relate the full subcategory of $D^\mathit{perf}\mathcal{F}(G)$ generated by thimbles associated to critical values in $S_\theta$ with the Fukaya category of $w_n:\mathbb{C}^{n-1}\rightarrow\mathbb{C}$. To this end, consider the $1$-parameter family of polynomials
\begin{equation}
G_r(\vec{e}):=F(\vec{e})-\frac{re^{-\sqrt{-1}(2n+1)\theta}}{2n+2}e_1^{2n+2}-e_1,\textrm{ where }r\geq0.
\end{equation}
Observe that $G_0=F-e_1$ and $G_r\vert_{e_1=0}=w_n$ for every $r$. Thus the deformation preserves the restriction of the polynomial to the hyperplane $e_1=0$.

To study the critical points and critical values of $G_r$, introduce the following coordinates on the open subset $\{e_1\neq0\}\subset\mathbb{C}^n$:
\begin{equation}\label{eq:xy}
x=e_1,\textrm{ }y_i=\frac{e_i}{e_1^i},\textrm{ }2\leq i\leq n.
\end{equation}
Let $\vec{y}=(y_2,\cdots,y_n)$, define
\begin{equation}
P(\vec{y})=F(1,\vec{y}).
\end{equation}
By the weighted homogeneity of $F$, we have $F(\vec{e})=x^{2n+2}P(\vec{y})$, which implies that
\begin{equation}\label{eq:GTP}
G_r(x,\vec{y})=x^{2n+2}\left(P(\vec{y})-\frac{re^{-\sqrt{-1}(2n+1)\theta}}{2n+2}\right)-x.
\end{equation}
The following lemma shows that, for a sufficiently generic choice of $\theta>0$, the critical points of $G_r$ remain non-degenerate, their critical values remain pairwise distinct, and no critical value crosses the boundary of any of the sectors $\zeta_iS_\theta$, $0\leq i\leq 2n$ throughout the deformation.

\begin{lemma}\label{lemma:GT}
Let $F(\vec{e})$ and $G_r(\vec{e})$ be as above. After an arbitrarily small adjustment of $\theta$, preserving the conclusions of Lemma \ref{lemma:per}, the following assertions hold for every $r\geq0$.
\begin{itemize}
	\item[(i)] The weighted homogeneous polynomial
	\begin{equation}
	F_r(\vec{e}):=F-\frac{re^{-\sqrt{-1}(2n+1)\theta}}{2n+2}e_1^{2n+2}
	\end{equation}
    has an isolated critical point at the origin.
    \item[(ii)] The polynomial $G_r$ has precisely $\binom{2n+1}{n}$ non-degenerate critical points, whose critical values are non-zero and pairwise distinct.
    \item[(iii)] No critical value of $G_r$ lies on the boundary of any of the sectors $\zeta_iS_\theta$, $i\in\mathbb{Z}_{2n+1}$. Consequently, under the deformation from $G$ to $G_r$, every critical value remains in the sector containing its initial value.
\end{itemize}
\end{lemma}
\begin{proof}
The proof consists of six steps. The key observation is that the critical points of the auxiliary polynomial $P$ introduced above parameterize the $\mathbb{Z}_{2n+1}$-orbits of critical points of $G_r$ throughout the deformation.

\paragraph{Step 1. Computing the critical points and values of $G_r$} First note that every critical point of $G_r$ satisfies $e_1\neq0$. In fact, suppose that $\vec{e}$ is a critical point of $G_r$ with $e_1=0$, then
\begin{equation}
\frac{\partial G_r}{\partial e_i}(\vec{e})=\frac{\partial w_n}{\partial e_i}(e_2,\cdots,e_n)=0,\textrm{ }2\leq i\leq n.
\end{equation}
By Lemma \ref{lemma:per}, $w_n$ has an isolated critical point at the origin, since it is weighted homogeneous, $e_2=\cdots=e_n=0$. Thus $\vec{e}=0$, contradicting $\frac{\partial G_r}{\partial e_1}(0)=-1$. It allows us to work in the coordinates (\ref{eq:xy}). Differentiating with respect to $x$ and $\vec{y}$, we obtain
\begin{equation}
\frac{\partial G_r}{\partial x}=x^{2n+1}\left((2n+2)P(\vec{y})-re^{-\sqrt{-1}(2n+1)\theta}\right)-1,
\end{equation}
\begin{equation}
\frac{\partial G_r}{\partial y_i}=x^{2n+2}\frac{\partial P}{\partial y_i}(\vec{y}),\textrm{ }2\leq i\leq n.
\end{equation}
Since $x\neq0$, we have
\begin{equation}\label{eq:CGT}
(x,\vec{y})\in\mathrm{Crit}(G_r)\Leftrightarrow\begin{cases}
dP(\vec{y})=0, \\
x^{2n+1}\left((2n+2)P(\vec{y})-re^{-\sqrt{-1}(2n+1)\theta}\right)=1.
\end{cases}
\end{equation}
Moreover, at such a critical point, the corresponding critical value $c$ satisfies
\begin{equation}\label{eq:Gxy}
c=G_r(x,\vec{y})=-\frac{2n+1}{2n+2}x.
\end{equation}

\paragraph{Step 2. Properties of the polynomial $P$} We claim that the following properties hold.
\begin{itemize}
	\item[(a)] The critical locus of $P$ is finite.
	\item[(b)] Every critical point of $P$ is non-degenerate.
	\item[(c)] The critical values of $P$ are nonzero and pairwise distinct.
\end{itemize}
To see that every critical value of $P$ is non-zero, assume by contradiction that $\vec{y}\in\mathrm{Crit}(P)$ satisfies $P(\vec{y})=0$. Since $F(x,\vec{y})=x^{2n+2}P(\vec{y})$, we have
\begin{equation}
\frac{\partial F}{\partial x}(1,\vec{y})=(2n+2)P(\vec{y})=0,\textrm{ }\frac{\partial F}{\partial y_i}(1,\vec{y})=\frac{\partial P}{\partial y_i}(\vec{y})=0
\end{equation}
for every $2\leq i\leq n$. Hence $(1,\vec{y})$ is a non-zero critical point of $F$, contradicting Lemma \ref{lemma:per}. Thus $P(\vec{y})\neq0$ for every critical point $\vec{y}$.

Next, we show that the critical locus of $P$ is finite. Setting $r=0$ in (\ref{eq:CGT}) gives $dP(\vec{y})=0$, $x^{2n+1}=\frac{1}{(2n+2)P(\vec{y})}$. Since $P(\vec{y})\neq0$, each critical point $\vec{y}$ of $P$ determines exactly $2n+1$ distinct critical points of $G_0$. Conversely, every critical point of $G_0$ arises in this way. By Lemma \ref{lemma:per}, $G_0$ has precisely $\binom{2n+1}{n}$ critical points, so
\begin{equation}
\vert\mathrm{Crit}(P)\vert=\frac{1}{n+1}\binom{2n}{n}.
\end{equation}

We then show that the critical values of $P$ are pairwise distinct. Suppose $\vec{y},\vec{y}'\in\mathrm{Crit}(P)$ satisfy $\vec{y}\neq\vec{y}'$, $P(\vec{y})=P(\vec{y}')$. Choose any solution $x$ of $x^{2n+1}=\frac{1}{(2n+2)P(\vec{y})}$, then both $(x,\vec{y})$ and $(x,\vec{y}')$ are critical points of $G_0$. However, by (\ref{eq:Gxy}), $G_0(x,\vec{y})=-\frac{2n+1}{2n+2}x=G_0(x,\vec{y}')$, contradicting the pairwise distinctness of the critical values of $G_0$.

Finally, we show that any critical point of $P$ is non-degenerate. At a critical point $(x,\vec{y})$ of $G_r$, we have
\begin{equation}
\frac{\partial^2G_r}{\partial x^2}=(2n+1)x^{2n}\left((2n+2)P(\vec{y})-re^{-\sqrt{-1}(2n+1)\theta}\right)=\frac{2n+1}{x},
\end{equation}
where the last equality follows from (\ref{eq:CGT}). Furthermore, $\frac{\partial^2G_r}{\partial x\partial y_i}=0$ for $2\leq i\leq n$ and by (\ref{eq:GTP}),
\begin{equation}
\frac{\partial^2G_r}{\partial y_i\partial y_j}=x^{2n+2}\frac{\partial^2P}{\partial y_i\partial y_j}(\vec{y}).
\end{equation}
Thus the Hessian of $G_r$ at $(x,\vec{y})$ has block diagonal form. Taking $r=0$ the non-degeneracy of the critical points of $G_0$ implies $\det\left(\mathrm{Hess}_{\vec{y}}(P)\right)\neq0$.

\paragraph{Step 3. The choice of $\theta$} Since $P$ has finitely many critical points and all of its critical values are nonzero, we may choose $\theta$ such that
\begin{equation}\label{eq:unreal}
e^{\sqrt{-1}(2n+1)\theta}(2n+1)P(\vec{y})\notin\mathbb{R}\textrm{ for every }\vec{y}\in\mathrm{Crit}(P).
\end{equation}
Since the height inequalities and the condition (\ref{eq:Ktheta}) are strict, a sufficiently small adjustment of $\theta$ preserves all these conditions. For every $r\geq0$, we then have
\begin{equation}\label{eq:TP}
e^{-\sqrt{-1}(2n+1)\theta}\left(e^{\sqrt{-1}(2n+1)\theta}(2n+2)P(\vec{y})-r\right)\neq0
\end{equation}
for every $\vec{y}\in\mathrm{Crit}(P)$ by (\ref{eq:unreal}).

\paragraph{Step 4. Isolation of the critical point for $F_r$} Suppose that $\vec{e}$ is a non-zero critical point of $F_r$. If $e_1=0$, the same argument as in Step 1 implies that $(e_2,\cdots,e_n)\in\mathrm{Crit}(w_n)$, which implies that $\vec{e}=0$, a contradiction. We may therefore assume that $x=e_1\neq0$. In the coordinates (\ref{eq:xy}),
\begin{equation}
F_r(x,\vec{y})=x^{2n+2}\left(P(\vec{y})-\frac{re^{-\sqrt{-1}(2n+1)\theta}}{2n+2}\right).
\end{equation}
The non-zero critical point $(x,\vec{y})$ of $F_r$ satisfies
\begin{equation}
\begin{cases}
x^{2n+1}\left((2n+2)P(\vec{y})-re^{-\sqrt{-1}(2n+1)\theta}\right)=0, \\
x^{2n+2}dP(\vec{y})=0.
\end{cases}
\end{equation}
Since $x\neq0$ we get $dP(\vec{y})=0$ and $(2n+2)P(\vec{y})-re^{-\sqrt{-1}(2n+1)\theta}=0$, contradicting (\ref{eq:TP}). This proves (i).

\paragraph{Step 5. Nondegeneracy and separation of the critical values of $G_r$} By (\ref{eq:CGT}) and (\ref{eq:TP}), each $\vec{y}\in\mathrm{Crit}(P)$ determines exactly $2n+1$ distinct nonzero solutions of
\begin{equation}
x^{2n+1}=\frac{1}{(2n+2)P(\vec{y})-re^{-\sqrt{-1}(2n+1)\theta}}.
\end{equation}
Consequently,
\begin{equation}
\vert\mathrm{Crit}(G_r)\vert=(2n+1)\vert\mathrm{Crit}(P)\vert=\binom{2n+1}{n}.
\end{equation}
Moreover, by our computations in Step 2,
\begin{equation}
\det\left(\mathrm{Hess}_{(x,\vec{y})}(G_r)\right)=(2n+1)x^{(2n+2)(n-1)-1}\det\left(\mathrm{Hess}_{\vec{y}}(P)\right).
\end{equation}
Since $x\neq0$ and every critical point of $P$ is non-degenerate, this determinant is nonzero, so every critical point of $G_r$ is non-degenerate.

To establish the separation of the critical values, suppose that $(x,\vec{y})$ and $(x',\vec{y}')$ are two critical points of $G_r$ satisfying $G_r(x,\vec{y})=G_r(x',\vec{y}')$. By (\ref{eq:Gxy}), $x=x'$. Combining with (\ref{eq:CGT}), we get
\begin{equation}
\frac{1}{(2n+2)P(\vec{y})-re^{-\sqrt{-1}(2n+1)\theta}}=\frac{1}{(2n+2)P(\vec{y}')-re^{-\sqrt{-1}(2n+1)\theta}},
\end{equation}
which implies that $P(\vec{y})=P(\vec{y}')$ and hence $\vec{y}=\vec{y}'$. Note that every critical value of $G_r$ is non-zero by (\ref{eq:Gxy}). This proves (ii).

\paragraph{Step 6. No critical value lies on the boundary of a sector} Let $(x,\vec{y})$ be a critical point of $G_r$ and write $c$ for its critical value. By (\ref{eq:CGT}) and (\ref{eq:Gxy}), we have
\begin{equation}
\begin{split}
(e^{-\sqrt{-1}\theta}c)^{2n+1}&=\left(-\frac{2n+1}{2n+2}\right)^{2n+1}e^{-\sqrt{-1}(2n+1)\theta}x^{2n+1} \\
&=-\frac{(2n+1)^{2n+1}e^{-\sqrt{-1}(2n+1)\theta}}{(2n+2)^{2n+1}\left((2n+2)P(\vec{y})-re^{-\sqrt{-1}(2n+1)\theta}\right)} \\
&=\frac{(2n+1)^{2n+1}}{(2n+2)^{2n+1}\left(r-e^{\sqrt{-1}(2n+1)\theta}(2n+2)P(\vec{y})\right)}.
\end{split}
\end{equation}
By (\ref{eq:unreal}), the denominator on the right-hand side has nonzero imaginary part for every $r\geq0$, so
\begin{equation}\label{eq:unreal1}
(e^{-\sqrt{-1}\theta}c)^{2n+1}\notin\mathbb{R}.
\end{equation}
On the other hand, suppose $c\in\zeta_i\partial\overline{S}_\theta$ for some $i\in\mathbb{Z}_{2n+1}$, then there exists a $\lambda>0$ such that
\begin{equation}
c=\lambda\exp\left(\sqrt{-1}\left(\theta+\frac{2i\pi}{2n+1}\pm\frac{\pi}{2n+1}\right)\right).
\end{equation}
Consequently,
\begin{equation}
(e^{-\sqrt{-1}\theta}c)^{2n+1}=-\lambda^{2n+1}\in\mathbb{R}_{<0},
\end{equation}
contradicting (\ref{eq:unreal1}). By (\ref{eq:CGT}) and (\ref{eq:TP}), each critical value depends continuously on $r\geq0$. Since it never vanishes or meets a sector boundary, it remains in the same sector throughout the deformation. This proves (iii).
\end{proof}

\subsection{Identifying with the Fukaya category of a limiting singularity}

Let $F(\vec{e})$ and $\theta>0$ be as in Lemmas \ref{lemma:per} and \ref{lemma:GT}. For each $K\in\mathcal{I}_n$, let $\vec{e}_K(r)$ be the critical point of $G_r$ obtained by deforming the corresponding critical point of $G_0$, and denote by $c_K(r)$ its critical value. Recall from (\ref{eq:Ktheta}) that $\mathcal{K}_\theta=\{K\vert c_K(0)\in S_\theta\}$, it follows from Lemma \ref{lemma:GT} that
\begin{equation}
\mathcal{K}_\theta=\left\{K\vert c_K(r)\in S_\theta\right\}.
\end{equation}
For $R>0$ sufficiently large, let $D\subset\mathbb{C}$ be a sufficiently large closed disc centered at the origin such that it contains all the critical values of $G_r$ in its interior for every $r\in[0,R]$. Pick $b\in\partial D\cap e^{\sqrt{-1}\theta}\mathbb{R}_{>0}$. For each $r\in[0,R]$, choose a collection of vanishing paths
\begin{equation}
\vec{\lambda}_r=(\lambda_{K,r})_{K\in\mathcal{K}_\theta}
\end{equation}
such that
\begin{equation}\label{eq:vp1}
\lambda_{K,r}(0)=b,\textrm{ }\lambda_{K,r}(1)=c_K(r),\textrm{ }\lambda_{K,r}((0,1))\subset\mathrm{int}(D)\cap S_\theta,
\end{equation}
and
\begin{equation}\label{eq:vp2}
\lambda_{K,r}([0,1])\cap\lambda_{K',r}([0,1])=\{b\}\textrm{ for }K\neq K'\in\mathcal{K}_\theta.
\end{equation}
Denote by $\mathcal{A}_\theta(\vec{\lambda}_r)$ the directed $A_\infty$-category associated with the ordered collection of Lefschetz thimbles fibered over the vanishing paths $\vec{\lambda}_r$, as defined in Section \ref{section:Morsi}. Let $\mathcal{B}_{\theta}(\vec{\lambda}_r):=D^\mathit{perf}\mathcal{A}_\theta(\vec{\lambda}_r)$ be its (split-closed) derived category.

\begin{figure}[htbp]
	\centering
	\begin{tikzpicture}[scale=1,font=\small,line cap=round,line join=round,smoothpath/.style={blue,line width=0.8pt},original/.style={orange,line width=0.7pt,dotted},direction/.style={decoration={markings, mark=at position 0.18 with {\arrow{Stealth[length=3mm,width=2mm]}}},postaction={decorate}}]
		
	% Parameters: m=7 and M=4.
	\pgfmathsetmacro{\halfangle}{180/7}
		
	% Distinguished points.
	\coordinate (O) at (0,0);
	\coordinate (b) at (8,0);
	\coordinate (q) at (4,0.85);
	\coordinate (w) at (2.5,0.85);
		
	% The sector intersected with the disc.
	\fill[black!7]
	(O) -- (-\halfangle:8) arc[start angle=-\halfangle,end angle=\halfangle,radius=8]-- cycle;
		
	% Boundary rays of the sector.
	\draw[black,dashed] (O) -- (\halfangle:8);
	\draw[black,dashed] (O) -- (-\halfangle:8);
		
	% Boundary of the disc.
	\draw[gray,semithick] (-\halfangle:8) arc[start angle=-\halfangle,end angle=\halfangle,radius=8];
		
	\node[black,right] at (17:8) {$\partial D$};
		
	% Central ray.
	\draw[gray,dashed] (O) -- (b);
		
	% Half-angle of the sector.
	\draw[gray!80!black] (1.1,0) arc[start angle=0,end angle=\halfangle,radius=1.1];
		
	\node[black] at (12.85:1.55) {$\frac{\pi}{2n+1}$};
		
	% Vertical line through q_K.
	\draw[black,dashed] (4,2.15) -- (4,-2.15) node[below=2pt] {$\operatorname{Re}(z')=C$};
		
	% Original piecewise linear path.
	\draw[original] (b) -- (q) -- (w);
	
	\draw[smoothpath,direction] (b) -- (5.8,0.4675)	.. controls (4.6,0.7225) and (3.6,0.85) .. (2.8,0.85) -- (w);
		
	% Label of the smooth path.
	\node[blue] at (6.2,0.75) {$\lambda_{K,0}$};
		
	% Basepoint.
	\fill (b) circle (1.8pt) node[right=3pt] {$b$};
		
	% Original corner.
	\draw[orange,fill=white,line width=0.7pt] (q) circle (1.2pt);
		
	\node[above right,orange] at (q) {$q_K$};
		
	% Critical value.
	\fill (w) circle (1.8pt) node[below] {$c_K(0)$};
		
	% Origin and sector label.
	\node[left] at (O) {$0$};
		
	\node[black] at (6.2,-1.5) {\large $S_\theta$};
		
	% Connecting line to the enlarged detail.
	\draw[gray,thin] (2.65,1.65) -- (3.83,0.98);
		
	% Enlarged schematic view of the smoothing.
	\begin{scope}[shift={(1.6,2.8)}]
			
	\filldraw[fill=black!3,draw=black!35] (-1.6,-1.15) rectangle (1.6,0.75);
			
	% Original corner.
	\draw[original] (-1.5,0) -- (0,0) -- (1.5,-0.9);
			
	% Rounded corner.
	\draw[smoothpath] (-1.5,0) .. controls (-0.45,0) and (0.45,-0.27) .. (1.5,-0.9);
			
	\draw[orange,fill=white,line width=0.7pt] (0,0) circle (1.2pt);
			
	\node[above,orange] at (0,0) {$q_K$};
			
	\node[blue] at (-0.3,-0.52) {$\lambda_{K,0}$};
	\end{scope}
	\end{tikzpicture}
    \caption{The smooth vanishing path $\lambda_{K,0}$ in the rotated coordinate $z'=e^{-\sqrt{-1}\theta}z$. The dotted orange line is the piecewise linear path $[b,q_K]\ast[q_K,c_K(0)]$. The solid blue curve is its smoothing in a neighborhood of $q_K$.}
	\label{fig:smoothed-sector-vanishing-path}
\end{figure}
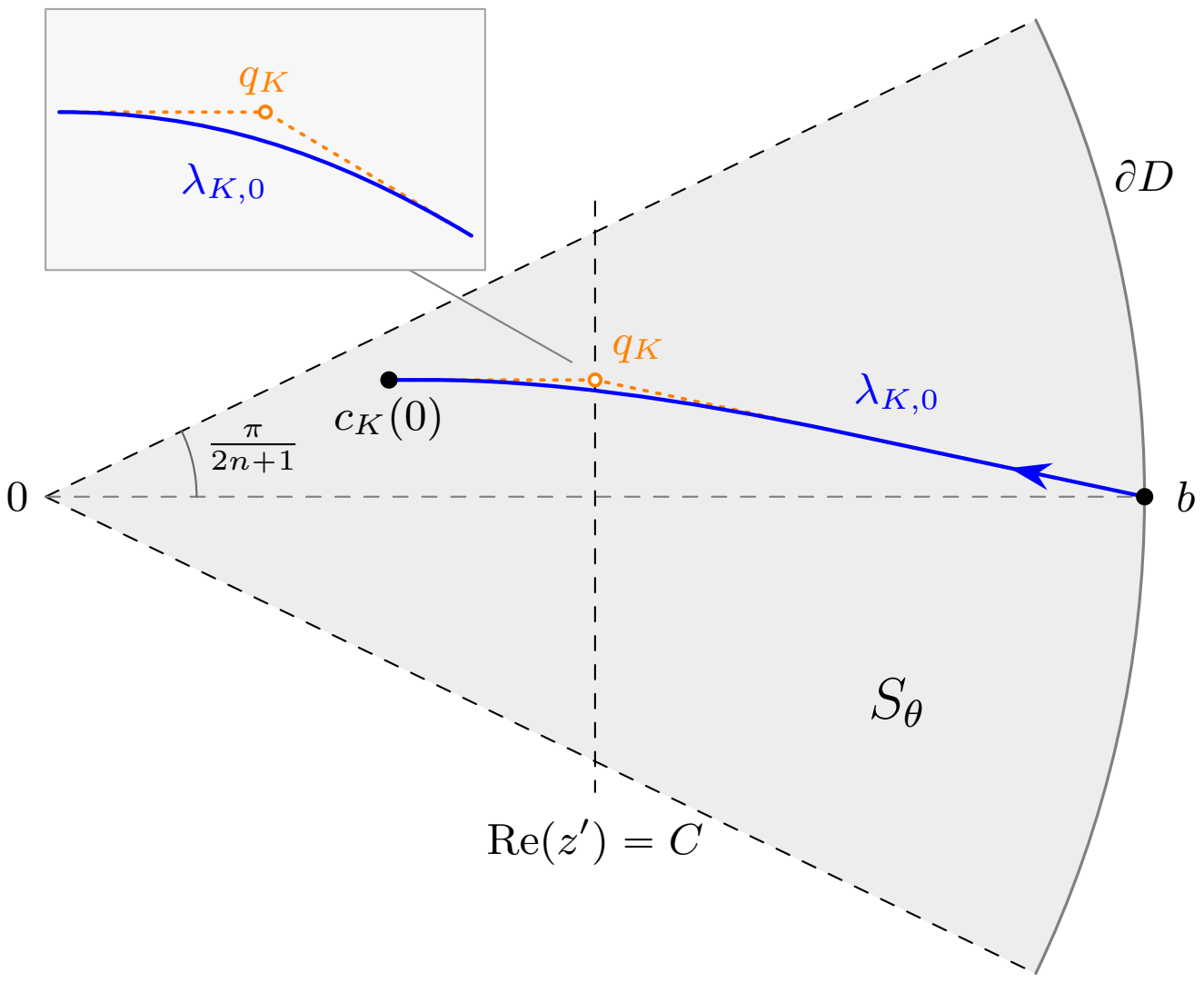

\begin{lemma}\label{lemma:independence}
For $r,r'\in[0,R]$ and any choices of the vanishing paths $\vec{\lambda}_r$ and $\vec{\lambda}_{r'}$, we have an equivalence
\begin{equation}
\mathcal{B}_{\theta}(\vec{\lambda}_r)\simeq\mathcal{B}_{\theta}(\vec{\lambda}_{r'}).
\end{equation}
\end{lemma}
\begin{proof}
The proof consists of three steps.

\paragraph{Step 1. Construction of the vanishing paths at $r=0$} Choose $C>0$ sufficiently large so that $\vert c_K(r)\vert<C$ for every $K$ and every $r\in[0,R]$. We may take
\begin{equation}
D:=\left\{z\in\mathbb{C}\vert|z|\leq2C\right\},\textrm{ }b=2Ce^{\sqrt{-1}\theta}.
\end{equation}
For each $K\in\mathcal{K}_\theta$, define
\begin{equation}
q_K=e^{\sqrt{-1}\theta}\left(C+\sqrt{-1}\mathrm{Im}\left(e^{-\sqrt{-1}\theta}c_K(0)\right)\right)
\end{equation}
Let $\lambda_{K,0}$ be the smoothing of the piecewise linear path obtained by concatenating the line segments $[b,q_K]$ and $\left[q_K,c_K(0)\right]$ at its unique corner $q_K$, see Figure \ref{fig:smoothed-sector-vanishing-path}. It is easy to see from the convexity of $S_\theta$ that if we choose the smoothing at $q_K$ to be sufficiently small, then $\lambda_{K,0}([0,1])\subset D\cap S_\theta$. By the genericity of $\theta$, the critical values of $G_0$ have pairwise distinct heights, so the line segments $[q_K,c_K(0)]$ are pairwise disjoint for different $K\in\mathcal{I}_n$, and the line segments $[b,q_K]$ meet only at $b$. Thus $\vec{\lambda}_0=(\lambda_{K,0})_{K\in\mathcal{K}_\theta}$ is a collection of vanishing paths contained in the sector $S_\theta$.

\paragraph{Step 2. Invariance under deformations} By Lemma \ref{lemma:GT}, the critical values $c_K(r)$ vary smoothly in $r$, remain pairwise distinct, and never cross the boundary of any sector $\zeta_iS_\theta$, $i\in\mathbb{Z}_{2n+1}$. It follows from the isotopy extension theorem that there exists a smooth family of diffeomorphisms $\psi_r:D\rightarrow D$, $r\in[0,R]$ such that
\begin{equation}
\psi_0=\mathrm{id}_D,\textrm{ }\psi_r|_{\partial D}=\mathrm{id}_{\partial D},\textrm{ }\psi_r(c_K(0))=c_K(r),\textrm{ }\psi_r(D\cap S_\theta)=D\cap S_\theta.
\end{equation}
For every $K\in\mathcal{K}_\theta$, define $\lambda'_{K,r}:=\psi_r\circ\lambda_{K,0}$, then
\begin{equation}
\vec{\lambda}_r'=(\lambda'_{K,r})_{K\in\mathcal{K}_\theta}
\end{equation}
is a collection of vanishing paths in $S_\theta$ satisfying (\ref{eq:vp1}) and (\ref{eq:vp2}). Complete the initial collection of vanishing paths to a collection of vanishing paths for all critical values of $G_0$, and then transform this collection by $\psi_r$. By Lemma \ref{lemma:GT}, the weighted homogeneous polynomial $F_r$ has an isolated critical point at the origin for every $r\in[0,R]$, and $G_r$ is Morse with pairwise distinct critical values for every $r\in[0,R]$. Hence the hypotheses of Lemma \ref{lemma:Morsi} are satisfied. We therefore get an equivalence
\begin{equation}
D^\mathit{perf}\mathcal{F}(G_0)\simeq D^\mathit{perf}\mathcal{F}(G_r)
\end{equation}
carrying the Lefschetz thimble associated with the vanishing path $\lambda_{K,0}$ to the Lefschetz thimble associated with the vanishing path $\lambda_{K,r}'$. Since this equivalence preserves grading shifts, taking cones and direct summands, it restricts to an equivalence between the triangulated subcategories generated by the Lefschetz thimbles in $G_r^{-1}(D\cap S_\theta)$, so we have
\begin{equation}\label{eq:B1}
\mathcal{B}_\theta(\vec{\lambda}_0)\simeq\mathcal{B}_\theta(\vec{\lambda}_r').
\end{equation}

\paragraph{Step 3. Independence of the choice of vanishing paths} Fix $r\in[0,R]$, and let $\vec{\lambda}_r=(\lambda_{K,r})_{K\in\mathcal{K}_\theta}$ be any other collection of vanishing paths satisfying (\ref{eq:vp1}) and (\ref{eq:vp2}). By Lemma \ref{lemma:GT}, the boundary of the closed region $D\cap\overline{S}_\theta$ contains no critical values of $G_r$, and its interior contains precisely the critical values $\{c_K(r)\vert K\in\mathcal{K}_\theta\}$. Since $D\cap\overline{S}_\theta$ is homeomorphic to a closed disc, the transitivity of the braid group action on the collection of vanishing paths implies that the two collections of vanishing paths $\vec{\lambda}_r$ and $\vec{\lambda}_r'$ are related by a finite sequence of isotopies and elementary Hurwitz moves performed entirely inside $S_\theta$. By \cite{psf}, Proposition 18.23, an elementary Hurwitz move induces a mutation of the associated exceptional collection. Hence every elementary Hurwitz move preserves the triangulated subcategory generated by the Lefschetz thimbles over the vanishing paths in $S_\theta$. Since isotopies also preserve these Lefschetz thimbles, there is an equivalence
\begin{equation}
\mathcal{B}_{\theta}(\vec{\lambda}_r')\simeq\mathcal{B}_{\theta}(\vec{\lambda}_r).
\end{equation}
Combining with (\ref{eq:B1}), we obtain an equivalence
\begin{equation}
\mathcal{B}_\theta(\vec{\lambda}_r)\simeq\mathcal{B}_\theta(\vec{\lambda}_0)
\end{equation}
for every $r\in[0,R]$.
\end{proof}

By Lemma \ref{lemma:independence}, we have a well-defined subcategory $\mathcal{B}_{r,\theta}\subset D^\mathit{perf}\mathcal{F}(G_r)$, which is independent of the choice of the vanishing paths in $S_\theta$. The next result identifies this subcategory with the derived Fukaya category of the once suspension of a weighted homogeneous polynomial $w_n:\mathbb{C}^{n-1}\rightarrow\mathbb{C}$ of degree $2n+2$ and weights $2,\cdots,n$. Note that the particular choice of such a $w_n$ doesn't matter by Lemma \ref{lemma:open}.

\begin{lemma}\label{lemma:sing}
Let $F(\vec{e})$ be the weighted homogeneous polynomial in Lemma \ref{lemma:per}, and let $w_n(e_2,\cdots,e_n)=F|_{e_1=0}$. Then there exists an $R_0>0$ such that for every $r>R_0$, there is an equivalence between triangulated categories
\begin{equation}
\mathcal{B}_{r,\theta}\simeq D^\mathit{perf}\mathcal{F}(w_n+v^2),
\end{equation}
where $v$ is a new variable.
\end{lemma}
\begin{proof}
The proof consists of five steps.

\paragraph{Step 1. Rescaling the polynomial} For $r>0$, let $s=-r^{-\frac{1}{2n+1}}e^{\sqrt{-1}\theta}$. Choose a continuous branch of $s^{\frac{1}{2n+2}}$ and introduce new coordinates
\begin{equation}\label{eq:coc}
e_1=su,\textrm{ }e_i=s^{\frac{i}{2n+2}}v_i,\textrm{ where }2\leq i\leq n.
\end{equation}
Define
\begin{equation}
H_s(u,v_2,\cdots,v_n):=\frac{1}{s}G_r\left(su,s^{\frac{2}{2n+2}}v_2,\cdots,s^{\frac{n}{2n+2}}v_n\right).
\end{equation}
Since $F$ is weighted homogeneous of degree $2n+2$ with respect to the weights $1,\cdots,n$, we have
\begin{equation}
F\left(su,s^{\frac{2}{2n+2}}v_2,\cdots,s^{\frac{n}{2n+2}}v_n\right)=sF\left(s^{\frac{2n+1}{2n+2}}u,v_2,\cdots,v_n\right).
\end{equation}
Consequently,
\begin{equation}\label{eq:Hs}
H_s(u,v_2,\cdots,v_n)=\frac{u^{2n+2}}{2n+2}-u+F\left(s^{\frac{2n+1}{2n+2}}u,v_2,\cdots,v_n\right).
\end{equation}
For every fixed $s\neq0$, consider the polynomial $s^{-1}G_r$. Multiplying by $s^{-1}$ in the target transforms the collection of vanishing paths $\vec{\lambda}_r$ into $s^{-1}\vec{\lambda}_r=(s^{-1}\lambda_{K,r})_{K\in\mathcal{K}_\theta}$, with common regular basepoint $s^{-1}b$, preserving the ordering of the vanishing paths. In particular, the corresponding ordered collections of vanishing cycles agree under the identification $(s^{-1}G_r)^{-1}(s^{-1}b)=G_r^{-1}(b)$. Next, for each $t\in[0,1]$, define the complex linear automorphism
\begin{equation}
\begin{split}
\Psi_t:\mathbb{C}^n&\rightarrow\mathbb{C}^n, \\
(u,v_2,\cdots,v_n)&\mapsto\left(s^tu,s^{\frac{2t}{2n+2}}v_2,\cdots,s^{\frac{nt}{2n+2}}v_n\right),
\end{split}
\end{equation}
and consider the family of polynomials $Q_t:=s^{-1}G_r\circ\Psi_t$. By construction, $Q_0=s^{-1}G_r$, $Q_1=H_s$. Since $\Psi_t$ is invertible, the critical points of $Q_t$ are $\Psi_t^{-1}\left(\vec{e}_K(r)\right)$, where $K\in\mathcal{I}_n$, and remain non-degenerate throughout the deformation. Moreover, $Q_t\left(\Psi_t^{-1}\left(\vec{e}_K(r)\right)\right)=s^{-1}c_K(r)$, the critical values are independent of $t$, and we may keep the collection of vanishing paths $s^{-1}\vec{\lambda}_r$ throughout the deformation. Furthermore, the weighted homogeneous part of degree $2n+2$ in $Q_t$ is $s^{-1}F_r\circ\Psi_t$. By Lemma \ref{lemma:GT}, (i), $F_r$ has an isolated critical point at the origin, so the same holds for $s^{-1}F_r\circ\Psi_t$ for every $t\in[0,1]$. The argument in the proof of Lemma \ref{lemma:Morsi} therefore implies
\begin{equation}
D^\mathit{perf}\mathcal{F}(Q_0)\simeq D^\mathit{perf}\mathcal{F}(Q_1).
\end{equation}
Let $\mathcal{A}(H_s,s^{-1}\vec{\lambda}_r)$ be the directed $A_\infty$-category associated to the collection of vanishing paths $s^{-1}\vec{\lambda}_r$ of $H_s:\mathbb{C}^n\rightarrow\mathbb{C}$ in the rescaled sector $s^{-1}S_\theta$, we have proved the existence of an equivalence
\begin{equation}
\mathcal{B}_{r,\theta}\simeq D^\mathit{perf}\mathcal{A}(H_s,s^{-1}\vec{\lambda}_r).
\end{equation}
It follows from (\ref{eq:Hs}) that $H_s$ converges, together with all its derivatives on compact subsets of $\mathbb{C}^n$, to the polynomial
\begin{equation}
H_0(u,v_2,\cdots,v_n)=\frac{u^{2n+2}}{2n+2}-u+w_n(v_2,\cdots,v_n)
\end{equation}
when $s\rightarrow0$.

\paragraph{Step 2. Identification of critical points} Recall from Lemma \ref{lemma:GT} that in the coordinates (\ref{eq:xy}), the critical points of $G_r$ are given by (\ref{eq:CGT}), whose critical value is $c=-\frac{2n+1}{2n+2}x$. By definition, the critical points of $H_s$ are the solutions of
\begin{equation}
\begin{cases}
dP(\vec{y})=0,\\
u^{2n+1}=\frac{1}{1+(2n+2)P(\vec{y})s^m}, \\
v_i=s^{\frac{(2n+1)i}{2n+2}}u^iy_i,\textrm{ }2\leq i\leq n.
\end{cases}
\end{equation}
Fix $\vec{y}\in\mathrm{Crit}(P)$. As $s\rightarrow0$ we have $\frac{1}{1+(2n+2)P(\vec{y})s^m}\rightarrow1$. Thus for every $\zeta_j$, $0\leq j\leq 2n$, there is precisely one solution $u_j(s,\vec{y})$ with $\lim_{s\rightarrow0}u_j(s,\vec{y})=\zeta_j$. For this solution, $\lim_{s\rightarrow0}v_i(s,\vec{y})=0$ for $2\leq i\leq n$. Consequently, the critical points of $H_s$ are divided into $2n+1$ groups, converging respectively to the points
\begin{equation}
p_j=(\zeta_j,0,\cdots,0).
\end{equation}
The corresponding critical values of $H_s$ are
\begin{equation}
\frac{c}{s}=-\frac{2n+1}{2n+2}u_j(s,\vec{y})\rightarrow-\frac{2n+1}{2n+2}\zeta_j\textrm{ as }s\rightarrow0.
\end{equation}
Among the $2n+1$ limiting critical values, exactly one belongs to $s^{-1}S_\theta$, which is $-\frac{2n+1}{2n+2}$. Since $\mathrm{Crit}(P)$ is finite, for sufficiently small $|s|>0$ the critical points whose critical values belong to $s^{-1}S_\theta$ are precisely those converging to $p=(1,0,\cdots,0)$, their critical values converge to $-\frac{2n+1}{2n+2}$. In particular, these critical points form a single group converging to the isolated critical point $p$ of $H_0$.

\paragraph{Step 3. Identification of the limiting singularity} Consider the polynomial $\varphi(u)=\frac{u^{2n+2}}{2n+2}-u$, we have $\varphi'(u)=u^{2n+1}-1$ and $\varphi''(u)=(2n+1)u^{2n}$. In particular, $\varphi'(1)=0$, $\varphi''(1)=2n+1$. Thus $u=1$ is a non-degenerate critical point of $\varphi$. By the holomorphic Morse lemma, there exists a local holomorphic coordinate $v=v(u)$, satisfying $v(1)=0$, $v'(1)\neq0$, such that $\varphi(u)=\varphi(1)+v^2$. It follows that in a neighborhood of $p$,
\begin{equation}
H_0(u,v_2,\cdots,v_n)+\frac{2n+1}{2n+2}=v^2+w_n(v_2,\cdots,v_n).
\end{equation}
Hence the germ of $H_0+\frac{2n+1}{2n+2}$ at $p$ is analytically equivalent to the germ of $w_n+v^2$ at the origin. In particular,
\begin{equation}
\mu(H_0,p)=\mu(w_n+v^2)=\mu(w_n).
\end{equation}
Choose a sufficiently small closed ball $B_\varepsilon(p)$ for the isolated singularity $p$ of $H_0$. By Step 2, for sufficiently small $|s|>0$, $B_\varepsilon(p)$ contains precisely the critical points of $H_s$ whose critical values belong to $s^{-1}S_\theta$. All these critical points are non-degenerate and have pairwise distinct critical values by Lemma \ref{lemma:GT}. Moreover, $H_s\rightarrow H_0$ in the $C^\infty$-topology on $B_\varepsilon(p)$. After taking $|s|$ and $\varepsilon>0$ smaller if necessary, we may assume $H_s^{-1}(z)\pitchfork\partial B_\varepsilon(p)$ for all $z$ lying in a sufficiently small disc centered at $-\frac{2n+1}{2n+2}$. It follows that the restriction of $H_s$ to $B_\varepsilon(p)$ is a Morsification of the germ of $H_0$ at $p$. Thus the derived Fukaya category associated with this local morsification is equivalent to $D^\mathit{perf}\mathcal{F}(w_n+v^2)$. It remains to compare this category defined using local data with the Fukaya category $\mathcal{B}_{r,\theta}$ associated to the sector $S_\theta$.

\begin{figure}[htbp]
	\centering
	\begin{tikzpicture}[line cap=round,line join=round,patharrow/.style={postaction={decorate},decoration={markings,mark=at position #1 with{\arrow{Stealth[length=5.2pt,width=4.1pt]}}}},point/.style={circle,fill=black,inner sep=1.5pt},localpath/.style={blue,line width=0.9pt},globalpath/.style={cyan,line width=0.9pt},tail/.style={black!55,densely dashed,line width=0.7pt},cross/.pic={\draw[red,line width=1.1pt](-2.2pt,-2.2pt) -- (2.2pt,2.2pt)(-2.2pt,2.2pt) -- (2.2pt,-2.2pt);}]
		
	% Distinguished points
	\coordinate (G) at (-6.5,0);
	\coordinate (L) at (-2.35,0);
	\coordinate (P) at (-0.84,0);
	\coordinate (Q) at (1.15,0);
	\coordinate (B) at (162:2.35);
		
	% Entry points of the global vanishing paths
	% on either side of b_s
	\coordinate (U) at (155:2.35);
	\coordinate (V) at (169:2.35);
		
	% The disc D_s
	\draw[line width=0.75pt,fill=black!5]
	(0,0) circle (2.35);
		
	\node at (52:2.7) {$\partial D_s$};
		
	% The real affine line through the critical values
	\draw[red,densely dashed,line width=0.65pt] (-2.75,0) -- (2.75,0);
		
	% A small boundary neighbourhood of a_s
	\draw[teal!65,line width=2.4pt] (154:2.35) arc (154:206:2.35);
		
	% The common segment eta_s before separation
	\draw[tail] (G) -- (B);
		
	% Local vanishing paths
	\draw[localpath,patharrow=0.57] (B) -- (P);
		
	\draw[localpath,patharrow=0.67] (B) -- (Q);
		
	% Global vanishing paths after separating
	% the two copies of the common segment
	\draw[globalpath,patharrow=0.46] (G) .. controls (-3.45,0.25) and (-2.78,0.65) .. (P);
		
	\draw[globalpath,patharrow=0.34] (G) .. controls (-3.15,1.22) and (-1.60,1.44) .. (Q);
		
	% Global basepoint 
	\node[point,inner sep=2pt,label=left:$b$] at (G) {};
		
	% Local basepoint
	\node[point,fill=teal,inner sep=2pt] at (B) {};
		
	\node[teal,fill=white,inner sep=1pt] at (-2.75,0.64) {$b_s$};
		
	% Excluded boundary points
	\pic at (L) {cross};
	\pic at (2.35,0) {cross};
		
	% The leftmost boundary point
	\node[below left,red] at (L) {$a_s$};
		
	% Selected critical values
	\node[point,label=below:$c_{K,s}$] at (P) {};
		
	\node[point,label=below:$c_{K',s}$] at (Q) {};
		
	% Legend
	\begin{scope}[shift={(-6.5,-0.85)},font=\small]
			
	\draw[globalpath] (0,0) -- (0.72,0) node[right,black] {global vanishing paths};
			
	\draw[localpath] (0,-0.47) -- (0.72,-0.47) node[right,black] {local vanishing paths};
			
	\draw[tail] (0,-0.94) -- (0.72,-0.94) node[right,black] {$[b,b_s]$};
			
	\end{scope}
	\end{tikzpicture}
	\caption{The choice of the local basepoint $b_s\in\partial D_s$ and the global vanishing paths}
	\label{fig:local-vanishing-paths}
\end{figure}
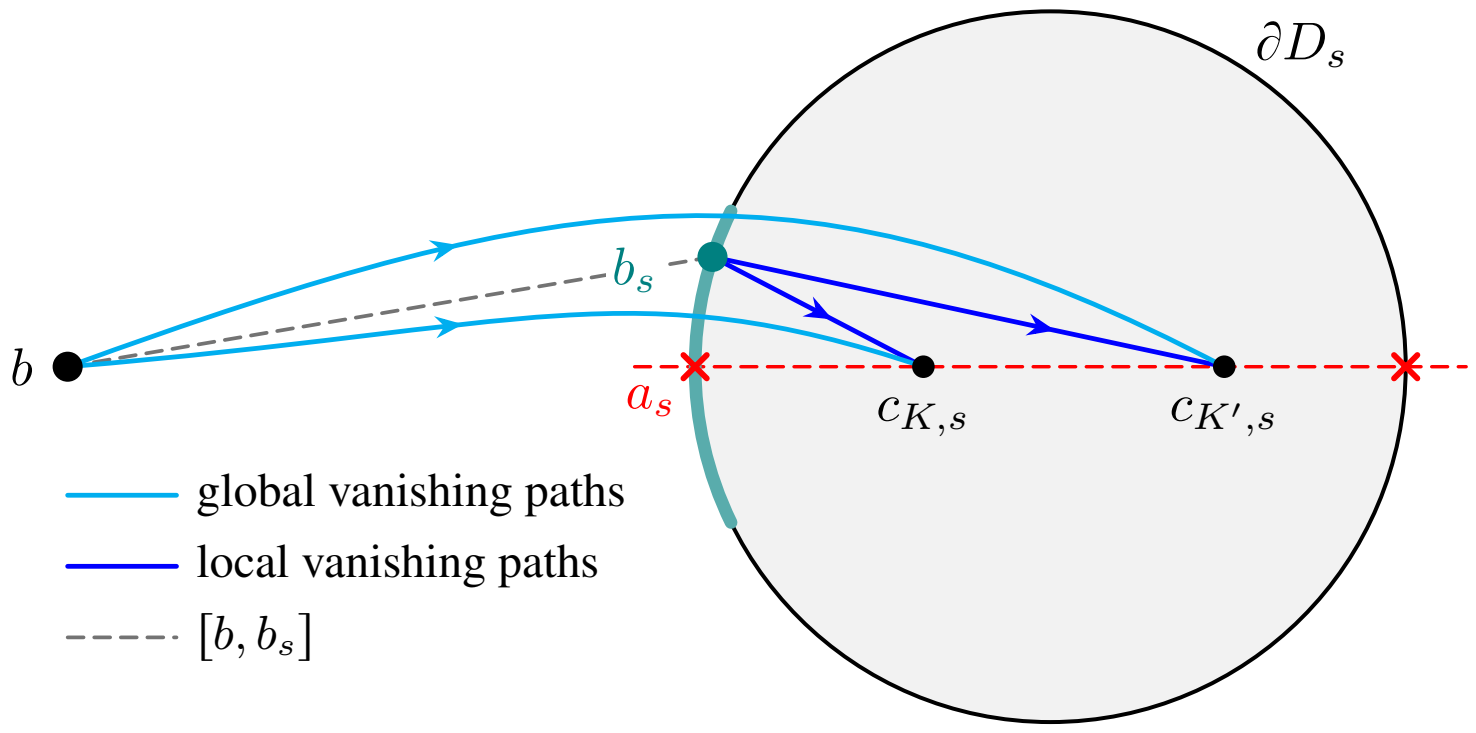

\paragraph{Step 4. Comparison of local and global vanishing cycles} Denote the critical values of $H_s$ in $s^{-1}S_\theta$ by $c_{K,s}$, where $K\in\mathcal{K}_\theta$. By Step 2, $\lim_{s\rightarrow0}c_{K,s}=-\frac{2n+1}{2n+2}$ for every $K\in\mathcal{K}_\theta$. Choose $\delta_s>0$ such that
\begin{equation}
\lim_{s\rightarrow0}\delta_s=0,\textrm{ }\max_{K\in\mathcal{K}_\theta}\left\vert c_{K,s}+\frac{2n+1}{2n+2}\right\vert<\delta_s,
\end{equation}
and let
\begin{equation}
D_s:=\left\{z\in\mathbb{C}\left\vert\left\vert z+\frac{2n+1}{2n+2}\right\vert\leq\delta_s\right.\right\}
\end{equation}
For sufficiently small $|s|>0$, $D_s\subset s^{-1}S_\theta$ and contains the critical values in $s^{-1}S_\theta$. Choose a regular basepoint $b_s\in\partial D_s$ sufficiently close to the leftmost point $a_s\in\partial D_s$ so that $b_s$ is not colinear with any two critical values $c_{K,s}$ and $c_{K',s}$ for $K,K'\in\mathcal{K}_\theta$. For each critical value $c_{K,s}$, let $\lambda_{K,s}^\mathrm{loc}$ be the oriented line segment from $b_s$ to $c_{K,s}$. These line segments are contained in $D_s$ and satisfy $\lambda_{K,s}^\mathrm{loc}\cap\lambda_{K',s}^\mathrm{loc}=\{b_s\}$ for $K\neq K'\in\mathcal{K}_\theta$. $\vec{\lambda}_s^\mathrm{loc}=(\lambda_{K,s}^\mathrm{loc})_{K\in\mathcal{K}_\theta}$ therefore defines a collection of vanishing paths in $D_s$, see Figure \ref{fig:local-vanishing-paths}. Moreover,
\begin{equation}
\mathrm{length}(\lambda_{K,s}^\mathrm{loc})\leq2\delta_s\rightarrow0.
\end{equation}
Consider the local and global regular fibers
\begin{equation}
X_{s,\varepsilon}:=H_s^{-1}(b_s)\cap B_{\varepsilon}(p),\textrm{ }\widehat{X}_s=H_s^{-1}(b_s).
\end{equation}
Using the same argument as in the proof of Lemma \ref{lemma:Morsi}, Step 4, one can show that the local vanishing cycles $V_{K,s}^\mathrm{loc}\subset\widehat{X}_s$ associated with the vanishing paths $\lambda_{K,s}^\mathrm{loc}$ are contained in the interior of $X_{s,\varepsilon}$.

\paragraph{Step 5. Comparison of the directed $A_\infty$-categories} We now show that the local and global $A_\infty$-structures on the vanishing cycles identified in Step 4 agree up to quasi-isomorphism. Choose a sufficiently large Liouville subdomain $M_s\subset\widehat{X}_s$ whose completion is $\widehat{X}_s$ such that $X_{s,\varepsilon}\subset\mathrm{int}(M_s)$. Since $H_s^{-1}(b_s)$ intersects $\partial B_\varepsilon(p)$ transversely, the restriction of the Liouville vector field of $M_s$ points strictly outwards along $\partial X_{s,\varepsilon}$, which shows that $X_{s,\varepsilon}\subset M_s$ is a Liouville subdomain. By \cite{kss}, Lemma 2.4, there is a quasi-equivalence between the Fukaya categories of the same collection of closed exact Lagrangians computed in $X_{s,\varepsilon}$ and $M_s$. Applying this result to the ordered collection of vanishing cycles $(V_{K,s}^\mathrm{loc})_{K\in\mathcal{K}_\theta}$, and passing to the directed $A_\infty$-subcategory, we obtain an equivalence between local and global Fukaya--Seidel categories.

Finally, let $b$ be the basepoint on the negative real axis in $s^{-1}S_\theta$, sufficiently far from the origin. By our choice of $b_s$, we may arrange that the line segment $[b,b_s]\subset s^{-1}S_\theta$ satisfies $[b,b_s]\cap D_s=\{b_s\}$. Here we use the fact that $b_s$ is sufficiently close to $a_s$. Concatenating $[b,b_s]$ with each of the local vanishing paths $\lambda_{K,s}^\mathrm{loc}$, we get a family of piecewise linear paths from the basepoint $b$ to the critical values contained in $D_s$. By replacing their common line segment $[b,b_s]$ with nearby pairwise disjoint copies according to the order of the local vanishing paths in $\vec{\lambda}_s^\mathrm{loc}$ and smoothing at the corners, we get a collection of smooth global vanishing paths $\vec{\lambda}_s=(\lambda_{K,s})_{K\in\mathcal{K}_\theta}$ which are contained in $s^{-1}S_\theta$.

The associated global vanishing cycles $V_{K,s}\subset H_s^{-1}(b)$ are obtained by applying symplectic parallel transports to the local vanishing cycles $V_{K,s}^\mathrm{loc}\subset H_s^{-1}(b_s)$ along the line segment from $b_s$ to $b$. The directed $A_\infty$-category associated to the ordered collection of vanishing cycles is unchanged up to quasi-equivalence. By Lemma \ref{lemma:independence}, the directed $A_\infty$-category associated to the choice of vanishing paths $\vec{\lambda}_s$ is quasi-equivalent to $\mathcal{B}_{r,\theta}$. Combining with what we have established in Step 3, we have
\begin{equation}
\mathcal{B}_{r,\theta}\simeq D^\mathit{perf}\mathcal{F}(w_n+v^2).
\end{equation}
\end{proof}

We are now at a position to prove the main result of this section.

\begin{proof}[Proof of Theorem \ref{theorem:sector}]
Let $F(\vec{e})$ be the weighted homogeneous polynomial in Lemma \ref{lemma:per}, and let $w_n(e_2,\cdots,e_n)=F|_{e_1=0}$. Choose $\theta>0$ so that it satisfies the genericity conditions of Lemmas \ref{lemma:per} and \ref{lemma:GT}. For each $K\in\mathcal{I}_n$, define $\mathcal{K}_\theta$ as in (\ref{eq:Ktheta}). By Lemma \ref{lemma:per}, the critical values $c_K(F)$ are non-zero and satisfy $c_{K+i}(F)=\zeta_ic_K(F)$ for each $i\in\mathbb{Z}_{2n+1}$. Since the sectors $\zeta_iS_\theta$ have pairwise disjoint interiors and no critical value lies on their boundaries, each $\mathbb{Z}_{2n+1}$ orbit in $\mathcal{I}_n$ contains precisely one element of $\mathcal{K}_\theta$. Moreover, by the choice of the perturbation $F$ of $F_0$ in Lemma \ref{lemma:per}, whenever $c_K=-\frac{2n+1}{2n+2}\sum_{i\in K}\zeta_i\neq0$, we have $c_K(F)\in S_\theta\Leftrightarrow c_K\in S_\theta$. This proves (i) and (ii).

Denote by $\mathcal{B}_{r,\theta}$ the directed $A_\infty$-category associated to the sector $S_\theta$. By Lemma \ref{lemma:independence}, we have an equivalence $\mathcal{B}_{r,\theta}\simeq\mathcal{B}_{0,\theta}$ for every $r\geq0$. Let $\Delta_K(F)\subset G_0^{-1}(S_\theta)$ be the Lefschetz thimbles fibered over the collection of vanishing paths $\vec{\lambda}_0$ as depicted in Figure \ref{fig:smoothed-sector-vanishing-path}, which generate $\mathcal{B}_{0,\theta}$. By Proposition \ref{proposition:general} and Lemma \ref{lemma:per}, there is an equivalence
\begin{equation}
\Phi_{F,\theta}:D^\mathit{perf}\mathcal{F}(F)\simeq\mathcal{W}_n,
\end{equation}
such that $\Phi_{F,\theta}(\Delta_K(F))\simeq L_K[\sigma_K]$ for some $\sigma_K\in\mathbb{Z}$, where $K\in\mathcal{K}_\theta$. Note that $\Phi_{F,\theta}$ restricts to an equivalence from $\mathcal{B}_{0,\theta}$ onto its image, which we denote by
\begin{equation}
\mathcal{B}_\theta=\mathrm{thick}\left(\left\{L_K\vert K\in\mathcal{K}_\theta\right\}\right).
\end{equation}
Now choose $r>0$ sufficiently large so that Lemma \ref{lemma:sing} applies, which gives $\mathcal{B}_{r,\theta}\simeq D^\mathit{perf}\mathcal{F}(w_n+v^2)$. Combining with Corollary \ref{corollary:stabilization}, we obtain
\begin{equation}
\mathcal{B}_\theta\simeq\mathcal{B}_{0,\theta}\simeq\mathcal{B}_{r,\theta}\simeq D^\mathit{perf}\mathcal{F}(w_n+v^2)\simeq D^\mathit{perf}\mathcal{F}(w_n),
\end{equation}
which proves (iii).
\end{proof}

\section{Interpolation between two collections}\label{section:WtoD}

In this section, we compare the triangulated subcategory $\mathcal{B}_\theta\subset\mathcal{W}_n$ with the derived category $D^b(\mathrm{Dyck}_n)$ of length-$n$ Dyck words. To do this, we need to replace the geometrically defined collection of objects $\left\{L_K\vert K\in\mathcal{K}_\theta\right\}$ with a combinatorial one. For any $\mathcal{K}\subset\mathcal{I}_n$ containing precisely one representative from each $\mathbb{Z}_{2n+1}$-orbit, define
\begin{equation}\label{eq:BK}
\mathcal{B}(\mathcal{K}):=\mathrm{thick}\left(\{L_K\vert K\in\mathcal{K}\}\right)\subset\mathcal{W}_n^\mathrm{op}.
\end{equation}
Our goal here is to construct a finite sequence
\begin{equation}
\mathcal{K}^{(0)},\cdots,\mathcal{K}^{(N)}\subset\mathcal{I}_n
\end{equation}
of representatives of $\mathbb{Z}_{2n+1}$-orbits, such that
\begin{itemize}
	\item[(i)] $\mathcal{K}^{(0)}=\mathcal{K}_\theta$.
	\item[(ii)] For every $0\leq r<N$, the two adjacent collections $\mathcal{K}^{(r)}$ and $\mathcal{K}^{(r+1)}$ differ by replacing a single representative with another representative in the same $\mathbb{Z}_{2n+1}$-orbit.
    \item[(iii)] The categories $\mathcal{B}\left(\mathcal{K}^{(r)}\right)$ and $\mathcal{B}\left(\mathcal{K}^{(r+1)}\right)$ satisfy the vanishing conditions of Theorem \ref{theorem:exceptional} in both directions (i.e. $\mathcal{B}\left(\mathcal{K}^{(r)}\right)$ can play the role of either $\mathcal{B}$ or $\mathcal{B}'$).
    \item[(iv)] We have
    \begin{equation}
    \mathcal{B}\left(\mathcal{K}^{(N)}\right)=\mathrm{thick}\left(\left\{L_{\alpha_{\vec{u}}}\vert\vec{u}\in\mathcal{I}_n^{\geq}\right\}\right),
    \end{equation}
    where, after a cyclic relabeling, $L_{\alpha_{\vec{u}}}\subset\mathrm{Sym}^n(D)$ is the product Lagrangian associated to a fan of arcs in the disc as introduced in Section \ref{section:exceptional}, and $\mathcal{I}_n^{\geq}\subset\mathcal{I}_n$ is the subset defined by
    \begin{equation}\label{eq:geq}
    \mathcal{I}_n^{\geq}=\left\{\vec{u}\in\mathbb{Z}^n\vert\vec{u}\in\mathcal{I}_n,u_i\geq2i\right\}.
    \end{equation}
\end{itemize}

\subsection{Two weights on arcs}

We shall introduce two weight functions on the set of arc indices $\mathbb{Z}_{2n+1}$. The first is determined by the critical values of the polynomial $f(x)=\frac{x^{2n+2}}{2n+2}-x$ and recovers the elements of $\mathcal{K}_\theta$ in Theorem \ref{theorem:sector}. The second is determined by a cyclic ordering of the arc indices and gives rise to the subset $\mathcal{I}_n^{\geq}$ defined by (\ref{eq:geq}).

\begin{definition}\label{definition:weight}
Let $\theta>0$ be chosen as in Theorem \ref{theorem:sector}, and let $\zeta=e^{\frac{2\pi\sqrt{-1}}{2n+1}}$. For each $i\in\mathbb{Z}_{2n+1}$, we introduce the following two weights.
\begin{itemize}
	\item[(i)] The cosine weight of $\alpha_i$ is
	\begin{equation}
    \mathrm{cw}_i:=\mathrm{Re}(-e^{-\sqrt{-1}\theta}\zeta^i)=-\cos\left(\frac{2\pi i}{2n+1}-\theta\right).
	\end{equation}
    \item[(ii)] The residue weight of $\alpha_i$ is the unique integer $\mathrm{rw}_i\in\{0,\cdots,2n\}$ satisfying
    \begin{equation}
    \mathrm{rw}_i\equiv i-\left\lfloor\frac{3n}{2}\right\rfloor-1\textrm{ }(\mathrm{mod}\textrm{ }2n+1).
    \end{equation}
\end{itemize}
For $t\in[0,1]$, define the interpolated weight of $\alpha_i$ by
\begin{equation}
\mathrm{wt}_i(t):=(1-t)\mathrm{cw}_i+t\mathrm{rw}_i.
\end{equation}
For every $K\in\mathcal{I}_n$, define its total weight by
\begin{equation}
\mathrm{wt}(K,t):=\sum_{i\in K}\mathrm{wt}_i(t).
\end{equation}
A selection at $t$ is a subset $\mathcal{K}_t\subset\mathcal{I}_n$ containing precisely one representative from each $\mathbb{Z}_{2n+1}$ orbit, such that
\begin{equation}
\mathrm{wt}(K,t)\geq\mathrm{wt}(K+j,t)
\end{equation}
for every $K\in\mathcal{K}_t$ and every $j\in\mathbb{Z}_{2n+1}$.
\end{definition}

\begin{lemma}\label{lemma:cosine}
Let $i,j\in\mathbb{Z}_{2n+1}$ and $k\in\{1,\cdots2n\}$. Suppose
\begin{equation}
R\hom_{\mathcal{W}_1^\mathrm{op}}\left(\alpha_i,\mathbb{S}_1^{-k-1}(\alpha_j)\right)\neq0,
\end{equation}
where $\mathbb{S}_1^{-1}$ is the Serre functor on $\mathcal{W}_1^\mathrm{op}$. Then the cosine weights satisfy
\begin{equation}
\mathrm{cw}_i+\mathrm{cw}_j\leq\mathrm{cw}_{i+k}+\mathrm{cw}_{j-k},
\end{equation}
where all subscripts are taken modulo $2n+1$. Moreover, equality holds if and only if $j=i+k$ in $\mathbb{Z}_{2n+1}$.
\end{lemma}
\begin{proof}
By Serre duality, we have
\begin{equation}
R\hom_{\mathcal{W}_1^\mathrm{op}}\left(\alpha_i,\mathbb{S}_1^{-k-1}(\alpha_j)\right)\simeq R\hom_{\mathcal{W}_1^\mathrm{op}}\left(\mathbb{S}_1^{-k}(\alpha_j),\alpha_i\right)^\ast\neq0.
\end{equation}
Consider the clockwise rotation of $\mathbb{C}$ by $\frac{2k\pi}{2n+1}$, which we denote by $\phi_{-k}:\mathbb{C}\rightarrow\mathbb{C}$. Let $\Gamma_j\subset\mathbb{C}$ denote the union of the two lifts of the ray $-\frac{2n+1}{2n+2}\zeta^j+e^{\sqrt{-1}\theta}\mathbb{R}_{\geq0}$ which meet at the critical point $\zeta^j$, so that $\alpha_i$ is the truncation of $\Gamma_i$ to a sufficiently large disc $D_R$. We claim that
\begin{equation}\label{eq:int}
\Gamma_i\cap\phi_{-k}(\Gamma_j)\neq\emptyset.
\end{equation}
To prove this claim, we examine the asymptotic directions of the endpoints of these arcs.

The asymptotic direction of the branch in the inverse image of $f$ labeled $i\in\mathbb{Z}_{2n+2}$ is $\vartheta_i=\frac{\theta+2\pi i}{2n+2}$ modulo $2\pi$. By Theorem \ref{theorem:DJL}, the Serre functor $\mathbb{S}_1^k$ acts, up to a grading shift, by clockwise rotation through $k$ free intervals. Thus an endpoint with label $i$ is sent to an endpoint with label $i-k$ modulo $2n+2$. On the other hand, the rotation $\phi_{-k}$ sends the asymptotic direction $\vartheta_i$ to
\begin{equation}
\vartheta_i-\frac{2k\pi}{2n+1}=\vartheta_{i-k}-\frac{2\pi k}{(2n+1)(2n+2)}.
\end{equation}
Since $1\leq k<2n+1$, we have $0<\frac{2\pi k}{(2n+1)(2n+2)}<\frac{\pi}{n+1}$, it follows that
\begin{equation}
\vartheta_{i-k-1}<\vartheta_i-\frac{2k\pi}{2n+1}<\vartheta_{i-k}.
\end{equation}
To make the comparison precise, choose the stops at angular positions $\vartheta_i+\frac{\varepsilon\pi}{n+1}$, where $i\in\mathbb{Z}_{2n+2}$ and $0<\varepsilon<1-\frac{k}{2n+1}$. With this choice, the free interval $I_{i-k}$ parametrizes the arguments strictly between $\vartheta_{i-k-1}+\frac{\varepsilon\pi}{n+1}$ and $\vartheta_{i-k}+\frac{\varepsilon\pi}{n+1}$. We have
\begin{equation}
\vartheta_{i-k-1}+\frac{\varepsilon\pi}{n+1}<\vartheta_i-\frac{2k\pi}{2n+1}<\vartheta_{i-k}<\vartheta_{i-k}+\frac{\varepsilon\pi}{n+1}.
\end{equation}
Since all these inequalities are strict, they remain valid for the actual endpoints on a sufficiently large truncating circle. It follows that the truncated arc $\phi_{-k}(\Gamma_j)$ has the following properties.
\begin{itemize}
	\item[(i)] Its endpoint labels coincide with those of $\mathbb{S}_1^{-k}(\alpha_j)$.
	\item[(ii)] In every free interval containing the endpoints of both $\phi_{-k}(\Gamma_j)$ and $\Gamma_i$, the endpoint of $\phi_{-k}(\Gamma_j)$ lies before the endpoint of $\Gamma_i$ in the counterclockwise order.
\end{itemize}
Let $u',v'\in\mathbb{Z}_{2n+2}$ be the endpoint labels of $\mathbb{S}_1^{-k}(\alpha_j)$, and let $u,v\in\mathbb{Z}_{2n+2}$ be those of $\alpha_i$. By Lemma \ref{lemma:int}, we have $\#\left(\{u,v\}\cap[u',v')\right)=1$. By the relative positions of the endpoints established above, this means that exactly one endpoint of $\Gamma_i$ lies on the counterclockwise boundary arc between the two endpoints of $\phi_{-k}(\Gamma_j)$. Hence the endpoints of the two truncated arcs alternate along the boundary of the disc, so they must intersect in the interior of the disc. This proves the claim (\ref{eq:int}).

Choose $\xi\in\Gamma_i\cap\phi_{-k}(\Gamma_j)$, then $\xi\in\Gamma_i$, $e^{\frac{2k\sqrt{-1}\pi}{2n+1}}\xi\in\Gamma_j$. By definition of $\Gamma_i$ and $\Gamma_j$, there exist $r,s\geq0$ such that
\begin{equation}
f(\xi)=-\left(\frac{2n+1}{2n+2}\right)\zeta^i+re^{\sqrt{-1}\theta},\textrm{ }f\left(e^{\frac{2k\sqrt{-1}\pi}{2n+1}}\xi\right)=-\left(\frac{2n+1}{2n+2}\right)\zeta^j+se^{\sqrt{-1}\theta}.
\end{equation}
It is easy to verify that $f\left(e^{\frac{2k\sqrt{-1}\pi}{2n+1}}\xi\right)=e^{\frac{2k\sqrt{-1}\pi}{2n+1}}f(\xi)$, so
\begin{equation}
-\left(\frac{2n+1}{2n+2}\right)\zeta^i+re^{\sqrt{-1}\theta}=e^{-\frac{2k\sqrt{-1}\pi}{2n+1}}\left(-\left(\frac{2n+1}{2n+2}\right)\zeta^j+se^{\sqrt{-1}\theta}\right).
\end{equation}
Multiplying both sides by $\left(\frac{2n+2}{2n+1}\right)e^{-\sqrt{-1}\theta}$, we obtain
\begin{equation}\label{eq:UV}
-e^{-\sqrt{-1}\theta}\zeta^i+\left(\frac{2n+2}{2n+1}\right)r=e^{-\frac{2k\sqrt{-1}\pi}{2n+1}}\left(-e^{-\sqrt{-1}\theta}\zeta^j+\left(\frac{2n+2}{2n+1}\right)s\right).
\end{equation}
Since $e^{\frac{2k\sqrt{-1}\pi}{2n+1}}=\zeta^k$, we have
\begin{equation}
e^{\frac{2k\sqrt{-1}\pi}{2n+1}}\cdot(-e^{-\sqrt{-1}\theta}\zeta^j)=-e^{-\sqrt{-1}\theta}\zeta^{j-k},\textrm{ }e^{\frac{2k\sqrt{-1}\pi}{2n+1}}\cdot(-e^{-\sqrt{-1}\theta}\zeta^i)=-e^{-\sqrt{-1}\theta}\zeta^{i+k}.
\end{equation}
Taking the real parts of (\ref{eq:UV}) gives
\begin{equation}\label{eq:id1}
\mathrm{cw}_i+\left(\frac{2n+2}{2n+1}\right)r=\mathrm{cw}_{j-k}+\left(\frac{2n+2}{2n+1}\right)s\cos\left(\frac{2k\pi}{2n+1}\right).
\end{equation}
Multiplying (\ref{eq:UV}) by $e^{\frac{2k\sqrt{-1}\pi}{2n+1}}$ and taking real parts gives
\begin{equation}\label{eq:id2}
\mathrm{cw}_{i+k}+\left(\frac{2n+2}{2n+1}\right)r\cos\left(\frac{2k\pi}{2n+1}\right)=\mathrm{cw}_j+\left(\frac{2n+2}{2n+1}\right)s.
\end{equation}
Adding (\ref{eq:id1}) and (\ref{eq:id2}), we obtain
\begin{equation}
\mathrm{cw}_i+\mathrm{cw}_j-\mathrm{cw}_{i+k}-\mathrm{cw}_{j-k}=\left(\left(\frac{2n+2}{2n+1}\right)r+\left(\frac{2n+2}{2n+1}\right)s\right)\left(\cos\left(\frac{2k\pi}{2n+1}\right)-1\right)\leq0.
\end{equation}
Thus we have proved
\begin{equation}\label{eq:ineq}
\mathrm{cw}_i+\mathrm{cw}_j\leq\mathrm{cw}_{i+k}+\mathrm{cw}_{j-k}.
\end{equation}
Finally, since $1\leq k\leq 2n$, we have $\cos\left(\frac{2k\pi}{2n+1}\right)-1<0$. Thus equality holds only if $\left(\frac{2n+2}{2n+1}\right)r+\left(\frac{2n+2}{2n+1}\right)s=0$, which implies that $r=s=0$. In this case, (\ref{eq:UV}) gives $e^{-\sqrt{-1}\theta}\zeta^j=e^{-\sqrt{-1}\theta}\zeta^{i+k}$, hence $j=i+k$ in $\mathbb{Z}_{2n+1}$. Conversely, if $j=i+k$ in $\mathbb{Z}_{2n+1}$, it is clear that equality holds in (\ref{eq:ineq}).
\end{proof}

In order to describe the endpoints of the arcs in increasing order of their residue weights $\mathrm{rw}_i$, we choose
\begin{equation}\label{eq:order}
\left\lfloor\frac{3n}{2}\right\rfloor-2n,\cdots,\left\lfloor\frac{3n}{2}\right\rfloor
\end{equation}
as integer representatives of the arc indices in $\mathbb{Z}_{2n+1}$, and
\begin{equation}
\left\lfloor\frac{3n}{2}\right\rfloor-2n,\cdots,\left\lfloor\frac{3n}{2}\right\rfloor+1
\end{equation}
as integer representatives of the labels in $\mathbb{Z}_{2n+2}$ of the branches in the inverse image of $f$. For every integer $u$ satisfying $\left\lfloor\frac{3n}{2}\right\rfloor-2n\leq u\leq\left\lfloor\frac{3n}{2}\right\rfloor$, we have
\begin{equation}
\mathrm{rw}_{u\textrm{ mod }2n+1}=u-\left\lfloor\frac{3n}{2}\right\rfloor+2n.
\end{equation}
Consequently, the sequence
\begin{equation}
\alpha_{\left\lfloor\frac{3n}{2}\right\rfloor-2n},\cdots,\alpha_{\left\lfloor\frac{3n}{2}\right\rfloor},
\end{equation}
where the subscripts are understood as mod $2n+1$, is precisely the sequence of arcs arranged in increasing order of their residue weights.

\begin{lemma}\label{lemma:index}
With the above indexing conventions, the following statements hold.
\begin{itemize}
	\item[(i)] For every integer $u$ with $\left\lfloor\frac{3n}{2}\right\rfloor-2n\leq u<\left\lfloor\frac{3n}{2}\right\rfloor+1$, there is a unique integer $v(u)$ with $u<v(u)\leq\left\lfloor\frac{3n}{2}\right\rfloor+1$, such that
	\begin{equation}
	\alpha_u=(\!(u,v(u))\!).
	\end{equation}
    \item[(ii)] For every $1\leq\ell\leq2n+1$, the graph $\Gamma_\ell$ with vertex set
    \begin{equation}
    V(\Gamma_\ell)=\left\{\left\lfloor\frac{3n}{2}\right\rfloor+1-\ell,\cdots,\left\lfloor\frac{3n}{2}\right\rfloor+1\right\}
    \end{equation}
    and edge set
    \begin{equation}
    E(\Gamma_\ell)=\left\{(\!(u,v(u))\!)\left\vert\left\lfloor\frac{3n}{2}\right\rfloor+1-\ell\leq u<\left\lfloor\frac{3n}{2}\right\rfloor+1\right.\right\}
    \end{equation}
    is a tree. Equivalently, the last $\ell$ arcs in the increasing order of their residue weights form a tree on the $\ell+1$ consecutive branch labels $\left\lfloor\frac{3n}{2}\right\rfloor+1-\ell,\cdots,\left\lfloor\frac{3n}{2}\right\rfloor+1$.
\end{itemize}
\end{lemma}
\begin{proof}
We first prove (i). Recall from Lemma \ref{lemma:label} that for $0\leq i\leq n$,
\begin{equation}
\alpha_i=(\!(i,\max\{i+1,n+1-i\})\!),
\end{equation}
and that, for $1\leq i\leq n$, the endpoints of $\alpha_{2n+1-i}$ are obtained by negating both endpoint labels of $\alpha_i$ modulo $2n+2$. We consider three possible cases.
\begin{itemize}
	\item When $0\leq u\leq n$, by Lemma \ref{lemma:label}, $\alpha_u=(\!(u,v(u))\!)$. Since $u<\max\{u+1,n+1-u\}\leq\left\lfloor\frac{3n}{2}\right\rfloor+1$, (i) holds with
	\begin{equation}
	v(u)=\max\{u+1,n+1-u\}.
	\end{equation}
    \item When $n<u<\left\lfloor\frac{3n}{2}\right\rfloor+1$, we have $\max\{2n+2-u,u-n\}=2n+2-u$. It follows from Lemma \ref{lemma:label} that
    \begin{equation}
    \alpha_u=\alpha_{2n+1-u}=(\!(u,u+1)\!).
    \end{equation}
    Since $u<\left\lfloor\frac{3n}{2}\right\rfloor+1$, we have $u<u+1\leq\left\lfloor\frac{3n}{2}\right\rfloor+1$, so (i) holds with $v(u)=u+1$.
    \item When $\left\lfloor\frac{3n}{2}\right\rfloor-2n\leq u<0$, Lemma \ref{lemma:label} gives
    \begin{equation}
    \alpha_u=\alpha_{2n+1+u}=(\!(u,2n+2-\max\{1-u,n+1+u\})\!).
    \end{equation}
    To prove (i) holds for $v(u)=2n+2-\max\{1-u,n+1+u\}$, it remains to show that $0<2n+2-\max\{1-u,n+1+u\}\leq\left\lfloor\frac{3n}{2}\right\rfloor+1$. In fact, since $\max\{1-u,n+1+u\}=1+\max\{-u,n+u\}$, we have
    \begin{equation}
    \max\{1-u,n+1+u\}\geq1+\left\lceil\frac{n}{2}\right\rceil=2n+1-\left\lfloor\frac{3n}{2}\right\rfloor.
    \end{equation}
    Moreover, $\max\{1-u,n+1+u\}\leq n+1<2n+2$. Combining these inequalities yields
    \begin{equation}
    u<0<2n+2-\max\{1-u,n+1+u\}\leq\left\lfloor\frac{3n}{2}\right\rfloor+1.
    \end{equation}
\end{itemize}

We will prove (ii) by induction on $\ell$. For $\ell=1$, (i) implies that $\left\lfloor\frac{3n}{2}\right\rfloor<v\left(\left\lfloor\frac{3n}{2}\right\rfloor\right)\leq\left\lfloor\frac{3n}{2}\right\rfloor+1$. Hence $v\left(\left\lfloor\frac{3n}{2}\right\rfloor\right)=\left\lfloor\frac{3n}{2}\right\rfloor+1$. Therefore, $\Gamma_1$ consists of two vertices $\left\lfloor\frac{3n}{2}\right\rfloor$, $\left\lfloor\frac{3n}{2}\right\rfloor+1$ joined by a single edge. Suppose that $\Gamma_\ell$ is a tree for $1\leq\ell\leq2n$. By definition,
\begin{equation}
V(\Gamma_{\ell+1})=V(\Gamma_\ell)\cup\left\{\left\lfloor\frac{3n}{2}\right\rfloor-\ell\right\}
\end{equation}
and
\begin{equation}
E(\Gamma_{\ell+1})=E(\Gamma_\ell)\cup\left\{\left(\!\left(\left\lfloor\frac{3n}{2}\right\rfloor-\ell,v\left(\left\lfloor\frac{3n}{2}\right\rfloor-\ell\right)\right)\!\right)\right\}.
\end{equation}
By (i), $\left\lfloor\frac{3n}{2}\right\rfloor-\ell<v\left(\left\lfloor\frac{3n}{2}\right\rfloor-\ell\right)\leq\left\lfloor\frac{3n}{2}\right\rfloor+1$. Since $v\left(\left\lfloor\frac{3n}{2}\right\rfloor-\ell\right)$ is an integer, we obtain
\begin{equation}
v\left(\left\lfloor\frac{3n}{2}\right\rfloor-\ell\right)\in\left\{\left\lfloor\frac{3n}{2}\right\rfloor+1-\ell,\cdots,\left\lfloor\frac{3n}{2}\right\rfloor+1\right\}=V(\Gamma_\ell).
\end{equation}
Thus $\Gamma_{\ell+1}$ is obtained from the tree $\Gamma_\ell$ by adjoining one new vertex and connecting it to an existing vertex by a single edge, which shows that it is also a tree.
\end{proof}

We now prove an analogue of Lemma \ref{lemma:cosine} for residue weights.

\begin{lemma}\label{lemma:root}
Let $i,j\in\mathbb{Z}_{2n+1}$ and $k\in\{1,\cdots,2n\}$. Suppose
\begin{equation}
R\hom_{\mathcal{W}_1^\mathrm{op}}\left(\alpha_i,\mathbb{S}_1^{-k-1}(\alpha_j)\right)\neq0,
\end{equation}
then the residue weights satisfy
\begin{equation}
\mathrm{rw}_i+\mathrm{rw}_j\leq\mathrm{rw}_{i+k}+\mathrm{rw}_{j-k},
\end{equation}
where the subscripts are taken modulo $2n+1$.
\end{lemma}
\begin{proof}
Recall that $\mathrm{rw}_i$ is the unique integer satisfying $0\leq\mathrm{rw}_i\leq2n$, $\mathrm{rw}_i\equiv i-\left\lfloor\frac{3n}{2}\right\rfloor-1$ (mod $2n+1$). Consequently,
\begin{equation}
\mathrm{rw}_{i+k}=\begin{cases}
\mathrm{rw}_i+k, & \mathrm{rw}_i<2n+1-k, \\
\mathrm{rw}_i+k-2n-1, & \mathrm{rw}_i\geq2n+1-k.
\end{cases}
\end{equation}
and
\begin{equation}
\mathrm{rw}_{j-k}=\begin{cases}
\mathrm{rw}_j-k, & \mathrm{rw}_j\geq k,\\
\mathrm{rw}_j-k+2n+1, & \mathrm{rw}_j<k.
\end{cases}
\end{equation}
It follows that
\begin{equation}
\mathrm{rw}_{i+k}+\mathrm{rw}_{j-k}-\mathrm{rw}_i-\mathrm{rw}_j=(2n+1)\left(\mathbf{1}_{\{\mathrm{rw}_j<k\}}-\mathbf{1}_{\{\mathrm{rw}_i\geq2n+1-k\}}\right),
\end{equation}
where $\mathbf{1}_{\{P\}}$ denotes the indicator of a condition $P$, which takes the value $1$ if $P$ holds, and the value $0$ otherwise. In particular, $\mathrm{rw}_{i+k}+\mathrm{rw}_{j-k}<\mathrm{rw}_i+\mathrm{rw}_j$ holds if and only if $\mathrm{rw}_i\geq2n+1-k$ and $\mathrm{rw}_j\geq k$. To prove the lemma, it suffices to show that
\begin{equation}\label{eq:vanish}
\mathrm{rw}_i\geq2n+1-k\textrm{ and }\mathrm{rw}_j\geq k\Rightarrow R\hom_{\mathcal{W}_1^\mathrm{op}}\left(\alpha_i,\mathbb{S}_1^{-k-1}(\alpha_j)\right)=0.
\end{equation}

Relabel the consecutive branches $\left\lfloor\frac{3n}{2}\right\rfloor-2n,\cdots,\left\lfloor\frac{3n}{2}\right\rfloor+1$ in the inverse image of $f$ by $0,\cdots,2n+1$, respectively, preserving their counterclockwise cyclic order. Under this relabeling, Lemma \ref{lemma:index} implies that for every $i\in\mathbb{Z}_{2n+1}$, there exists an integer $t_i$ such that
\begin{equation}
\alpha_i=(\!(\mathrm{rw}_i,t_i)\!),\textrm{ where }0\leq\mathrm{rw}_i<t_i\leq2n+1.
\end{equation}
Assume that $\mathrm{rw}_i\geq2n+1-k$, $\mathrm{rw}_j\geq k$. We first determine the endpoint labels of $\mathbb{S}_1^{-k}(\alpha_i)$. Since $2n+1-k\leq\mathrm{rw}_i<t_i\leq2n+1$, both endpoint labels of $\alpha_i$ belong to $\{2n+1-k,\cdots,2n+1\}$. By Theorem \ref{theorem:DJL}, $\mathbb{S}_1^{-1}$ acts, up to a grading shift, by counterclockwise rotation through one free interval. Hence
\begin{equation}
\mathbb{S}_1^{-k}(\alpha_i)\cong(\!(\mathrm{rw}_i+k,t_i+k)\!)[\sigma]
\end{equation}
for some $\sigma\in\mathbb{Z}$, where the endpoint labels are taken modulo $2n+2$. Since
\begin{equation}
2n+1\leq\mathrm{rw}_i+k<t_i+k\leq 2n+1+k,
\end{equation}
both endpoint labels of $\mathbb{S}_1^{-k}(\alpha_i)$ belong, modulo $2n+2$, to the set $\{2n+1,0,1,\cdots,k-1\}$. On the other hand, the assumption $\mathrm{rw}_j\geq k$ gives $k\leq\mathrm{rw}_j<t_j\leq2n+1$, so $\alpha_j=(\!(\mathrm{rw}_j,t_j)\!)$, and the associated half-open cyclic interval satisfies
\begin{equation}
[\mathrm{rw}_j,t_j)=\{\mathrm{rw}_j,\mathrm{rw}_j+1,\cdots,t_j-1\}\subset\{k,k+1,\cdots,2n\}.
\end{equation}
Since
\begin{equation}
\{2n+1,0,1,\cdots,k-1\}\cap\{k,k+1,\cdots,2n\}=\emptyset,
\end{equation}
neither endpoint label of $\mathbb{S}_1^{-k}(\alpha_i)$ belongs to $[\mathrm{rw}_j,t_j)$.

It follows that
\begin{equation}
\#\left(\{\mathrm{rw}_i+k,t_i+k\}\cap[\mathrm{rw}_j,t_j)\right)=0.
\end{equation}
By Lemma \ref{lemma:int}, we get $R\hom_{\mathcal{W}_1^\mathrm{op}}\left(\alpha_j,\mathbb{S}_1^{-k}(\alpha_i)\right)=0$. By Serre duality and the fact that $\mathbb{S}_1$ is an autoequivalence, we have proved (\ref{eq:vanish}), hence the lemma.
\end{proof}

\subsection{Selections and interpolation}

We combine the inequalities established in Lemmas \ref{lemma:cosine} and \ref{lemma:root} to obtain a necessary condition for the non-vanishing of morphisms between the products of arcs and their images under the Serre functor in the opposite Fukaya category $\mathcal{W}_n^\mathrm{op}$. This will be important for the vanishing conditions required by Theorem \ref{theorem:exceptional}.

\begin{lemma}\label{lemma:nonvan}
Let $t\in[0,1)$ and let $K,J\in\mathcal{I}_n$. Suppose that $K$ and $J$ maximize the weight function in their respective translation orbits, i.e.
\begin{equation}
\mathrm{wt}(K,t)\geq\mathrm{wt}(K+r,t),\textrm{ }\mathrm{wt}(J,t)\geq\mathrm{wt}(J+r,t)
\end{equation}
for every $r\in\mathbb{Z}_{2n+1}$. The translation orbits of $K$ and $J$ are allowed to coincide.

Let $\mathbb{S}_n$ be the Serre functor on $\mathcal{W}_n$, then for every $1\leq k\leq2n$,
\begin{equation}
R\hom_{\mathcal{W}_n^\mathrm{op}}\left(L_K,\mathbb{S}_n^{-k-1}(L_J)\right)\neq0
\end{equation}
only if $J=K+k$. Moreover, if $R\hom_{\mathcal{W}_n^\mathrm{op}}\left(L_K,\mathbb{S}_n^{-k-1}(L_J)\right)\neq0$, then there exists an integer $\sigma\in\mathbb{Z}$ such that
\begin{equation}
R\hom_{\mathcal{W}_n^\mathrm{op}}\left(L_K,\mathbb{S}_n^{-k-1}(L_J)\right)\simeq\Bbbk[-\sigma].
\end{equation}
\end{lemma}
\begin{proof}
Suppose that $R\hom_{\mathcal{W}_n^\mathrm{op}}\left(L_K,\mathbb{S}_n^{-k-1}(L_J)\right)\neq0$, the proof consists of three steps.

\paragraph{Step 1. Existence of a bijection} By Theorem \ref{theorem:DJL}, the Serre functor $\mathbb{S}_n^{-1}$ on $\mathcal{W}_n^\mathrm{op}$ acts on a product of arcs by applying rotation to each factor simultaneously. Consequently, up to a grading shift,
\begin{equation}
\mathbb{S}_n^{-k-1}(L_J)\cong\prod_{j\in J}\mathbb{S}_1^{-k-1}(\alpha_j).
\end{equation}
It follows from the non-vanishing hypothesis and Lemma \ref{lemma:ab} that there exists a bijection $\varsigma:K\rightarrow J$ such that
\begin{equation}\label{eq:nonvan}
R\hom_{\mathcal{W}_1^\mathrm{op}}\left(\alpha_i,\mathbb{S}_1^{-k-1}\left(\alpha_{\varsigma(i)}\right)\right)\neq0
\end{equation}
for every $i\in K$. Fix any bijection $\varsigma:K\rightarrow J$ satisfying (\ref{eq:nonvan}).

\paragraph{Step 2. Application of the weight inequalities} For each $i\in K$, applying Lemma \ref{lemma:cosine} to the pair $(i,\varsigma(i))$ gives
\begin{equation}\label{eq:cw}
\mathrm{cw}_i+\mathrm{cw}_{\varsigma(i)}\leq\mathrm{cw}_{i+k}+\mathrm{cw}_{\varsigma(i)-k}.
\end{equation}
Moreover, equality in (\ref{eq:cw}) implies $\varsigma(i)=i+k$. Similarly, applying Lemma \ref{lemma:root} to the same pair gives
\begin{equation}\label{eq:rw}
\mathrm{rw}_i+\mathrm{rw}_{\varsigma(i)}\leq\mathrm{rw}_{i+k}+\mathrm{rw}_{\varsigma(i)-k}.
\end{equation}
Recall from Definition \ref{definition:weight} that $\mathrm{wt}_i(t)=(1-t)\mathrm{cw}_i+t\mathrm{rw}_i$. Multiplying (\ref{eq:cw}) by $1-t$ and (\ref{eq:rw}) by $t$, and adding up the resulting inequalities, we get
\begin{equation}\label{eq:wt}
\mathrm{wt}_i(t)+\mathrm{wt}_{\varsigma(i)}(t)\leq\mathrm{wt}_{i+k}(t)+\mathrm{wt}_{\varsigma(i)-k}(t).
\end{equation}
Taking the sum of (\ref{eq:wt}) over $i\in K$, and using the facts that
\begin{equation}
\sum_{i\in K}\mathrm{wt}_{\varsigma(i)}(t)=\mathrm{wt}(J,t),\textrm{ }\sum_{i\in K}\mathrm{wt}_{i+k}(t)=\mathrm{wt}(K+k,t),\textrm{ }\sum_{i\in K}\mathrm{wt}_{\varsigma(i)-k}(t)=\mathrm{wt}(J-k,t),
\end{equation}
we obtain
\begin{equation}\label{eq:leqwt}
\mathrm{wt}(K,t)+\mathrm{wt}(J,t)\leq\mathrm{wt}(K+k,t)+\mathrm{wt}(J-k,t).
\end{equation}

\paragraph{Step 3. Maximality forces equality} By assumption, $K$ and $J$ maximize the weight function. In particular, $\mathrm{wt}(K,t)\geq\mathrm{wt}(K+k,t)$, $\mathrm{wt}(J,t)\geq\mathrm{wt}(J-k,t)$. Combining with (\ref{eq:leqwt}), we conclude that
\begin{equation}\label{eq:eqwt}
\mathrm{wt}(K,t)+\mathrm{wt}(J,t)=\mathrm{wt}(K+k,t)+\mathrm{wt}(J-k,t).
\end{equation}
For each $i\in K$, define
\begin{equation}
\delta_i^\mathrm{cw}:=\mathrm{cw}_{i+k}+\mathrm{cw}_{\varsigma(i)-k}-\mathrm{cw}_i-\mathrm{cw}_{\varsigma(i)},
\end{equation}
\begin{equation}
\delta_i^\mathrm{rw}:=\mathrm{rw}_{i+k}+\mathrm{rw}_{\varsigma(i)-k}-\mathrm{rw}_i-\mathrm{rw}_{\varsigma(i)}.
\end{equation}
By (\ref{eq:cw}) and (\ref{eq:rw}), we have $\delta_i^\mathrm{cw}\geq0$, $\delta_i^\mathrm{rw}\geq0$. On the other hand, (\ref{eq:eqwt}) can be rewritten as
\begin{equation}
\sum_{i\in K}\left((1-t)\delta_i^\mathrm{cw}+t\delta_i^\mathrm{rw}\right)=0.
\end{equation}
Since every summand is nonnegative, we must have $(1-t)\delta_i^\mathrm{cw}+t\delta_i^\mathrm{rw}=0$ for every $i\in K$. Since $0\leq t<1$, this implies $\delta_i^\mathrm{cw}=0$ for every $i\in K$. In other words,
\begin{equation}
\mathrm{cw}_i+\mathrm{cw}_{\varsigma(i)}=\mathrm{cw}_{i+k}+\mathrm{cw}_{\varsigma(i)-k}
\end{equation}
for every $i\in K$. By Lemma \ref{lemma:cosine}, we obtain $\varsigma(i)=i+k$ for every $i\in K$. Since $\varsigma:K\rightarrow J$ is surjective, $J=\varsigma(K)=K+k$.

The preceding argument applies to every bijection $\varsigma:K\rightarrow J$ satisfying (\ref{eq:nonvan}). It follows that any such bijection must be the translation map $\varsigma_k(i)=i+k$. Existence of such a bijection is established in Step 1. Applying Lemma \ref{lemma:ab}, (ii) finishes the proof.
\end{proof}

For any $K\in\mathcal{I}_n$, recall from Definition \ref{definition:weight} that $\mathrm{wt}(K,1)=\sum_{i\in K}\mathrm{rw}_i$. Let
\begin{equation}
\vec{u}(K)=(u_1,\cdots,u_n)
\end{equation}
be the unique strictly increasing tuple satisfying $\{u_1,\cdots,u_n\}=\{\mathrm{rw}_i\vert i\in K\}$. We call $\vec{u}(K)$ the \textit{tuple of residue positions} of $K$. In particular, $0\leq u_1<\cdots<u_n\leq2n$ and $\mathrm{wt}(K,1)=\sum_{i=1}^nu_i$. Define
\begin{equation}
\mathcal{I}_n^{\geq}:=\left\{\vec{u}\in\mathbb{Z}^n\vert0\leq u_1<\cdots<u_n\leq2n,u_i\geq2i\textrm{ for }1\leq i\leq n\right\}
\end{equation}
as in (\ref{eq:geq}). Note that $\mathcal{I}_n^{\geq}$ is an upper order ideal in the componentwise ordered poset of strictly increasing $n$-tuples with entries in $\{0,\cdots,2n\}$.

\begin{lemma}\label{lemma:max}
We have the following.
\begin{itemize}
	\item[(i)] Every $\mathbb{Z}_{2n+1}$-orbit in $\mathcal{I}_n$ contains a unique representative maximizing the weight function $\mathrm{wt}(\cdot,1)$.
	\item[(ii)] A $K\in\mathcal{I}_n$ with $\vec{u}(K)=(u_1,\cdots,u_n)$ maximizes $\mathrm{wt}(\cdot,1)$ in the $\mathbb{Z}_{2n+1}$-orbit if and only if $u_i\geq2i$ for $1\leq i\leq n$. Consequently, the map $K\mapsto\vec{u}(K)$ induces a bijection between the set of residue weight maximizers and $\mathcal{I}_n^{\geq}$.
\end{itemize}
\end{lemma}
\begin{proof}
For every integer $l$ with $1\leq l\leq2n$, consider $K-l=\{i-l\vert i\in K\}$. By definition, we have
\begin{equation}
\mathrm{rw}_{i-l}=\begin{cases}
\mathrm{rw}_i-l, & \mathrm{rw}_i\geq l, \\
\mathrm{rw}_i-l+2n+1, & \mathrm{rw}_i<l.
\end{cases}
\end{equation}
It follows that an arc whose residue position is $u_i$ has residue position
\begin{equation}
\begin{cases}
u_i-l, & u_i\geq l, \\
u_i-l+2n+1, & u_i<l,
\end{cases}
\end{equation}
after translation by $-l$. Define
\begin{equation}
N_K(l):=\#\left\{i\in\{1,\cdots,n\}\vert u_i<l\right\}.
\end{equation}
By definition, we have
\begin{equation}\label{eq:ww}
\begin{split}
\mathrm{wt}(K-l,1)&=\sum_{u_i\geq l}(u_i-l)+\sum_{u_i<l}(u_i-l+2n+1) \\
&=\sum_{i=1}^nu_i-nl+(2n+1)N_K(l) \\
&=\mathrm{wt}(K,1)-nl+(2n+1)N_K(l).
\end{split}
\end{equation}

Suppose that for some $1\leq l\leq2n$, $\mathrm{wt}(K-l,1)=\mathrm{wt}(K,1)$, then by (\ref{eq:ww}), $(2n+1)N_K(l)=nl$. In particular, $2n+1$ divides $nl$, which means $2n+1$ divides $l$, which is impossible. Thus $w(K-l,1)\neq w(K,1)$ for every $1\leq l\leq2n$. Hence the restriction of $\mathrm{wt}(\cdot,1)$ to each $\mathbb{Z}_{2n+1}$-orbit attains its maximum at precisely one element. This proves (i).

A $K\in\mathcal{I}_n$ maximizes $\mathrm{wt}(\cdot,1)$ in its $\mathbb{Z}_{2n+1}$-orbit if and only if $w(K-l,1)<w(K,1)$ for all $1\leq l\leq2n$. Using (\ref{eq:ww}), this condition is equivalent to
\begin{equation}\label{eq:Nl}
(2n+1)N_K(l)<nl\textrm{ for }1\leq l\leq2n.
\end{equation}
We prove that (\ref{eq:Nl}) is equivalent to the inequalities $u_i\geq2i$ for $1\leq i\leq n$.

Suppose $K\in\mathcal{I}_n$ maximizes $\mathrm{wt}(\cdot,1)$ in its $\mathbb{Z}_{2n+1}$-orbit. Assume, towards a contradiction, that there exists some $i\in\{1,\cdots,n\}$ such that $u_i<2i$. Since the residue positions are strictly increasing, we have $u_1<\cdots<u_i<2i$. Consequently, $N_K(2i)\geq i$. Since $1\leq2i\leq2n$, we may apply (\ref{eq:ww}) with $l=2i$, which gives
\begin{equation}
\begin{split}
\mathrm{wt}(K-2i,1)-\mathrm{wt}(K,1)&=(2n+1)N_K(2i)-2ni \\
&\geq(2n+1)i-2ni>0,
\end{split}
\end{equation}
which contradicts the maximality of $K$. Therefore, $u_i\geq2i$ for every $1\leq i\leq n$.

Conversely, suppose that $u_i\geq2i$ for $1\leq i\leq n$. Fix an arbitrary integer $l$ with $1\leq l\leq2n$. If $N_K(l)=0$, then $(2n+1)N_K(l)-nl<0$. Suppose $N_K(l)\geq1$, then by definition $u_{N_K(l)}<l$. On the other hand, our assumption gives $u_{N_K(l)}\geq2N_K(l)$, so
\begin{equation}
2N_K(l)\leq u_{N_K(l)}<l.
\end{equation}
It follows that $2N_K(l)\leq l-1$, and we have
\begin{equation}
(2n+1)N_K(l)-nl\leq\frac{(2n+1)(l-1)}{2}-nl=\frac{l-2n-1}{2}<0.
\end{equation}
Thus, in either case $(2n+1)N_K(l)-nl<0$, and (\ref{eq:ww}) implies $\mathrm{wt}(K-l,1)<\mathrm{wt}(K,1)$ for any $1\leq l\leq2n$. This proves (ii).

Finally, the map $K\mapsto\vec{u}(K)$ is a bijection between $\mathcal{I}_n$ and the set of strictly increasing $n$-tuples with entries in $\{0,\cdots,2n\}$, whose inverse is given by $\vec{u}\mapsto\{\left\lfloor\frac{3n}{2}\right\rfloor+1+u_1,\cdots,\left\lfloor\frac{3n}{2}\right\rfloor+1+u_n\}$. By (ii), such a bijection restricts to a bijection between the set of residue weight maximizers and $\mathcal{I}_n^\geq$.
\end{proof}

\begin{proposition}\label{proposition:interpolation}
Let $\mathcal{K}_\theta$ be the set of orbit representatives as defined in (\ref{eq:Ktheta}), and let
\begin{equation}
\mathcal{K}_{\max}:=\left\{K\in\mathcal{I}_n\left\vert\vec{u}(K)\in\mathcal{I}_n^{\geq}\right.\right\}
\end{equation}
be the set of residue weight maximizers characterized in Lemma \ref{lemma:max}. For any set $\mathcal{K}\subset\mathcal{I}_n$ of representatives of the $\mathbb{Z}_{2n+1}$-orbits, let $\mathcal{B}(\mathcal{K})\subset\mathcal{W}_n^\mathrm{op}$ be the triangulated subcategory as defined in (\ref{eq:BK}). Then there exists a finite sequence $\mathcal{K}^{(0)},\cdots,\mathcal{K}^{(N)}$ of sets of $\mathbb{Z}_{2n+1}$-orbit representatives satisfying the following conditions.
\begin{itemize}
	\item[(i)] We have $\mathcal{K}^{(0)}=\mathcal{K}_\theta$, $\mathcal{K}^{(N)}=\mathcal{K}_{\max}$.
	\item[(ii)] For every $0\leq r\leq N-1$, there exist $J_r$ and $K_r$ belonging to the same $\mathbb{Z}_{2n+1}$ orbit such that $J_r\in\mathcal{K}^{(r)}$, $K_r\notin\mathcal{K}^{(r)}$ and
	\begin{equation}
	\mathcal{K}^{(r+1)}=\left(\mathcal{K}^{(r)}\setminus\{J_r\}\right)\cup\{K_r\}.
	\end{equation}
    Moreover, there exists $t_r\in[0,1)$ such that both $\mathcal{K}^{(r)}$ and $\mathcal{K}^{(r+1)}$ are selections at $t_r$ in the sense of Definition \ref{definition:weight}.
    \item[(iii)] The collections
    \begin{equation}
    \left\{L_K\left\vert K\in\mathcal{K}^{(r)}\right.\right\},\textrm{ }0\leq r\leq N
    \end{equation}
    are subcollections of a common exceptional collection in $\mathcal{W}_n^\mathrm{op}$.
    \item[(iv)] For every $0\leq r\leq N$, denote by $\mathcal{B}^{(r)}$ the subcategory $\mathcal{B}\left(\mathcal{K}^{(r)}\right)\subset\mathcal{W}_n^\mathrm{op}$, then
    \begin{equation}
    R\hom_{\mathcal{W}_n^\mathrm{op}}\left(\mathcal{B}^{(r)},\mathbb{S}_n^{-j}\left(\mathcal{B}^{(r)}\right)\right)=0\textrm{ for }2\leq j\leq2n+1.
    \end{equation}
    \item[(v)] Consider any two adjacent collections $\mathcal{K}^{(r)}$ and $\mathcal{K}^{(r+1)}$, in either order, and denote them by $\mathcal{K}$ and $\mathcal{K}'$. Suppose that $\mathcal{K}'=\left(\mathcal{K}\setminus\{J\}\right)\cup\{K\}$, where $J=K+m$ for some $1\leq m\leq 2n$, then
    \begin{equation}
    R\hom_{\mathcal{W}_n^\mathrm{op}}\left(L_K,\mathbb{S}_n^{-j}(\mathcal{B}(\mathcal{K}))\right)=0\textrm{ for }2\leq j\leq2n+1\textrm{ and }j\neq m+1.
    \end{equation}
    In particular, every pair of adjacent collections satisfies the vanishing hypotheses of Theorem \ref{theorem:exceptional} in both directions.
\end{itemize}
\end{proposition}
\begin{proof}
The proof consists of five steps.

\paragraph{Step 1. Identifications of the selections at $t=0$ and $1$} By Definition \ref{definition:weight}, at $t=0$ we have
\begin{equation}
\mathrm{wt}(K,0)=\sum_{i\in K}\mathrm{cw}_i=\mathrm{Re}\left(-e^{-\sqrt{-1}\theta}\sum_{i\in K}\zeta^i\right)=\left(\frac{2n+2}{2n+1}\right)\mathrm{Re}(e^{-\sqrt{-1}\theta}c_K),
\end{equation}
where $c_K=-\frac{2n+1}{2n+2}\sum_{i\in K}\zeta^i$ is the critical value corresponding to $K\in\mathcal{I}_n$. For every $m\in\mathbb{Z}_{2n+1}$, we have $c_{K+m}=\zeta^mc_K$. Consequently,
\begin{equation}
\mathrm{wt}(K+m,0)=\left(\frac{2n+2}{2n+1}\right)\mathrm{Re}(e^{-\sqrt{-1}\theta}\zeta^mc_K).
\end{equation}
Suppose first that $c_K\neq0$. Writing $c_K=\vert c_K\vert e^{\sqrt{-1}\vartheta_K}$, we have
\begin{equation}
\mathrm{wt}(K+m,0)=\frac{(2n+2)|c_K|}{2n+1}\cos\left(\vartheta_K+\frac{2m\pi}{2n+1}-\theta\right).
\end{equation}
The $2n+1$ complex numbers $e^{-\sqrt{-1}\theta}\zeta^mc_K$, $m\in\mathbb{Z}_{2n+1}$ are equally spaced on the circle of radius $|c_K|$. By the genericity assumption on $\theta>0$, exactly one of these complex numbers has argument belonging to $\left(-\frac{\pi}{2n+1},\frac{\pi}{2n+1}\right)$, which is precisely the one with maximal real part. It follows that the unique maximizer of $\mathrm{wt}(\cdot,0)$ in the $\mathbb{Z}_{2n+1}$-orbit of $K$ is the representative $K+m$ with $c_{K+m}\in S_\theta$. Suppose now that $c_K=0$, then $c_{K+m}=0$ for every $m\in\mathbb{Z}_{2n+1}$, hence $\mathrm{wt}(K+m,0)=0$. Thus every representative of this orbit maximizes $\mathrm{wt}(\cdot,0)$. In particular, we may choose the representative specified by Theorem \ref{theorem:sector}.

We have therefore proved that $\mathcal{K}_\theta$ is a selection at $t=0$. On the other hand, by Lemma \ref{lemma:max}, every $\mathbb{Z}_{2n+1}$-orbit has a unique maximizer at $t=1$, and the resulting set of maximizers is precisely $\mathcal{K}_{\max}$. Hence $\mathcal{K}_{\max}$ is the unique selection at $t=1$.

\paragraph{Step 2. Construction of a finite sequence of exchanges} For any $K\in\mathcal{I}_n$, consider the function
\begin{equation}
f_K:[0,1]\rightarrow\mathbb{R},\textrm{ }t\mapsto\mathrm{wt}(K,t).
\end{equation}
By definition, $f_K(t)=(1-t)\mathrm{wt}(K,0)+t\mathrm{wt}(K,1)$. In particular, it is an affine function of $t$. Let $K,J\in\mathcal{I}_n$ be two different subsets belonging to the same $\mathbb{Z}_{2n+1}$-orbit. By the proof of Lemma \ref{lemma:max}, $\mathrm{wt}(K,1)\neq\mathrm{wt}(J,1)$. It follows that the affine function $f_K(t)-f_J(t)$ is not identically zero, so the equation $\mathrm{wt}(K,t)=\mathrm{wt}(J,t)$ has at most one solution in $[0,1)$. Since there are only finitely many elements in $\mathcal{I}_n$, the set
\begin{equation}
\mathcal{E}:=\left\{t\in(0,1)\vert\mathrm{wt}(K,t)=\mathrm{wt}(J,t)\textrm{ for some }K\neq J\textrm{ belonging to the same }\mathbb{Z}_{2n+1}\textrm{-orbit}\right\}
\end{equation}
is finite. Write $\mathcal{E}=\{\tau_1,\cdots,\tau_s\}$, where
\begin{equation}
0=\tau_0<\tau_1<\cdots<\tau_s<\tau_{s+1}=1.
\end{equation}
For $0\leq i\leq s$, the relative order of the weights of the subsets belonging to any fixed $\mathbb{Z}_{2n+1}$-orbit is constant on the interval $(\tau_i,\tau_{i+1})$. In particular, the weight maximizing representative of each $\mathbb{Z}_{2n+1}$-orbit is unique and independent of $t$ in the interval. Denote the resulting selection by $\mathcal{J}_i$. We claim that $\mathcal{J}_i$ is a selection at every parameter value in the closed interval $[\tau_i,\tau_{i+1}]$. Indeed, if $K\in\mathcal{J}_i$, then $\mathrm{wt}(K,t)\geq\mathrm{wt}(K+m,t)$ for every $m\in\mathbb{Z}_{2n+1}$ and every $t\in(\tau_i,\tau_{i+1})$. By continuity, these inequalities remain valid at both endpoints. In particular,
\begin{itemize}
	\item Both $\mathcal{K}_\theta$ and $\mathcal{J}_0$ are selections at $t=0$.
	\item For every $1\leq i\leq s$, the sets $\mathcal{J}_{i-1}$ and $\mathcal{J}_i$ are both selections at $t=\tau_i$.
	\item Since the selection at $t=1$ is unique, we have $\mathcal{J}_s=\mathcal{K}_{\max}$.
\end{itemize}

We now explain how to pass from one selection to another at the same parameter value by changing one representative at a time. Let $\mathcal{J}$ and $\mathcal{J}'$ be two selections at $t\in[0,1)$. Suppose that they differ at precisely $q$ orbits $\mathcal{O}_1,\cdots,\mathcal{O}_q\subset\mathcal{I}_n$ of the $\mathbb{Z}_{2n+1}$-action. For each $1\leq i\leq q$, write $\mathcal{J}\cap\mathcal{O}_i=\{J_i\}$ and $\mathcal{J}'\cap\mathcal{O}_i=\{K_i\}$. Since both $\mathcal{J}$ and $\mathcal{J}'$ are selections at $t$, we have
\begin{equation}
\mathrm{wt}(J_i,t)=\mathrm{wt}(K_i,t)=\max_{O\in\mathcal{O}_i}\mathrm{wt}(O,t).
\end{equation}
Define $\mathcal{J}^{(0)}:=\mathcal{J}$ and inductively,
\begin{equation}
\mathcal{J}^{(i)}:=\left(\mathcal{J}^{(i-1)}\setminus\{J_i\}\right)\cup\{K_i\},\textrm{ }1\leq i\leq q.
\end{equation}
Each $\mathcal{J}^{(i)}$ is again a selection at $t$. Moreover, $\mathcal{J}^{(q)}=\mathcal{J}'$. Applying this construction successively to the sequence
\begin{equation}
\mathcal{K}_\theta,\mathcal{J}_0,\cdots,\mathcal{J}_s=\mathcal{K}_{\max}
\end{equation}
and omitting repeated collections yields a finite sequence $\mathcal{K}^{(0)},\cdots,\mathcal{K}^{(N)}$ satisfying (i) and (ii). Observe also that every collection in this sequence is a selection at some parameter $t<1$. In particular, $\mathcal{K}_{\max}$ is already a selection throughout the interval $(\tau_s,1)$.

\paragraph{Step 3. Exceptionality of the collections} By Proposition \ref{proposition:general} and Lemma \ref{lemma:per}, the objects $L_K$ for $K\in\mathcal{I}_n$ correspond, up to degree shifts, to the Lefschetz thimbles associated with a collection of parallel vanishing paths. It follows that these objects form an exceptional collection in the Fukaya category $\mathcal{W}_n$. Reversing the order of this exceptional collection gives rise to an exceptional collection in the opposite Fukaya category $\mathcal{W}_n^\mathrm{op}$. Since each collection $\left\{L_K\vert K\in\mathcal{K}^{(r)}\right\}$ is a subcollection of this exceptional collection, (iii) follows.

\paragraph{Step 4. Verification of the internal vanishing condition} Fix $0\leq r\leq N$. By Step 2, there exists $t\in[0,1)$ such that $\mathcal{K}^{(r)}$ is a selection at $t$. Let $K,J\in\mathcal{K}^{(r)}$ and $2\leq j\leq 2n+1$, we claim that
\begin{equation}\label{eq:van}
R\hom_{\mathcal{W}_n^\mathrm{op}}\left(L_K,\mathbb{S}_n^{-j}(L_J)\right)=0.
\end{equation}
Suppose that  $R\hom_{\mathcal{W}_n^\mathrm{op}}\left(L_K,\mathbb{S}_n^{-j}(L_J)\right)\neq0$. Since both $K$ and $J$ maximize the weight function $\mathrm{wt}(\cdot,t)$ in their respective $\mathbb{Z}_{2n+1}$-orbits, Lemma \ref{lemma:nonvan} implies that $J=K+j-1$. In particular, $K$ and $J$ belong to the same $\mathbb{Z}_{2n+1}$-orbit. Since $\mathcal{K}^{(r)}$ contains precisely one representative in each $\mathbb{Z}_{2n+1}$-orbit, we must have $J=K$, i.e. $K=K+j-1$. Since the $\mathbb{Z}_{2n+1}$-action on $\mathcal{I}_n$ is free, we have $j=1$, contradicting the assumption that $j\geq2$. We have therefore proved (\ref{eq:van}) for every $K,J\in\mathcal{K}^{(r)}$ and $2\leq j\leq 2n+1$. Since $\mathcal{B}^{(r)}$ is split-generated by $L_K$ for $K\in\mathcal{K}^{(r)}$, it follows from (\ref{eq:van}) that
\begin{equation}
R\hom_{\mathcal{W}_n^\mathrm{op}}\left(X,\mathbb{S}_n^{-j}(Y)\right)=0
\end{equation}
for any objects $X$ and $Y$ of $\mathcal{B}^{(r)}$. This proves (iv).

\paragraph{Step 5. Verification of the vanishing condition under an exchange} Let $\mathcal{K},\mathcal{K}'\subset\mathcal{I}_n$ be two adjacent collections such that $\mathcal{K}'=\left(\mathcal{K}\setminus\{J\}\right)\cup\{K\}$. Since $K$ and $J$ belong to the same $\mathbb{Z}_{2n+1}$-orbit and $K\neq J$, there exists a unique integer $1\leq m\leq2n$ such that $J=K+m$. By Step 2, there exists $t\in[0,1)$ such that both $\mathcal{K}$ and $\mathcal{K}'$ are selections at $t$. Let $I\in\mathcal{K}$ and $2\leq j\leq2n+1$, suppose that
\begin{equation}
R\hom_{\mathcal{W}_n^\mathrm{op}}\left(L_K,\mathbb{S}_n^{-j}(L_I)\right)\neq0.
\end{equation}
Since $K\in\mathcal{K}'$ and $I\in\mathcal{K}$, both $K$ and $I$ maximize the weight at $t$ in their respective $\mathbb{Z}_{2n+1}$-orbits, applying Lemma \ref{lemma:nonvan} we obtain $I=K+j-1$. Thus $I$ belongs to the $\mathbb{Z}_{2n+1}$-orbit of $K$. Since $J$ is the unique representative of this orbit in $\mathcal{K}$, we have $I=J$. It follows that $K+j-1=J=K+m$. By the freeness of the $\mathbb{Z}_{2n+1}$-action, $j-1\equiv m$ (mod $2n+1$). Since $1\leq j-1,m\leq2n$, we conclude that $j=m+1$. We have proved that
\begin{equation}
R\hom_{\mathcal{W}_n^\mathrm{op}}\left(L_K,\mathbb{S}_n^{-j}(L_I)\right)\neq0\Rightarrow I=J\textrm{ and }j=m+1.
\end{equation}
Consequently, $R\hom_{\mathcal{W}_n^\mathrm{op}}\left(L_K,\mathbb{S}_n^{-j}(L_I)\right)=0$ for every $I\in\mathcal{K}$ and every $2\leq j\leq2n+1$ with $j\neq m+1$. Passing to the thick triangulated subcategory generated by the objects $L_I$ implies
\begin{equation}
R\hom_{\mathcal{W}_n^\mathrm{op}}\left(L_K,\mathbb{S}_n^{-j}(\mathcal{B}(\mathcal{K}))\right)=0,\textrm{ where }2\leq j\leq2n+1,j\neq m+1.
\end{equation}
Finally, since both $\mathcal{K}$ and $\mathcal{K}'$ are selections at the same parameter value $t<1$, the argument is symmetric with respect to the two collections. This proves (v).
\end{proof}

We end this subsection by illustrating, in the case $n=3$, how the construction in Proposition \ref{proposition:interpolation} produces an exchange of representatives within a $\mathbb{Z}_{2n+1}$-orbit in $\mathcal{I}_n$, and how this exchange determines the integer $a$ in Theorem \ref{theorem:exceptional}.

\begin{example}\label{example:3}
When $n=3$, the residue weights introduced in Definition \ref{definition:weight} are given by
\begin{center}
	\begin{tabular}{c|c|c|c|c|c|c|c}
	$i$ & $5$ & $6$ & $0$ & $1$ & $2$ & $3$ & $4$ \\
	\hline
	$\mathrm{rw}_i$ & $0$ & $1$ & $2$ & $3$ & $4$ & $5$ & $6$
	\end{tabular}
\end{center}
Consider the subsets $K=\{2,3,4\}$ and $K'=K+1=\{3,4,5\}$ of $\{0,\cdots,6\}$. The residue positions and residue weights of the $\mathbb{Z}_{2n+1}$ orbit of $K$ are summarized in the following table.
\begin{center}
	\begin{tabular}{c|c|c|c}
		$r$ & $K+r$ & $\vec{u}(K+r)$ & $\mathrm{wt}(K+r,1)$ \\
		\hline
		$0$ & $\{2,3,4\}$ & $(4,5,6)$ & $15$ \\
		\hline
		$1$ & $\{3,4,5\}$ & $(0,5,6)$ & $11$ \\
		\hline
		$2$ & $\{4,5,6\}$ & $(0,1,6)$ & $7$ \\
		\hline
		$3$ & $\{0,5,6\}$ & $(0,1,2)$ & $3$ \\
		\hline
		$4$ & $\{0,1,6\}$ & $(1,2,3)$ & $6$ \\
		\hline
		$5$ & $\{0,1,2\}$ & $(2,3,4)$ & $9$ \\
		\hline
		$6$ & $\{1,2,3\}$ & $(3,4,5)$ & $12$
	\end{tabular}
\end{center}
It follows that $K$ is the unique maximizer of $\mathrm{wt}(\cdot,1)$ in its $\mathbb{Z}_7$-orbit. Note that this also follows from Lemma \ref{lemma:max}, since $\vec{u}(K)=(4,5,6)$ and $4\geq2$, $5\geq2\times2$, $6\geq 2\times3$. In particular, $K\in\mathcal{K}_{\max}$.

Let $\zeta=e^{\frac{2\sqrt{-1}\pi}{7}}$. The critical value of the critical point of $f^{(n)}$ labeled by $K$ is
\begin{equation}
c_K=-\frac{7}{8}(\zeta^2+\zeta^3+\zeta^4)=\frac{7}{8}\left(1+2\cos\frac{2\pi}{7}\right)e^{-\frac{\sqrt{-1}\pi}{7}}.
\end{equation}
More generally, for every $r\in\mathbb{Z}_7$,
\begin{equation}
c_{K+r}=\frac{7}{8}\left(1+2\cos\frac{2\pi}{7}\right)e^{\frac{(2r-1)\sqrt{-1}\pi}{7}}.
\end{equation}
By definition of the cosine weights,
\begin{equation}
\mathrm{wt}(K+r,0)=\left(1+2\cos\frac{2\pi}{7}\right)\cos\left(\frac{(2r-1)\pi}{7}-\theta\right).
\end{equation}
In particular, $\mathrm{wt}(K,0)=\left(1+2\cos\frac{2\pi}{7}\right)\cos\left(\frac{\pi}{7}+\theta\right)$, $\mathrm{wt}(K',0)=\left(1+2\cos\frac{2\pi}{7}\right)\cos\left(\frac{\pi}{7}-\theta\right)$. For sufficiently small $0<\theta<\frac{\pi}{7}$, we have $0<\frac{\pi}{7}-\theta<\frac{\pi}{7}+\theta<\frac{3\pi}{7}-\theta$. It follows that
\begin{equation}
\mathrm{wt}(K',0)>\mathrm{wt}(K,0)>\mathrm{wt}(J,0)
\end{equation}
for every $J\neq K,K'$ in the same $\mathbb{Z}_7$-orbit. Thus $K'$ is the unique maximizer of $\mathrm{wt}(\cdot,0)$ in its $\mathbb{Z}_7$-orbit. Consequently, $K'\in\mathcal{K}_\theta$.

For every $J\neq K,K'$ in the $\mathbb{Z}_7$-orbit of $K$ and $t\in[0,1]$, we have
\begin{equation}
\mathrm{wt}(K,t)-\mathrm{wt}(J,t)=(1-t)(\mathrm{wt}(K,0)-\mathrm{wt}(J,0))+t(\mathrm{wt}(K,1)-\mathrm{wt}(J,1))>0.
\end{equation}
Hence, throughout the interpolation between $\mathcal{K}_\theta$ and $\mathcal{K}_{\max}$ in Proposition \ref{proposition:interpolation}, the only possible maximizing representatives in the $\mathbb{Z}_7$-orbit are $K$ and $K'$. Let $\delta=\mathrm{wt}(K',0)-\mathrm{wt}(K,0)$, it is easy to find that $\delta=2\left(1+2\cos\frac{2\pi}{7}\right)\sin\frac{\pi}{7}\sin\theta$. On the other hand, $\mathrm{wt}(K',1)-\mathrm{wt}(K,1)=-4$. It follows that
\begin{equation}
\mathrm{wt}(K',t)-\mathrm{wt}(K,t)=\delta-(\delta+4)t.
\end{equation}
Let $t_\ast=\frac{\delta}{\delta+4}\in(0,1)$, we conclude that as $t$ increases from $0$ to $1$, the maximizing representative of the $\mathbb{Z}_7$-orbit changes exactly once at $t_\ast$, from $K'$ to $K$.

Recall that $\vec{u}(K')=(0,5,6)$, $\vec{u}(K)=(4,5,6)$. Relabel the branches $7,0,1,2,3,4,5,6$ in the inverse image of $f(z)=\frac{z^8}{8}-z$ by $0,1,2,3,4,5,6,7$, Lemma \ref{lemma:label} gives
\begin{equation}
\alpha_0=(\!(0,7)\!),\textrm{ }\alpha_4=(\!(4,5)\!),\textrm{ }\alpha_5=(\!(5,6)\!),\textrm{ }\alpha_6=(\!(6,7)\!).
\end{equation}
Thus $L_{K'}=\alpha_0\times\alpha_5\times\alpha_6$, $L_K=\alpha_4\times\alpha_5\times\alpha_6$. See the first two diagrams in Figure \ref{fig:arcs}.

In the proof of Theorem \ref{theorem:main}, we will traverse the interpolation in Proposition \ref{proposition:interpolation} in the reverse order, from $\mathcal{K}_{\max}$ to $\mathcal{K}_\theta$. For the $\mathbb{Z}_7$-orbit considered above, this replaces $L_K$ with $L_{K'}$. Since $K'=K+1$, we have $K=K'+6$, which implies $m=6$ in Proposition \ref{proposition:interpolation}, (v). Hence $a=7$ in Theorem \ref{theorem:exceptional}. Passing to the opposite category $\mathcal{W}_3^\mathrm{op}$ replaces $a$ by $a'=2$.
\end{example}

\subsection{Comparison with the objects associated to a fan of arcs}\label{section:comparison}

Relabel the branches $\left\lfloor\frac{3n}{2}\right\rfloor-2n,\cdots,\left\lfloor\frac{3n}{2}\right\rfloor+1$ in the inverse image of $f(z)=\frac{z^{2n+2}}{2n+2}-z$ by $0,\cdots,2n+1$, preserving their counterclockwise cyclic order. For each $0\leq i\leq2n$, denote by $\kappa_i$ the arc whose residue weight is $i$, i.e.
\begin{equation}
\kappa_i:=\alpha_{\left\lfloor\frac{3n}{2}\right\rfloor+1+i\textrm{ mod }2n+1}.
\end{equation}
By Lemma \ref{lemma:index}, there exists an integer $t_i$ with $i<t_i\leq2n+1$ such that $\kappa_i=(\!(i,t_i)\!)$. On the other hand, recall from Section \ref{section:exceptional} that the arcs in a fan are given by $\alpha_i=(\!(i,2n+1)\!)$, where $0\leq i<2n+1$. Choose pairwise disjoint representatives within each of the two families
\begin{equation}
(\kappa_0,\cdots,\kappa_{2n})\textrm{ and }(\alpha_0,\cdots,\alpha_{2n}).
\end{equation}
Let $\mathcal{I}_n$ be as in (\ref{eq:ind}), and equip it with the componentwise partial order $\vec{u}\leq\vec{v}$, i.e. $u_i\leq v_i$ for every $1\leq i\leq n$. For each $\vec{u}\in\mathcal{I}_n$, define
\begin{equation}
L_{\kappa_{\vec{u}}}:=\prod_{i=1}^n\kappa_{u_i},\textrm{ }L_{\alpha_{\vec{u}}}:=\prod_{i=1}^n\alpha_{u_i}.
\end{equation}
By construction, for every $K\in\mathcal{I}_n$, we have
\begin{equation}
L_{\kappa_{\vec{u}(K)}}\cong L_K
\end{equation}
up to a grading shift in $\mathcal{W}_n$, where $\vec{u}(K)$ is the tuple of residue positions.

Recall from Lemma \ref{lemma:max} that the tuples of residue positions of the maximizers of the residue weight form the upper order ideal $\mathcal{I}_n^{\geq}\subset\mathcal{I}_n$, so by definition
\begin{equation}\label{eq:Bmax}
\mathcal{B}_{\max}:=\mathcal{B}(\mathcal{K}_{\max})=\mathrm{thick}\left(\{L_{\kappa_{\vec{u}}}\vert\vec{u}\in\mathcal{I}_n^{\geq}\}\right).
\end{equation}
The following proposition identifies this subcategory with the thick subcategory generated by the objects $\left(L_{\alpha_{\vec{u}}}\right)_{\vec{u}\in\mathcal{I}_n^{\geq}}$.

\begin{proposition}\label{proposition:comparison}
With the notations above, the two collections of objects $\{L_{\kappa_{\vec{u}}}\vert\vec{u}\in\mathcal{I}_n^{\geq}\}$ and $\{L_{\alpha_{\vec{u}}}\vert\vec{u}\in\mathcal{I}_n^{\geq}\}$ generate the same thick subcategory of $\mathcal{W}_n^\mathrm{op}$, which is $\mathcal{B}_{\max}$.
\end{proposition}
\begin{proof}
The proof consists of four steps.

\paragraph{Step 1. Morphisms between individual arcs} Let $0\leq i,j\leq2n$. Recall that $\kappa_i=(\!(i,t_i)\!)$, $\alpha_j=(\!(j,2n+1)\!)$, where $i<t_i\leq2n+1$. By Lemma \ref{lemma:int}, we have
\begin{equation}\label{eq:ka}
R\hom_{\mathcal{W}_1^\mathrm{op}}(\kappa_i,\alpha_j)\neq0\Leftrightarrow\#\left(\{j,2n+1\}\cap[i,t_i)\right)=1.
\end{equation}
Since $i<t_i\leq2n+1$, we have $[i,t_i)=\{i,i+1,\cdots,t_i-1\}$. In particular, $2n+1\notin[i,t_i)$. It follows that $j\in[i,t_i)$, i.e. $i\leq j<t_i$.

\paragraph{Step 2. Morphisms between product arcs} We claim that for any $\vec{u},\vec{v}\in\mathcal{I}_n$, 
\begin{equation}\label{eq:uv}
R\hom_{\mathcal{W}_n^\mathrm{op}}(L_{\kappa_{\vec{u}}},L_{\alpha_{\vec{v}}})=0\textrm{ if }\vec{u}\nleq\vec{v},
\end{equation}
and
\begin{equation}\label{eq:uu}
R\hom_{\mathcal{W}_n^\mathrm{op}}(L_{\kappa_{\vec{u}}},L_{\alpha_{\vec{u}}})\simeq\Bbbk[-\sigma_{\vec{u}}]
\end{equation}
for some $\sigma_{\vec{u}}\in\mathbb{Z}$.

We first prove (\ref{eq:uv}). Suppose that $R\hom_{\mathcal{W}_n^\mathrm{op}}(L_{\kappa_{\vec{u}}},L_{\alpha_{\vec{v}}})\neq0$. By Lemma \ref{lemma:ab}, there exists a permutation $\varsigma\in S_n$ such that
\begin{equation}
R\hom_{\mathcal{W}_1^\mathrm{op}}\left(\kappa_{u_i},\alpha_{v_{\varsigma(i)}}\right)\neq0\textrm{ for all }1\leq i\leq n.
\end{equation}
Applying (\ref{eq:ka}), we obtain $u_i\leq v_{\varsigma(i)}<t_{u_i}$ for $1\leq i\leq n$. We show that this implies $\vec{u}\leq\vec{v}$. Fix $1\leq r\leq n$. For every $1\leq j\leq r$, the inequality $u_i\leq v_{\varsigma(i)}$ gives $u_{\varsigma^{-1}(j)}\leq v_j\leq v_r$. It follows that at least $r$ entries in $\vec{u}$ are less than or equal to $\vec{v}$. Since $u_1<\cdots<u_n$, we conclude that $u_r\leq v_r$. Since $r$ is arbitrary, we have proved $\vec{u}\leq\vec{v}$, and therefore (\ref{eq:uv}).

We then prove (\ref{eq:uu}). Since $u_i<t_{u_i}$, (\ref{eq:ka}) implies that $R\hom_{\mathcal{W}_1^\mathrm{op}}(\kappa_{u_i},\alpha_{u_i})\neq0$ for every $1\leq i\leq n$. Let $\varsigma\in S_n$ be any matching between the factors of $L_{\kappa_{\vec{u}}}$ and $L_{\alpha_{\vec{u}}}$. By (\ref{eq:ka}), we have $u_i\leq u_{\varsigma(i)}$ for every $1\leq i\leq n$. Since $\sum_{i=1}^n\left(u_{\varsigma(i)}-u_i\right)=0$ and every summand is non-negative, we conclude that $\varsigma$ is the identity. Now (\ref{eq:uu}) follows from Lemma \ref{lemma:ab}, (ii).

\paragraph{Step 3. Construction of an exact triangle relating $L_{\kappa_{\vec{u}}}$ and $L_{\alpha_{\vec{u}}}$} Since $\mathcal{I}_n^{\geq}\subset\mathcal{I}_n$ is an upper order ideal, we may choose a linear extension $\triangleleft$ of the componentwise partial order on $\mathcal{I}_n$ such that
\begin{equation}
\vec{v}\triangleleft\vec{u}\textrm{ for all }\vec{v}\in\mathcal{I}_n\setminus\mathcal{I}_n^{\geq}\textrm{ and }\vec{u}\in\mathcal{I}_n^{\geq}.
\end{equation}
By Theorem \ref{theorem:DJL}, (ii), the objects $L_{\alpha_{\vec{u}}}$, according to $\triangleleft$, form a full exceptional collection in $\mathcal{W}_n^\mathrm{op}$. For each $\vec{u}\in\mathcal{I}_n$, define
\begin{equation}
\mathcal{W}_{n,<\vec{u}}^\mathrm{op}:=\mathrm{thick}\left(\{L_{\alpha_{\vec{v}}}\vert\vec{v}\triangleleft\vec{u}\}\right),\textrm{ }\mathcal{W}_{n,>\vec{u}}^\mathrm{op}:=\mathrm{thick}\left(\{L_{\alpha_{\vec{v}}}\vert\vec{u}\triangleleft\vec{v}\}\right).
\end{equation}
We have a semiorthogonal decomposition
\begin{equation}
\mathcal{W}_n^\mathrm{op}=\left\langle\mathcal{W}_{n,<\vec{u}}^\mathrm{op},\langle L_{\alpha_{\vec{u}}}\rangle,\mathcal{W}_{n,>\vec{u}}^\mathrm{op}\right\rangle.
\end{equation}
We claim that there exists an exact triangle
\begin{equation}\label{eq:triangle4}
Z_{\vec{u}}\rightarrow L_{\kappa_{\vec{u}}}\xrightarrow{f_{\vec{u}}}L_{\alpha_{\vec{u}}}[\sigma_{\vec{u}}]\xrightarrow{[1]},
\end{equation}
such that $Z_{\vec{u}}$ is an object of $\mathcal{W}_{n,>\vec{u}}^\mathrm{op}$. In fact, it follows from (\ref{eq:uu}) that we can choose a non-zero morphism $f_{\vec{u}}:L_{\kappa_{\vec{u}}}\rightarrow L_{\alpha_{\vec{u}}}[\sigma_{\vec{u}}]$ and complete it to an exact triangle. To see that $Z_{\vec{u}}$ belongs to $\mathcal{W}_{n,>\vec{u}}^\mathrm{op}$, we first show that
\begin{equation}\label{eq:Zu}
R\hom_{\mathcal{W}_n^\mathrm{op}}(Z_{\vec{u}},L_{\alpha_{\vec{u}}})=0.
\end{equation} 
Applying the contravariant functor $R\hom_{\mathcal{W}_n^\mathrm{op}}\left(\cdot,L_{\alpha_{\vec{u}}}[\sigma_{\vec{u}}]\right)$ to (\ref{eq:triangle4}), we obtain an exact triangle
\begin{equation}
R\hom_{\mathcal{W}_n^\mathrm{op}}\left(L_{\alpha_{\vec{u}}}[\sigma_{\vec{u}}],L_{\alpha_{\vec{u}}}[\sigma_{\vec{u}}]\right)\xrightarrow{f_{\vec{u}}^\ast}R\hom_{\mathcal{W}_n^\mathrm{op}}\left(L_{\kappa_{\vec{u}}},L_{\alpha_{\vec{u}}}[\sigma_{\vec{u}}]\right)\rightarrow R\hom_{\mathcal{W}_n^\mathrm{op}}\left(Z_{\vec{u}},L_{\alpha_{\vec{u}}}[\sigma_{\vec{u}}]\right)\xrightarrow{[1]}.
\end{equation}
Since $L_{\alpha_{\vec{u}}}$ is exceptional, we have $R\hom_{\mathcal{W}_n^\mathrm{op}}\left(L_{\alpha_{\vec{u}}}[\sigma_{\vec{u}}],L_{\alpha_{\vec{u}}}[\sigma_{\vec{u}}]\right)\simeq\Bbbk$. Combining with (\ref{eq:uu}), we conclude that $f_{\vec{u}}^\ast$ is a quasi-isomorphism, which proves (\ref{eq:Zu}). Next, let $\vec{v}\triangleleft\vec{u}$. Since $\triangleleft$ is a linear extension of the componentwise order, we necessarily have $\vec{u}\nleq\vec{v}$. By (\ref{eq:uv}), $R\hom_{\mathcal{W}_n^\mathrm{op}}(L_{\kappa_{\vec{u}}},L_{\alpha_{\vec{v}}})=0$. Furthermore, exceptionality of $L_{\alpha_{\vec{u}}}$ gives $R\hom_{\mathcal{W}_n^\mathrm{op}}\left(L_{\alpha_{\vec{u}}}[\sigma_{\vec{u}}],L_{\alpha_{\vec{v}}}\right)=0$. Applying $R\hom_{\mathcal{W}_n^\mathrm{op}}(\cdot,L_{\alpha_{\vec{v}}})$ to (\ref{eq:triangle4}) gives
\begin{equation}\label{eq:Zv}
R\hom_{\mathcal{W}_n^\mathrm{op}}(Z_{\vec{u}},L_{\alpha_{\vec{v}}})=0\textrm{ for every }\vec{v}\triangleleft\vec{u}.
\end{equation}
Combining (\ref{eq:Zu}) and (\ref{eq:Zv}) proves that $Z_{\vec{u}}$ is an object of $\mathcal{W}_{n,>\vec{u}}^\mathrm{op}$.

\paragraph{Step 4. Descending induction} Write the elements of $\mathcal{I}_n^{\geq}$ in the chosen linear order as
\begin{equation}
\vec{u}_1\triangleleft\cdots\triangleleft\vec{u}_N.
\end{equation}
For every $1\leq r\leq N$, define
\begin{equation}
\mathcal{W}_n^\mathrm{op}(\kappa,r):=\mathrm{thick}\left(\{L_{\kappa_{\vec{u}_i}}\vert r\leq i\leq N\}\right),
\end{equation}
\begin{equation}
\mathcal{W}_n^\mathrm{op}(\alpha,r):=\mathrm{thick}\left(\{L_{\alpha_{\vec{u}_i}}\vert r\leq i\leq N\}\right).
\end{equation}
We prove by descending induction on $r$ that $\mathcal{W}_n^\mathrm{op}(\kappa,r)=\mathcal{W}_n^\mathrm{op}(\alpha,r)$. Since $\vec{u}_N$ is the last element of $\mathcal{I}_n^{\geq}$, by Theorem \ref{theorem:DJL}, (ii) we have $\mathcal{W}^\mathrm{op}_{n,>\vec{u}_N}=0$. Since $Z_{\vec{u}_N}$ lies in $\mathcal{W}_{n,>\vec{u}_N}^\mathrm{op}$ by Step 3, we have $Z_{\vec{u}_N}=0$. The exact triangle (\ref{eq:triangle4}) therefore gives an isomorphism
\begin{equation}
L_{\kappa_{\vec{u}_N}}\cong L_{\alpha_{\vec{u}_N}}[\sigma_{\vec{u}_N}].
\end{equation}
Thus $\mathcal{W}_n^\mathrm{op}(\kappa,N)=\mathcal{W}_n^\mathrm{op}(\alpha,N)$. Suppose that $\mathcal{W}_n^\mathrm{op}(\kappa,r+1)=\mathcal{W}_n^\mathrm{op}(\alpha,r+1)$ for some $1\leq r<N$. Since all elements of $\mathcal{I}_n^{\geq}$ occur at the end of the chosen linear ordering $\triangleleft$, $Z_{\vec{u}_r}$ is an object of $\mathcal{W}_n^\mathrm{op}(\kappa,r+1)=\mathcal{W}_n^\mathrm{op}(\alpha,r+1)$. Consider the exact triangle
\begin{equation}
Z_{\vec{u}_r}\rightarrow L_{\kappa_{\vec{u}_r}}\rightarrow L_{\alpha_{\vec{u}_r}}[\sigma_{\vec{u}_r}]\xrightarrow{[1]}.
\end{equation}
Since both $Z_{\vec{u}_r}$ and $L_{\kappa_{\vec{u}_r}}$ belong to $\mathcal{W}_n^\mathrm{op}(\kappa,r)$, we have that $L_{\alpha_{\vec{u}_r}}$ is an object of $\mathcal{W}_n^\mathrm{op}(\kappa,r)$. Together with the induction hypothesis, this yields $\mathcal{W}_n^\mathrm{op}(\alpha,r)\subset\mathcal{W}_n^\mathrm{op}(\kappa,r)$. Conversely, using the fact that both $Z_{\vec{u}_r}$ and $L_{\alpha_{\vec{u}_r}}$ belong to $\mathcal{W}_n^\mathrm{op}(\alpha,r)$, we get the inclusion in the reverse direction. Thus $\mathcal{W}_n^\mathrm{op}(\kappa,r)=\mathcal{W}_n^\mathrm{op}(\alpha,r)$. Taking $r=1$ finishes the proof.
\end{proof}

\begin{figure}[htbp]
	\centering
	\resizebox{\linewidth}{!}{%
	\begin{tikzpicture}[line cap=round,line join=round,ordinary/.style={draw=black!30,line width=0.7pt},chosen/.style={draw=blue,line width=1pt},stopmark/.style={draw=black,fill=white,line width=0.5pt}]
	\def\discRadius{1.95}
			
	%------------------------------------------------
	% The boundary of the stopped disc
	%------------------------------------------------
			
	\newcommand{\DiscFrame}{%
	% Boundary circle
	\draw[black!65,line width=0.65pt] (0,0) circle (\discRadius);
				
	\foreach \i in {0,...,7}{
					
	% Labels of the free boundary intervals
	\node at ({90+45*\i}:2.32)
	{$I_{\i}$};
					
	% Stops between consecutive free intervals
	\draw[stopmark] ({112.5+45*\i}:\discRadius)circle[radius=1.6pt];
	}
	}
			
	%------------------------------------------------
	% Smooth properly embedded arcs
	%
	% Arguments:
	% #1 = drawing style
	% #2 = first free interval
	% #3 = angular offset at the first endpoint
	% #4 = second free interval
	% #5 = angular offset at the second endpoint
	%------------------------------------------------
			
	\newcommand{\DrawDiscArc}[5]{%
	\pgfmathsetmacro{\angA}{90+45*(#2)+(#3)}
	\pgfmathsetmacro{\angB}{90+45*(#4)+(#5)}
				
	% Radial control points for the Bezier curve
	\pgfmathsetmacro{\ctrlRadius}{\discRadius*(4/(1+abs(sin((\angA-\angB)/2)))-1)/3}
				
	\draw[#1] (\angA:\discRadius) .. controls (\angA:\ctrlRadius) and (\angB:\ctrlRadius) .. (\angB:\discRadius);
	}
			
	%------------------------------------------------
	% The family C_0,...,C_6
	%
	% The two arguments determine the styles
	% of C_0 and C_4, respectively.
	%------------------------------------------------
			
	\newcommand{\DrawTree}[2]{%
				
	% C_0
	\DrawDiscArc{#1}{0}{0}{7}{11}
				
	% C_1
	\DrawDiscArc{ordinary}{1}{0}{7}{0}
				
	% C_2
	\DrawDiscArc{ordinary}{2}{0}{6}{0}
				
	% C_3
	\DrawDiscArc{ordinary}{3}{0}{5}{0}
				
	% C_4
	\DrawDiscArc{#2}{4}{0}{5}{-11}
				
	% C_5
	\DrawDiscArc{chosen}{5}{11}{6}{-11}
				
	% C_6
	\DrawDiscArc{chosen}{6}{11}{7}{-11}
	}
			
	%------------------------------------------------
	% First diagram: Sector representative
	%------------------------------------------------
			
	\begin{scope}
				
	\DiscFrame
				
	% Highlight C_0, C_5 and C_6
	\DrawTree{chosen}{ordinary}
				
	\node at (0,-3.00)
	{sector};
				
	\end{scope}
			
	%------------------------------------------------
	% Second diagram: Residue representative
	%------------------------------------------------
			
	\begin{scope}[xshift=5.55cm]
				
	\DiscFrame
				
	% Highlight C_4, C_5 and C_6
	\DrawTree{ordinary}{chosen}
				
	\node at (0,-3.00)
	{residues};
				
	\end{scope}
			
	%------------------------------------------------
	% Third diagram: Star collection
	%------------------------------------------------
			
	\begin{scope}[xshift=11.10cm]
				
	\DiscFrame
				
	% The arcs D_0,...,D_3
	\foreach \i in {0,1,2,3}{\DrawDiscArc{ordinary}{\i}{0}{7}{5*(3-\i)}}
				
	% Highlight D_4, D_5 and D_6
	\foreach \i in {4,5,6}{\DrawDiscArc{chosen}{\i}{0}{7}{5*(3-\i)}}
				
	\node at (0,-3.00)
	{fan};
				
    \end{scope}
			
	\end{tikzpicture}%
	}
	\caption{The exchange of representatives and the comparison with the star collection for $n=3$. The blue arcs represent the factors of the indicated product, while the grey arcs represent the remaining members of the corresponding arc system.}
	\label{fig:arcs}
\end{figure}
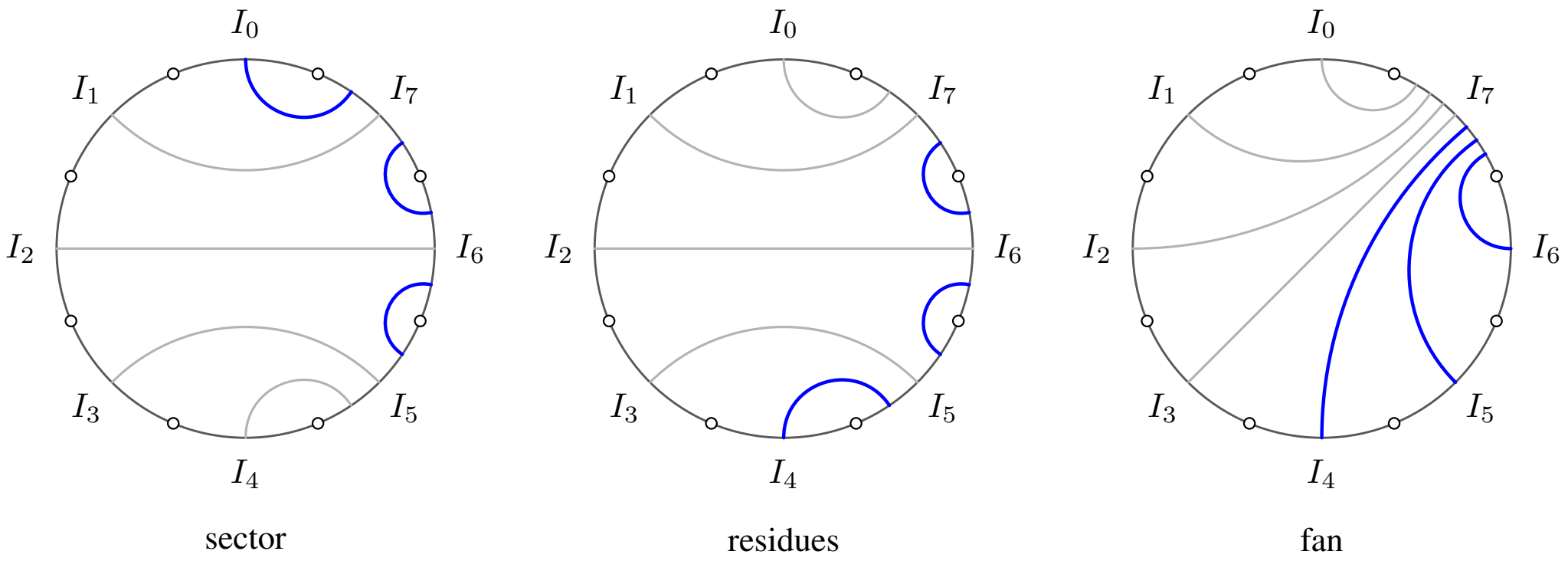

\begin{example}\label{example:3c}
Continuing the discussions in Example \ref{example:3}, we have $L_{\kappa_{\vec{u}(K)}}=L_K=(\!(4,5)\!)\times(\!(5,6)\!)\times(\!(6,7)\!)$ under the labeling convention at the beginning of this section. On the other hand, the corresponding arcs in the fan are $\alpha_4=(\!(4,7)\!)$, $\alpha_5=(\!(5,7)\!)$, $\alpha_6=(\!(6,7)\!)$. See Figure \ref{fig:arcs}.
\end{example}

\section{The Dyck projectives and proof of the main theorem}\label{section:proj}

In this section, we finish the proof of Theorem \ref{theorem:main} by identifying the category $\mathcal{B}_{\max}$ defined in (\ref{eq:Bmax}) with the derived category of modules over the Dyck words, and then applying Theorem \ref{theorem:exceptional}. Throughout this section, we assume $n\geq3$.

\subsection{Higher Auslander algebras and lattice paths}\label{section:Auslander}

Recall from Section \ref{section:exceptional} that the product Lagrangian $L_{\alpha_{\vec{u}}}$ indexed by $\vec{u}=(u_1,\cdots,u_n)$ with $0\leq u_1<\cdots<u_n\leq2n$ corresponds in the convention of \cite{djlt} to the strictly increasing tuple
\begin{equation}\label{eq:omega}
\vec{\omega}=(\omega_1,\cdots,\omega_n),\textrm{ }\omega_i=2n+1-u_{n+1-i}.
\end{equation}
In particular, $1\leq\omega_1<\cdots<\omega_n\leq2n+1$. Denote by
\begin{equation}
\mathcal{P}_n:=\left\{\vec{\omega}\in\mathbb{Z}^n\vert1\leq\omega_1<\cdots<\omega_n\leq2n+1\right\}
\end{equation}
the set of such tuples. We recall the following definition from \cite{djlt}, Section 2, which is originally introduced in \cite{oth} as an equivalent definition of Iyama's higher Auslander algebras of type $A$ \cite{oic}.

\begin{definition}\label{definition:Auslander}
For $\vec{\omega},\vec{\omega}'\in\mathcal{P}_n$, we write $\vec{\omega}\preccurlyeq\vec{\omega}'$ if
\begin{equation}
\omega_1\leq\omega_1'<\omega_2\leq\omega_2'<\cdots<\omega_n\leq\omega_n'.
\end{equation}
Let $\mathcal{A}_n$ be the $\Bbbk$-linear category defined as follows.
\begin{itemize}
	\item[(i)] Its objects are elements of $\mathcal{P}_n$.
	\item[(ii)] For every pair of objects $\vec{\omega},\vec{\omega}'$, the morphism space is
	\begin{equation}
	\hom_{\mathcal{A}_n}(\vec{\omega},\vec{\omega}')=\begin{cases}
	\Bbbk\cdot f_{\vec{\omega},\vec{\omega}'} & \vec{\omega}\preccurlyeq\vec{\omega}', \\
	0 & \textrm{otherwise}.
	\end{cases}
	\end{equation}
    \item[(iii)] For $\vec{\omega}\preccurlyeq\vec{\omega}'$ and $\vec{\omega}'\preccurlyeq\vec{\omega}''$, composition of morphisms is defined by
    \begin{equation}
    f_{\vec{\omega}',\vec{\omega}''}\circ f_{\vec{\omega},\vec{\omega}'}=\begin{cases}
    f_{\vec{\omega},\vec{\omega}''} & \vec{\omega}\preccurlyeq\vec{\omega}'', \\
    0 & \textrm{otherwise}.
    \end{cases}
    \end{equation}
    \item[(iv)] $f_{\vec{\omega},\vec{\omega}}$ is the identity.
\end{itemize}
Let
\begin{equation}
A_n:=\bigoplus_{\vec{\omega},\vec{\omega}'\in\mathcal{P}_n}\hom_{\mathcal{A}_n}(\vec{\omega},\vec{\omega}')
\end{equation}
be the endomorphism algebra of $\mathcal{A}_n$. For $\vec{\omega}\in\mathcal{P}_n$, let $e_{\vec{\omega}}=f_{\vec{\omega},\vec{\omega}}$ be the corresponding idempotent. For any subset $\Omega\subset\mathcal{P}_n$, define $e_\Omega:=\sum_{\vec{\omega}\in\Omega}e_{\vec{\omega}}$.
\end{definition}

By Theorem \ref{theorem:DJL}, there is an equivalence
\begin{equation}
\Psi:\mathcal{W}_n\xrightarrow{\simeq}\mathit{Perf}(A_n)
\end{equation}
between the wrapped Fukaya category of the stopped Liouville domain $\left(\mathrm{Sym}^n(D),\Lambda^{(n)}\right)$ and the triangulated category of perfect modules over $A_n$, such that
\begin{equation}
\Psi(L_{\alpha_{\vec{u}}})=e_{\vec{\omega}}A_n,\textrm{ where }\omega_i=2n+1-u_{n+1-i}.
\end{equation}

Now let $\vec{u}\in\mathcal{I}_n^{\geq}$, we determine the labels of the projective modules corresponding to the generators of $\mathcal{B}_{\max}^\mathrm{op}\subset\mathcal{W}_n^\mathrm{op}$. For $1\leq i\leq n$, we have
\begin{equation}
u_{n+1-i}\geq2(n+1-i)\Leftrightarrow\omega_i\leq2i-1.
\end{equation}
Thus under the coordinate change $\vec{u}\mapsto\vec{\omega}$, $\mathcal{I}_n^{\geq}$ corresponds to the subset
\begin{equation}
\mathcal{P}_n^{\leq}:=\{\vec{\omega}\in\mathcal{P}_n\vert\omega_i\leq2i-1\textrm{ for every }1\leq i\leq n\}.
\end{equation}
It follows that
\begin{equation}
\mathcal{B}_{\max}^\mathrm{op}\simeq\mathrm{thick}\left(\{e_{\vec{\omega}}A_n\vert\vec{\omega}\in\mathcal{P}_n^{\leq}\}\right)=\mathrm{thick}(e_{\mathcal{P}_n^{\leq}}A_n).
\end{equation}

The following lemma identifies the poset $\mathcal{P}_n^{\leq}$ with the opposite poset of Dyck words.

\begin{lemma}\label{lemma:PDyck}
The following statements are true.
\begin{itemize}
	\item[(i)] $\mathcal{P}_n^{\leq}\subset\mathcal{P}_n$ is the closed interval
	\begin{equation}\label{eq:interval}
	[(1,2,\cdots,n),(1,3,\cdots,2n-1)].
	\end{equation}
    \item[(ii)] Let $\mathcal{L}_n$ be the set of lattice paths from $(0,0)$ to $(n,n+1)$ consisting of horizontal steps $H=(1,0)$ and vertical steps $V=(0,1)$, which remain weakly below the diagonal line segment joining $(0,0)$ to $(n,n+1)$. For each $\gamma\in\mathcal{L}_n$, let $\omega_i(\gamma)$ denote the position of its $i$-th horizontal step, i.e. if we write $\gamma$ as a word of $H$ and $V$, then the $i$-th $H$ appears as the $\omega_i(\gamma)$-th letter. Then the map
    \begin{equation}
    \begin{split}
    \mathcal{L}_n&\rightarrow\mathcal{P}_n^{\leq}, \\
    \gamma&\mapsto\left(\omega_1(\gamma),\cdots,\omega_n(\gamma)\right)
    \end{split}
    \end{equation}
    is a bijection.
    \item[(iii)] For every $\vec{\omega}\in\mathcal{P}_n^{\leq}$, let $d_{\vec{\omega}}$ be the word with $2n$ letters which are defined by
    \begin{equation}
    d_{\vec{\omega}}(i)=\begin{cases}
    \nearrow & i\in\{\omega_1,\cdots\omega_n\}, \\
    \searrow & i\notin\{\omega_1,\cdots\omega_n\}.
    \end{cases}
    \end{equation}
    Then $d_{\vec{\omega}}$ is a Dyck word of length $n$, and the map
    \begin{equation}\label{eq:psi}
    \begin{split}
    \psi:\mathcal{P}_n^{\leq}&\rightarrow\mathrm{Dyck}_n, \\
    \vec{\omega}&\mapsto d_{\vec{\omega}}
    \end{split}
    \end{equation}
    is an order-reversing bijection whose inverse is also order-reversing. In particular, there is a poset isomorphism $\mathcal{P}_n^{\leq}\cong\mathrm{Dyck}_n^\mathrm{op}$.
\end{itemize}
\end{lemma}
\begin{proof}
Let $\vec{\omega}_{\min}=(1,2,\cdots,n)$ and $\vec{\omega}_{\max}=(1,3,\cdots,2n-1)$. Since every $\vec{\omega}\in\mathcal{P}_n$ is a strictly increasing tuple of positive integers, we necessarily have $\omega_i\geq i$ for $1\leq i\leq n$. Equivalently, $\vec{\omega}\geq\vec{\omega}_{\min}$. On the other hand, by the definition of $\mathcal{P}_n^{\leq}$, $\omega_i\leq2i-1$ for every $1\leq i\leq n$, so $\vec{\omega}\leq\vec{\omega}_{\max}$. This proves (i).

Every lattice path from $(0,0)$ to $(n,n+1)$ has exactly $n$ horizontal steps and $n+1$ vertical steps. The total number of steps is therefore $2n+1$. Such a path is uniquely determined by the positions of its horizontal steps. Consequently, there is a bijection between the set of all such lattice paths and $\mathcal{P}_n$. We determine which tuples correspond to paths remaining weakly below the diagonal line segment joining $(0,0)$ and $(n,n+1)$, which has equation $y=\frac{n+1}{n}x$. Thus a lattice path remains weakly below the diagonal if and only if every vertex $(x,y)$ of the path satisfies 
\begin{equation}\label{eq:leq}
y\leq\frac{n+1}{n}x.
\end{equation}
Let $\gamma$ be a lattice path with horizontal step positions $\omega_1<\cdots<\omega_n$. Immediately before the $i$-th horizontal step, $\gamma$ has taken precisely $\omega_i-1$ steps, of which $i-1$ are horizontal. The number of vertical steps already taken is therefore $\omega_i-i$. It follows that the vertex immediately preceding the $i$-th horizontal step is $P_i=(i-1,\omega_i-i)$. We claim that $\gamma$ remains weakly below the diagonal line segment if and only if each of the vertices $P_1,\cdots,P_n$ satisfies (\ref{eq:leq}). To see this, note that along a vertical step the quantity  $y-\frac{n+1}{n}x$ increases, whereas along a horizontal segment it decreases. Its maximum is therefore attained either immediately before a horizontal step or at the final endpoint $(n,n+1)$, which lies on $y=\frac{n+1}{n}x$. For $1\leq i\leq n$, the condition (\ref{eq:leq}) at $P_i$ becomes
\begin{equation}
\omega_i-i\leq\left\lfloor\frac{(n+1)(i-1)}{n}\right\rfloor.
\end{equation}
Since $0\leq i-1\leq n-1$, we have $\left\lfloor\frac{(n+1)(i-1)}{n}\right\rfloor=i-1$, so $\omega_i\leq2i-1$. This proves (ii).

Let $\vec{\omega}\in\mathcal{P}_n^{\leq}$, and let $\gamma_{\vec{\omega}}$ be the corresponding lattice path in $\mathcal{L}_n$. Since $\omega_n\leq2n-1<2n+1$, the last step of $\gamma_{\vec{\omega}}$ is necessarily vertical. Delete this final step and replace each horizontal step $H$ by $\nearrow$, and each vertical step by $\searrow$. The resulting word $d_{\vec{\omega}}$ has length $2n$ and contains precisely $n$ occurrences of $\nearrow$ and $n$ occurrences of $\searrow$. Moreover, the positions of its up steps are precisely $\omega_1,\cdots,\omega_n$. We claim that $d_{\vec{\omega}}$ is a Dyck word. To prove this, it suffices to show that every prefix in $d_{\vec{\omega}}$ contains at least as many occurrences of $\nearrow$ as of $\searrow$. Since $P_i=(i-1,\omega_i-i)$, immediately before the $i$-th occurrence of $\nearrow$ in $d_{\vec{\omega}}$, there are exactly $i-1$ occurrences of $\nearrow$ and $\omega_i-i$ occurrences of $\searrow$. Since $\vec{\omega}\in\mathcal{P}_n^{\leq}$, we have $\omega_i-i\leq i-1$. Thus the height of $d_{\vec{\omega}}$ immediately before the $i$-th occurrence of $\nearrow$ is $(i-1)-(\omega_i-i)\geq0$. This proves that $d_{\vec{\omega}}\in\mathrm{Dyck}_n$. Conversely, let $d\in\mathrm{Dyck}_n$, and let $\omega_1<\cdots<\omega_n$ be the positions of its $\nearrow$ steps. The nonnegativity of the height immediately before its $i$-th $\nearrow$ step implies $\omega_i\leq2i-1$. Thus $\vec{\omega}\in\mathcal{P}_n^{\leq}$ and $\psi:\mathcal{P}_n^{\leq}\rightarrow\mathrm{Dyck}_n$ is a bijection.

For $\vec{\omega}\in\mathcal{P}_n^{\leq}$ and $0\leq r\leq2n$, define
\begin{equation}
N_{\vec{\omega}}(r):=\#\left\{i\vert\omega_i\leq r\right\}
\end{equation}
the number of occurrences of $\nearrow$ among the first $r$ letters of $d_{\vec{\omega}}$. The number of occurrences of $\searrow$ in the same prefix is $r-N_{\vec{\omega}}(r)$. Consequently, the height of the prefix of the first $r$ letters is
\begin{equation}\label{eq:N}
N_{\vec{\omega}}(r)-\left(r-N_{\vec{\omega}}(r)\right)=2N_{\vec{\omega}}(r)-r.
\end{equation}
Let $\vec{\omega},\vec{\omega}'\in\mathcal{P}_n^{\leq}$, and suppose $\vec{\omega}\leq\vec{\omega}'$ in the componentwise order, then $\omega_i\leq\omega_i'$ and we have $N_{\vec{\omega}}(r)\geq N_{\vec{\omega}'}(r)$. By (\ref{eq:N}), the height of the prefix of the first $r$ letters in $d_{\vec{\omega}}$ is no less than the height of the prefix of the first $r$ letters in $d_{\vec{\omega}'}$. By definition of the order $\leq_n$ on $\mathrm{Dyck}_n$, this means that $d_{\vec{\omega}'}\leq_nd_{\vec{\omega}}$. Conversely, suppose that $d_{\vec{\omega}'}\leq_nd_{\vec{\omega}}$, we have $N_{\vec{\omega}}(r)\geq N_{\vec{\omega}'}(r)$. In particular, taking $r=\omega_i'$, we have $N_{\vec{\omega}}(\omega_i')\geq N_{\vec{\omega}'}(\omega_i')=i$. Thus at least $i$ up steps $\nearrow$ of $d_{\vec{\omega}}$ occur among its first $\omega_i'$ letters, which implies $\omega_i\leq\omega_i'$. This proves that $\psi:\mathcal{P}_n^{\leq}\rightarrow\mathrm{Dyck}_n^\mathrm{op}$ is an isomorphism of posets.
\end{proof}

\begin{example}
Continuing the discussions in Examples \ref{example:3} and \ref{example:3c}, we illustrate the correspondence between the maximizers of the residue weights in $\mathcal{I}_3$ and the Dyck words in $\mathrm{Dyck}_3$. Each of the five $\mathbb{Z}_7$-orbits in $\mathcal{I}_3$ contains a unique subset $K$ maximizing $\mathrm{wt}(\cdot,1)$. The first column of the following table lists these five subsets. The second column records the tuple $\vec{u}(K)$ of residue positions in the order specified in Example \ref{example:3}. The third column gives the corresponding tuple $\vec{\omega}(K)$ as specified by (\ref{eq:omega}). The fourth column records the corresponding Dyck words under the map (\ref{eq:psi}) in Lemma \ref{lemma:PDyck}.
\begin{center}
\begin{tabular}{c|c|c|c}
$K$ & $\vec{u}(K)$ & $\vec{\omega}(K)$ & $\psi(K)$ \\
\hline
$\{0,2,4\}$ & $(2,4,6)$ & $(1,3,5)$ & $\nearrow\searrow\nearrow\searrow\nearrow\searrow$ \\
\hline
$\{0,3,4\}$ & $(2,5,6)$ & $(1,2,5)$ & $\nearrow\nearrow\searrow\searrow\nearrow\searrow$ \\
\hline
$\{1,2,4\}$ & $(3,4,6)$ & $(1,3,4)$ & $\nearrow\searrow\nearrow\nearrow\searrow\searrow$ \\
\hline
$\{1,3,4\}$ & $(3,5,6)$ & $(1,2,4)$ & $\nearrow\nearrow\searrow\nearrow\searrow\searrow$ \\
\hline
$\{2,3,4\}$ & $(4,5,6)$ & $(1,2,3)$ & $\nearrow\nearrow\nearrow\searrow\searrow\searrow$
\end{tabular}
\end{center}
\end{example}

The next theorem is due to Pan, see \cite{spr}, Theorem 4.4, Proposition 4.5 and Corollary 6.7, and Xing \cite{wxr}, Proposition 4.24. Note however that they work in the more general case of rational Dyck posets.

\begin{theorem}\label{theorem:Pan}
Let
\begin{equation}
P^{\leq}:=e_{\mathcal{P}_n^{\leq}}A_n
\end{equation}
be the associated projective right $A_n$-module, and let $\mathbb{S}_A$ denote the Serre functor of $\mathit{Perf}(A_n)$. Then we have the following.
\begin{itemize}
	\item[(i)] There is a $\Bbbk$-linear equivalence
	\begin{equation}
	\mathit{Perf}(e_{\mathcal{P}_n^{\leq}}A_ne_{\mathcal{P}_n^{\leq}})\simeq D^b(\mathcal{P}_n^{\leq})
	\end{equation}
    between triangulated categories, where the right-hand side is the bounded derived category of modules over the incidence algebra of the poset $\mathcal{P}_n^{\leq}$.
    \item[(ii)] The objects $\mathbb{S}_A(P^{\leq}),\cdots,\mathbb{S}_A^{2n+1}(P^{\leq})$ generate $\mathit{Perf}(A_n)$ as a thick triangulated category.
\end{itemize}
\end{theorem}
\begin{proof}
We explain how to deduce these facts from the results of Pan \cite{spr}. The proof is divided into three steps.

\paragraph{Step 1. Comparison of index conventions} We first explain the relationship between the notation for higher Auslander algebras used in \cite{spr} and that adopted in Definition \ref{definition:Auslander}. For positive integers $r\leq N$, let
\begin{equation}
\mathrm{os}_r(N):=\left\{(\omega_1,\cdots,\omega_r)\in\mathbb{Z}^r\vert1\leq\omega_1<\cdots<\omega_r\leq N\right\}.
\end{equation}
In the notation of \cite{spr}, the higher Auslander algebra $A_{N-r+1}^r$ has the set of idempotents indexed by $\mathrm{os}_r(N)$, with morphisms and compositions determined by the relations in (ii) and (iii) of Definition \ref{definition:Auslander}. In particular, by \cite{spr}, Definition 2.6 and Equation (29), we have $A_n=A_{n+2}^n$ and $\mathrm{os}_n(2n+1)=\mathcal{P}_n$.

\paragraph{Step 2. Identification of $e_{\mathcal{P}_n^{\leq}}A_ne_{\mathcal{P}_n^{\leq}}$} By Lemma \ref{lemma:PDyck}, $\mathcal{P}_n^{\leq}$ is identified with the closed interval (\ref{eq:interval}) in $\mathcal{P}_n$. Hence $\mathcal{P}_n^{\leq}$ satisfies the hypotheses of \cite{spr}, Theorem 4.4 and Proposition 4.5. Recall that Pan associates to every interval $\Omega\subset\mathcal{P}_n$ a sequence of $\Bbbk$-linear categories
\begin{equation}\label{eq:C}
\mathcal{C}_0(\Omega),\cdots,\mathcal{C}_{n-1}(\Omega),
\end{equation}
all having object set $\Omega$. For $0\leq j\leq n-1$, the morphism space $\hom_{\mathcal{C}_j(\Omega)}(\vec{\omega},\vec{\omega}')$ is $1$-dimensional precisely when
\begin{equation}\label{eq:i1}
\omega_i\leq\omega_i'\textrm{ for every }1\leq i\leq n
\end{equation}
and
\begin{equation}\label{eq:i2}
\omega_i'<\omega_{i+1}\textrm{ for every }1\leq i\leq j.
\end{equation}
Otherwise, $\hom_{\mathcal{C}_j(\Omega)}(\vec{\omega},\vec{\omega}')=0$. The composition is given by the corresponding outer-pair rule. In particular, when $j=0$, the inequalities (\ref{eq:i2}) are void, so $\mathcal{C}_0(\Omega)=\Bbbk\Omega$. When $j=n-1$, we have
\begin{equation}
\omega_1\leq\omega_1'<\omega_2\leq\omega_2'<\cdots<\omega_n\leq\omega_n',
\end{equation}
which is precisely $\vec{\omega}\preccurlyeq\vec{\omega}'$. It follows that $\mathcal{C}_{n-1}(\Omega)$ is the full subcategory of $\mathcal{A}_n$ on the objects indexed by $\Omega$, its endomorphism algebra is therefore $e_{\Omega}A_ne_{\Omega}$. \cite{spr}, Theorem 4.4 establishes a sequence of derived equivalences between the categories (\ref{eq:C}), and \cite{spr}, Proposition 4.5 identifies the final endomorphism algebra with $e_{\Omega}A_ne_{\Omega}$. It follows that
\begin{equation}\label{eq:corner}
D^b(\Omega)\simeq\mathit{Perf}(e_{\Omega}A_ne_{\Omega}).
\end{equation}
Note that \cite{spr} states the equivalence using left modules, taking the linear duality and passing to the opposite gives the corresponding equivalence for right modules. This proves (i).

\paragraph{Step 3. Identification of projective modules} In \cite{spr}, Pan considers the higher Auslander algebra $A_{b+1}^a$ and the set $\mathrm{Dyck}_{a,b}^{\leq}$ of lattice paths from $(0,0)$ to $(a,b)$ lying weakly below the line segment connecting $(0,0)$ to $(a,b)$. As in Lemma \ref{lemma:PDyck}, for any lattice path $\gamma\in\mathrm{Dyck}_{a,b}^{\leq}$, let $\vec{\omega}(\gamma)=(\omega_1(\gamma),\cdots,\omega_a(\gamma))$ be the increasing tuple recording the positions of its horizontal steps. The projective right module associated with $\gamma$ is $P_\gamma=e_{\vec{\omega}(\gamma)}A_{b+1}^a$.

We specialize to the case when $a=n$, $b=n+1$ and $\Omega=\mathcal{P}_n^{\leq}$. By Lemma \ref{lemma:PDyck}, the map
\begin{equation}
\begin{split}
\mathrm{Dyck}_{n,n+1}^{\leq}&\rightarrow\mathcal{P}_n^{\leq} \\
\gamma&\mapsto\vec{\omega}(\gamma)
\end{split}
\end{equation}
is a bijection. Consequently,
\begin{equation}
\bigoplus_{\gamma\in\mathrm{Dyck}_{n,n+1}^{\leq}}P_\gamma\cong\bigoplus_{\vec{\omega}\in\mathcal{P}_n^{\leq}}e_{\vec{\omega}}A_n=P^{\leq}.
\end{equation}
Since $n$ and $n+1$ are coprime, (ii) now follows from \cite{spr}, Corollary 6.7.
\end{proof}

\begin{remark}
When $\Omega=\mathcal{P}_n$, the equivalence (\ref{eq:corner}) recovers a special case of Gottesman’s derived equivalence \cite{tgf}, since $\mathcal{P}_n$, when equipped with the componentwise partial order, is isomorphic to the lattice of order ideals of the product of two chains of cardinalities $n$ and $n+1$.
\end{remark}

\subsection{Passing from the fan to the sector}

We now translate Theorem \ref{theorem:Pan} into the geometric setting of the partially wrapped Fukaya category.

\begin{proposition}\label{proposition:maxD}
We have the following.
\begin{itemize}
	\item[(i)] There is a triangle equivalence
	\begin{equation}
	\mathcal{B}_{\max}\simeq D^b(\mathrm{Dyck}_n).
	\end{equation}
    \item[(ii)] $\mathcal{B}_{\max}$ admits a tilting generator.
    \item[(iii)] The first $2n+1$ translates of $\mathcal{B}_{\max}$ under the Serre functor $\mathbb{S}_n^{-1}$ on $\mathcal{W}_n^\mathrm{op}$ generate $\mathcal{W}_n^\mathrm{op}$ as a thick triangulated category, i.e.
    \begin{equation}
    \mathrm{thick}\left(\left\{\left.\mathbb{S}_n^{-i}(\mathcal{B}_{\max})\right\vert 0\leq i\leq 2n\right\}\right)=\mathcal{W}_n^\mathrm{op}.
    \end{equation}
\end{itemize}
\end{proposition}
\begin{proof}
The proof has four steps.

\paragraph{Step 1. Identification of $\mathcal{B}_{\max}^\mathrm{op}$ with the subcategory generated by $P^{\leq}$} By Proposition \ref{proposition:comparison}, we have $\mathcal{B}_{\max}=\mathrm{thick}\left(\{L_{\alpha_{\vec{u}}}\vert\vec{u}\in\mathcal{I}_n^{\geq}\}\right)$. We have noticed in Section \ref{section:Auslander} that by Theorem \ref{theorem:DJL}, there is an equivalence $\Psi:\mathcal{W}_n\simeq\mathit{Perf}(A_n)$ sending $L_{\alpha_{\vec{u}}}$ to $e_{\vec{\omega}}A_n$, with $\omega_i=2n+1-u_{n+1-i}$, $1\leq i\leq n$. Since the change of coordinates $\vec{u}\mapsto\vec{\omega}$ induces a bijection between $\mathcal{I}_n^{\geq}$ and $\mathcal{P}_n^{\leq}$, the object $\bigoplus_{\vec{u}\in\mathcal{I}_n^{\geq}}L_{\alpha_{\vec{u}}}$ of $\mathcal{W}_n$ satisfies
\begin{equation}
\Psi\left(\bigoplus_{\vec{u}\in\mathcal{I}_n^{\geq}}L_{\alpha_{\vec{u}}}\right)\cong\bigoplus_{\vec{\omega}\in\mathcal{P}_n^{\leq}}e_{\vec{\omega}}A_n=e_{\mathcal{P}_n^{\leq}}A_n=P^{\leq}.
\end{equation}
Since an exact equivalence preserves thick subcategories, we get a triangle equivalence
\begin{equation}
\mathcal{B}_{\max}^\mathrm{op}\simeq\mathrm{thick}_{\mathit{Perf}(A_n)}(P^{\leq}).
\end{equation}

\paragraph{Step 2. Construction of a tilting generator} Since $P^{\leq}$ is projective over $A_n$, we have
\begin{equation}
\hom_{\mathit{Perf}(A_n)}\left(P^{\leq},P^{\leq}[i]\right)=0 
\end{equation}
for every $i\neq0$. Let $G=\bigoplus_{\vec{u}\in\mathcal{I}_n^{\geq}}L_{\alpha_{\vec{u}}}$, using the equivalence $\Psi:\mathcal{W}_n\simeq\mathit{Perf}(A_n)$, we get
\begin{equation}
\hom_{\mathcal{W}_n}\left(G,G[i]\right)=0
\end{equation}
for every $i\neq0$. Moreover, by construction, $\mathcal{B}_{\max}^\mathrm{op}=\mathrm{thick}(G)$. Thus $G$ is a tilting generator of $\mathcal{B}_{\max}^\mathrm{op}$. Let $G^\mathrm{op}$ denote the corresponding generator of $\mathcal{B}_{\max}$, we have
\begin{equation}
\hom_{\mathcal{W}_n^\mathrm{op}}\left(G^\mathrm{op},G^\mathrm{op}[i]\right)\cong\hom_{\mathcal{W}_n}(G,G[i])=0
\end{equation}
for every $i\neq0$. Furthermore, $\mathcal{B}_{\max}=\mathrm{thick}(G^\mathrm{op})$, so $G^\mathrm{op}$ is a tilting generator of $\mathcal{B}_{\max}$. This proves (ii).

\paragraph{Step 3. Identification with the derived category of Dyck words} Since $P^{\leq}$ is a tilting generator of $\mathrm{thick}(P^{\leq})\subset\mathit{Perf}(A_n)$, derived Morita theory gives a triangle equivalence
\begin{equation}
\mathrm{thick}(P^{\leq})\simeq\mathit{Perf}\left(\mathrm{End}_{A_n}(P^{\leq})\right).
\end{equation}
We claim that $\mathrm{End}_{A_n}(P^{\leq})\cong e_{\mathcal{P}_n^{\leq}}A_ne_{\mathcal{P}_n^{\leq}}$. To see this, simply note that the homomorphism
\begin{equation}
\begin{split}
e_{\mathcal{P}_n^{\leq}}A_ne_{\mathcal{P}_n^{\leq}}&\rightarrow\mathrm{End}_{A_n}(e_{\mathcal{P}_n^{\leq}}A_n) \\
a&\mapsto a\cdot,
\end{split}
\end{equation}
where $a\cdot$ denotes the left multiplication by $a$, is an isomorphism. Combining with Step 2, we obtain an equivalence
\begin{equation}
\mathcal{B}_{\max}^\mathrm{op}\simeq\mathit{Perf}(e_{\mathcal{P}_n^{\leq}}A_ne_{\mathcal{P}_n^{\leq}}).
\end{equation}
Applying Theorem \ref{theorem:Pan}, (i), we conclude that
\begin{equation}\label{eq:equiv}
\mathcal{B}_{\max}^\mathrm{op}\simeq D^b(\mathcal{P}_n^{\leq}).
\end{equation}
On the other hand, Lemma \ref{lemma:PDyck} gives an isomorphism of posets $\mathcal{P}_n^{\leq}\cong\mathrm{Dyck}_n^\mathrm{op}$. Combining with (\ref{eq:equiv}), we get the equivalence $\mathcal{B}_{\max}\simeq D^b(\mathrm{Dyck}_n)$, which proves (i).

\paragraph{Step 4. Generation by Serre translates} Since triangle equivalences intertwine Serre functors, there is a natural isomorphism
\begin{equation}\label{eq:Serre1}
\Psi\circ\mathbb{S}_n\cong\mathbb{S}_A\circ\Psi.
\end{equation}
In particular, for every integer $r$ we have $\Psi\left(\mathbb{S}_n^r(G)\right)\cong\mathbb{S}_A^r(P^{\leq})$. By Theorem \ref{theorem:Pan}, (ii),
\begin{equation}
\mathrm{thick}\left(\left\{\mathbb{S}_A^r(P^{\leq})\left\vert1\leq r\leq2n+1\right.\right\}\right)=\mathit{Perf}(A_n).
\end{equation}
Applying a quasi-inverse of $\Psi$ and using (\ref{eq:Serre1}), we obtain
\begin{equation}
\mathrm{thick}\left(\left\{\mathbb{S}_n^r(G)\left\vert1\leq r\leq2n+1\right.\right\}\right)=\mathcal{W}_n.
\end{equation}
Since $\mathcal{B}_{\max}^\mathrm{op}=\mathrm{thick}(G)$, it follows that
\begin{equation}
\mathrm{thick}\left(\left\{\mathbb{S}_n^r(\mathcal{B}_{\max}^\mathrm{op})\left\vert1\leq r\leq2n+1\right.\right\}\right)=\mathcal{W}_n.
\end{equation}
Now (iii) is proved by passing to the opposite category and using the fact that the Serre functor of the opposite category is the inverse of the original Serre functor.
\end{proof}

We can now finish the proof of Theorem \ref{theorem:main}, by applying Theorem \ref{theorem:exceptional} inductively to the sequence of exchanges constructed in Proposition \ref{proposition:interpolation}, starting from $\mathcal{B}_{\max}$, which has been identified with the derived category of Dyck words in Proposition \ref{proposition:maxD}.

\begin{proof}[Proof of Theorem \ref{theorem:main}]
The case $n=2$ can be checked directly, so we assume $n\geq3$. 

By Proposition \ref{proposition:interpolation}, there exists a finite sequence $\mathcal{K}^{(0)},\cdots,\mathcal{K}^{(N)}$ of sets of representatives of the $\mathbb{Z}_{2n+1}$-orbits in $\mathcal{I}_n$, such that $\mathcal{K}^{(0)}=\mathcal{K}_\theta$ and $\mathcal{K}^{(N)}=\mathcal{K}_{\max}$. By definition, the associated triangulated categories $\mathcal{B}^{(0)},\cdots,\mathcal{B}^{(N)}$ satisfy
\begin{equation}
\mathcal{B}^{(0)}=\mathcal{B}_\theta^\mathrm{op},\textrm{ }\mathcal{B}^{(N)}=\mathcal{B}_{\max}.
\end{equation}
Our goal is to prove that $\mathcal{B}^{(0)}\simeq\mathcal{B}^{(N)}$. By Proposition \ref{proposition:maxD}, we have $\mathcal{B}^{(N)}\simeq D^b(\mathrm{Dyck}_n)$, $\mathcal{B}^{(N)}$ admits a tilting generator, and $\mathrm{thick}\left(\left\{\left.\mathbb{S}_n^{-i}\left(\mathcal{B}^{(N)}\right)\right\vert 0\leq i\leq 2n\right\}\right)=\mathcal{W}_n^\mathrm{op}$. Furthermore, by Theorem \ref{theorem:DJL}, $\mathcal{W}_n^\mathrm{op}$ is smooth and proper, and its Serre functor $\mathbb{S}_n^{-1}$ has the property that $\mathbb{S}_n^{-2n-2}$ is a degree shift. Thus the restrictions on the ambient category $\mathcal{T}$ before the statement of Theorem \ref{theorem:exceptional} are satisfied.

We proceed by descending induction on $r$ to show that for every $0\leq r\leq N$, we have
\begin{itemize}
	\item[(i)] $\mathcal{B}^{(r)}\simeq D^b(\mathrm{Dyck}_n)$,
	\item[(ii)] $\mathcal{B}^{(r)}$ admits a tilting generator.
	\item[(iii)] $\mathrm{thick}\left(\left\{\left.\mathbb{S}_n^{-i}\left(\mathcal{B}^{(r)}\right)\right\vert 0\leq i\leq 2n\right\}\right)=\mathcal{W}_n^\mathrm{op}$.
\end{itemize}
Assume that (i)---(iii) hold for some $r$ with $1\leq r\leq N$, we shall prove that they also hold for $r-1$. By Proposition \ref{proposition:interpolation}, there exist two distinct subsets $K,J\in\mathcal{I}_n$, belonging to the same $\mathbb{Z}_{2n+1}$-orbit, such that $\mathcal{K}^{(r-1)}=\left(\mathcal{K}^{(r)}\setminus\{J\}\right)\cup\{K\}$. Since the $\mathbb{Z}_{2n+1}$-action is free, there exists a unique integer $1\leq m\leq2n$ such that $J=K+m$. As in Section \ref{section:object}, let
\begin{equation}
\mathcal{U}=\mathrm{thick}\left(\left\{L_I\left\vert I\in\mathcal{K}^{(r)}\cap\mathcal{K}^{(r-1)}\right.\right\}\right)
\end{equation}
be the thick triangulated category generated by the common objects of $\mathcal{B}^{(r)}$ and $\mathcal{B}^{(r-1)}$, then
\begin{equation}
\mathcal{B}^{(r)}=\mathrm{thick}(\mathcal{U},L_J),\textrm{ }\mathcal{B}^{(r-1)}=\mathrm{thick}(\mathcal{U},L_K).
\end{equation}
The hypotheses of Theorem \ref{theorem:exceptional} hold for $\mathcal{B}^{(r)}$ and $\mathcal{B}^{(r-1)}$, which play the roles of $\mathcal{B}$ and $\mathcal{B}'$ there, respectively. These follow from Proposition \ref{proposition:interpolation}, (iii), (iv), (v) and the induction hypotheses (ii) and (iii) above. By Theorem \ref{theorem:exceptional}, we get a triangle equivalence
\begin{equation}\label{eq:B}
\mathcal{B}^{(r-1)}\simeq\mathcal{B}^{(r)}
\end{equation}
and the generation property
\begin{equation}
\mathrm{thick}\left(\left\{\left.\mathbb{S}_n^{-i}\left(\mathcal{B}^{(r-1)}\right)\right\vert 0\leq i\leq 2n\right\}\right)=\mathcal{W}_n^\mathrm{op}.
\end{equation}
Combining (\ref{eq:B}) with the induction hypothesis (i), we have $\mathcal{B}^{(r-1)}\simeq D^b(\mathrm{Dyck}_n)$. Since a triangle equivalence preserves tilting generators, we conclude that $\mathcal{B}^{(r-1)}$ also admits a tilting generator. This establishes the properties (i)---(iii) above for $\mathcal{B}^{(r-1)}$. Taking $r=0$ we obtain the equivalence
\begin{equation}
\mathcal{B}_\theta^\mathrm{op}\simeq D^b(\mathrm{Dyck}_n).
\end{equation}

By Theorem \ref{theorem:sector}, there is a triangle equivalence $\mathcal{B}_\theta\simeq D^\mathit{perf}\mathcal{F}(w_n)$. Passing to the opposite category and using Theorem \ref{theorem:Dyck}, we have
\begin{equation}\label{eq:final}
D^\mathit{perf}\mathcal{F}(w_n)^\mathrm{op}\simeq\mathcal{B}_\theta^\mathrm{op}\simeq D^b(\mathrm{Dyck}_n)\simeq D^b(\mathrm{Tam}_n).
\end{equation}
Since the Tamari poset is self-dual, with self-duality induced  by the reflection of planar binary trees, we have
\begin{equation}
D^b(\mathrm{Tam}_n)\simeq D^b(\mathrm{Tam}_n^\mathrm{op})\simeq D^b(\mathrm{Tam}_n)^\mathrm{op}.
\end{equation}
This fact and (\ref{eq:final}) finish the proof.
\end{proof}


\begin{thebibliography}{99}
\bibitem{asa}M. Abouzaid and P. Seidel, \textit{An open string analogue of Viterbo functoriality}. Geom. Topol. 14 (2010), no. 2, 627--718.
\bibitem{jas}J. Asplund, \textit{Singular Legendrian unknot links and relative Ginzburg algebras}. Algebr. Geom. Topol., 25(6):3737--3754, 2025.
\bibitem{daICM}D. Auroux, \textit{Fukaya categories and bordered Heegaard-Floer homology}. Proceedings of the International Congress of Mathematicians. Volume II, Hindustan Book Agency, New Delhi, 2010, pp. 917--941.
\bibitem{daf}D. Auroux, \textit{Fukaya categories of symmetric products and bordered Heegaard-Floer homology}. J. G\"{o}kova Geom. Topol. GGT 4 (2010), 1--54.
\bibitem{fco}F. Chapoton, \textit{On the categories of modules over the Tamari posets}. In Associahedra, Tamari Lattices and Related Structures, Progress in Mathematics 299, 2012, 269--280.
\bibitem{fcp}F. Chapoton, \textit{Posets and fractional Calabi--Yau categories}. Mathematics research reports Volume 6 (2025), 1--16.
\bibitem{ccl}C. Chenevi\`{e}re, \textit{Linear intervals in the Tamari and the Dyck lattices and in the alt-Tamari posets}. arXiv:2209.00418.
\bibitem{cghh}L. C\^{o}t\'{e}, B. Gammage and J. Hilburn, \textit{Hypertoric Fukaya categories and categories $\mathcal{O}$}. Annales Henri Lebesgue 9 (2026) 1065--1122.
\bibitem{idr}I. Di Dedda, \textit{Realising perfect derived categories of Auslander algebras of type $A$ as Fukaya--Seidel categories}. J. Symplectic Geom. Volume 21 (2023), no. 2, 383--438.
\bibitem{ids}I. Di Dedda, \textit{Symplectic higher Auslander correspondence for type $A$}. Quantum Topol. (2026), published online first.
\bibitem{djlt}T. Dyckerhoff, G. Jasso, and Y. Lekili, \textit{The symplectic geometry of higher Auslander algebras: symmetric products of disks}. Forum Math. Sigma 9 (2021), Paper No. e10, 49 pp.
\bibitem{elf}T. Etg\"{u} and Y. Lekili, \textit{Fukaya categories of plumbings and multiplicative preprojective algebras}. Quantum Topol. 10 (2019), no. 4, 777--813.
\bibitem{gpss}S. Ganatra, J. Pardon and V. Shende, \textit{Sectorial descent for wrapped Fukaya categories}. J. Amer. Math. Soc. 37 (2024), 499--635.
\bibitem{tgf}T. Gottesman, \textit{Fractionally Calabi--Yau lattices that tilt to higher Auslander algebras of type $A$}. Adv. Math. 488 (2026), Article 110785.
\bibitem{ega}E. Gorsky, \textit{Arc spaces and DAHA representations}. Sel. Math. New Ser. 19, 125--140 (2013).
\bibitem{ggsq}E. Gorsky, S. Gukov and M. Sto\v{s}i\'{c}, \textit{Quadruply-graded colored homology of knots}. Fundamenta Mathematicae 243 (2018), 209--299.
\bibitem{htp}S. Huang and D. Tamari, \textit{Problems of associativity: A simple proof for the lattice property of systems ordered by a semi-associative law}. J. Combinatorial Theory, Series A, 13 (1972): 7--13.
\bibitem{oic}O. Iyama, \textit{Cluster tilting for higher Auslander algebras}. Adv. Math. 226 (2011), no. 1, 1--61.
\bibitem{klt}D. Karabas and S. Lee, \textit{The wrapped Fukaya category of plumbings}. J. Symplectic Geom. 23 (4) (2025), 853--949.
\bibitem{bko}B. Keller, \textit{On differential graded categories}. International Congress of Mathematicians, vol. II, Eur. Math. Soc., Zürich, 2006, pp. 151--190.
\bibitem{lllmf}S. Lee, Y. Li, S. Liu, and C.Y. Mak, \textit{Fukaya categories of hyperplane arrangements}. Geom. Topol. 29(9) (2025), 4841--4909.
\bibitem{ylk}Y. Li, \textit{Koszul duality via suspending Lefschetz fibrations}, J. Topology (2019) 12 (4), 1174--1245.
\bibitem{oth}S. Oppermann and H. Thomas, \textit{Higher-dimensional cluster combinatorics and representation theory}, J. Eur. Math. Soc. 14 (2012), no. 6, 1679--1737.
\bibitem{spr}S. Pan, \textit{Relative tilting, interlacing categories and rational Dyck posets}. arXiv:2608.06696.
\bibitem{tph}T. Perutz, \textit{Hamiltonian handleslides for Heegaard Floer homology}. Proceedings of G\"{o}kova Geometry Topology Conference 2007, G\"{o}kova Geometry/Topology Conference (GGT), G\"{o}kova, 2008, pp. 15--35.
\bibitem{brt}B. Rognerud, \textit{The bounded derived categories of the Tamari lattices are fractionally Calabi--Yau}. Adv. Math. 389 (2021), 31 pp.
\bibitem{psf}P. Seidel, \textit{Fukaya categories and Picard--Lefschetz theory}. Zurich Lectures in Advanced Mathematics. European Mathematical Society (EMS), Z\"{u}rich, 2008.
\bibitem{pss}P. Seidel, \textit{Suspending Lefschetz fibrations, with an application to local mirror symmetry}. Comm. Math. Phys. 297 (2010), 515--528.
\bibitem{psf1}P. Seidel, \textit{Fukaya $A_\infty$-structures associated to Lefschetz fibrations}. J. Symplectic Geom. Volume 10, Number 3 (2012), 325--388.
\bibitem{kss}K. Siegel, \textit{Squared Dehn twists and deformed symplectic invariants}. J. Symp. Geom. 19(5), 1189--1280, 2021.
\bibitem{isq}I. Smith, \textit{Quiver algebras as Fukaya categories}. Geom. Topol. 19 (2015), no. 5, 2557--2617.
\bibitem{zso}Z. Sylvan, \textit{On partially wrapped Fukaya categories}. J. Topol., 12(2): 372--441, 2019.
\bibitem{wxr}W. Xing, \textit{Replicated algebras derived equivalent to higher Auslander algebras of type $\mathbb{A}$}. arXiv:2511.22655.
\end{thebibliography}
\end{document}